\documentclass[11pt,reqno,a4paper]{amsart}

\usepackage[margin=25mm]{geometry}
\usepackage{amsmath,amssymb,amsthm,mathtools,array}

\usepackage[hidelinks]{hyperref}
\usepackage{lmodern,microtype,booktabs}
\usepackage{tikz}
\usepackage{placeins,capt-of}
\usepackage[T1]{fontenc}
\usepackage{etoolbox}

\allowdisplaybreaks[2]
\hypersetup{pdftitle={A Berger criterion for conformal holonomy},bookmarksnumbered=true,bookmarksdepth=2}

\newtheorem{thm}{Theorem}[section]
\newtheorem{mainthm}{Theorem}

\newtheorem{lem}[thm]{Lemma}
\newtheorem{prop}[thm]{Proposition}
\newtheorem{cor}[thm]{Corollary}

\newtheorem*{introcompletion}{\hyperref[alg]{Theorem~\ref*{alg} \textnormal{(Algebraic curvature completion)}}}
\newtheorem*{introberger}{\hyperref[berger]{Theorem~\ref*{berger} \textnormal{(Conformal Berger criterion)}}}
\newtheorem*{introuniform}{\hyperref[uniform]{Theorem~\ref*{uniform} \textnormal{(Uniform realisation via Bianchi tableaux)}}}
\newtheorem*{introcr}{\hyperref[fullcr]{Theorem~\ref*{fullcr} \textnormal{(Completely reducible conformal holonomy)}}}
\newtheorem*{introthm}{\hyperref[lorcomplete]{Theorem~\ref*{lorcomplete} \textnormal{(Lorentzian conformal holonomy)}}}

\theoremstyle{remark}
\newtheorem*{introremark}{Remark}
\newtheorem{rema}[thm]{Remark}
\newtheorem{example}[thm]{Example}
\theoremstyle{plain}

\newcommand{\g}{\mathfrak g}
\newcommand{\h}{\mathfrak h}
\newcommand{\hprescribed}{{\overline{\mathfrak h}}}
\newcommand{\Hprescribed}{{\overline{\mathcal H}}}
\newcommand{\D}{\mathcal D}
\newcommand{\T}{\mathcal T}
\newcommand{\Ric}{\operatorname{Ric}}
\newcommand{\Div}{\operatorname{div}}
\newcommand{\rk}{\operatorname{rk}}
\newcommand{\im}{\operatorname{im}}
\newcommand{\tr}{\operatorname{tr}}
\newcommand{\ad}{\operatorname{ad}}
\newcommand{\so}{\mathfrak{so}}
\newcommand{\slie}{\mathfrak{sl}}
\newcommand{\gl}{\mathfrak{gl}}
\newcommand{\spn}{\operatorname{span}}
\newcommand{\C}{\mathbb C}
\newcommand{\pair}[2]{\langle #1,#2\rangle}
\newcommand{\Ber}{\operatorname{Ber}}
\newcommand{\K}{\mathcal K_0}
\newcommand{\jj}{\mathfrak j}
\newcommand{\pp}{\mathfrak p}
\newcommand{\bb}{\mathfrak b}
\newcommand{\nn}{\mathfrak n}
\newcommand{\su}{\mathfrak{su}}
\newcommand{\spin}{\mathfrak{spin}}
\newcommand{\sprm}{\mathfrak{sp}}

\makeatletter
\patchcmd{\abstract}{\leftmargin3pc}{\leftmargin1pc}{}{}
\patchcmd{\@maketitle}{\global\topskip42\p@}{\global\topskip15\p@}{}{}
\patchcmd{\@maketitle}{\dimen@34\p@}{\dimen@14\p@}{}{}
\patchcmd{\@setauthors}{\@topsep30\p@}{\@topsep18\p@}{}{}
\makeatother

\title{A Berger criterion for conformal holonomy}
\author[Hammerl]{Matthias Hammerl}
\email{matthias.hammerl@univie.ac.at}
\subjclass[2020]{Primary 53C29; Secondary 53C18, 53B30}

\keywords{Conformal holonomy, Berger criterion, algebraic curvature tensors, Lorentzian
  conformal geometry}
\date{4 January 2027}

\begin{document}

\begin{abstract}
We establish a Berger criterion for the holonomy of smooth conformal structures in
arbitrary signature by solving an algebraic curvature completion problem for orthogonal
Lie subalgebras. The criterion is also sufficient if the subalgebra acts completely
reducibly or the conformal signature is Lorentzian. In both cases we classify the holonomy
representations and realise each of them locally by a real-analytic conformal structure.
The complete list of irreducible conformal holonomy representations has eight entries. In
Lorentzian signature there are, up to orthogonal conjugacy, three representations in
dimension~$3$, eleven in dimension~$4$ and twenty-six in dimension~$5$. In every higher
dimension there are continuous families, although only finitely many abstract Lie algebras
occur in each dimension. Finally, we show that conformal structures with proper holonomy
and non-zero obstruction tensor are, locally on a dense open set, Fefferman structures,
Bryant structures or conformal classes admitting Walker metrics.
\end{abstract}

\maketitle
\linespread{1}\selectfont
\section{Introduction}\label{sec:intro}
A striking feature of Berger's classification of Riemannian holonomy is the brevity of the list.
Once locally symmetric spaces are set aside, the list of irreducible restricted holonomy groups
has just seven entries \cite{Ber55,Sim62,Ale68}.

What is the corresponding list of irreducible conformal holonomy representations?

A conformal structure $c=[g]$ of signature $(p,q)$ on a manifold $M$ of dimension $n=p+q\ge3$ is
equivalently encoded by the standard tractor bundle $\T$ of rank $n+2$ with its metric of
signature $(p+1,q+1)$, canonical isotropic line and normal conformal tractor connection
$\nabla^\T$ \cite{BEG94}. By \emph{conformal holonomy} we mean the holonomy algebra
$\h_x\subset\so(\T_x)$ of $\nabla^\T$, considered up to orthogonal conjugacy \cite{BJ10}.

The question has remained open in arbitrary signature. Lischewski \cite{Lis15} identified the
absence of an analogue of Berger's algebraic criterion as one obstacle.

In this article we establish \hyperref[berger]{such a criterion} and obtain the complete list
of irreducible conformal holonomy representations. It has eight entries.

\begin{table}[!ht]
\setlength{\belowcaptionskip}{0pt}
\centering
\setlength{\tabcolsep}{10pt}
\renewcommand{\arraystretch}{1.23}
\setlength{\belowbottomsep}{5pt}
\begin{tabular}{@{}llcc@{}}
\toprule
Lie algebra $\h$ & Tractor representation & Conformal signature & $\dim\h_\ell^1$\\
\midrule
$\so(p+1,q+1)$ & Standard on $\mathbb R^{p+1,q+1}$ & $(p,q)$ & $n$\\
$\su(r,s)$, $r+s\ge3$ & Standard on $\C^{r,s}$ & $(2r-1,2s-1)$ & $1$\\
$\sprm(r,s)$ & Standard on $\mathbb H^{r,s}$ & $(4r-1,4s-1)$ & $0$\\
$\mathfrak g_{2(2)}$ & Standard on $\mathbb R^7$ & $(2,3)$ or $(3,2)$ & $2$\\
$\spin(4,3)$ & Spin on $\mathbb R^8$ & $(3,3)$ & $3$\\
\addlinespace[4pt]
$\so(k,\C)_{\mathbb R}$, $k\ge5$ & Standard on $\C^k$ & $(k-1,k-1)$ & $0$\\
$(\mathfrak g_2^\C)_{\mathbb R}$ & Standard on $\C^7$ & $(6,6)$ & $0$\\
$\spin(7,\C)_{\mathbb R}$ & Spin on $\C^8$ & $(7,7)$ & $0$\\
\bottomrule
\end{tabular}
\caption{Irreducible conformal holonomy
  (Theorem~\ref{confclassification}).}\label{tab:irreducible}
{\small\centering
The last column gives the dimension of $\h_\ell^1=\h\cap(\ell\wedge\ell^\perp)$ for any
isotropic line $\ell$.\par}
\end{table}

In the first five cases the connected holonomy group acts transitively on the quadric of
isotropic lines in $\T_x$. Under this additional assumption Alt \cite{Alt12} had reduced the
problem to seven cases, two of which we exclude.

\newpage
\linespread{.96}\selectfont
Berger's criterion \cite{Ber55} states that the holonomy algebra $\h$ of a pseudo-Riemannian
manifold is spanned by the values of $\h$-valued algebraic curvature tensors on the tangent space.

This follows from the Ambrose--Singer theorem, which also shows that the parallel translates of
the values of the tractor curvature $\Omega$ span $\h_x$. The difficulty is that $\h_x$ acts on
$\T_x$, whereas $\Omega_x$ takes its arguments in $T_xM$. Leistner \cite{Lei06} proved Berger's
criterion for conformal classes containing a metric with vanishing Cotton tensor, i.e.\ a
$C$-space (see also \cite{AL07}).

In the Fefferman--Graham construction \cite{FG85,FG12} the ambient tangent space at a point of
the metric cone over $x$ identifies with $\T_x$ and the ray direction with the canonical
isotropic line $\ell$. On tangent vectors to the cone the ambient curvature agrees with the
tractor curvature \cite{CG03}. For $n\ne4$ its values with one transverse argument also lie in
$\h_x$ by \cite{CGGH16}. In dimension~$4$ the \hyperref[rem:ambientberger]{comparison} is
restricted to tangential arguments.

In a metric splitting $V=\T_x=\mathbb RY\oplus T_xM\oplus\mathbb RX$ with $\ell=\mathbb RX$,
$X,Y$ null and $(X,Y)=1$, we seek to complete $\Omega_x$ to a Ricci-flat algebraic curvature
tensor
\[
 \Omega_x\colon\Lambda^2T_xM\longrightarrow\h_x
 \qquad\leadsto\qquad
 H\colon\Lambda^2V\longrightarrow\h_x,\qquad H(X\wedge V)=0.
\]
This fixes $H$ on the stabiliser $\pp_\ell=X\wedge V+\Lambda^2T_xM$ of $\ell$. The curvature
identities give a completion in $\so(V)$. We require also $H(Y\wedge u)\in\h_x$ for all
$u\in T_xM$.

For a Lie subalgebra $\h\subset\g=\so(V)$ write $\K(\h)$ for the space of $\h$-valued Ricci-flat
algebraic curvature tensors. Let $\mathcal P_\ell(\h)$ consist of the linear maps
$\pp_\ell\to\h$ which extend to elements of $\K(\g)$. We show that for generic $\ell$ the
extension can be chosen to take values in $\h$:

\begin{introcompletion}\phantomsection\label{intro:sequence}
Let $V$ be an indefinite pseudo-Euclidean space of dimension at least~$4$ and $\h\subset\so(V)$
a Lie subalgebra. For a generic isotropic line $\ell$, restriction to $\pp_\ell$ gives a short
exact sequence
\[
 0\;\longrightarrow\;
 \underbrace{\,S^2_0\h_\ell^1\,}_{\textnormal{ambiguity}}
 \;\longrightarrow\;
 \underbrace{\,\K(\h)\,}_{\textnormal{curvature tensors}}
 \;\xrightarrow{\quad\operatorname{res}_\ell\quad}\;
 \underbrace{\,\mathcal P_\ell(\h)\,}_{\textnormal{partial curvature data}}
 \;\longrightarrow\;0.
\]
\end{introcompletion}
\noindent
Choosing a generator of $\ell$ identifies $\ell\wedge\ell^\perp$ with $\ell^\perp/\ell$, whose
metric defines the trace.

On a dense open set the canonical line is generic for $\h_x$, so that $\Omega_x$ admits the
desired completion. By continuity, parallel translates of the values of $\Omega$ on this set
already span $\h$.

\begin{introberger}
In dimension $n\ge3$ and arbitrary signature the holonomy algebra $\h$ of a smooth conformal
structure satisfies
\[
 \Ber_N(\h)=\h,
\]
where $\Ber_N(\h)$ is the span of the values of all $\h$-valued Ricci-flat algebraic curvature
tensors that annihilate some generic isotropic line.
\end{introberger}

\hyperref[intro:uniform]{Theorem~\ref*{uniform} (below)} gives the converse if $\h$
acts completely reducibly or $V$ has Witt index at most two. In either case $\Ber_N(\h)$ is
the largest conformal holonomy algebra contained in $\h$
(Corollary~\ref{cor:largestconformal}).

For completely reducible $\h$, Ricci-flatness singles out the simple ideals of $\h_\C$ of Dynkin
index one. The condition on the isotropic line then excludes precisely those of rank one:

\begin{introcr}
Let $V$ have signature $(p+1,q+1)$, $p+q\ge3$, and let $\h\subseteq\so(V)$ act completely
reducibly. Then $\h$ occurs as conformal holonomy if and only if $\h_\C$ is semisimple and each
of its simple ideals has rank at least two and Dynkin index one in $\so(V_\C)$.
\end{introcr}

No irreducible symmetric Berger algebra occurs. Indeed, every algebraic curvature tensor with
values in such an algebra is invariant. For such a tensor $R$ the subspace
$\{v\in V:R(v,\cdot)=0\}$ is invariant. If it contains an isotropic line, irreducibility gives
$R=0$.

Among proper irreducible isotropy representations of pseudo-Riemannian symmetric spaces,
precisely the standard complex orthogonal ones occur (Theorem~\ref{symmetricisotropy}). In the
three cases studied by Alt, Di Scala and Leistner \cite{ADL14}, containment in the isotropy
algebra already forces local conformal flatness (Theorem~\ref{symmetricflat}).

Alekseevsky, Cort\'es and Leistner \cite{ACL23} realised the last three entries of
Table~\ref{tab:irreducible} as holonomies of metric cones. We complexify suitable Ricci-flat
Riemannian cones and show that the induced conformal structures have the same holonomy algebras
(Proposition~\ref{holonomyrestriction}).

\newpage
\begingroup
\linespread{.986}\selectfont
\setlength{\parskip}{2pt}
In \hyperref[definiteclassification]{positive-definite} and \hyperref[lorcomplete]{Lorentzian}
signature we prove the converse of the conformal Berger criterion without any irreducibility
assumption. The positive-definite classification (Theorem~\ref{definiteclassification}) goes
back to Armstrong \cite{Arm07a} (see also \cite{AL12}). The classification of irreducible
Lorentzian conformal holonomy was completed in \cite{ADL14}.

\begin{introthm}
In Lorentzian signature there are, up to orthogonal conjugacy, three conformal holonomy
representations in dimension~$3$, eleven in dimension~$4$ and twenty-six in dimension~$5$. In
every dimension $n\ge6$ there are continuous families, although only finitely many Lie algebras
occur up to isomorphism for each $n$.
\end{introthm}

\noindent
In dimension three we recover Cartan's classification \cite{Car26}. The three conformal holonomy
algebras in Lorentzian signature are
\[
 \so(3,2),\qquad \slie(2,\mathbb R)\ltimes\mathfrak{heis}_3,\qquad 0.
\]

\noindent
In dimension four we obtain the eleven algebras in Table~\ref{low:table}:

\begingroup
\setlength{\intextsep}{15pt plus 2pt minus 2pt}
\begin{table}[!ht]
\setlength{\belowcaptionskip}{0pt}
\setlength{\tabcolsep}{15pt}
\renewcommand{\arraystretch}{1.02}
\setlength{\belowbottomsep}{5pt}
\centering
\begin{tabular*}{\dimexpr\linewidth-2\captionindent\relax}{@{\extracolsep{\fill}}llc@{}}
\toprule
Lie algebra $\h$ & Fixed subspace in $\mathbb R^{4,2}$ & $\dim\h$\\
\midrule
$\so(4,2)$ & $0$ & 15\\
$\su(2,1)$ & $0$ & 8\\
\addlinespace[2pt]
$(\gl(2,\mathbb R)\oplus\so(2))\ltimes\mathfrak{heis}_5$ & $0$ & 10\\
$\slie(2,\mathbb R)\ltimes\mathfrak{heis}_5$ & $0$ & 8\\
\addlinespace[2pt]
$\so(4,1)$ & Negative line & 10\\
$\so(3,2)$ & Positive line & 10\\
$\slie(2,\mathbb R)\ltimes\mathfrak{heis}_3$ & Positive line & 6\\
\addlinespace[2pt]
$\so(3,1)\ltimes\mathbb R^{3,1}$ & Isotropic line & 10\\
$\mathfrak{sim}(2)\ltimes\mathbb R^{3,1}$ & Isotropic line & 8\\
\addlinespace[2pt]
$\mathfrak{heis}_5$ & Totally isotropic plane & 5\\
\addlinespace[2pt]
$0$ & $\mathbb R^{4,2}$ & 0\\
\bottomrule
\end{tabular*}
\caption{Conformal holonomy in signature $(3,1)$.}\label{low:table}
\end{table}
\endgroup

In dimensions~$3$ to~$5$ the abstract Lie algebra determines the orthogonal conjugacy class. In
dimension~$6$ there are two nilpotent families and six further nilpotent classes. In all
continuous families the algebra fixes a totally isotropic plane pointwise
(Remark~\ref{rem:brinkmann}).

\medskip
Can we realise all these representations by a single construction, without first classifying
them? For torsion-free connections with holonomy in $\h$, Bryant \cite{Bry00} explains how to
apply Cartan's realisation theorem to the tableau defined by the second Bianchi identity. In
the conformal case we let the tableau vary along the null cone:

\begin{introuniform}\phantomsection\label{intro:uniform}
Let $V$ have signature $(p+1,q+1)$, $p+q\ge3$, and let $\h\subseteq\so(V)$ satisfy
$\h=\Ber_N(\h)$. Suppose that $\h$ acts completely reducibly or that $\min(p,q)\le1$.

For a generic null vector $v$ the Bianchi tableau $\mathsf T_v$ defined in \eqref{un:formula}
is involutive. As $v$ varies, the values of $\mathsf T_v$ span $\h$ even if all arguments are
tangent to the null cone at $v$. The same holds for each prolongation.

There is a local real-analytic conformal structure with a straight Ricci-flat ambient metric
such that both holonomy algebras equal $\h$. We may require the ambient curvature to vanish
to any prescribed finite order at a point of the cone.
\end{introuniform}

If $\h$ acts completely reducibly, $\mathsf T_v$ is the full second Bianchi tableau on
$\K(\h_v)$, where $\h_v$ is the stabiliser of $v$ in $\h$. In general the representation
determines an invariant flag which singles out the required subtableau.

In signature $(7,7)$ we exhibit a non-zero abelian algebra $\mathfrak b=\Ber_N(\mathfrak b)$
such that no non-zero subalgebra of $\mathfrak b$ occurs as smooth conformal holonomy
(Proposition~\ref{un:counter}).

\par\endgroup
\newpage
\begingroup
\linespread{1.035}\selectfont
\setlength{\parskip}{6pt}
Independently of Theorem~\ref{uniform}, we give explicit geometric realisations of all eight
irreducible representations (Table~\ref{tab:irrrealisations}) and of every Lorentzian case in
dimensions three and four (Table~\ref{low:metrics}). Several of these realisations have
non-vanishing obstruction tensor, whereas those furnished by Theorem~\ref{uniform} are
obstruction-flat in even dimensions.

\begingroup
\setlength{\abovedisplayskip}{10pt}
\setlength{\belowdisplayskip}{10pt}
We return to the kernel in Theorem~\ref{alg}. In even dimensions the Fefferman--Graham
obstruction tensor $\mathcal O$ gives a distinguished example of the difference between two
completions. Indeed, by the insertion theorem of Leistner and Lischewski \cite{LL17},
\[
 X\wedge\mathcal O_x^\sharp(u)\in\h_x\qquad\text{for all }u\in T_xM.
\]
Thus the symmetric trace-free tensor $\mathcal O_x$ lies in the
\hyperref[intro:sequence]{kernel} $S^2_0\h_\ell^1$ via $u\mapsto X\wedge u$.

As $\ell$ varies over the generic isotropic lines, the values of all such differences span an
ideal $\jj(\h)$ of $\h$ (Theorem~\ref{alg}). By continuity the insertions transported to a fixed
point span a subspace $\mathfrak i_{\mathcal O}\subseteq\jj(\h)$. We show that equality holds in
any signature if $\mathcal O$ is non-zero somewhere (Theorem~\ref{obstructionideal}):
\[
 \mathcal O\not\equiv0 \quad\Rightarrow\quad
 \underbrace{\mathfrak i_{\mathcal O}}_{\text{obstruction}}
 =
 \underbrace{\jj(\h)}_{\text{ambiguity}}.
\]
In fact, any single non-zero insertion generates $\jj(\h_x)$ as an ideal of $\h_x$. For
completely reducible holonomy both sides of the identity then equal $\h$.

\par\endgroup
A non-zero fixed tractor gives a parallel tractor $I$ on the universal cover. Applying
$X\wedge\mathcal O^\sharp(u)$ to $I$ and taking the tangent component gives
$(X,I)\mathcal O^\sharp=0$, so $\mathcal O=0$ by density.

Thus $\mathcal O\not\equiv0$ excludes all continuous Lorentzian families. In dimension~$4$ only
the first four entries in Table~\ref{low:table} remain if the Bach tensor is non-zero somewhere
(Corollary~\ref{low:bach}). In positive-definite signature $\mathcal O\not\equiv0$ forces full
holonomy \cite{LL17}.

\begingroup
\edef\introindent{\the\parindent}
\noindent\begin{minipage}[t]{\linewidth}
\setlength{\parindent}{\introindent}
\setlength{\abovecaptionskip}{9pt}
Corollary~\ref{cor:obstructiongeometries} shows that, for proper holonomy and $\mathcal
O\not\equiv0$, the three cases in Figure~\ref{fig:obstruction-geometries} exhaust the local
possibilities on a dense open set.

\vspace{10pt}
\begingroup
\centering
\begin{tikzpicture}[font=\small]
\tikzset{box/.style={draw, rounded corners=2pt, align=center, inner sep=4pt}}
\node[box, fill=black!5, text width=7cm] (hyp) at (0,0)
 {Proper conformal holonomy\\$\mathcal O\not\equiv0$};
\node[box, text width=4.5cm, minimum height=2.8cm] (f) at (-5.05,-2.73)
 {\textbf{Fefferman}\\CR geometry or\\torsion-free Lagrangean\\contact geometry\\[2pt]$\rk\mathcal O\le1$};
\node[box, text width=4.5cm, minimum height=2.8cm] (b) at (0,-2.73)
 {\textbf{Bryant}\\Generic three-plane\\distribution\\Signature $(3,3)$\\[2pt]$\rk\mathcal O\le3$};
\node[box, text width=4.5cm, minimum height=2.8cm] (w) at (5.05,-2.73)
 {\textbf{Walker}\\$L$ parallel and\\totally isotropic\\\smash[t]{$\im\Ric^\sharp,\im\mathcal O^\sharp\subset L$}\\[2pt]$\rk\mathcal O\le\dim L$};
\draw (hyp.south) -- ++(0,-0.32) coordinate (fork);
\draw[->] (fork) -| (f.north);
\draw[->] (fork) -- (b.north);
\draw[->] (fork) -| (w.north);
\end{tikzpicture}
\par
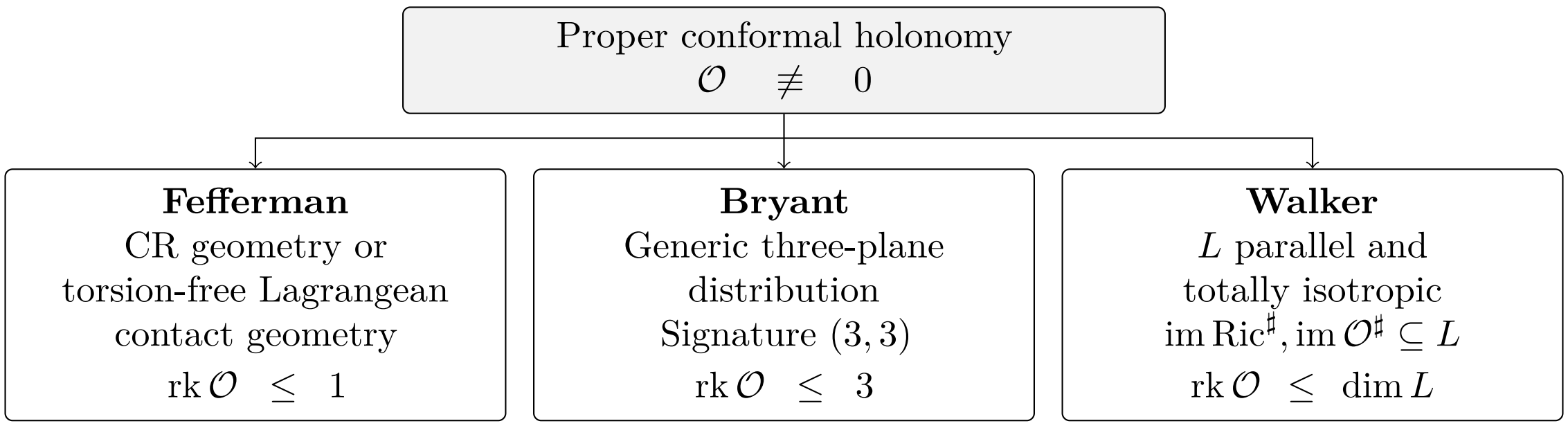
\captionof{figure}{Local geometries for proper holonomy and non-zero obstruction tensor.}
\label{fig:obstruction-geometries}
\par\endgroup
\end{minipage}\par
\endgroup

In particular, outside signature $(3,3)$ a single value of the obstruction tensor of rank at
least two forces the Walker case (Corollary~\ref{obstructionrank}).

\par\endgroup
\newpage
\begingroup
\linespread{1}\selectfont
\pdfbookmark[1]{Contents}{organisation}
\begingroup
\setlength{\parindent}{0pt}
\newcommand{\itemline}[3]{%
  \noindent\makebox[1.75em][l]{\hyperref[#1]{\textbf{#2.}}}%
  \hyperref[#1]{{\small\bfseries\nameref*{#1}}}\hfill
  {\small\itshape\mbox{#3}}\makebox[2.2em][r]{\pageref{#1}}\par\nobreak}
\newcommand{\detail}[1]{%
  \vspace{1pt}\begingroup
  \leftskip=1.75em\rightskip=2.2em
  \small\setlength{\baselineskip}{13pt}\noindent #1\par\endgroup}
\newcommand{\atsec}[1]{\hyperref[#1]{\S\,\ref*{#1}}}
\newcommand{\atsecs}[2]{\S\S\,\ref{#1}--\ref{#2}}
\newcommand{\oneThm}[1]{\hyperref[#1]{Theorem~\ref*{#1}}}
\newcommand{\twoThm}[2]{Theorems~\ref{#1} and~\ref{#2}}
\newcommand{\nextentry}{\par\vspace{7pt}}
\newcommand{\grptitle}[1]{{\centering\scshape #1\par}}
\grptitle{Contents}
\nextentry
\itemline{sec:intro}{1}{}
\detail{Table~\ref{tab:irreducible} shows the eight irreducible cases and Table~\ref{low:table} all
  eleven cases in signature $(3,1)$.}
\nextentry
\itemline{sec:smooth}{2}{\oneThm{alg}}
\detail{If a Ricci-flat algebraic curvature operator takes values in $\h$ on the stabiliser of
  a generic isotropic line $\ell$, it agrees there with an $\h$-valued one. The ambiguity is
  $S^2_0\h_\ell^1$, and as $\ell$ varies the spaces $\h_\ell^1$ span the ideal $\jj(\h)$
  (\atsec{sec:ideal}).}
\nextentry
\itemline{sec:berger}{3}{\twoThm{berger}{uniform}}
\detail{Completing the tractor curvature yields $\h=\Ber_N(\h)$ in every signature. If $\h$
  acts completely reducibly or $V$ has Witt index at most two, we prove the converse without
  using the classification lists. From the representation alone we construct an involutive
  Bianchi tableau which gives a uniform realisation of $\h$ as both conformal and ambient
  holonomy. In signature $(7,7)$ the converse fails even for an abelian algebra
  (\atsec{sec:failure}).}
\nextentry
\itemline{sec:classifications}{4}{\oneThm{fullcr}}
\detail{A completely reducible $\h$ occurs precisely when $\h_\C$ is semisimple and each of
  its simple ideals has rank at least two and Dynkin index one in $\so(V_\C)$. We obtain the
  eight irreducible cases (Table~\ref{tab:irreducible}) and recover Armstrong's classification
  in positive-definite signature (Theorem~\ref{definiteclassification}).}
\nextentry
\itemline{sec:lorcomplete}{5}{\oneThm{lorcomplete}}
\detail{Only finitely many abstract Lie algebras occur in each dimension. In dimensions three
  to five the Lie algebra determines the orthogonal conjugacy class. For $n\ge6$ Ricci-flat
  plane waves realise a three-parameter family of pairwise non-conjugate representations of
  $\mathfrak{heis}_{2n-5}$ (\atsec{sec:waves}).}
\nextentry
\itemline{sec:positiveconformal}{6}{\oneThm{obstructionideal}}
\detail{A single non-zero insertion of the obstruction tensor $\mathcal O$ generates the ideal
  $\jj(\h)$ of \atsec{sec:ideal}. For proper holonomy and $\mathcal O\not\equiv0$, only the
  Fefferman, Bryant and Walker cases of Figure~\ref{fig:obstruction-geometries} occur locally
  on a dense open set.}
\nextentry
\grptitle{Appendices}
\nextentry
\itemline{app:formsandrealisations}{A}{}
\detail{We determine the real forms and signatures and verify the realisations in the
  irreducible case.}
\renewcommand{\nextentry}{\par\vspace{5pt}}
\nextentry
\itemline{app:loralg}{B}{}
\detail{We prove the classification, give the list in dimension five and verify the explicit
  examples.}
\nextentry
\itemline{app:uniform}{C}{}
\detail{We check Cartan's conditions and show that curvature derivatives along the null cone
  span $\h$.}
\nextentry
\smallskip\noindent\hspace*{1.75em}\hyperref[sec:refs]{{\small\bfseries
References}}\hfill\pageref{sec:refs}\par
\endgroup

\vspace{10pt}
\begingroup\small
\makeatletter
\renewcommand{\subsection}{\@startsection{subsection}{2}%
  \z@{.64\linespacing\@plus.7\linespacing}{.27\linespacing}%
  {\normalfont\bfseries\raggedright}}
\makeatother
\subsection*{AI use}
The author used ChatGPT in carrying out computations, constructing examples and counterexamples,
testing conjectures and developing and checking proofs. The classifications in
\S\S\,\ref{sec:classifications}--\ref{sec:positiveconformal}, including the detailed arguments
in Appendices~\ref{app:formsandrealisations} and~\ref{app:loralg}, were carried out by ChatGPT
under the author's guidance, as were the construction of the Bianchi tableau in
Section~\ref{un:construction} and the corresponding involutivity and compatibility calculations
in Appendix~\ref{app:uniform}. The author also used ChatGPT for bibliographical research and in
preparing and revising the manuscript. The underlying mathematical ideas, as well as any
remaining mathematical misconceptions, are~his~own. The author has carefully examined the
arguments throughout the article and takes \mbox{full responsibility for its content.}
\par\endgroup

\vspace{6pt}
\begin{introremark}
The \hyperref[alg]{algebraic curvature completion theorem} underlying our Berger criterion also
has consequences for ambient holonomy. In \cite{H26A} we use the
\hyperref[intro:sequence]{ambiguity in the completion} to determine which ambient holonomy
algebras can occur locally for a given obstruction-flat conformal structure of even dimension.
\end{introremark}

\par\endgroup
\newpage
\linespread{0.986}\selectfont
\addtolength{\abovedisplayskip}{-1pt plus 0pt minus 1.2pt}
\addtolength{\belowdisplayskip}{-1pt plus 0pt minus 1.2pt}
\section{Algebraic curvature completion}\label{sec:smooth}
\subsection{The completion problem}
Let $V$ be an indefinite pseudo-Euclidean space and $\h\subset\so(V)$ a Lie subalgebra. If a
Ricci-flat algebraic curvature operator takes values in $\h$ on the stabiliser of an isotropic
line, does it agree there with an $\h$-valued one?

We assume $\dim V\ge3$ and count positive squares first. Put $G=\mathrm O(V)$, $\g=\so(V)$. Our
conventions for $\g\cong\Lambda^2V$ and its invariant pairing are
\[
 (u\wedge v)z=(v,z)u-(u,z)v,\qquad
 \pair{a}{b}=-\tfrac12\tr(ab),\qquad \pair{a}{u\wedge v}=(u,av).
\]
The pairing identifies $S^2\g$ with the self-adjoint operators on $\g$. Write
$\K(\g)\subset S^2\g$ for the Ricci-flat algebraic curvature operators and
$\K(\h)=\K(\g)\cap S^2\h$ for those taking values in $\h$.

For a Witt pair $X,Y$ of null vectors with $(X,Y)=1$ put $\ell=[X]=\mathbb RX$,
$T=\langle X,Y\rangle^\perp$. Then
\[
 V=\mathbb RY\oplus T\oplus\mathbb RX,\qquad
 \g=\underbrace{(X\wedge V)\oplus\Lambda^2T}_{\mathfrak p_\ell=\operatorname{stab}_{\g}(\ell)}
       \oplus\,(Y\wedge T).
\]
Prescribing $\operatorname{res}_\ell R=R|_{\mathfrak p_\ell}$ fixes all entries of the symmetric
form $\pair{R(-)}{-}$ except
\[
 (u,v)\longmapsto\pair{R(Y\wedge u)}{Y\wedge v},\qquad u,v\in T.
\]
Thus the difference of two symmetric extensions lies in $S^2\mathfrak p_{\ell,+}$, where
$\mathfrak p_{\ell,+}$ is the abelian nilradical of $\mathfrak p_\ell$. For $\h$-valued
extensions it lies in $S^2\h_\ell^1$, with
\[
 \mathfrak p_{\ell,+}=\mathfrak p_\ell^\perp=X\wedge T=\ell\wedge\ell^\perp,
 \qquad \h_\ell^1=\h\cap\mathfrak p_{\ell,+}.
\]
On the density line $\mathbb R[w]$, an element $p\in P_\ell=\operatorname{Stab}_G(\ell)$ with
$pX=\lambda X$ acts by $|\lambda|^{-w}$. The metric on $\ell^\perp/\ell$ induces a metric on
$\mathfrak p_{\ell,+}\cong\ell\otimes(\ell^\perp/\ell)$ with values in
$\mathbb R[-2]\cong\ell^{\otimes2}$, given in the scale $X$ by $s_X(X\wedge u,X\wedge v)=(u,v)$.
Since $s_{\lambda X}=\lambda^{-2}s_X$, the trace-free part $S^2_0F$ of $S^2F$ is well defined
for every subspace $F\subset\mathfrak p_{\ell,+}$, even if $F$ is degenerate. We denote both
$s_X$ and the metric on $T$ by $s$.

Let $Q=G/P$ be the quadric of isotropic lines, with $P$ the stabiliser of a chosen isotropic
line. We call $r(\h):=\min_{\ell\in Q}\dim\h_\ell^1$ the \emph{generic rank} of the family
$\ell\mapsto\h_\ell^1$. Since $\h_\ell^1=\ker(\mathfrak p_{\ell,+}\to\g/\h)$, the \emph{regular
locus} $Q_{\rm reg}(\h)$ where this minimum is attained is dense and Zariski open. The
intersections form a vector bundle there.

For $\h=0,\g$ put $Q_{\rm comp}(\h)=Q$. Otherwise define the \emph{completion locus} by
\[
 Q_{\rm comp}(\h)=\{\ell\in Q_{\rm reg}(\h):\h_\ell^1\ne0
                  \text{ or }\h\not\subset\mathfrak p_\ell\}.
\]
Thus for $0\ne\h\ne\g$ we take the regular locus, omitting the $\h$-invariant lines if $r(\h)=0$.

\begin{mainthm}[Algebraic curvature completion and its ambiguity]\label{alg}
Let $\dim V\ge4$ and let $\h\subset\g$ be a Lie subalgebra. For $\ell$ in the dense open set
$Q_{\rm comp}(\h)$ we have
\[
 \operatorname{res}_\ell\K(\h)
 =\underbrace{\operatorname{res}_\ell\K(\g)\cap\operatorname{Hom}(\mathfrak p_\ell,\h)}_{\mathcal P_\ell(\h)}.
\]
More precisely, restriction to $\mathfrak p_\ell$ gives a short exact sequence
\[
 0\longrightarrow S^2_0\h_\ell^1
 \longrightarrow\K(\h)
 \xrightarrow{\ \operatorname{res}_\ell\ }
 \mathcal P_\ell(\h)
 \longrightarrow0.
\]
The kernel formula holds at every isotropic line. For proper $\h$, $\h_\ell^1$ is totally
isotropic on $Q_{\rm reg}(\h)$ and the kernel there is $S^2\h_\ell^1$. For $\h=\g$ it is
$S^2_0\mathfrak p_{\ell,+}$.

As $\ell$ ranges over any non-empty open subset of $Q_{\rm reg}(\h)$, the images of the
curvature operators in these kernels span the ideal
\[
 \mathfrak j(\h)=\spn_{\ell\in Q_{\rm reg}(\h)}\h_\ell^1.
\]
\end{mainthm}

For proper $\h$ and $\ell\in Q_{\rm comp}(\h)$ each fibre is an affine space of dimension
$r(r+1)/2$, where $r=r(\h)$. For $r=0$ the completion is unique. For $r=1$, if
$\h_\ell^1=\mathbb Rd$ and $H$ is one completion, all completions are $H+t\,d\otimes d$,
$t\in\mathbb R$.

\begin{lem}[The ambiguity at an arbitrary isotropic line]\label{bergeralllinekernel}
For every linear subspace $\h\subset\g$ and every isotropic line $\ell$,
\[
 \ker\big(\operatorname{res}_\ell:\K(\h)\longrightarrow
 \operatorname{Hom}(\mathfrak p_\ell,\h)\big)=S^2_0\h_\ell^1,
 \qquad \operatorname{res}_\ell H=H|_{\mathfrak p_\ell}.
\]
\end{lem}
\begin{proof}
By symmetry the kernel on $S^2\h$ is $S^2\h\cap S^2\mathfrak p_{\ell,+}=S^2\h_\ell^1$. Every
$N\in S^2\mathfrak p_{\ell,+}$ satisfies the first Bianchi identity since the bivectors share
the factor $X$. With $\Ric_R(y,z)=\tr(x\mapsto R(x\wedge y)z)$ and $a=X\wedge w$ we have
$\Ric_{a\otimes a}^\sharp=-a^2=(w,w)X\otimes X^\flat$. Polarisation gives
\[
 \Ric_N^\sharp=\tr_s(N)\,N_X,\qquad N_X=X\otimes X^\flat.\qedhere
\]
\end{proof}

\subsection{Two obstructions to completion}\label{sec:twoobstructions}
Put $\mathfrak p=\mathfrak p_\ell$, $\mathfrak p_+=\mathfrak p_{\ell,+}$ and $\h^1=\h_\ell^1$ at
the line under consideration. We seek a decomposition
\[
 R=H+N,\qquad H\in\K(\h),\qquad N\in S^2_0\mathfrak p_+.
\]
We first ask for a symmetric extension with values in $\h$, leaving aside the curvature
identities.

If $R\in S^2\g$ takes $\mathfrak p$ into $\h$, symmetry gives $R(\h^\perp)\subset\mathfrak p_+$.
Hence
\[
 L=(\h+\mathfrak p_+)^\perp=\h^\perp\cap\mathfrak p,
 \qquad m=R|_L:L\longrightarrow\h^1.
\]
Every symmetric operator with values in $\h$ vanishes on $\h^\perp$. Thus $m$ must vanish if the
extension exists. Conversely, if $m=0$, the prescribed map descends to
\[
 \bar R:\mathfrak p/L\longrightarrow\h,\qquad \mathfrak p/L\hookrightarrow\g/\h^\perp\cong\h^*.
\]
This prescribes a bilinear form on $(\mathfrak p/L)\times\h^*$ which is symmetric on
$(\mathfrak p/L)^2$. Choose a complement in $\h^*$ and extend the form by symmetry, setting it
to zero on the square of the complement. This gives $H\in S^2\h$ agreeing with $R$ on
$\mathfrak p$. Thus
\[
 m=0\quad\Leftrightarrow\quad R\in S^2\h+S^2\mathfrak p_+.
\]
In particular $m=0$ if $\h^1=0$.

Suppose now that $R\in\K(\g)$ and $R=H+N$ with $H\in S^2\h$ and $N\in S^2\mathfrak p_+$. Since
$N$ satisfies Bianchi, so does $H$. By Lemma~\ref{bergeralllinekernel} the only remaining
obstruction for this choice of $H$ is a scalar,
\[
 \Ric_H^\sharp=-\Ric_N^\sharp=-\tr_s(N)\,N_X.
\]
For $0\ne\h\ne\g$ we shall show that both $m$ and $\tr_s(N)$ vanish on $Q_{\rm comp}(\h)$. At a
regular line every $d\in\h^1$ extends to a local section as the line varies. Differentiating
gives bracket identities which, together with a curvature identity, imply $m=0$. For the trace
we shall also have to consider whether $\h$ preserves $\ell$.

\subsection{Infinitesimal conformal transformations of the quadric}\label{sec:quadricfields}
How does $\h_\ell^1$ vary with $\ell$? For $B\in\g$ let $\xi_B$ be the vector field on $Q$
generated by $\exp(tB)$. Under the identification $\mathfrak p_{\ell,+}=T_\ell^*Q$ by the
invariant pairing, any linear subspace $\mathfrak a\subset\g$ satisfies
\[
 \mathfrak a\cap\mathfrak p_{\ell,+}
 =\operatorname{Ann}\{\xi_B(\ell):B\in\mathfrak a^\perp\}.
\]
Indeed $\xi_B(\ell)$ is the class of $B$ modulo $\mathfrak p_\ell$. We shall use the fields
which vanish at $\ell$, and in particular those which vanish there to second order.

The grading element $E=X\wedge Y$ acts by $1,0,-1$ on $\mathbb RX,T,\mathbb RY$, respectively,
and by $-w$ on $\mathbb R[w]$. We have $[E,a]=ja$ for $a\in\g_j$, where
\[
 \g_{-1}=Y\wedge T,\qquad \g_0=\mathbb RE\oplus\so(T),\qquad
 \g_1=\mathfrak p_+=X\wedge T.
\]
Take $P=P_\ell$ for $\ell=[X]$. In the exponential chart centred at $\ell$ write
$A=a\wedge Y\in\g_{-1}$, $q(a)=s(a,a)$. Then
\[
 \varphi_e(A)=\exp(A)P=[X+a-\tfrac12q(a)Y].
\]
The frame $\exp A$ identifies $\g_1$ with $\mathfrak p_{\varphi_e(A),+}$ by
$\operatorname{Ad}(\exp A)$. In this frame the intersections are the kernels of the quadratic
family
\begin{equation}\label{quadraticincidence}
 F_{\mathfrak a}(A)\colon\g_1\longrightarrow\g/\mathfrak a,\qquad
 d\longmapsto\bigl(1+\ad A+\tfrac12(\ad A)^2\bigr)d\bmod\mathfrak a,
\end{equation}
since $(\ad A)^3=0$. For $f(A)\in\g_1$ and $S(A)\in S^2\g_1$ the conditions
$f(A)\in\ker F_{\mathfrak a}(A)$ and $S(A)\in S^2(\ker F_{\mathfrak a}(A))$ can be written as
\[
 F_{\mathfrak a}(A)f(A)=0,\qquad F_{\mathfrak a}(A)S(A)=0,
\]
where $S(A)$ acts from $\g_1^*$ to $\g_1$. These same equations will hold in suitable local
frames on a conformal manifold.

\begin{lem}[Incidence identities]\label{incidence}
Let $\mathfrak a\subset\g$ be a linear subspace and $d\in\mathfrak a\cap\mathfrak p_+$ the value
at $[X]$ of a continuous local section of $\ell\mapsto\mathfrak a\cap\mathfrak p_{\ell,+}$. Then
\begin{equation}\label{move}
 [\g,d]\subset\mathfrak a+\mathfrak p_+,\qquad [(\mathfrak a+\mathfrak p_+)^\perp,d]=0,
 \qquad [[\g_{-1},d],\mathfrak a^\perp\cap \mathfrak p_+]=0.
\end{equation}
In particular, $d\in\mathfrak a^\perp$ implies $d=0$. If $\dim T\ge3$ (or $T$ is real definite),
$d\ne0$ implies $\mathfrak a^\perp\cap \mathfrak p_+=0$. The same assertions hold for the
constant term of a formal solution of the incidence equation.
\end{lem}
\begin{proof}
For $B\in\mathfrak a^\perp$ the annihilator condition reads
\[
  \pair{f(tA)}{\operatorname{Ad}(\exp(-tA))B}=0,\qquad f(0)=d.
\]
If $B\in\mathfrak p$, the constant term of the second factor pairs trivially with $\g_1$.
Dividing by $t$ and passing to the limit gives $\pair{d}{[A,B]}=0$. Since $[B,d]\in\g_1$ and
$A\in\g_{-1}$ is arbitrary, $[B,d]=0$. This gives the second identity in \eqref{move}, which is
equivalent to the first by invariance.

If $B\in\mathfrak p_+$, the linear term also pairs trivially with $\g_1$. Dividing by $t^2$ now
gives $\pair{d}{[A,[A,B]]}=0$. Polarising in $A$ and using $[\g_{-1},\g_{-1}]=0$ gives the third
identity in \eqref{move} by invariance. In the chart above the field of $B=X\wedge u$ is
$\tfrac12 K_u$, where
\[
 K_u(a)=q(a)u-2s(a,u)a.
\]
Indeed, differentiate the action of $\exp(tB)$ on $X+a-\tfrac12q(a)Y$ after normalising the
$X$-coefficient to one. For $d=X\wedge w$ the quadratic identity therefore reads
\[
 s(w,K_u(a))=0\qquad(a\in T).
\]
Polarisation gives
\[
 w\otimes u^\flat+u\otimes w^\flat=s(w,u)\,\mathrm{id}_T.
\] Taking the trace gives $(\dim T-2)s(w,u)=0$. Thus for $u\ne0$ the values of $K_u$ span $T$ if
$\dim T\ne2$, and also in definite signature since $a=u$ gives $s(w,u)=0$. Taking $u=w$ forces
$w=0$ in every signature and dimension. For a formal solution the same argument applies by
comparing the coefficients of $t$ and $t^2$.
\end{proof}

\begin{rema}\label{rem:splitfour}
In signature $(2,2)$ a non-zero section value need not imply
$\mathfrak a^\perp\cap\mathfrak p_+=0$. Take for $\mathfrak a$ either of the two simple ideals
of $\so(2,2)$. The other is $\mathfrak a^\perp$ and both meet $\mathfrak p_+$ in a line. Over
$\C$ the same proof of the lemma applies, with the same exception in dimension four.
\end{rema}

For the completion argument we record the brackets
\begin{equation}\label{incidencebrackets}
\begin{split}
 [Y\wedge v,X\wedge w]&=s(v,w)E+w\wedge v,\\
 [[Y\wedge v,X\wedge w],X\wedge u]&=X\wedge\bigl(s(v,w)u+s(v,u)w-s(w,u)v\bigr).
\end{split}
\end{equation}

\begin{lem}[Total isotropy and transversality]\label{genericnullity}
For a proper Lie subalgebra $\h\subset\g$ and $\ell\in Q_{\rm reg}(\h)$ one has
\begin{equation}\label{Dproperties}
 s|_{\h_\ell^1}=0,\qquad \h_\ell^1\cap\h^\perp=0.
\end{equation}
Here $s$ is the metric on $\mathfrak p_+$, whereas $\h^\perp$ is taken in $\g$ with respect to
the trace pairing.
\end{lem}
\begin{proof}
For $X\wedge w,X\wedge u\in\h^1$, the first bracket in \eqref{incidencebrackets} belongs to
$(\h\cap\mathfrak p)+\mathfrak p_+$ by \eqref{move}. Since $\mathfrak p_+$ is abelian, its
bracket with $X\wedge u$ belongs to $\h^1$. Subtracting the terms in $X\wedge u$ and $X\wedge w$
in \eqref{incidencebrackets} gives
\[
 s(w,u)\,X\wedge v\in\h^1\qquad(v\in T).
\]
If $s(w,u)\ne0$, then $\h^1=\mathfrak p_+$. As the dimension is minimal here, $\h$ would contain
every $\mathfrak p_{\ell,+}$. These span $\g$. Indeed, in a pseudo-orthonormal basis the sums
and differences of $(e_i\pm f_j)\wedge z$ for vectors of opposite signs and $z\perp e_i,f_j$
span the coordinate wedges. This contradicts properness. The second assertion follows from
Lemma~\ref{incidence}.
\end{proof}

\subsection{Proof of the completion theorem}\label{sec:proofA}
For an algebraic curvature operator $R=\sum_i\epsilon_i a_i\otimes a_i$ we have
\begin{equation}\label{weit}
 \sum_i\epsilon_i\ad(a_i)^2=-(\Ric_R^\sharp)^{[2]}+2R,
 \qquad \Ric_R^\sharp=-\sum_i\epsilon_i a_i^2.
\end{equation}
Here $A^{[2]}(x\wedge y)=Ax\wedge y+x\wedge Ay$. Expanding the left hand side on $x\wedge y$
gives the Ricci terms and $2\sum_i\epsilon_i a_i x\wedge a_i y=2R(x\wedge y)$ by Bianchi.

We shall use \eqref{weit} first for $R\in\K(\g)$, when the left hand side is $2R$, and then for
an algebraic curvature operator $H\in S^2\h$, when it shows that $(\Ric_H^\sharp)^{[2]}$
preserves $\h$.

\begin{lem}[Splitting the curvature operator]\label{mixedblock}
Let $\h\subset\g$ be a proper Lie subalgebra and $\ell$ a regular line. If $R\in\K(\g)$ and
$R(\mathfrak p)\subset\h$, then $R$ vanishes on $L=(\h+\mathfrak p_+)^\perp$. Equivalently,
$R\in S^2\h+S^2\mathfrak p_+$.
\end{lem}
\begin{proof}
Write $F=\h^1$ and $m=R|_L\colon L\to F$. Choose a presentation $m(k)=\sum_i\pair{a_i}{k}d_i$
with $d_i\in F$ and $a_i\in\g$. Since $d_i\perp\mathfrak p$, the symmetric tensor
$\sum_i(d_i\otimes a_i+a_i\otimes d_i)$ maps $\mathfrak p$ into $\h$ and agrees with $R$ on $L$.
Subtracting it removes the first obstruction of Section~\ref{sec:twoobstructions}, giving
\[
 R=H+N+\sum_i(d_i\otimes a_i+a_i\otimes d_i),\qquad H\in S^2\h,\quad N\in S^2\mathfrak p_+.
\]
By \eqref{move} choose $u\in\mathfrak p_+$ with $u\equiv\sum_i[d_i,a_i]\pmod{\h}$. Its class
modulo $F$ depends only on $m\in F\otimes L^*$, since $L^*=\g/(\h+\mathfrak p_+)$ and
$[F,\h+\mathfrak p_+]\subseteq\h$.

Apply \eqref{weit} to $k\in L$. As $R$ is Ricci-flat, the right hand side is $2m(k)$. On the
left the contribution from $H$ lies in $\h^\perp$, since $\h^\perp$ is $\h$-invariant. That from
$N$ vanishes since $k\in\mathfrak p$ and $\mathfrak p_+$ is an abelian ideal of $\mathfrak p$.
For the mixed terms we use $[d_i,k]=0$ from \eqref{move}. Thus
\[
 [d_i,[a_i,k]]+[a_i,[d_i,k]]=[[d_i,a_i],k].
\]
Summing and using $[\h,k]\subset\h^\perp$ gives
\[
 2m(k)\equiv[u,k]\pmod{\h^\perp}.
\]
As $m(k)\in\h^1$ and $\h^1\cap\h^\perp=0$, this determines $m(k)$.

For $q\in\h^\perp$ we have $[F,q]\subseteq L$ by invariance of the pairing. Put $v=-X\wedge qX$,
so $s(b,v)=\pair{b}{q}$ for $b\in\mathfrak p_+$. These $v$ fill $F^{\perp_s}$ since the
annihilator of $\h^\perp$ in $\mathfrak p_+$ is $F$. We compute the trace of
$d\mapsto 2m([d,q])$ on $F$ in two ways. First,
\[
 \tr_F\big(d\mapsto 2m([d,q])\big)
 =2\sum_i\pair{a_i}{[d_i,q]}=-2\pair{u}{q}=-2s(u,v).
\]
Write $v=X\wedge v_0$ with $v_0\in T$. Then $q\equiv Y\wedge v_0\bmod\mathfrak p$. For $d\in F$
the $\mathfrak p$-component of $q$ contributes nothing to $[u,[d,q]]$, since
$[d,\mathfrak p]\subseteq\mathfrak p_+$ and $\mathfrak p_+$ is abelian. Applying the congruence
to $k=[d,q]$ and using $s(d,v)=0$ in \eqref{incidencebrackets} gives
\[
 2m([d,q])\equiv [u,[d,q]]=s(u,v)d-s(u,d)v\pmod{\h^\perp}.
\]
Whenever the right hand side lies in $F$, this is equality by \eqref{Dproperties}.

First take $v\in F$, possible by total isotropy. The rank-one term $d\mapsto s(u,d)v$ has trace
$s(u,v)$. Thus the right hand side has trace $(\dim F-1)s(u,v)$, so comparison gives $s(u,F)=0$.
Now take arbitrary $v\in F^{\perp_s}$. The second term vanishes and the trace is
$\dim F\,s(u,v)$. Thus $s(u,F^{\perp_s})=0$, so $u\in F$. By \eqref{move} we have $[u,L]=0$,
proving $m=0$.
\end{proof}

We return to the second obstruction. Let $0\ne\h\ne\g$, $\ell\in Q_{\rm comp}(\h)$ and
$R\in\K(\g)$ with $R(\mathfrak p)\subset\h$. Write $R=H+N$ as in Lemma~\ref{mixedblock}. It
remains to show that $\tr_s(N)=0$. If $\tr_s(N)\ne0$, then $\Ric_H^\sharp=-\tr_s(N)N_X$ and
\eqref{weit} imply
\[
 N_X^{[2]}\h\subset\h.
\]
The map $N_X^{[2]}$ vanishes on $\mathfrak p$ and sends $Y\wedge v$ to $X\wedge v$. Thus its
image on $\h$ would lie in $\h^1$. For $r(\h)=0$ this would give $\h\subset\mathfrak p$, the
case excluded in the definition of $Q_{\rm comp}$. If $r(\h)>0$, then for $a\in\h$ and
$d\in\h^1$ we would have
\[
 \pair{a}{d}=s(N_X^{[2]}a,d)=0
\]
by total isotropy, contrary to $\h^1\cap\h^\perp=0$. Hence $\tr_s(N)=0$.

This also explains the precise choice of $Q_{\rm comp}$. Among regular lines for $0\ne\h\ne\g$,
these are exactly those for which $N_X^{[2]}$ fails to preserve $\h$. This set is dense and
Zariski open. Indeed, no non-zero skew endomorphism preserves every isotropic line. Over $\C$
its eigenlines lie in a finite union of proper projective subspaces, whereas the quadric is
irreducible and spans the projective space. The real points are Zariski dense, as the following
argument also shows.

We now pass from the kernel at one regular line to the span of its images as the line varies.

\begin{lem}\label{rationalspan}
Let $M$ be an affine space or a quadric of isotropic lines as above. Let $F,G$ be algebraic
vector bundles over $M$ and let $A:F\to G$ and $E:F\to M\times W$ be rational bundle maps
defined on a common dense Zariski open subset. On the maximum-rank locus of $A$ in this subset,
the span of $E_x(\ker A_x)$ is unchanged by restriction to any non-empty relatively open subset
in the Euclidean topology. For maps defined over $\mathbb R$ this span commutes with
complexification. In particular, in affine space one can restrict to vectors of a given non-zero
sign, if present.
\end{lem}
\begin{proof}
The quadric is geometrically irreducible since the defining form has rank at least three. In a
Witt splitting, $w\mapsto[X+w-\tfrac12(w,w)Y]$ for $w\in T$ parametrises a dense affine open
set. Hence any non-empty Euclidean-open part of the maximum-rank locus is Zariski dense. For
$\lambda\in W^*$ the restriction of $\lambda\circ E$ to $\ker A$ is a regular section of
$(\ker A)^*$ on the maximum-rank locus. If it vanishes on such an open set, it therefore
vanishes throughout the locus. The same argument applies to the complexification of $\lambda$
since the real open set is still Zariski dense and the maximum rank is unchanged.
\end{proof}

\begin{proof}[Conclusion of the proof of Theorem~\ref{alg}]
For $\h=0,\g$ the completion assertion is immediate. For every $\h$ we have proved on
$Q_{\rm comp}(\h)$ that
\[
 \{R\in\K(\g):R(\mathfrak p_\ell)\subset\h\}
 =\K(\h)+S^2_0\mathfrak p_{\ell,+}.
\]
Restriction to $\mathfrak p_\ell$ gives $\mathcal P_\ell(\h)$ on the left and
$\operatorname{res}_\ell\K(\h)$ on the right. By Lemma~\ref{bergeralllinekernel} the two
summands intersect in $S^2_0\h_\ell^1$.

At each regular line the images of the operators in the kernel span $\h_\ell^1$. Indeed, for
proper $\h$ total isotropy (Lemma~\ref{genericnullity}) gives $d\otimes d$ in the kernel for
every $d\in\h_\ell^1$. For $\h=\g$, the symmetric product of any two distinct vectors of a
pseudo-orthonormal basis of $\mathfrak p_{\ell,+}$ lies in the kernel and has their span as its
image. Here $\dim\mathfrak p_{\ell,+}\ge2$. Lemma~\ref{rationalspan} now gives the same span
$\mathfrak j(\h)$ on every non-empty open subset of $Q_{\rm reg}(\h)$. Invariance under the
normaliser of $\h$ makes this span an ideal of $\h$.
\end{proof}

\begin{rema}\label{rem:bracketweyl}
One can also characterise $\K(\g)$ in terms of the Lie bracket. For bases $a_i,a^i$ of $\g$ dual
with respect to the invariant pairing put
\[
 \mathcal Q(R)=\sum_i\ad(a_i)R\ad(a^i).
\] Invariance gives $\mathcal Q(x\otimes y)(z)=[x,[y,z]]$. On the Weyl, trace-free Ricci, scalar
and four-form parts of $S^2\g$ the eigenvalues are $2,4-\dim V,-2(\dim V-2),-4$, respectively.

Indeed, for an algebraic curvature tensor this follows from \eqref{weit} and
$\Ric_{A^{[2]}}^\sharp=(\dim V-2)A+(\tr A)\,\mathrm{id}_V$ for self-adjoint $A$. For a four-form
$R=\sum_i\epsilon_i b_i\otimes b_i$ the Ricci contraction vanishes and
$\sum_i\epsilon_i b_ix\wedge b_iy=-2R(x\wedge y)$ by alternation. Thus
$\K(\g)=\ker(\mathcal Q-2\,\mathrm{id})$ also in dimension four.

For the Casimir $C$ of the induced action on $S^2\g$ with respect to our pairing, expansion of
the commutators gives
\[
 C(R)=\sum_i[\ad(a_i),[\ad(a^i),R]]
     =-4(\dim V-2)R-2\mathcal Q(R),
\]
since $\sum_i\ad(a_i)\ad(a^i)=\mathcal Q(\mathrm{id}_{\g})=-2(\dim V-2)\mathrm{id}_{\g}$. Thus
$\K(\g)$ is the eigenspace of $C$ with eigenvalue $-4(\dim V-1)$.
\end{rema}

\subsection{Curvature generation}\label{sec:curvaturegeneration}
\label{genericK}
In the conformal application the prescribed map vanishes on $\ell\wedge V$. Since
$\ell\wedge V\subset\mathfrak p_\ell$, every completion retains this property. Thus for
$\ell=[X]$ we have three nested spaces of curvature operators,
\[
 \underbrace{S^2_0\h_\ell^1}_{\text{differences of completions}}
 \ \subset\
 \underbrace{\mathcal K_{0,\ell}(\h)}_{H(\ell\wedge V)=0}
 \ \subset\
 \underbrace{\K(\h)}_{\text{all Ricci-flat curvatures in }\h}.
\]
Here $\mathcal K_{0,\ell}(\h)=\{H\in\K(\h):H(\ell\wedge V)=0\}$. By pair symmetry this condition
is equivalent to $H(a)X=0$ for every $a\in\g$. Thus
\[
 \mathcal K_{0,\ell}(\h)=\K(\h_X),\qquad \h_X=\{a\in\h:aX=0\}.
\]
The dimension of the middle space may jump even where completion holds. We therefore take the
span of its values where this dimension is minimal. Put
\begin{equation}\label{maximalPhi}
\begin{split}
 \Phi_\ell:\mathcal K_0(\h)&\longrightarrow\operatorname{Hom}(\ell\wedge V,\h),\qquad
 R\longmapsto R|_{\ell\wedge V},\\
 Q_{\rm gen}(\h)&=Q_{\rm comp}(\h)\cap\{\ell\in Q:\rk\Phi_\ell=\max_Q\rk\Phi\}.
\end{split}
\end{equation}
The maps $\Phi_\ell$ form a morphism of algebraic vector bundles on $Q$. Its maximum-rank locus
is dense and Zariski open by the minor criterion and irreducibility of $Q$. Thus $Q_{\rm gen}$
is again dense and Zariski open. The normaliser of $\h$ preserves all three loci
$Q_{\rm gen}\subseteq Q_{\rm comp}\subseteq Q_{\rm reg}$ since it intertwines the defining maps
and preserves the set of $\h$-invariant lines. Lemma~\ref{rationalspan} permits us to take the
span over any non-empty open part of the maximum-rank locus of $\Phi_\ell$. For a space $L$ of
curvature operators write $\im L=\sum_{R\in L}\im R$.

Taking the spans of the images of the three spaces above as $\ell$ varies over $Q_{\rm gen}$
gives, in dimension at least four, the ideal $\mathfrak j(\h)$ of Theorem~\ref{alg} and the two
spaces
\[
 \operatorname{Ber}_N(\h)=\spn_{\ell\in Q_{\rm gen}(\h)}\im\mathcal K_{0,\ell}(\h),\qquad
 \operatorname{Ber}_0(\h)=\im\mathcal K_0(\h).
\]
In dimension three we still put $\mathfrak j(\h)=\spn_{\ell\in Q_{\rm reg}}\h_\ell^1$.

\begin{prop}[The three curvature spans]\label{generationoperations}
Let $V$ be indefinite of dimension at least three. The operations
$\mathfrak j,\operatorname{Ber}_N,\operatorname{Ber}_0$ on its orthogonal Lie subalgebras are
monotone, idempotent and equivariant under orthogonal conjugation and commute with
complexification. They take values in ideals. If $\dim V\ge4$ or $\h$ is proper, then
\[
 \mathfrak j(\h)\subseteq\operatorname{Ber}_N(\h)\subseteq\operatorname{Ber}_0(\h)\subseteq\h.
\]
\end{prop}
\begin{proof}
Equivariance makes the three spans invariant under the normaliser of $\h$, hence ideals. For
$\h\subset\h'$ take the intersection of the two generic loci. By Lemma~\ref{rationalspan} we may
compute both spans there. At each such line the defining spaces for $\h$ are contained in those
for $\h'$, proving monotonicity. The same lemma gives compatibility with complexification. For
$\operatorname{Ber}_0$ both assertions follow directly from the linear curvature identities.

Let $\mathfrak c$ be any one of the three spans. On the common generic locus each generator for
$\h$ already takes values in $\mathfrak c$. In the curvature cases pair symmetry then puts the
operator in $S^2\mathfrak c$. In the case of $\mathfrak j$ we simply have
$\h_\ell^1\subset\mathfrak c$. Thus the generators for $\mathfrak c$ and $\h$ agree there,
proving idempotence.

Since $\ell\wedge V\subset\mathfrak p_\ell$, the kernel in Theorem~\ref{alg} lies in
$\mathcal K_{0,\ell}(\h)$. Taking the span of its images over $Q_{\rm gen}(\h)$ gives the first
inclusion for $\dim V\ge4$. For proper $\h$ in dimension three, $\mathfrak j(\h)=0$ by
Lemma~\ref{genericnullity}. The other inclusions are immediate.
\end{proof}

\begin{rema}\label{rem:threedimspans}
If $\dim V=3$, then $\K(\g)=0$ and completion is trivial. For the full algebra
$\mathfrak j(\g)=\g$ whereas $\Ber_N(\g)=0$, which explains the exception in
Proposition~\ref{generationoperations}.
\end{rema}

\subsection{The ideal generated by the ambiguity}\label{sec:ideal}
For a proper subalgebra, the non-zero elements of $\h_\ell^1$ at regular lines have rank two and
square zero. Each one already generates the whole ideal $\mathfrak j(\h)$. This follows from the
double bracket identity for extremal elements (cf.\ \cite{CSUW01}).

\begin{thm}[Structure of the ideal $\jj(\h)$]\label{movingperfect}
Let $\h$ be an orthogonal Lie subalgebra of an indefinite metric space of dimension at least
three and put $\mathfrak c=\mathfrak j(\h)$. Then
\[
 [\mathfrak c,\mathfrak c]=\mathfrak c.
\]
If $\mathfrak c\ne0$ and either $\h$ is proper or $\dim V\ne4$, then
\[
 \operatorname{rad}(\mathfrak c)=\mathfrak c\cap\mathfrak c^\perp,
 \qquad \mathfrak c/\operatorname{rad}(\mathfrak c)\text{ is simple}.
\]
Under these hypotheses every element of $\mathfrak c$ outside its radical generates
$\mathfrak c$ as a Lie ideal of $\mathfrak c$. In particular this holds for every non-zero
$A\in \h_{[X]}^1$ on $Q_{\rm comp}(\h)$.
\end{thm}
\begin{proof}
For $\h=\g$ the nilradicals span $\g$ as in the proof of Lemma~\ref{genericnullity}. Now $\g$ is
perfect and is simple for $\dim V\ne4$. The case $\mathfrak c=0$ is trivial.

For proper $\h$ take $0\ne A=X\wedge w\in \h_{[X]}^1$ on $Q_{\rm comp}$. Then $A^2=0$ and there
is $B\in\h$ with $\pair{A}{B}\ne0$ by Lemma~\ref{genericnullity}. For any $B\in\g$ the wedge
formula gives $ABA=-\pair{A}{B}A$, hence
\[
 [A,[A,B]]=2\pair{A}{B}A.
\]
For our choice of $B$ we have $[A,B]\in\mathfrak c$, so $A\in[\mathfrak c,\mathfrak c]$. These
$A$ span $\mathfrak c$ by Lemma~\ref{rationalspan}, so $\mathfrak c$ is perfect. Moreover
$[B,[B,A]]\in\mathfrak c$ and invariance gives
\[
 \pair{A}{[B,[B,A]]}=\pair{B}{[A,[A,B]]}=2\pair{A}{B}^2\ne0.
\]
Thus every such $A$ lies outside $\mathfrak c^\perp$.

Let $\mathfrak i$ be an ideal of $\mathfrak c$ containing $a\notin\mathfrak c^\perp$. By
Lemma~\ref{rationalspan}, $\pair{a}{\cdot}|_{\h_{[Y]}^1}\ne0$ for generic $[Y]$. For
$d\in \h_{[Y]}^1$ with $\pair{a}{d}\ne0$ we have $[d,[d,a]]=2\pair{a}{d}d$, so
$d\in\mathfrak i$. These elements span $\h_{[Y]}^1$, and thus $\mathfrak i=\mathfrak c$.

The radical $\mathfrak c\cap\mathfrak c^\perp$ of the trace form on $\mathfrak c$ is a Lie ideal
and is solvable by Cartan's criterion in its faithful representation on $V$ (after
complexification, the trace pairing vanishes identically on this ideal). Since $\mathfrak c$ is
perfect, its solvable radical is proper. Every proper ideal lies in
$\mathfrak c\cap\mathfrak c^\perp$, so this is the solvable radical and the quotient is simple.
In particular $\mathfrak j(\h)=0$ for solvable $\h$.
\end{proof}

For proper conformal holonomy, Leistner and Lischewski \cite[Propositions~4.4 and~4.5]{LL17}
proved total isotropy of the holonomy distribution on the regular locus and, in even dimension,
the existence of an open orbit on the null cone if the generic rank is at least two. On the
quadric of isotropic lines, positive generic rank suffices.

\begin{thm}[The open orbit of regular lines]\label{regularorbits}
Let $\dim V=n+2\ge5$ and let $\h\subset\g$ be a proper Lie subalgebra of positive generic rank.
Then
\[
 Q_{\rm reg}(\h)=\{\ell:\h+\mathfrak p_\ell=\g\}.
\]
The regular locus is the unique open orbit of the connected immersed group with Lie algebra
$\h$. Its complement has codimension at least two, also over $\C$, and $\h_\ell^1$ is totally
isotropic on the orbit.
\end{thm}
\begin{proof}
At a regular line each element of $\h_\ell^1$ extends to a local section. A non-zero such value
excludes any non-zero $X\wedge u\in\h^\perp$ by Lemma~\ref{incidence}. Thus
$(\h+\mathfrak p)^\perp=0$. Conversely, each open orbit meets the regular set and
$\dim\h_\ell^1$ is constant along it. This proves the displayed equality, also over $\C$.

In any exponential chart $F_\h$ has positive-dimensional generic kernel. Choose a non-zero
rational kernel vector, clear denominators and divide out the common factors of its components.
The resulting polynomial section vanishes at every non-regular line by the equality just proved
and Lemma~\ref{incidence}. An irreducible hypersurface of non-regular lines in this chart over
$\C$ would have a defining polynomial dividing every component of the section. Hence the
exceptional set has complex codimension at least two. Here the generic rank is unchanged over
$\C$ since it is determined by polynomial minors. Thus the real exceptional set also has
codimension at least two. The projective quadric $Q$ is connected, being a product of two
spheres modulo simultaneous antipodes. A path between regular lines can be perturbed to avoid
every smooth stratum of the exceptional set. Hence the regular set is connected and consists of
one orbit. Total isotropy follows from Lemma~\ref{genericnullity}.
\end{proof}

In fact the ideal $\jj(\h)$ itself acts transitively on the regular locus. This allows us to
compute $\Ber_N(\h)$ at a single line.

\begin{prop}[Generation at one regular line]\label{singlefibregen}
If $\dim V\ge5$ and $\h$ has positive generic rank, then $Q_{\rm gen}=Q_{\rm comp}=Q_{\rm reg}$
and at every regular line $\ell=[X]$
\begin{equation}\label{singlefiberformula}
 \operatorname{Ber}_N(\h)=\mathfrak j(\h)+\im\mathcal K_0(\h_X).
\end{equation}
The regular loci of $\jj(\h)$ and $\h$ coincide.
\end{prop}

\begin{proof}
Put $\mathfrak c=\jj(\h)$. Since $\mathfrak c\subseteq\h$ and $\mathfrak c_\ell^1=\h_\ell^1$ on
$Q_{\rm reg}(\h)$, the two generic ranks agree and
$Q_{\rm reg}(\h)\subseteq Q_{\rm reg}(\mathfrak c)$. The latter set is a single orbit by
Theorem~\ref{regularorbits}, hence is contained in $Q_{\rm reg}(\h)$ by invariance. For $\h=\g$
this is immediate. The rank of $\Phi_\ell$ is constant on the orbit, hence maximal.

The connected group of $\mathfrak c$ acts trivially on $\h/\mathfrak c$ and transitively on
$Q_{\rm reg}$. Thus the curvature image modulo $\mathfrak c$ is constant on $Q_{\rm gen}$. Since
$\mathfrak c\subset\operatorname{Ber}_N(\h)$ this gives \eqref{singlefiberformula}.
\end{proof}

\begin{rema}\label{rem:singleline}
The subspace $\im\mathcal K_0(\h_X)$ in \eqref{singlefiberformula} need not be an ideal of $\h$.
For instance, for $\h=\g$ it contains $\h_\ell^1$ and is contained in the proper subalgebra
$\{A\in\g:AX=0\}$, whereas $\g$ is simple. For a tractor holonomy algebra of positive generic
rank, Theorem~\ref{berger} gives $\h=\mathfrak j(\h)+\im\mathcal K_0(\h_X)$.
\end{rema}

For $r(\h)=0$ both inclusions $Q_{\rm gen}\subseteq Q_{\rm comp}\subseteq Q_{\rm reg}$ can be
strict. We give examples of the two obstructions of Section~\ref{sec:twoobstructions} and then
show why the choice of lines matters even when completion is possible.

\begin{example}\label{ex:failedsymmetry}
In signature $(3,2)$ take mutually orthogonal null pairs $p,q$ and $r,z$ and a unit vector $t$
orthogonal to both pairs. Put $X=p$, $a=p\wedge r$, $c=r\wedge t$ and $\h=\mathbb Ra$. Here
$\h^1_{[X]}=\h$, whereas generically the intersection is zero. Since $a\wedge c=0$ and
$ac=ca=0$, the tensor $R=a\otimes c+c\otimes a$ belongs to $\K(\g)$. It maps $\pp_{[X]}$ into
$\h$ as $a\in\pp_{[X],+}$. But $z\wedge t\in\pp_{[X]}\cap\h^\perp$ and $R(z\wedge t)=a$, so even
a symmetric $\h$-valued extension is impossible.

At the same line, for $\h=\mathbb R(p\wedge t)$ the space $S^2\h^1_{[X]}$ is one-dimensional and
its trace-free part is zero (Lemma~\ref{bergeralllinekernel}).
\end{example}

\begin{example}\label{ex:failedtrace}
In signature $(5,2)$ take the same two null pairs and an orthonormal basis $t,u,v$ of their
common orthogonal complement. Put $X=p-r$ and
\[
 A_1=p\wedge t,\qquad A_2=r\wedge u,\qquad A_3=(p+r)\wedge v,\qquad \h=\spn(A_1,A_2,A_3).
\]
The $A_i$ commute and kill $X$. If $\sum_i a_i A_i\in X\wedge V$, applying it to $t,u,v$ gives
$a_1p,a_2r,a_3(p+r)\in\mathbb RX$. Thus $\h^1_{[X]}=0$. Hence
$[X]\in Q_{\rm reg}\setminus Q_{\rm comp}$. Put
\[
 H=2A_1^{\otimes2}+2A_2^{\otimes2}-A_3^{\otimes2},\qquad C=X\wedge t .
\]
All four squares satisfy Bianchi and
\[
 \Ric_H^\sharp=2p\otimes p^\flat+2r\otimes r^\flat-(p+r)\otimes(p+r)^\flat=X\otimes X^\flat.
\]
Thus $R=H-C^{\otimes2}\in\K(\g)$. Since $C\in\pp_{[X],+}$, $H$ agrees with $R$ on $\pp_{[X]}$.
It is the unique symmetric $\h$-valued extension since $S^2\h\cap S^2\pp_{[X],+}=0$. Hence there
is no Ricci-flat one. In fact $\K(\h)=0$, since the three $A_i\wedge A_j$ for $i<j$ are
independent, as are the three Ricci contractions of the squares.
\end{example}

\begin{example}\label{ex:jumpgeneration}
Let $V=V_1\perp V_2$ with signatures $(3,1)$ and $(1,1)$ and let $\h=\so(V_1)$ act trivially on
$V_2$. For generic null $X=X_1+X_2$, $X_1$ is non-null. Then $\K(\h_X)=0$ since
$X_1^\perp\cap V_1$ has dimension three. Now take $X=p+r$ with $p\in V_1$, $r\in V_2$ non-zero
and null. Since $X\notin V_1$ we have $\h^1_{[X]}=0$, and $\h$ moves $[X]$. Thus
$[X]\in Q_{\rm comp}$. For an orthonormal pair $t,u\in V_1\cap p^\perp$ we have
\[
 (p\wedge t)^{\otimes2}-(p\wedge u)^{\otimes2}\in\K(\h_X).
\]
Indeed both squares satisfy Bianchi and have the same Ricci contraction. Hence
$[X]\notin Q_{\rm gen}$. The span over $Q_{\rm comp}$ is invariant under $\h$, hence equals the
simple algebra $\h$. Thus $\Ber_N(\h)=0$ and $\Ber_0(\h)=\h$.
\end{example}

\subsection{Invariant lines and totally isotropic planes}\label{sec:structural}
For positive generic rank the stabilisers of totally isotropic planes give sharp dimension
bounds. We first determine the ambiguity in the completion for these stabilisers.

For a totally isotropic $k$-plane $U$ let $W=U^\perp/U$ be its orthogonal quotient. Choose a
totally isotropic complement to $U^\perp$ in $V$. The metric identifies it with $U^*$ and
identifies $(U\oplus U^*)^\perp$ with $W$. This gives a Witt splitting $V=U\oplus W\oplus U^*$.
Put
\[
 \mathfrak p_U=\operatorname{stab}_{\g}(U),\qquad \mathfrak p_{U,+}=\mathfrak p_U^\perp\cong(U\otimes W)\oplus\Lambda^2U,\qquad
 \mathfrak j_U=\slie(U)\ltimes\mathfrak p_{U,+}.
\]
The subspace $\Lambda^2U$ of the nilradical and the quotient $U\otimes W$ are canonical, whereas
the displayed direct sum and semidirect product use the Witt splitting. If $U$ has even
dimension and carries a non-degenerate alternating form $\omega$, put
$\Lambda^2_0U=\ker(\omega:\Lambda^2U\to\mathbb R)$ and define
\[
 \mathfrak S_U=\begin{cases}
 \mathfrak{sp}(U,\omega)\ltimes\mathfrak p_{U,+},&W\ne0,\\
 \mathfrak{sp}(U,\omega)\ltimes\Lambda^2_0U,&W=0.
 \end{cases}
\]

\begin{lem}[Nilradical intersections and their span]\label{nullplanespan}
In ambient dimension at least five, let $U$ be a totally isotropic $k$-plane, $k\ge2$. For
$[X]\notin\mathbb P(U^\perp)$ one has
\[
 (\mathfrak p_U)_{[X]}^1=(\mathfrak j_U)_{[X]}^1=X\wedge(U\cap X^\perp),
 \qquad \rk (\mathfrak p_U)^1=k-1,\qquad \mathfrak j(\mathfrak p_U)=\mathfrak j(\mathfrak j_U)=\mathfrak j_U.
\]
The indicated rank is generic. For $k=1$ the intersection still has the displayed form and is
zero. Both generic spans are then zero although $\mathfrak j_U=U\otimes W\ne0$.
\end{lem}
\begin{proof}
If $X\wedge w$ preserves $U$, choose $p\in U$ with $(X,p)\ne0$. Applying the wedge to $p$ gives
$w\in\langle X\rangle+U$. The condition $(X,w)=0$ yields the displayed intersection. Conversely
every such wedge preserves $U$, acts on $U$ by a rank-one map of trace zero (or zero) and acts
trivially on $W$. Thus it belongs to $\mathfrak j_U$.

The open set $(X,U)\ne0$ is dense, so its constant rank is the generic minimum. The generic span
is an ideal of $\mathfrak p_U$ and lies in $\mathfrak j_U$. In a Witt splitting
$V=U\oplus W\oplus U^*$ the wedges $y\wedge l$, $0\ne y\in U^*$ and $l\in\ker y$, span
$\slie(U)$, being its trace-free rank-one maps. If $W\ne0$, bracketing with $U\otimes W$ gives
all of $U\otimes W$, and its brackets give $\Lambda^2U$ by non-degeneracy of $W$. If $W=0$ then
$k\ge3$ by the ambient dimension assumption, and $[\slie(U),\Lambda^2U]=\Lambda^2U$. Hence the
generic span is $\mathfrak j_U$ in either case. Since the intersections agree on a dense open
set, both span identities follow.
\end{proof}

\begin{rema}\label{rem:cartanthree}
For a totally isotropic plane $U\subset\mathbb R^{3,2}$, the identity
$\mathfrak j(\mathfrak p_U)=\mathfrak j_U$ already appears in Cartan's classification of
three-dimensional conformal holonomy \cite[\S VI, p.~33]{Car26}. Cartan obtains the
six-dimensional ideal by varying the point at which an infinitesimal conformal transformation
vanishes to second order. In modern terminology, Cartan's observation in \cite[\S~5]{Car26}
amounts in dimension three to the necessary condition $\h=\mathfrak j(\h)$.
\end{rema}

We now compare an arbitrary proper algebra of positive generic rank with $\jj_U$ and $\pp_U$.
Fix a Witt pair $X,Y$ and use the grading of Section~\ref{sec:quadricfields}. For a subalgebra
$\mathfrak a\subseteq\g$ write $\operatorname{gr}_\ell\mathfrak a$ for the associated graded
algebra of
\[
  \mathfrak a\supseteq\mathfrak a\cap\pp_\ell\supseteq\mathfrak a\cap\pp_{\ell,+},\qquad \ell=[X].
\]
Its components in $\g_{-1},\g_0,\g_1$ are the projections of these three spaces onto the
respective summands.

\begin{prop}[Isotropy at a regular line]\label{prop:isotropy}
Let $\dim V=n+2\ge5$ and let $\h$ be proper with $r=r(\h)>0$. At a regular line $\ell=[X]$ write
$\h_\ell^1=X\wedge F$ with $F\subseteq T$. Then $U=\mathbb RY\oplus F$ is a totally isotropic
$(r+1)$-plane and, for $\mathfrak c=\jj(\h)$,
\[
 \jj_U\subseteq\operatorname{gr}_\ell\mathfrak c\subseteq
 \operatorname{gr}_\ell\h\subseteq\pp_U .
\]
In particular, putting $b_r=(r+1)n-\binom r2$, we have
\[
 b_r\le\dim\mathfrak c\le\dim\h\le b_r+1+\binom{n-2r}2 .
\]
For $\h=\pp_U$ both outer inequalities are equalities.
\end{prop}
\begin{proof}
By Lemma~\ref{genericnullity}, $F$ is totally isotropic. Since $\mathfrak c_\ell^1=\h_\ell^1$,
both graded algebras have component $X\wedge F$ in degree one. Transitivity of $\mathfrak c$ on
the regular locus gives the full component $Y\wedge T$ in degree $-1$
(Proposition~\ref{singlefibregen}). Their degree-zero components preserve $F$ since they
normalise $X\wedge F$. Thus all three components preserve $U$.

By Lemma~\ref{nullplanespan}, $\pp_U$ and $\operatorname{gr}_\ell\mathfrak c$ have the same
intersection $X\wedge F$ with $\pp_{\ell,+}$. Both algebras contain $\g_{-1}$, so conjugation by
$\exp(\g_{-1})$ preserves both. Their intersections with $\pp_{\ell',+}$ therefore agree for
every $\ell'$ in the open chart of Section~\ref{sec:quadricfields}. For $\pp_U$ these
intersections span $\jj_U$ by Lemmas~\ref{rationalspan} and~\ref{nullplanespan}. This proves the
first inclusion.

With $k=r+1$ we have $\dim W=n-2r$ and $\dim\jj_U=k^2-1+k\dim W+\binom k2=b_r$. The bounds
follow since $\pp_U/\jj_U\cong\mathbb R\oplus\so(W)$ and passage to the associated graded
preserves dimension.
\end{proof}

Every ideal $\mathfrak c'$ of $\h$ of generic rank $r$ contains $\mathfrak c$. Indeed, for
generic $\ell'$ we have $(\mathfrak c')^1_{\ell'}=\h^1_{\ell'}$, and these spaces span
$\mathfrak c$ by Lemma~\ref{rationalspan}. As $\h=\mathfrak c+(\h\cap\pp_\ell)$ and
$\h\cap\pp_{\ell,+}\subseteq\mathfrak c$, projection in degree zero gives
\[
 \h/\mathfrak c'\cong(\h\cap\pp_\ell)/(\mathfrak c'\cap\pp_\ell)
 \cong\operatorname{gr}_\ell\h/\operatorname{gr}_\ell\mathfrak c'.
\]
Thus $\h/\mathfrak c'$ is a subquotient of $\mathbb R\oplus\so(W)$, where $W\cong F^\perp/F$
with $F^\perp$ taken in $T$. In particular $\dim\h=b_r$ implies $\h=\mathfrak c$.

For a decomposition $V=U\oplus U^*$ into complementary maximal isotropic subspaces, generically
$X=z+y$ with $z\in U$, $y\in U^*$ both non-zero and $y(z)=0$. Vanishing of the pure blocks of
$X\wedge v$ for $X\wedge v\in\gl(U)$ forces the two components of $v$ to be proportional to
$z,y$, respectively. Thus $(\gl(U))_{[X]}^1=(\slie(U))_{[X]}^1=\mathbb R(y\wedge z)$, and these
trace-free rank-one maps span $\slie(U)$.

\begin{lem}[Invariant lines]\label{invlinezero}
If $\h=\Ber_N(\h)$, then $\h$ fixes every invariant real line pointwise. Any algebra $\h$ fixing
a non-zero vector satisfies $\mathfrak j(\h)=0$.
\end{lem}
\begin{proof}
Curvature pair symmetry implies $\im H\subset\h_X:=\{A\in\h:AX=0\}$ for
$H\in\mathcal K_{0,[X]}(\h)$. By the generation hypothesis and Lemma~\ref{rationalspan}, $\h$ is
spanned by the $\h_X$ even when $[X]$ ranges over any non-empty relatively open subset of
$Q_{\rm gen}(\h)$. If $Ap=\chi(A)p$, then $0=(AX,p)=-\chi(A)(X,p)$ for $A\in\h_X$. Generically
$(X,p)\ne0$, so $\chi=0$. For the second assertion, $(X\wedge v)p=0$ and $(X,p)\ne0$ imply
$v\in\mathbb RX$, as required.
\end{proof}

\smallskip\noindent In Section~\ref{sec:berger} the canonical tractor line will belong to
$Q_{\rm gen}$ on a dense open subset of the manifold. For the Berger criterion this suffices.
For the normal tractor curvature we shall also obtain smooth completions on the whole regular
locus by a constant rank argument (Corollary~\ref{smoothcompletion}).

\section{The conformal Berger criterion and its converse}\label{sec:berger}
\subsection{The canonical line and the model quadric}\label{sec:normalcomparison}
Let $(M,c)$ be a conformal manifold of signature $(p,q)$, $n=p+q\ge3$. Write $\mathcal E[w]$ for
the bundle of conformal densities of weight $w$. In the scales $g$ and
$\widehat g=e^{2\varphi}g$ the representatives of a section satisfy
$\widehat\sigma=e^{w\varphi}\sigma$.

The standard tractor bundle $\T$ has fibre $V$ of signature $(p+1,q+1)$ and canonical filtration
\[
 \T\supset\mathcal L^\perp\supset\mathcal L\cong\mathcal E[-1],
 \qquad \mathcal L^\perp/\mathcal L\cong TM\otimes\mathcal E[-1].
\]
A metric $g\in c$ gives a splitting $\T=\mathbb RY\oplus TM\oplus\mathbb RX$
(cf.\ \cite[Section~5.1]{CS09}). Here $X$ represents the canonical tractor and spans
$\mathcal L$. The tractors $X,Y$ are null with $(X,Y)=1$. Write
$Z:TM\to\langle X,Y\rangle^\perp$ for the isometric inclusion. The normal tractor connection is
given by
\begin{align*}
 \nabla_u X&=Z(u),\\
 \nabla_u Y&=Z(P^\sharp u),\\
 \nabla_u Z(v)&=Z(D_u v)-P(u,v)X-g(u,v)Y.
\end{align*}
Here $D$ is the Levi-Civita connection of $g$ and $P$ its Schouten tensor, with
$g(P^\sharp u,v)=P(u,v)$. We write $C_{cab}=2D_{[a}P_{b]c}$ for the Cotton tensor.

The induced filtration of the adjoint tractor bundle $\mathcal A=\so(\T)$ is
\[
 \mathcal A\supset\mathcal A^0\supset\mathcal A^1,
 \qquad \mathcal A^0=\operatorname{stab}_{\mathcal A}(\mathcal L),\quad
 \mathcal A^1=\mathcal L\wedge\mathcal L^\perp=(\mathcal A^0)^\perp.
\]
The canonical projection $\Pi:\mathcal A\to TM$ is the quotient by $\mathcal A^0$ followed by
the soldering isomorphism (cf.\ \cite[Sections~1.5.7 and~3.1.2]{CS09} and \cite{BEG94,CG02}). On
$G/P$ it is induced by the action of $\g$ on the isotropic line. The invariant pairing
identifies $\mathcal A^1$ with $T^*M$. With our bivector convention we use the insertion
$\iota:T^*M\to\mathcal A^1$ given by
\[
 \pair{\iota(\alpha)}{a}=-\alpha(\Pi(a)),\qquad
 \iota(\alpha)=X\wedge Z(\alpha^{\sharp_g}).
\]
Indeed $\Pi(a)$ is represented by $aX$ modulo $\mathcal L$ and
$\pair{a}{X\wedge Z(\alpha^{\sharp_g})}=-(aX,Z(\alpha^{\sharp_g}))$. Write $\mathcal H$ for the
tractor holonomy algebra bundle and $\mathcal H^1=\mathcal H\cap\mathcal A^1$. More generally,
for a parallel Lie subalgebra bundle $\Hprescribed\subset\mathcal A$ put
$\Hprescribed^1=\Hprescribed\cap\mathcal A^1$. The associated cotangent and tangent subspaces are
\[
 \mathcal F_{\Hprescribed}=\iota^{-1}(\Hprescribed^1)\subset T^*M,
 \qquad \D_{\Hprescribed}=\boldsymbol g^{-1}(\mathcal F_{\Hprescribed}\otimes\mathcal E[2])\subset TM.
\]
Here $\boldsymbol g$ is the conformal metric of weight $2$, and the intersections are smooth
subbundles on the respective constant-rank loci, not in general parallel subbundles. For the
holonomy algebra bundle $\mathcal H$ we call $\D_{\mathcal H}$ the holonomy distribution, and
otherwise $\D_{\Hprescribed}$ is the distribution associated to the reduction. We use
$\h,\hprescribed$ for the model algebras of $\mathcal H,\Hprescribed$ and, where no confusion is
possible, also for the fibres. By Proposition~\ref{prop:comparison} the generic rank of
$\D_{\Hprescribed}$ is $r(\hprescribed)$. For proper $\hprescribed$, $\D_{\Hprescribed}$ is
totally isotropic on the regular locus by Lemma~\ref{genericnullity}.

Parallel transport preserves $\Hprescribed$ precisely when the full holonomy group is contained
in the normaliser of its fibre. We impose $\mathcal H\subset\Hprescribed$ separately when
needed. The normaliser-invariant algebraic constructions above define parallel subbundles, in
particular the parallel ideal bundle $\mathcal J_{\Hprescribed}$ with model fibre
$\mathfrak j(\hprescribed)$. Throughout, $\mathcal H$ denotes the holonomy algebra bundle on the
given connected domain (see Remark~\ref{rem:smoothholonomy}).

We use a local comparison with the model quadric (cf.\ \cite[Section~2.6]{CGH12} and
\cite[Lemma~2.6]{CGH14}). For our purposes parallel transport along coordinate rays suffices.

\begin{prop}[Comparison of the incidence equations]\label{prop:comparison}
Identify the tractor fibres in a neighbourhood of $x$ with $V=\T_x$ by parallel transport along
coordinate rays from $x$. Then $\psi:y\mapsto[X_y]\in Q$ is a local diffeomorphism at $x$. For
every parallel $\Hprescribed$ with fibre $\hprescribed$ at $x$,
\[
       \Hprescribed_y^1=\hprescribed\cap\mathfrak p_{\psi(y),+}
\]
in this frame. Thus the comparison identifies the rank loci and the equations for sections and
symmetric tensors, preserving their orders of vanishing.
\end{prop}
\begin{proof}
The connection form vanishes at $x$ since it vanishes on all radial velocities. In a scale
$d\psi_x(v)$ thus sends $X_x$ to $\nabla_v X=Z(v)$ modulo $\mathcal L_x$. The tractor splitting
shows that $d\psi_x$ is an isomorphism. The bundle $\Hprescribed$ is constant in this frame, and
$\mathcal A^1$ is determined by the canonical line. In the chart $[\exp(A)X_x]$ of
Section~\ref{sec:quadricfields}, conjugation by $\exp(-A)$ therefore gives exactly
$\ker F_{\hprescribed}(A)$ in \eqref{quadraticincidence}.
\end{proof}

The fibre identification uses parallel transport and need not agree with $d\psi$. Every
normaliser-invariant dense Zariski open subset of $Q$ gives a well-defined dense open subset of
$M$ by the proposition. This applies simultaneously to $Q_{\rm reg}$, $Q_{\rm comp}$ and
$Q_{\rm gen}$.

\subsection{The conformal Berger criterion}\label{sec:criterion}
The curvature $\Omega$ of the normal tractor connection gives the partial data of
Theorem~\ref{alg}. Indeed
\[
 \mathcal A^0/(\mathcal L\wedge\T)
 \cong\Lambda^2(\mathcal L^\perp/\mathcal L)
 \cong\Lambda^2TM\otimes\mathcal E[-2].
\]
Composing the quotient map with $\Omega\otimes\mathrm{id}_{\mathcal E[-2]}$ thus gives a map
$\mathcal A^0\to\mathcal H\otimes\mathcal E[-2]$ vanishing on $\mathcal L\wedge\T$.

\begin{mainthm}[Conformal Berger criterion]\label{berger}
For the standard tractor holonomy algebra $\h$ on a fixed connected smooth conformal manifold of
dimension $n\ge3$, one has
\begin{equation}\label{nullberger}
 \h=\operatorname{Ber}_N(\h)=\operatorname{Ber}_0(\h).
\end{equation}
The generic span $\operatorname{Ber}_N(\h)$ may be taken over every non-empty relatively open
subset of $Q_{\rm gen}(\h)$. Thus $\h$ is spanned by the values of those $H\in\K(\h)$ for which
$H(\ell\wedge V)=0$ for some $\ell\in Q_{\rm gen}(\h)$. The normal tractor curvature admits a
completion in $\mathcal K_{0,[X]}(\h)$ wherever $[X]\in Q_{\rm comp}(\h)$, and on the entire
regular locus by Corollary~\ref{smoothcompletion}. If the generic rank is positive, the
criterion is equivalently $\h=\mathfrak j(\h)+\im\mathcal K_0(\h_X)$ at any one regular line
$[X]$ (Proposition~\ref{singlefibregen}).
\end{mainthm}

By pair symmetry the condition $H(\ell\wedge V)=0$ means that every value of $H$ annihilates
every vector of $\ell$. This additional condition distinguishes the conformal Berger criterion
from the Ricci-flat one.

\begin{proof}[Proof of Theorem~\ref{berger}]
In a scale write $\ell=[X]$ and $T=Z(T_xM)$. By normality \cite[Section~3.1.12]{CS09},
\[
 \Omega(u,v)=W(u,v)-X\wedge Z(C(u,v)),\qquad C(u,v)^\flat=C_{\cdot\,ab}u^av^b ,
\]
where $W(u,v)$ denotes the Weyl endomorphism. For a symmetric extension $H$ of the partial data
the bilinear form $\pair{H(\cdot)}{\cdot}$ has matrix
\[
\begin{array}{c|ccc}
 & X\wedge V & \Lambda^2 T & Y\wedge T \\ \hline
 X\wedge V & 0 & 0 & 0 \\
 \Lambda^2 T & 0 & \mathsf W & \mathsf C \\
 Y\wedge T & 0 & \mathsf C^t & S
\end{array}\,.
\]
Here $\mathsf W,\mathsf C$ are the Weyl and Cotton blocks and $S$ is symmetric. The zero first
row and column express $H(X\wedge V)=0$ and $\Omega(u,v)X=0$. The first Bianchi identity reduces
to the Weyl Bianchi identity and the cyclic Cotton identity. The Weyl and Cotton traces vanish,
leaving just $\tr S=0$ for Ricci-flatness.

Taking $S=0$ gives a reference extension $R\in\K(\g)$ with $R(\mathfrak p_\ell)\subseteq\h$. At
each line of $Q_{\rm comp}(\h)$ Theorem~\ref{alg} therefore supplies an $\h$-valued completion,
with freedom $S^2_0\h_\ell^1$.

By Proposition~\ref{generationoperations}, $\operatorname{Ber}_N(\h)$ defines a parallel ideal
bundle in $\mathcal H$. Wherever $[X]\in Q_{\rm gen}(\h)$, each value $\Omega(u,v)$ is a value
of the completion $H\in\K(\h_X)$ and hence belongs to this bundle. By continuity this holds
everywhere. The Ambrose--Singer theorem \cite{AS53} (see also \cite[Ch.~II, Theorem~8.1]{KN63}
and \cite{Mic08}) gives $\h\subseteq\operatorname{Ber}_N(\h)\subseteq\operatorname{Ber}_0(\h)\subseteq\h$.
The assertion for open subsets of $Q_{\rm gen}(\h)$ follows from Lemma~\ref{rationalspan}.
\end{proof}

For a parallel $\Hprescribed\supset\mathcal H$ we have
$\h\subset\operatorname{Ber}_N(\hprescribed)\subset\operatorname{Ber}_0(\hprescribed)$ by
monotonicity. In particular $\operatorname{Ber}_N(\hprescribed)=0$ implies local conformal
flatness. On any dense subset of the $Q_{\rm comp}(\h)$ points choose completions
$H\in\mathcal K_{0,[X]}(\h)$. The span of their transported values contains all transported
tractor curvatures by continuity and thus equals $\h$. No smooth choice of $H$ is needed.

\begin{cor}[Lifting the normal tractor curvature]\label{smoothcompletion}
Let $\Hprescribed\supset\mathcal H$ be a parallel Lie subalgebra bundle. On its regular locus
the Ricci-flat $\Hprescribed$-valued completions of the partial curvature data form a smooth
affine bundle in $\mathcal K_0(\Hprescribed)\otimes\mathcal E[-2]$ with translation bundle
\[
 S^2_0(\Hprescribed^1)\otimes\mathcal E[-2].
\]
Here $\mathcal K_0(\Hprescribed)$ is the fibrewise curvature module and the trace on
$S^2\mathcal A^1$ takes values in $\mathcal E[-2]$. It vanishes identically on
$S^2(\Hprescribed^1)$ for proper $\hprescribed$. For $\hprescribed=\g$ the translation bundle is
$S^2_0\mathcal A^1\otimes\mathcal E[-2]$. In generic rank zero the canonical lift
$H_\hprescribed$ on the regular locus vanishes precisely where $\Omega$ vanishes.
\end{cor}
\begin{proof}
Consider restriction of curvature operators,
\[
 \mathcal K_0(\Hprescribed)\otimes\mathcal E[-2]\longrightarrow
 \operatorname{Hom}(\mathcal A^0,\Hprescribed)\otimes\mathcal E[-2].
\]
The kernel is the indicated translation bundle by Lemma~\ref{bergeralllinekernel}, of constant
rank on the regular locus by Lemma~\ref{genericnullity}. The image is therefore a subbundle. It
contains the partial data on the dense completion locus by Theorem~\ref{alg}, hence everywhere
on the regular locus by continuity. Local splittings give the affine bundle. In generic rank
zero the unique lift of zero is zero.
\end{proof}

Denote by $\mathfrak{hol}^{\rm inf}_x$ the infinitesimal holonomy algebra of the normal tractor
connection at $x$. This is the span of the values at $x$ of
\[
 \nabla_{\xi_k}\cdots\nabla_{\xi_1}\big(\Omega(\eta,\zeta)\big),\qquad k\ge0,
\]
for arbitrary local vector fields, where the derivatives are taken in the endomorphism bundle
(cf.\ \cite[(1-2)]{CGGH16}). In the real-analytic case it equals the holonomy algebra
\cite[Ch.~II, Theorem~10.8]{KN63}.

\begin{rema}\label{rem:smoothholonomy}
Theorem~\ref{berger} allows us to compute $\Ber_N(\h)$ on any non-empty open subset of
$Q_{\rm gen}(\h)$. In the smooth case the conformal holonomy algebra may decrease on restriction
to an open subset of $M$ and may strictly contain the infinitesimal holonomy algebra at a point.
For the entire regular locus in positive generic rank, however, restriction preserves even the
full holonomy group (Proposition~\ref{singularincidence}).

For example, consider on $\mathbb R^3$ the smooth metric
\[
 dx^2+dy^2+f(x)^2dz^2,\qquad
 f(x)=\begin{cases}
 1 & x\le0,\\
 1+e^{-1/x^2} & x>0.
 \end{cases}
\]
The surface metric $dx^2+f(x)^2dz^2$ has Gauss curvature $K=-f''/f$. For the product metric
$P_{yy}=-K/2$, so $C_{yxy}=-K'/2$. Since $K(0)=0$ and $K<0$ for small $x>0$, the Cotton tensor
is non-zero arbitrarily close to $x=0$. Thus the conformal holonomy algebra is non-zero on
$\mathbb R^3$ and trivial on $x<0$. At each point of $x=0$ the tractor curvature and all its
covariant derivatives vanish, although every connected neighbourhood has non-zero conformal
holonomy.
\end{rema}

\begin{prop}\label{infberger}
For every point $x$ of a smooth conformal manifold of dimension $n\ge3$ the Lie algebra
$\mathfrak a=\mathfrak{hol}^{\rm inf}_x$ satisfies
\[
 \mathfrak a=\Ber_N(\mathfrak a)=\Ber_0(\mathfrak a).
\]
\end{prop}
\begin{proof}
Take local coordinates $t^1,\ldots,t^n$ centred at $x$ and the radially parallel tractor frame
constructed above. Let $A_i,F_{ij}$ be the matrices of the connection and curvature in this
frame. We use the same notation for their Taylor series in $S=\mathbb R[[t^1,\ldots,t^n]]$ and
put $K=\operatorname{Frac}S$.

Every coefficient of $F_{ij}$ belongs to $\mathfrak a$. Indeed, on the ray $t=sv$ the ordinary
derivatives at $s=0$ are the iterated covariant derivatives of $\Omega(\partial_i,\partial_j)$
along the constant coordinate field $v$. Polarising in $v$ gives the assertion.

By Proposition~\ref{prop:comparison} the affine coordinates of the canonical line $\ell$ on $Q$
have invertible linear part in $t$. Substitution is therefore an isomorphism of formal power
series rings. In particular $\mathbb R(Q)$ embeds in $K$, and $\ell$ is generic over $K$ even if
the line at $x$ is exceptional. Theorem~\ref{alg} holds at the generic point since exactness is
a rank condition on rational matrices. Likewise the values of a rational frame of
$\mathcal K_{0,\ell}(\mathfrak a)$ lie in $\mathfrak i=\Ber_N(\mathfrak a)$ by
Lemma~\ref{rationalspan}. Both assertions extend to $K$.

The reference curvature operator in the proof of Theorem~\ref{berger} is defined in any scale
and its algebraic identities hold for Taylor series. Its restriction to $\mathfrak p_\ell$ takes
values in $\mathfrak a_K$ by the first part of the proof. A completion thus gives
$F_{ij}\in \mathfrak i_K$. Projecting to $\g/\mathfrak i$ and using $S\subset K$ shows that all
coefficients of $F_{ij}$ already belong to $\mathfrak i$. Now $t^j A_j=0$ gives
\[
 (t^j\partial_j+1)A_i=t^j F_{ji}.
\]
Comparison of homogeneous terms gives the same assertion for the $A_i$. Since $\mathfrak i$ is a
Lie algebra, all iterated covariant derivatives in the definition of $\mathfrak a$ take values
in $\mathfrak i$ at $x$. Thus $\mathfrak a\subseteq \mathfrak i\subseteq\mathfrak a$.
\end{proof}

\begin{rema}[Relation to infinitesimal ambient holonomy]\label{rem:ambientberger}
For $n\ne4$ one can also deduce \eqref{nullberger} from the curvature of a finite-order smooth
ambient metric along the cone. The comparison theorem \cite[Theorem~1.1]{CGGH16} allows one
transverse curvature argument in these dimensions. The curvature along the cone is Ricci-flat,
annihilates the Euler field and restricts to tractor curvature. Its values at $Q_{\rm gen}(\h)$
points give the same Ambrose--Singer argument on the fixed domain. For $n=4$ the definition of
infinitesimal ambient holonomy in \cite[Section~1]{CGGH16} excludes transverse arguments.
Theorem~\ref{berger} and Corollary~\ref{smoothcompletion} give the criterion and the affine
space of completions in all dimensions independently of ambient existence.
\end{rema}

\begin{cor}[Complementary maximal isotropic subspaces]\label{smoothdet}
If smooth tractor holonomy preserves complementary maximal isotropic subspaces $E,F$, with
$V=E\oplus F$, then the tractor holonomy algebra satisfies $\h\subset\slie(E)\subset\gl(E)$,
with the dual action on $F\cong E^*$.
\end{cor}
\begin{proof}
For $R\in\K(\h)$, pair symmetry gives $R(E,E)=R(F,F)=0$. For $e\in E$ and $f\in F$ the map
$z\mapsto R(z,f)e$ takes values in $E$ and agrees with $R(e,f)$ there by the Bianchi identity.
Hence $\tr_E R(e,f)=\Ric_R(f,e)=0$. Now apply Theorem~\ref{berger}.
\end{proof}

\subsection{The regular locus and curvature insertions}\label{sec:insertions}
We now consider the kernel in Theorem~\ref{alg}. The obstruction tensor gives a section of this
kernel in any scale. To see how a single non-zero insertion can generate the entire ideal
$\jj(\h)$, we first show that such an insertion can occur only at a regular point. We shall also
use the resulting rank estimate to determine the holonomy of the examples in
Section~\ref{sec:irrrealisations}.

\begin{lem}\label{lem:incidencejet}
Let $\dim T\ge3$ and let $\mathfrak a\subset\g$ be a linear subspace with
$\mathfrak a^\perp\cap\mathfrak p_{\ell,+}\ne0$. Let $S$ be a differentiable symmetric tensor
field such that $S(\ell')\in S^2(\mathfrak a\cap\mathfrak p_{\ell',+})$ for all $\ell'$ in a
neighbourhood of $\ell$. Then $S$ has zero first jet at $\ell$. The constant and linear terms of
a formal solution of $F_{\mathfrak a}S=0$ vanish as well.
\end{lem}
\begin{proof}
Use the chart of Section~\ref{sec:quadricfields} centred at $\ell=[X]$ and choose
$0\ne X\wedge u\in\mathfrak a^\perp\cap\mathfrak p_{\ell,+}$. Applying Lemma~\ref{incidence} to
the contraction of $S$ with each constant covector gives $S(0)=0$. Identify $\g_1$ with $T$ by
$X\wedge w\mapsto w$ and view $S$ as self-adjoint via $s$. In these coordinates the vector field
of $X\wedge u$ is $\tfrac12 K_u(a)$, with $K_u(a)=q(a)u-2s(a,u)a$. Since $\g_{-1}$ is abelian,
the model tangent frame is the coordinate frame. The annihilator condition therefore gives
$S(a)K_u(a)=0$.

Write $S_1$ for the linear term. Comparing terms of degree three along each ray yields
\[
 q(a)S_1(a)u=2s(a,u)S_1(a)a.
\]
On $u^\perp$ we have $S_1(a)u=0$ by density, since $q$ does not vanish identically on a
hyperplane. Hence $S_1(a)u=s(a,u)c$ for a fixed $c\in T$, and cancellation gives
\[
 2S_1(a)a=q(a)c.
\]
Pairing with $u$ and using symmetry we obtain $s(c,K_u(a))=0$ for all $a$. The values of $K_u$
span $T$ by the proof of Lemma~\ref{incidence}, so $c=0$. Polarisation now shows that
$s(S_1(a)b,c')$ is skew in $a,b$ and symmetric in $b,c'$. It therefore vanishes. The argument
uses only the indicated homogeneous terms and applies equally to formal solutions.
\end{proof}

\begin{prop}[Non-regular lines and holonomy on the regular locus]\label{singularincidence}
Let $n\ge3$ and let $\Hprescribed$ be a proper parallel Lie subalgebra bundle. At every
non-regular point each continuous local section of $\Hprescribed^1$ vanishes and each
differentiable symmetric tensor field $S$ with $S_x\in S^2(\Hprescribed_x^1)$ at every point $x$
has zero first jet. The same holds for the corresponding terms of formal solutions of the
incidence equations.

The same vanishing assertions hold on $Q$ for a fixed proper Lie subalgebra. In positive generic
rank the non-regular locus has codimension at least two. If $M$ is connected and the generic
rank is positive, $M_{\rm reg}$ is connected and the full tractor holonomy groups of
$M_{\rm reg}$ and $M$ agree at each $x\in M_{\rm reg}$.
\end{prop}
\begin{proof}
By Proposition~\ref{prop:comparison} we may work on $Q$ with $\mathfrak a=\hprescribed$. In
positive generic rank, at a non-regular line $\ell$ we have
$\mathfrak a^\perp\cap\mathfrak p_{\ell,+}\ne0$ by Theorem~\ref{regularorbits}.
Lemmas~\ref{incidence} and~\ref{lem:incidencejet} give the two vanishing assertions. In generic
rank zero continuous sections vanish by density, and a non-zero maximal minor of
$F_{\mathfrak a}$ gives zero kernel over the fraction field of the formal power series ring.

In positive generic rank the comparison map and Theorem~\ref{regularorbits} identify the
non-regular locus locally with a real algebraic set of codimension at least two. Thus paths with
regular endpoints can be approximated in $C^1$ by paths in $M_{\rm reg}$ with the same
endpoints, by transversality to the smooth strata in finitely many charts. This proves
connectedness and surjectivity on fundamental groups. Allowing the terminal point to vary, we
can likewise approximate any path starting at $x$. By continuity of parallel transport, every
curvature value transported back to $x$ is therefore a limit of such values from $M_{\rm reg}$.
Ambrose--Singer gives equality of the holonomy algebras, since vector subspaces are closed.
Hence the restricted groups agree. Every based loop in $M$ is homotopic to one in $M_{\rm reg}$,
so their transports differ by restricted holonomy. This proves equality of the full groups.
\end{proof}

\begin{prop}[Generation by insertions]\label{movingsaturation}
Let $A$ be a continuous bundle map with image in $\mathcal H^1$ on a connected smooth conformal
domain.
\begin{enumerate}
\item Each non-zero $A_x(v)$ generates $(\mathcal J_{\mathcal H})_x$ as an ideal of
$(\mathcal J_{\mathcal H})_x$ and of $\mathcal H_x$. If $A\not\equiv0$, its parallel translates
span $\mathcal J_{\mathcal H}$.
\item For every parallel $\Hprescribed\supseteq\mathcal H$ we have
$\im A\subseteq\mathcal J_{\Hprescribed}$ and $\rk A\le r(\hprescribed)$. If equality holds at
some point and $r(\hprescribed)>0$, then $\mathfrak j(\hprescribed)\subseteq\h$. If also
$\h\to\hprescribed/\mathfrak j(\hprescribed)$ is onto, then $\h=\hprescribed$.
\end{enumerate}
\end{prop}
\begin{proof}
The inclusions $\im A\subseteq\mathcal J_{\Hprescribed}$ and the rank bounds hold on the
corresponding regular loci by definition, hence everywhere by continuity. In particular
$\im A\subseteq\mathcal J_{\mathcal H}$. By Proposition~\ref{singularincidence} a non-zero value
occurs only at a regular point for $\mathcal H$. Here the generic rank is positive, so the line
belongs to $Q_{\rm comp}(\h)$ by Proposition~\ref{singlefibregen}. Theorem~\ref{movingperfect}
gives generation there. The span of all translates back to this point is holonomy-invariant,
hence an ideal of $\mathcal H_x$ containing $A_x(v)$. This proves (1) by parallel transport.

In (2), equality of ranks persists on an open set meeting the regular locus for $\Hprescribed$.
There $\im A_y=\Hprescribed_y^1$. In the frame of Proposition~\ref{prop:comparison} both
algebras are constant and the canonical line ranges over an open subset of $Q$. Thus these
images lie in $\h$ and span $\mathfrak j(\hprescribed)$ by Lemma~\ref{rationalspan}. The last
assertion follows by projection.
\end{proof}

Let $n\ge4$ be even and let $\mathcal O\in\Gamma(S^2T^*M\otimes\mathcal E[2-n])$ be the
Fefferman--Graham obstruction tensor. Composing with $\iota$ gives the bundle map
$\mathcal A_{\mathcal O}:TM\otimes\mathcal E[n-2]\to\mathcal A^1$. The insertion theorem of
\cite[Theorem~1.1]{LL17} states that its image lies in $\mathcal H^1$. In a scale the insertion is
\[
 \mathcal A_{\mathcal O,x}(v)=X_x\wedge Z_x(\mathcal O^\sharp_x(v)),
\]
whose image is independent of scale. Since $\rk\mathcal A_{\mathcal O}=\rk\mathcal O$,
Proposition~\ref{movingsaturation}(2) applies with $\rk\mathcal O$ in place of $\rk A$. In
particular, generic rank zero implies obstruction-flatness. At every non-regular point of a
proper parallel $\Hprescribed\supseteq\mathcal H$, the first jet of $\mathcal O$ vanishes by
symmetry and Proposition~\ref{singularincidence}.

\linespread{0.957}\selectfont
\subsection{Uniform realisation}\label{sec:converse}
We realise the given algebra simultaneously as conformal and ambient holonomy. In particular, we
have to ensure that restriction to the null hypersurface preserves holonomy.

\setcounter{mainthm}{4}
\begin{mainthm}[Uniform realisation via Bianchi tableaux]\label{uniform}
Let $V$ have signature $(p+1,q+1)$, $p+q\ge3$, and let $\h\subseteq\so(V)$ satisfy
$\h=\Ber_N(\h)$. Suppose that $\h$ acts completely reducibly or that $\min(p,q)\le1$.

For generic null $x$ the Bianchi tableau $\mathsf T_x$ defined in \eqref{un:formula} is
involutive. As $x$ varies, its values with all arguments in $x^\perp$ span $\h$. The same
holds for each of its prolongations.

For every integer $m\ge0$ there is a local real-analytic Ricci-flat metric $\widetilde g$
with a vector field $E$ and a point $o$ satisfying
\[
  \widetilde\nabla E=\mathrm{id},\qquad E_o\ne0,\qquad
  \widetilde g(E_o,E_o)=0,\qquad
  (\widetilde\nabla^j\widetilde R)_o=0\quad(0\le j\le m).
\]
Under a suitable isometry $T_o\widetilde M\cong V$, the holonomy algebra of $\widetilde g$ and
the normal conformal holonomy algebra on the local space of rays of $\widetilde g(E,E)=0$ both
equal $\h$.
\end{mainthm}

A vector field $E$ is called \emph{concurrent} if $\widetilde\nabla_u E=u$ for all $u$. For the
infinitesimal generator of the dilations this is the straightness condition on the ambient
metric \cite[Proposition~2.4]{FG12}. The germ may depend on $m$. In even conformal dimension
these realisations are obstruction-flat by \cite{FG12}. For the irreducible representations of
positive generic rank, Proposition~\ref{obstructionsharp} gives other realisations attaining the
upper bound of Proposition~\ref{movingsaturation}(2).

\begin{cor}[Largest conformal holonomy algebra]\label{cor:largestconformal}
Let $V$ be indefinite of dimension at least five and let $\h\subseteq\so(V)$. If $\h$ acts
completely reducibly or $V$ has Witt index at most two, then $\Ber_N(\h)$ is the largest
subalgebra of $\h$ occurring as conformal holonomy.
\end{cor}
\begin{proof}
Every conformal holonomy algebra $\mathfrak a\subseteq\h$ satisfies
$\mathfrak a=\Ber_N(\mathfrak a)\subseteq\Ber_N(\h)$ by Theorem~\ref{berger} and
Proposition~\ref{generationoperations}. By the same proposition $\Ber_N(\h)$ is an ideal of $\h$
fixed by $\Ber_N$. As an ideal it acts completely reducibly whenever $\h$ does.
Theorem~\ref{uniform} therefore realises $\Ber_N(\h)$.
\end{proof}

For torsion-free connections with holonomy in a prescribed group, Bryant
\cite[pp.~360--361]{Bry00} considers the tableau given by the second Bianchi identity. Here the
curvature must also annihilate the concurrent vector field. At any one point all its values thus
lie in a vector stabiliser. We use higher curvature derivatives in directions tangent to the
null hypersurface to generate $\h$.

\subsection{The Bianchi tableau}\label{un:construction}
In this construction $x$ denotes a vector in $V$ and $\h_x=\{A\in\h:Ax=0\}$ its stabiliser in
$\h$. Write $C=\{x\in V\setminus\{0\}:(x,x)=0\}$. By Section~\ref{sec:curvaturegeneration} the
conformal Berger criterion reads
\begin{equation}\label{un:berger}
           \h=\sum_{x\ {\rm generic\ null}}\im\K(\h_x).
\end{equation}
Let $x$ vary in a neighbourhood in $V$ of a generic point of $C$. At a point where $E=x$ the
identity $\widetilde\nabla E=\mathrm{id}$ gives $R(u,v)x=0$, so $R\in\K(\h_x)$ and $\iota_xR=0$
by pair symmetry. Here $\iota$ denotes insertion in the first curvature argument.
Differentiating and applying the second Bianchi identity gives the equations for the covariant
derivative $P\in V^*\otimes\K(\h)$,
\begin{equation}\label{un:jet}
 \iota_xP_y=-\iota_yR,\qquad
 (\operatorname{Alt}_{123}P)(y,u,v)=P_y(u,v)+P_u(v,y)+P_v(y,u)=0.
\end{equation}

In \eqref{un:berger} only the span of the values matters. In Witt index two the same values can
occur both in the curvature of the rotation algebra and in the mixed curvature terms. We shall
retain the mixed terms and restrict their variation to one variable after fixing the scale. To
do this as $x$ varies we use a flag which depends only on the representation of $\h$.

Let $\mathfrak u$ be the largest ideal of $\h$ consisting of nilpotent endomorphisms of $V$. It
is the kernel of the action on the associated graded of a composition series of $V$. Indeed, on
each irreducible subquotient the common kernel of such an ideal is $\h$-invariant and non-zero
by Engel's theorem. Conversely, an endomorphism lowering the series is nilpotent. Put
\begin{equation}\label{un:flag}
 \nn_x=\mathfrak u\cap\h_x,\qquad
 \mathfrak a=\sum_{z\ {\rm generic\ null}}\nn_z,\qquad
 M=\mathfrak a V,\quad U=\mathfrak a M .
\end{equation}
\linespread{.986}\selectfont
In the sum we take the maximum-rank locus of $A\mapsto Az$ on $\mathfrak u$ among null $z$.
Shrinking this locus to a dense open subset leaves the span unchanged by constant rank. The
orthogonal normaliser of $\h$ preserves $\mathfrak a$ and hence the flag $U\subseteq M$. Write
$\Pi$ for the action of $\h$ on $M/U$.

Let $\mathcal J_x$ consist of the pairs $(R,P)$ above satisfying \eqref{un:jet} and the single
additional condition
\begin{equation}\label{un:extra}
             P_y(u,v)M\subseteq U\qquad (y,u\in U^\perp,\ v\in V).
\end{equation}
For a curvature field $F$ on $V$ with $P=\partial F_x$, this says that for fixed $u\in U^\perp$,
$v\in V$ the function $x\mapsto\Pi(F(x)(u,v))$ is locally constant on each affine subspace
parallel to $U^\perp$.

For example, suppose that $\h$ preserves a totally isotropic plane $P_0$ and contains
$\slie(P_0)\ltimes\pp_{P_0,+}$ in a Witt splitting with $E=P_0^\perp/P_0$ definite and non-zero.
Then $\mathfrak u=(P_0\wedge E)\oplus\Lambda^2P_0$. For generic $x$ put
$\mathbb R l=P_0\cap x^\perp$. In a splitting adapted to $x$ we have $\nn_x=l\wedge E$. As $x$
varies these lines span $P_0$, and \eqref{un:flag} gives
\[
 U=P_0,\qquad M=P_0^\perp,\qquad M/U=E .
\]
Thus $\Pi$ gives the induced action on $E$. For a solution of \eqref{un:jet} and
\eqref{un:extra} with $R=F(x)$ and $P=\partial F_x$ we have $P_x=-2R$ by Bianchi. Hence for
$u\in U^\perp$ the function $\Pi(F(x)(u,v))$ is homogeneous of degree $-2$ on the
two-dimensional quotient $V/U^\perp$. Once we fix the scale, it depends on just one variable.

The restriction on curvature follows from Bianchi. For $u,v\in U^\perp$ and arbitrary $y$ we have
\[
  \Pi(P_y(u,v))=-\Pi(P_u(v,y))-\Pi(P_v(y,u))=0 .
\]
Taking $y=x$ and using $P_x(u,v)=-P_u(v,x)-P_v(x,u)=-2R(u,v)$ by \eqref{un:jet} gives
$R(u,v)M\subseteq U$. For general $y$ the same calculation gives the derivative of this
condition since $M$ and $U$ are fixed. Put
\begin{equation}\label{un:formula}
\begin{aligned}
 L_x&=\{R\in\K(\h_x):R(u,v)M\subseteq U\ \text{for all }u,v\in U^\perp\},\\
 \mathsf T_x&=\{P\in V^*\otimes L_x:\operatorname{Alt}_{123}P=0,\
                        P_y(u,v)M\subseteq U\ \ (y,u\in U^\perp,\ v\in V)\}.
\end{aligned}
\end{equation}
At $R=0$ we have $\iota_xP_y=0$ for all $y$, so $\mathsf T_x$ is precisely the kernel of
$(R,P)\mapsto R$ on $\mathcal J_x$. Wherever $\dim L_x$ is locally constant, the two
differentiated conditions say that $(y,P_y)\in T_{(x,R)}L$ for every $y$, since $L$ is the
kernel bundle of the two linear equations on $\K(\h)$.

For completely reducible $\h$ we have $\mathfrak u=0$, even though $\h_x$ may have a non-zero
ideal of nilpotent endomorphisms. Then $M=0$, $L_x=\K(\h_x)$ and $\mathsf T_x$ is the full
second Bianchi tableau on $L_x$.

For a tableau $\mathsf T\subset V^*\otimes L$ and a generic basis $v_1,\ldots,v_{\dim V}$ of $V$
put
\[
  \mathsf T^{(j-1)}=(S^jV^*\otimes L)\cap((V^*)^{\otimes(j-1)}\otimes \mathsf T)\quad(j\ge1),\qquad
  \mathsf T_i=\{P\in \mathsf T:P_{v_1}=\cdots=P_{v_i}=0\}.
\]
The characters are $\dim \mathsf T_{i-1}-\dim \mathsf T_i$. The tableau is involutive if
equality holds in Cartan's estimate
\[
       \dim \mathsf T^{(1)}\le \sum_{i=0}^{\dim V-1}\dim \mathsf T_i.
\]
For the tableau in \eqref{un:formula} put $G_0(x)=L_x$ and $G_j(x)=\mathsf T_x^{(j-1)}$ for
$j\ge1$.

\begin{prop}[Involutivity and generation on the null cone]\label{un:test}
Under the assumptions of Theorem~\ref{uniform} the following hold on an open set $O\subseteq V$
with $O\cap C$ dense in $C$.
\begin{enumerate}
\item Either $M=0$ or $U$ is a totally isotropic plane and $U\subseteq M\subseteq U^\perp$. We
have $\nn_x^2V:=\spn\{ABv:A,B\in\nn_x,\ v\in V\}=U\cap x^\perp$ and $\im L_x=\im\K(\h_x)$. There
is an exact sequence of equivariant real-analytic vector bundles
\[ 0\longrightarrow \mathsf T_x\longrightarrow\mathcal J_x\xrightarrow{(R,P)\mapsto
R}L_x\longrightarrow0. \]
\item $\mathsf T_x$ is involutive with locally constant characters. Every pair in $\mathcal J_x$
extends to a two-jet satisfying the first prolongation of the linear system
\begin{equation}\label{un:linear}
         F(y)\in L_y,\qquad \mathrm{d} F=0,\qquad
         (\partial_u F)_y(v,w)M\subseteq U\quad(u,v\in U^\perp,\ w\in V).
\end{equation}
Here $F$ is an $\h$-valued two-form on $V$ and $\partial$ denotes its ordinary derivative.
Equivalently, $(F(y),\partial F_y)\in\mathcal J_y$.
\item For $R\in L_x$ we have
\begin{equation}\label{un:quadratic}
              Q_R(u,v)=R(u,v)\cdot R,\qquad Q_R\in\operatorname{Alt}(V^*\otimes \mathsf T_x),
\end{equation}
where $(\operatorname{Alt}T)(u,v)=T_{uv}-T_{vu}$.
\item For every $j\ge0$ and every non-empty relatively open subset $C'$ of $O\cap C$,
\[
 \h=\spn\big\{T(v_1,\ldots,v_j;u,v): x\in C',\ T\in G_j(x),\ v_1,\ldots,v_j,u,v\in x^\perp\big\}.
\]
\end{enumerate}
\end{prop}

In (4) both curvature arguments and all derivative arguments lie in $T_xC=x^\perp$. For fixed
$x$ the values lie in $\h_x$.

By (1) and (2) we can successively prescribe the derivatives of a solution of \eqref{un:linear}.
In passing to covariant derivatives we have to satisfy the Ricci identity as well. By (3) we can
make the corresponding correction to the second derivative. The point of (4) is that we can
still generate $\h$ after restriction to the null cone, however many initial derivatives we set
equal to zero.

For completely reducible $\h$ we use the curvature formula of Theorem~\ref{confcomplete}. Over
$\C$ each simple ideal of Dynkin index one contributes to $\K(\h)$ the span of $z\otimes z$ as
$[z]$ runs over the highest root orbit in the projectivised ideal. Each $z$ has rank two and
\[
 \iota_x(z\otimes z)=0\quad\Leftrightarrow\quad zx=0
               \quad\Leftrightarrow\quad \im z\subseteq x^\perp .
\]
On each orbit these equations define a subscheme which need not be reduced. The Koszul
resolutions on the orbits and on these subschemes, together with Borel--Weil--Bott, give a
linear free resolution of $\bigoplus_{j\ge0}G_j(x)^*$ over $\operatorname{Sym}V$
(Appendix~\ref{un:cr}). In the quotient by the first $i$ vectors of a generic basis,
multiplication by the next vector is therefore injective in positive degrees. Passing to the
next quotient decreases the dimension in degree two by the dimension in degree one, i.e.\ by
$\dim(\mathsf T_x)_i$. Summing over $i$ gives equality in Cartan's estimate.

For (3) one can first take $x$ in a Euclidean real form of $V_\C$ preserved by a compact real
form of $\h_\C$. Then the stabiliser is again completely reducible, and the quadratic identity
follows by polarisation on the highest root orbits. Constancy of the ranks extends solvability
to generic null $x$ (Lemmas~\ref{un:pure} and~\ref{un:solve}).

For (4) the span is an ideal by equivariance and Lemma~\ref{rationalspan}, so it suffices to
obtain one non-zero value in each simple ideal. The Berger condition \eqref{un:berger} ensures
that in each ideal there is a highest root vector $z$ with $zx=0$ for generic null $x$
(Lemmas~\ref{un:regular} and~\ref{un:tangent}). The tensors
\[
       \xi^{\otimes j}\otimes R_z,\qquad R_z=z\otimes z,\qquad
       0\ne\xi\in\im z ,
\]
belong to $G_j(x)$, using the metric to identify vectors and covectors. Their restrictions to
$x^\perp$ are non-zero if $x\notin\im z$. If instead $x\in\im z$ throughout the incidence $zx=0$
over generic null $x$, write $z=x\wedge\xi$. At a general point we can choose $z$ locally as a
function of $x$ by generic smoothness. Vary $x$ in a direction $u\in\ker z$ outside $\im z$.
Since $\dot z x=-zu=0$, the derivative still belongs to $G_j(x)$. On restriction to $x^\perp$
the term with $u\wedge\xi$ in the curvature arguments survives (Lemma~\ref{un:tangent}).

For Witt index at most two we first pass to orthogonally indecomposable summands by
Lemma~\ref{splitberger} and Corollary~\ref{radialberger}. On a summand which is not completely
reducible the fixed space has dimension zero, one or two. In all three cases the stabiliser
calculations in Lemmas~\ref{lem:curvblocks}--\ref{lem:weakcentre}, \ref{lem:fixedtranslations}
and~\ref{lem:planestabiliser} give the same description of the part on which \eqref{un:extra}
imposes a restriction.

In fact this part of $\h_x$ has the form $\mathfrak q\ltimes(l\wedge F)$ for a null pair $l,n$
with $(l,n)=1$ and $F\subseteq\langle l,n\rangle^\perp$. Here
$\mathfrak q\subseteq\mathbb R\oplus\so(W)$ acts by multiples of $l\wedge n$ and by rotations on
a definite subspace $W\subseteq F$. The curvature has three parts, a rotation curvature on $W$,
a mixed term $\mathcal M(B)$ and a tensor in $S^2_0(l\wedge F)$. The restriction to $L_x$
discards precisely the first part. Why does this preserve the span? Given a rotation curvature
$R$ and $u\in W$, put $B=R(u,\cdot)$. The first Bianchi identity gives the cyclic identity for
$B$. Taking $W$ positive definite and $(e_i)$ orthonormal we have $\sum_i B(e_i)e_i=0$ by
Ricci-flatness. Writing $a\odot b=a\otimes b+b\otimes a$, we have
\[
 \mathcal M(B)=\sum_i(l\wedge e_i)\odot B(e_i),\qquad \mathcal M(B)(n,w)=R(u,w)\qquad(w\in W).
\]
Thus every value of the omitted part already occurs in the mixed part.

For a free derivative we have $P_x=0$ and $\iota_xP_y=0$. Thus for $y\in U^\perp$ the two-form
$\Pi\circ P_y$ vanishes on insertion of any vector in $U^\perp+\mathbb R x=l^\perp$ by
\eqref{un:extra}. Since this is a hyperplane, the two-form vanishes. Hence the mixed part can
vary only in the direction transverse to $l^\perp$. On this summand insertion of $n$ in a
derivative argument maps $G_j$ onto $G_{j-1}$ with kernel $S^{j+2}_0 F$ for every $j\ge1$
(Lemma~\ref{un:lineD}). This gives equality in Cartan's estimate and recovers all curvature
values by repeated insertion.

To see why tangential arguments suffice, consider first a fixed null vector $p$. We can project
all arguments to $\langle x,p\rangle^\perp\subseteq x^\perp$, since insertion of $x$ or $p$
vanishes by the two Bianchi identities and pair symmetry. If there is no fixed vector we are in
the example following \eqref{un:extra}. In the adapted splitting $n$ and $E$ lie in $x^\perp$
for null $x$. The mixed terms give the action on $\Lambda^2P_0$ and $E$, while
$(l\wedge w)\odot(l\wedge x)$ evaluated at $(n,w)$ gives $(w,w)l\wedge x$ for $w\in E$. As $x$
varies these values span $\jj_{P_0}$ by Lemma~\ref{nullplanespan}. On a proper orthogonal
summand the projection of $x^\perp$ is generically onto. These arguments use neither the list in
Corollary~\ref{cr:list} nor the Lorentzian classification in Section~\ref{sec:lorcomplete}.

\subsection{Curvature jets at a null vector}\label{un:cartan}
At $x\in C$ call a curvature jet $(R_0,\ldots,R_k)$ \emph{realisable} if there is a local
real-analytic Ricci-flat metric $\widetilde g$ with a concurrent vector field $E$ and an
isometry $V\to T_o\widetilde M$ under which
\[
  E_o=x,\qquad (\widetilde\nabla^j\widetilde R)_o=R_j\quad(0\le j\le k),\qquad
  \mathfrak{hol}_o(\widetilde g)\subseteq\h .
\]
Linearising $\widetilde R(u,v)E=0$ and the second Bianchi identity at the flat metric gives
$F(y)\in\K(\h_y)$ and $\mathrm dF=0$. Write $F|_{TC}$ for the pullback of $F$ to $C$.

\begin{lem}[Variation of the flat jet]\label{un:jetlemma}\label{un:onejet}
Under the hypotheses of Theorem~\ref{uniform} on $\h$, there are a point $x\in C$ and a vector
space $\mathcal F$ of germs at $x$ of real-analytic closed $\h$-valued two-forms on $V$, with
$F(y)\in\K(\h_y)$, such that
\begin{enumerate}
\item for each $0\ne\lambda\in\h^*$ the space of germs $(\lambda\circ F)|_{TC}$,
$F\in\mathcal F$, is infinite-dimensional,
\item if $F\in\mathcal F$, $j_x^mF=0$ and $k>m\ge0$, then $j_x^kF$ is the derivative at zero of
a smooth curve of realisable curvature $k$-jets through the flat jet, all with vanishing $m$-jet.
\end{enumerate}
\end{lem}

\begin{proof}
Fix $x\in C$ in the open set of Proposition~\ref{un:test}. Take for $\mathcal F$ the space of
germs of real-analytic solutions of \eqref{un:linear} at $x$. We first apply Cartan's
realisation theorem to the linear system and then to the structure equations of the metric.

We use the version with free derivatives \cite[Theorem~3]{Bry14}, a consequence of the
Cartan--K\"ahler theorem \cite[Ch.~III, Corollary~2.3]{BCGGG91}. For analytic data we require
$\mathrm d^2=0$ on the coframe identically and on the invariants for some analytic choice of
differentials of the free derivatives. Their tableau must be involutive with locally constant
characters and dimension equal to the number of free derivatives. The initial invariants and
free derivatives may then be prescribed.

For \eqref{un:linear} take the closed coframe $\eta=\mathrm{d}y$, primary invariants $(y,F)$ and
free derivatives given by affine coordinates of $\partial F$ in the fibre of $\mathcal J\to L$.
Since the derivatives commute, the two-jet in Proposition~\ref{un:test}(2) gives the
compatibility identities. The freedom in this two-jet is $G_2(y)$, of locally constant
dimension, so we may choose it analytically by constant rank. By Proposition~\ref{un:test}(1)
the free derivatives vary in $\mathsf T_y$, involutive with locally constant characters by (2).
By prolongation \cite[Section~4.4]{Bry14} the solution $j$-jets form vector bundles and the
projections to order $j-1$ are surjective with kernels $G_j(y)$. Every such finite jet is
realised by a real-analytic solution.

Fix $0\ne\lambda\in\h^*$ and an integer $r\ge0$. Choose finitely many solutions whose $r$-jets
span the solution $r$-jets at $x$. They still span at each nearby $y$. Work in a neighbourhood
on which all these solutions are defined and whose intersection with $C$ is connected.

For each $0\le j\le r$ the set of $y$ in this intersection for which $\lambda\circ G_j(y)$ has
non-zero tangential restriction is open and dense by Proposition~\ref{un:test}(4). Choose $y$
common to these finitely many open sets. For each $j$ choose a tensor in $G_j(y)$ with this
property, set all lower derivatives equal to zero and extend to a solution $r$-jet. A linear
combination of our chosen solutions has this jet at $y$. Its scalar restriction to $C$ vanishes
to order exactly $j$, since the leading term is obtained by restricting all arguments to
$y^\perp$. The $r+1$ scalar restrictions are therefore linearly independent at $y$ as germs,
hence also at $x$ by analytic continuation. This proves~(1).

For (2) we pass from ordinary derivatives to covariant derivatives.
Let $(\eta,\phi)$ be a coframe with values in $V\oplus\h$. For $x\in V$ and
$(R,P)\in\mathcal J_x$ consider the structure equations
\[
 \mathrm{d}\eta=-\phi\wedge\eta,\qquad \mathrm{d}\phi+\phi\wedge\phi=\Omega_R,\qquad
 \nabla x=\eta,\qquad \nabla R=P(\eta),
\]
where $\Omega_R(a,b)=R(\eta(a),\eta(b))$ and $\nabla=\mathrm{d}+\phi$. Exterior differentiation
of the first three equations gives the two Bianchi identities and $R(u,v)x=0$. For the last
equation we need $T_{uv}=(\nabla_uP)_v$ satisfying the differentiated equations for $\mathcal J$
and the Ricci identity
\[
             T_{uv}-T_{vu}=Q_R(u,v).
\]
By Proposition~\ref{un:test}(2) the differentiated equations admit a symmetric solution. Adding
an element of $V^*\otimes \mathsf T_x$ we can impose the Ricci identity by (3). The remaining
freedom is $\mathsf T_x^{(1)}$, of locally constant dimension. Thus the correction can be chosen
analytically by constant rank. A vertical coframe vector $A\in\h$ differentiates $x,R,P$ as
$-Ax,-A\cdot R,-A\cdot P$. For a horizontal coframe vector $u\in V$ the structure equations give
$[A,u]=Au$. Indeed the commutator gives $Au$ on $x$ and $-(A\cdot P)_u+A\cdot P_u=P_{Au}$ on
$R$. The vertical commutators follow from the representation identities. Extending $\mathsf T_x$
by zero on $\ker\eta$ only appends zero characters, since a generic flag projects to a generic
flag of $V$ until the projection is onto.

For the Cartan--K\"ahler theorem and the general theory of prolongation see \cite[Chs.~III, IV
and VI]{BCGGG91}. In Cartan's realisation theorem \cite[Theorem~3]{Bry14} the primary invariants
are local coordinates of $(x,R)$ on $L$ and the free derivatives are affine coordinates of $P$
in the fibre of $\mathcal J\to L$. By the preceding calculation the compatibility identities
hold. The tableau is involutive with locally constant characters by
Proposition~\ref{un:test}(2). On prolonging, the coordinates of $P$ become invariants and the
new free derivatives parametrise the solutions for $T$ above. By \cite[Section~4.4]{Bry14} the
prolonged system again satisfies the hypotheses of the theorem, with tableau
$\mathsf T_x^{(1)}$. We call a curvature jet \emph{admissible} if it is obtained from the
structure equations and their successive prolongations to the corresponding order. Iteration
gives surjective projections from admissible curvature jets of order $j$ to those of order
$j-1$, with affine fibres modelled on $G_j(x)$, and a real-analytic realisation of each finite
jet.

On a transversal to $\ker\eta$ we obtain an orthonormal coframe $\eta$ with Levi-Civita
connection form $\phi$. In this frame $E$ has components $x$.

Fix $F\in\mathcal F$ with $j_x^mF=0$ and $k>m$. We compare the space of admissible curvature
$k$-jets with zero $m$-jet at $x$ with the solution jets of \eqref{un:linear}.

The first space is a tower of affine bundles over the flat $m$-jet. The commutators of covariant
derivatives give sums of products of curvature derivatives, so their linearisation at the flat
jet vanishes. The linearised equations are therefore those of \eqref{un:linear} and its
prolongations. This identifies the tangent space with a subspace of the solution $k$-jets with
zero $m$-jet. The two spaces have the same dimension
\[
                         \sum_{j=m+1}^k\dim G_j(x)
\]
by the successive projections. Hence $j_x^kF$ is tangent at the flat jet to a smooth curve of
admissible jets with zero $m$-jet. Each jet on this curve is realisable by the preceding
construction, since the connection form takes values in $\h$.
\end{proof}

\begin{proof}[Proof of Theorem~\ref{uniform}]
The assertions about $\mathsf T_x$ follow from Proposition~\ref{un:test}(2) and~(4).
Take $x,\mathcal F$ as in Lemma~\ref{un:jetlemma}. Starting with $F=0$ and $k=m$, consider the
span in $\h$ of the Taylor coefficients of $F|_{TC}$ through order $k$ at $x$. If the span is
proper, take $0\ne\lambda\in\h^*$ annihilating it. The condition $j_x^k H=0$ has finite
codimension in $\mathcal F$. By (1) we may therefore choose $H\in\mathcal F$ with $j_x^k H=0$
and $(\lambda\circ H)|_{TC}\ne0$. Changing the sign of $H$ if necessary, we have
$(\lambda\circ(F+H))|_{TC}\ne0$. Its first non-zero Taylor coefficient has order $j>k$ by
analyticity. Replacing $F$ by $F+H$ and $k$ by $j$ retains all the previous coefficients and
strictly increases their span.

After at most $\dim\h$ steps these coefficients span $\h$ and we still have $j_x^mF=0$.
Increasing $k$ if necessary, take $k>m$. By (2) we can vary the flat jet through realisable jets
$R(s)$ with
\[
 R(0)=0,\qquad \left.\frac{d}{ds}\right|_{s=0} R_j(s)=\partial^j F_x\quad(0\le j\le k).
\]
For each $s$ choose a realisation. We only differentiate the jets with respect to $s$.

Develop a curve $\gamma$ in $C$ starting at $x$ into a curve $c$ starting at $o$ in the chosen
realisation. In the parallel frame $b(t)\colon V\to T_{c(t)}\widetilde M$ with the prescribed
initial value we have
\[
          \dot c(t)=b(t)\dot\gamma(t),\qquad E_{c(t)}=b(t)\gamma(t),
\]
where the second identity follows from $\widetilde\nabla E=\mathrm{id}$. Hence $c$ lies in the
null hypersurface $\Sigma$ of $E$. Write $A_j(t)$ for $\widetilde\nabla^j\widetilde R$ in the
frame $b(t)$. For smooth vector fields $u,v$ tangent to $C$ along $\gamma$, all derivatives at
zero of $A_0(t)(u(t),v(t))$ belong to the holonomy algebra of the restriction to $\Sigma$ by
Ambrose--Singer.

In the parallel frame we have
\[
 A_j(0)=R_j(s),\qquad \dot A_j(t)=A_{j+1}(t)(\dot\gamma(t),\cdot)\quad(j<k).
\]
The derivative of order $i\le k$ at zero is therefore linear in $R_0(s),\ldots,R_i(s)$ with
coefficients depending only on $\gamma,u,v$. Taking the first variation replaces $R_j(s)$ by
$\partial^j F_x$. Since $\partial^j F_{\gamma(t)}$ satisfies the same recursion, we obtain the
derivative of order $i$ of $F_{\gamma(t)}(u(t),v(t))$ at zero. Taking straight lines through $x$
in a chart of $C$ and coordinate fields $u,v$, we recover by polarisation all coefficients of
$F|_{TC}$ through order $k$. Thus the first variations span $\h$. Choose a basis among them.
After division by $s$ the corresponding derivatives of the transported curvature converge to
this basis. For all sufficiently small $s\ne0$ the holonomy algebra on $\Sigma$ is therefore $\h$.

On $\Sigma$ we have $T\Sigma=E^\perp$ and $\mathcal L_E\widetilde g=2\widetilde g$. The metric
on $E^\perp/\mathbb RE$ thus gives a conformal structure on the local space of rays. The
restricted connection is the pullback of its normal tractor connection \cite{FG12,CGGH16}.
Indeed $\widetilde\nabla E=\mathrm{id}$ gives $\widetilde R(u,v)E=0$, hence
$\iota_E\widetilde R=0$ by pair symmetry. If a field $Z$ is parallel along the rays and
$[E,u]=0$, then
\[
 \widetilde\nabla_E\widetilde\nabla_u Z=\widetilde R(E,u)Z=0.
\]
Thus the connection descends. On a local section of the rays,
$u\mapsto\widetilde\nabla_u E\bmod\mathbb RE$ gives the soldering isomorphism. In the ambient
Ricci contraction both terms pairing $E$ with a complementary null vector vanish. The remaining
trace on $E^\perp/\mathbb RE$ is therefore zero, giving normality. Hence
\[ \h\subseteq\mathfrak{hol}_{\rm conf}\subseteq\mathfrak{hol}(\widetilde g)\subseteq\h.\qedhere
\]
\end{proof}

\subsection{Failure of the converse}\label{sec:failure}
For a closed two-form $F$ as in Lemma~\ref{un:jetlemma}, insertion of the Euler field vanishes
by pair symmetry. Its Lie derivative along this field is therefore zero, so its coefficients are
homogeneous of degree $-2$. In the following example the curvature equations force the
corresponding coefficients to be polynomial.

\begin{prop}[An abelian counterexample]\label{un:counter}
\label{un:limit}
In conformal signature $(7,7)$ there is a non-zero algebra $\bb=\Ber_N(\bb)$ with $AB=0$ for all
$A,B\in\bb$ such that no non-zero subalgebra of $\bb$ occurs as smooth conformal holonomy.
\end{prop}
\begin{proof}
Let $\dim U=8$ and give $V=U\oplus U^*$ its natural split metric. Identify $A\in\Lambda^2U^*$
with the skew map $(u,\xi)\mapsto(0,\iota_uA)$. Take $U^*=\mathbb R[t]_{\le7}$ and
\[
  \h=\ker\big(\Lambda^2U^*\longrightarrow\mathbb R[t]_{\le12},
     \quad f\wedge g\longmapsto fg'-f'g\big).
\]
Taking monomials shows that the map is surjective, so $\dim\h=15$. Since $(g/f)'=(fg'-f'g)/f^2$
for $f\ne0$, $\h_\C$ contains no non-zero decomposable two-form.

For a null vector $X=(x,p)$ with $x\ne0$ put $\mathfrak k_x=\ker(\iota_x|_{\h})$. Since
$\im(\iota_x|_\h)\subset\operatorname{Ann}(x)$ we have $\dim\mathfrak k_x\ge8$. The Ricci
contraction vanishes identically since $U^*$ is totally isotropic. Thus
\[
  \dim\K(\h_X)
    =\dim\ker\big(S^2\mathfrak k_x\xrightarrow{\wedge}\Lambda^4\operatorname{Ann}(x)\big)
    \ge\binom92-\binom74=1.
\]
The projection of the punctured null cone onto $U$ is dominant. Hence $0\ne\bb=\Ber_N(\h)$ and
$\Ber_N(\bb)=\bb$ by Proposition~\ref{generationoperations}.

Suppose that the holonomy algebra of a smooth conformal structure is contained in $\h$.

On the bundle of positive generators of the canonical isotropic tractor line write $X=(x,p)$ for
the tautological tractor and $\nabla=\mathrm{d}+A$ for the pullback of the tractor connection in
a local holonomy frame. Then $\nabla X$ identifies the tangent space of this bundle with
$X^\perp$ and its $U$-component is $\mathrm{d}x$. Thus $x$ is a submersion for $x\ne0$. At $x=0$
the image of $\mathrm{d}x$ is $\ker p$ of dimension seven, so the zero set has empty interior.

Since $\h$ is abelian, $\mathrm{d}\Omega=0$ by the second Bianchi identity. Differentiating
$\Omega x=0$, which holds by normality, gives $\Omega\wedge\mathrm{d}x=0$. Thus
$\Omega(a,b)(\mathrm{d}x(c),\mathrm{d}x(d))$ is skew in each pair and satisfies the first
Bianchi identity, hence has pair symmetry. On $x\ne0$ the map $\mathrm{d}x$ is onto, so $\Omega$
vanishes on insertion of any vertical vector. Closedness gives $\Omega=x^*F$ locally for a
closed two-form $F$ on an open subset of $U$. By pair symmetry $F(x)x=0$ implies $\iota_xF=0$.

For the Euler field $E_x=x$ we obtain $\mathcal L_E F=0$, i.e. $E(F_{ij})=-2F_{ij}$ in linear
coordinates. In a basis of $\h$ each component $\omega$ of $F$ is a closed two-form and, by pair
symmetry, $\omega(x)\in\h\subset\Lambda^2U^*$. The symbol of this constant coefficient system is
\[ \h_\C\longrightarrow\Lambda^3 U^*_\C,\qquad a\longmapsto\xi\wedge a. \]
It is injective for every $0\ne\xi\in U^*_\C$ since $\h_\C\cap(\xi\wedge U^*_\C)=0$.

By the adjugate identity each maximal minor, viewed as a differential operator, annihilates each
coefficient of $\omega$. The minors have only the origin as a common zero. By the
Nullstellensatz their ideal contains a power of the homogeneous maximal ideal. Hence all
sufficiently high derivatives of $\omega$ vanish. The coefficients are locally polynomial and
homogeneous of degree $-2$, so $F=0$. Thus $\Omega=0$ everywhere by continuity.
\end{proof}

The example also shows where the argument for Theorem~\ref{uniform} breaks down. Generation at
every order as in Proposition~\ref{un:test}(4) is impossible. Indeed, for $T\in G_j(X)$ and
$\lambda\in\bb^*$ the two-form
\[
             y\longmapsto\lambda\big(T(y,\ldots,y;\,\cdot,\cdot)\big)
\]
is closed by the second Bianchi identity. By pair symmetry it takes values in
$\bb\subseteq\Lambda^2U^*$, considered as a subspace of $\Lambda^2 V^*$. The same symbol
argument on $V$ gives a uniform bound on the degrees of these homogeneous polynomial solutions,
since $\bb_\C$ contains no non-zero decomposable bivector. Thus $G_j(X)=0$ for all sufficiently
large $j$.

\section{Completely reducible and positive-definite conformal holonomy}\label{sec:classifications}

Throughout this section $V$ has signature $(p+1,q+1)$, $p+q=n\ge3$. For completely reducible
$\h$ or $\min(p,q)\le1$, Theorems~\ref{berger} and~\ref{uniform} reduce the holonomy problem to
the equation $\h=\Ber_N(\h)$. By Proposition~\ref{infberger} and analyticity of the
realisations, the same equation characterises infinitesimal conformal holonomy.

\subsection{Orthogonal decompositions}\label{sec:curvaturesplitting}
For $0\ne X\in V$ put $\Phi_X(R)(v)=R(X\wedge v)$. For null $X$ this map has the same rank and
kernel as $\Phi_{[X]}$ in \eqref{maximalPhi}. Let $\Ber_{\rm rad}(\mathfrak a)$ be the span of
$\im\K(\mathfrak a_X)$ over non-null $X$ at which $\Phi_X$ has maximum rank. The same span
appears when we project null vectors onto a proper summand.

\begin{lem}[Independent curvature factors]\label{splitberger}
Let $V=\bigoplus_i V_i$ be an invariant orthogonal decomposition for
$\mathfrak a\subseteq\so(V)$ over $\mathbb R$ or $\C$, and put
$\mathfrak a_i=\mathfrak a\cap\so(V_i)$. Then
\[
  \K(\mathfrak a)=\bigoplus_i\K(\mathfrak a_i),\qquad
  \K(\mathfrak a_X)=\bigoplus_i\K((\mathfrak a_i)_{X_i})\qquad (X=\textstyle\sum_i X_i).
\]
In particular $\mathfrak a=\Ber_0(\mathfrak a)$ implies $\mathfrak a=\bigoplus_i\mathfrak a_i$.
\end{lem}
\begin{proof}
For $R\in\K(\mathfrak a)$ pair symmetry gives $R(V_i,V_j)=0$ for $i\ne j$, since every curvature
value preserves the summands. Bianchi gives $R(V_i,V_i)V_j=0$ for $i\ne j$. Each component is
thus $\mathfrak a_i$-valued and Ricci-flat. Conversely, each element of $\K(\mathfrak a_i)$
extends by zero to an element of $\K(\mathfrak a)$. The second equality follows by applying the
first to $\mathfrak a_X$, since $\mathfrak a_X\cap\so(V_i)=(\mathfrak a_i)_{X_i}$.
\end{proof}

\begin{cor}[The Berger criterion for orthogonal sums]\label{radialberger}
Let $\dim V\ge3$ and assume $V$ indefinite in the real case. For a proper orthogonal
decomposition as above,
\[
 \Ber_N(\mathfrak a)=\Ber_{\rm rad}(\mathfrak a)
       =\bigoplus_i\Ber_{\rm rad}(\mathfrak a_i).
\]
Thus $\mathfrak a=\Ber_N(\mathfrak a)$ if and only if $\mathfrak a=\bigoplus_i\mathfrak a_i$ and
$\mathfrak a_i=\Ber_{\rm rad}(\mathfrak a_i)$ for each $i$. If $\mathfrak a_i\ne0$, then
$\dim V_i\ge5$.

The equality $\Ber_N(\mathfrak a)=\Ber_{\rm rad}(\mathfrak a)$ also holds whenever $\mathfrak a$
fixes a non-zero vector.
\end{cor}
\begin{proof}
For $0\ne W\subseteq V$ the projection of the null cone to $V/W$ is submersive at each null
$X\notin W^\perp$, since $X^\perp+W=V$. Such $X$ are generic because null vectors span $V$. Thus
both null and non-null vectors project onto sets containing open subsets.

Apply this to each projection onto $V_i$. Lemma~\ref{rationalspan} permits all generic rank
conditions simultaneously, so taking spans in Lemma~\ref{splitberger} gives the formula.
Restriction to $X_i^\perp$ gives the dimension bound since Ricci-flat algebraic curvature
vanishes in dimension at most three.

If $0\ne p$ is fixed, use the projection onto $V/\langle p\rangle$ instead. Indeed
$\mathfrak a_X$ depends only on the class of $X$ in this quotient.
\end{proof}

\begin{lem}[Uniqueness of the orthogonal factors]\label{lem:uniqueorth}
Suppose that
\[
 V=V_0\perp V_1\perp\cdots\perp V_r,\qquad
 \h=\h_1\oplus\cdots\oplus\h_r,
\]
where $V_0$ is trivial and each $0\ne\h_i\subset\so(V_i)$ acts orthogonally indecomposably on
$V_i$ and trivially on $V_i^\perp$. Then the non-trivial factors are unique up to permutation
and isometry, although the subspaces $V_i$ need not be unique.
\end{lem}
The proof in Appendix~\ref{app:uniqueness} compares the orthogonal projections of two such
decompositions.

\subsection{Completely reducible representations and Dynkin indices}\label{sec:completelyreducible}\label{sec:fullcr}
We compute both spans for arbitrary completely reducible subalgebras (cf.\ Armstrong
\cite{Arm07b} for affine holonomy).

\begin{thm}[Ricci-flat curvature and the Berger spans]\label{confcomplete}
Let $\h=\mathfrak z\oplus\bigoplus_i\mathfrak s_i\subset\so(V)$ act completely reducibly over
$\C$, with centre $\mathfrak z$, simple ideals $\mathfrak s_i$ and $\dim V\ge5$.
Normalise the invariant forms $B_i$ by giving long roots squared length two and define the
Dynkin indices \cite[\S\,2]{Dyn52} by $\tfrac12\tr_V(ab)=j_i B_i(a,b)$ for $a,b\in\mathfrak s_i$.
For the highest roots $\theta_i$ we have
\[
 \K(\h)=\bigoplus_{j_i=1} V_{2\theta_i}(\mathfrak s_i),\qquad
 \Ber_0(\h)=\bigoplus_{j_i=1}\mathfrak s_i,\qquad
 \Ber_N(\h)=\bigoplus_{\substack{j_i=1\\\mathfrak s_i\not\cong\slie(2,\C)}}\mathfrak s_i .
\]
Here $V_{2\theta_i}$ is the highest weight summand of $S^2\mathfrak s_i$.
The formula for $\Ber_N$ holds also for $\Ber_{\rm rad}$. If $r(\h)>0$, then
\[
             \jj(\h)=\Ber_N(\h)=\Ber_0(\h).
\]
The formulas for $\K$ and $\Ber_0$ remain valid in dimension four. Over $\mathbb R$ the formulas
give the complexifications of the corresponding spaces, assuming indefiniteness for assertions
involving isotropic lines.
\end{thm}
\begin{proof}
By complete reducibility $\h$ is reductive with toral centre. If $j$ is the Dynkin index of a
simple ideal $\mathfrak s$ in $\so(V)$, the Dynkin index of its representation on $V$ is $2j$.
For the $\slie(2,\C)$-triple $(e,H,f)$ associated to the highest root $\theta$ of $\mathfrak s$
we have $H=\theta^\vee$. Since $B_{\mathfrak s}(H,H)=2$, we obtain $\tr_V H^2=4j$.
Each copy of the standard representation contributes two to the trace. For an irreducible
summand of highest weight $m\ge2$ the two extreme weights alone contribute $2m^2\ge8$. The
standard representation occurs with even multiplicity since its multiplicity space is symplectic.
Thus $j\ge1$, with equality precisely when the non-trivial summands are two copies of the
standard representation.

Let $R\in\K(\h)$. On $\mathfrak s$ the left hand side of \eqref{weit} depends only on the
$S^2\mathfrak s$ component $R_{\mathfrak s}$ and maps into $\mathfrak s$. Since the pairing is
non-degenerate there and $\mathfrak s$ is orthogonal to the other ideals and the centre, $2R$
has no mixed terms involving $\mathfrak s$.
For bases $b_i,b^i$ dual with respect to $B_{\mathfrak s}$ put
$\Omega_{\mathfrak s}=\sum_i\ad(b_i)\otimes\ad(b^i)$.
Under contraction with $B_{\mathfrak s}$, $\Omega_{\mathfrak s}(a\otimes a)$ is $-\ad(a)^2$ by
invariance.
Our pairing restricts to $-jB_{\mathfrak s}$, so \eqref{weit} reads
$\Omega_{\mathfrak s} R_{\mathfrak s}=2j R_{\mathfrak s}$.
Expanding the diagonal Casimir gives on a summand of highest weight $\mu$ the eigenvalue
$(c(\mu)-2c(\theta))/2$, where $c(\mu)=(\mu,\mu+2\rho)$ and $\rho$ is half the sum of the
positive roots. It is at most two, with equality only on $V_{2\theta}$, since $c$ increases
strictly in dominance order.

Conversely, for $j=1$ the endomorphism $e$ has rank two and $e^2=0$. Thus $e\otimes e$ satisfies
Bianchi by decomposability and has zero Ricci tensor. It generates $V_{2\theta}$.
Subtracting all such components leaves a curvature tensor in $S^2\mathfrak z$. On a Cartan
subalgebra of $\so(V)$ containing $\mathfrak z$ the left hand side of \eqref{weit} vanishes. The
pairing on this Cartan subalgebra is non-degenerate, so the tensor vanishes even if the pairing
on $\mathfrak z$ is degenerate.
This proves the first formula. Each non-zero summand has invariant image span in its simple
ideal, giving the second.

The first two formulas also hold in dimension four. Adjoining a trivial line leaves $\K$
unchanged by pair symmetry. For either simple ideal of $\so(4,\C)$ the representation on $\C^4$
is the sum of two copies of the standard representation of $\slie(2,\C)$, so both indices are one.

\looseness=-1 For the last formula assume $\dim V\ge5$.
Suppose $j=1$ and $\mathfrak s\not\cong\slie(2,\C)$. We claim that every $x\in V$ is killed by a
conjugate of $e$. Use subscripts for $H$-weights. Then $V=V_{-1}\oplus V_0\oplus V_1$ with
$eV=V_1$ of dimension two.
Choose a simple root $\alpha$ with $(\theta,\alpha)>0$. Since $\theta$ is long and not simple,
$\alpha(H)=1$ and $\theta-\alpha$ is a root. Thus there are $a,b\in\mathfrak s_1$ with
$[a,b]=e$. For an orthonormal basis $(u_i)$ of $V_0$,
\[
 \sum_i au_i\wedge bu_i=-[a,b]=-e
\]
since for $z\in V_{-1}$ the sum is $-abz+baz$ by skew symmetry, and both sides kill
$V_0\oplus V_1$. Thus for some $v=u_i$ we have $\mathfrak s_1v=V_1$.
Let $S$ be the connected group of $\mathfrak s$. The pairs $([d],x)$ with $dx=0$ form a vector
bundle over the closed highest weight orbit $S\cdot[e]\subset\mathbb P\mathfrak s$, since the
rank is constant. The projection to $V$ is submersive at $([e],v)$. By the triple and our choice
of $v$ we have $[\mathfrak s_{-1},e]v=\mathfrak s_1v=V_1=eV$, so we can solve $e\dot x+[A,e]v=0$
for every $\dot x$.
The image is Zariski closed by projectivity and contains an open set, so is all of $V$.
Thus at every line we obtain a non-zero curvature value in $\mathfrak s$ from $d\otimes d$, in
particular on $Q_{\rm gen}(\h)$ of \eqref{maximalPhi}. Both spans are invariant under $S$, so
contain $\mathfrak s$.

For $\mathfrak s=\slie(2,\C)$ of index one the two copies of the standard representation form a
non-degenerate subspace $\C^2\oplus\C^2$ on which the squared norm is proportional to
$(u,v)\mapsto\det(u,v)$. Its orthogonal complement is non-zero, so every pair occurs as the
projection of a null vector. Generically the components are independent and their common
stabiliser in $\mathfrak s$ is zero. No cancellation is possible since evaluation of $R$ on
$\mathfrak s$ isolates $R_{\mathfrak s}$ and every value must kill $x$ by pair symmetry.
Lemma~\ref{rationalspan} permits all these open conditions on either maximum-rank locus and
gives real descent, allowing conjugation to permute the ideals.

Finally, suppose $r(\h)>0$. By Proposition~\ref{generationoperations} it suffices to show that
every simple ideal of index one lies in $\jj(\h)$. This is clear for $\h=\g$. For proper $\h$
the key observation is that every $A\in\g$ centralising $\jj(\h)$ has scalar square. Indeed, at
a generic isotropic line choose
\[
          0\ne X\wedge w\in\h_{[X]}^1\subseteq\jj(\h).
\]
Since $A$ commutes with $X\wedge w$, it preserves its image $\langle X,w\rangle$. This plane is
totally isotropic by Lemma~\ref{genericnullity}. Hence $(AX,AX)=-(A^2X,X)$ vanishes on the null
cone and is a multiple of $(X,X)$ by irreducibility of the quadric. Polarisation gives the
assertion.

If a simple ideal $\mathfrak s$ of index one were not contained in $\jj(\h)$, then
$[\mathfrak s,\jj(\h)]\subseteq\mathfrak s\cap\jj(\h)=0$. For the corresponding highest root
triple, however, $H^2$ is the identity on the two copies of the standard representation and
vanishes on their non-zero orthogonal complement. This proves equality.
\end{proof}

\begin{cor}[Completely reducible representations]\label{cr:list}
Let $\dim V\ge5$ and let $\h\subset\so(V)$ act completely reducibly. Over $\mathbb R$ assume $V$
indefinite.
Then $\h=\Ber_N(\h)$ if and only if, after complexification in the real case, the representation
is an orthogonal sum of those in the table and a possibly zero trivial summand. Here the algebra
is the direct sum of the indicated algebras, each acting only on its own summand.
\[
\renewcommand{\arraystretch}{1.08}
\begin{array}{l|l|l}
\text{Complex Lie algebra}&\text{Representation}&\text{Range}\\ \hline
\so(d,\C)&\C^d&d\ge5\\
\slie(k,\C)&W\oplus W^*&k\ge3\\
\mathfrak{sp}(2l,\C)&W\otimes\C^2&l\ge2\\
\mathfrak g_2^\C&\C^7&\text{standard}\\
\mathfrak{spin}(7,\C)&\C^8&\text{spin}
\end{array}
\]
Here $W$ is the standard module. We use the dual pairing and the product of the symplectic
forms, respectively.
\end{cor}
\begin{proof}
By Theorem~\ref{confcomplete} we need only consider simple ideals of index one and rank at least
two. For a highest root triple $(e,H,f)$ write $V_1$ for the weight-one space of $H$. It has
dimension two.
On each non-trivial irreducible constituent the highest weight $\lambda$ has $\lambda(H)=1$.
Thus its top $H$-weight space has dimension one or two. In the first case we obtain a standard
module of type $A$ or $C$ or its dual. The metric pairs it with its dual, giving the second and
third rows. In the second case the constituent accounts for all of $V_1$ and gives one of the
three irreducible orthogonal modules in the table. The calculation on the Dynkin diagrams is
given in Appendix~\ref{app:dynkin}.

Each support $\mathfrak s V$ is the orthogonal complement of $V^{\mathfrak s}$ and is
non-degenerate by complete reducibility. By Schur's lemma its orthogonal centraliser algebra is
zero on an irreducible module, one-dimensional on $W\oplus W^*$ and $\slie(2,\C)$ on the
symplectic multiplicity space. Hence for $\h=\Ber_N(\h)$ every other simple ideal acts trivially
there. The supports are therefore mutually orthogonal and their complement is fixed. Conversely
each listed block has index one by the same count.
\end{proof}

A factor can be reducible and orthogonally indecomposable, as in the action of
$\slie(k,\mathbb R)$ on $W\oplus W^*$ with the dual pairing.

Conjugation either preserves a complex summand or interchanges it with another. In the latter
case the pair gives the underlying real representation of one summand. In the former case, for
instance, conjugation on $W\oplus W^*$ either preserves the two isotropic summands or
interchanges them, giving $\slie(k,\mathbb R)$ or $\su(r,s)$, respectively.

The following table gives all real factors with their signatures. The subscript $\mathbb R$
indicates that we regard a complex representation as real, taking the real part of its metric.
Definite factors are allowed in an indefinite orthogonal sum.
\[
\renewcommand{\arraystretch}{1.00}
\begin{array}{l|c|l}
\text{Lie algebra}&\text{Tractor signature}&\text{Representation}\\ \hline
\so(r,s)&(r,s)&\text{standard},\ r+s\ge5\\
\mathfrak{su}(r,s)&(2r,2s)&\text{complex standard},\ r+s\ge3\\
\mathfrak{sp}(r,s)&(4r,4s)&\text{quaternionic standard},\ r+s\ge2\\
\mathfrak g_2&(7,0)\text{ or }(0,7)&\text{compact standard}\\
\mathfrak g_{2(2)}&(3,4)\text{ or }(4,3)&\text{split standard}\\
\mathfrak{spin}(7)&(8,0)\text{ or }(0,8)&\text{compact spin}\\
\mathfrak{spin}(4,3)&(4,4)&\text{split spin}\\
\slie(k,\mathbb R)&(k,k)&W\oplus W^*,\ k\ge3\\
\mathfrak{sp}(2l,\mathbb R)&(2l,2l)&W\otimes\mathbb R^2,\ l\ge2\\ \hline
\so(d,\C)_{\mathbb R}&(d,d)&(\C^d)_{\mathbb R},\ d\ge5\\
\slie(k,\C)_{\mathbb R}&(2k,2k)&(\C^k\oplus(\C^k)^*)_{\mathbb R},\ k\ge3\\
\mathfrak{sp}(2l,\C)_{\mathbb R}&(4l,4l)&(\C^{2l}\otimes\C^2)_{\mathbb R},\ l\ge2\\
(\mathfrak g_2^\C)_{\mathbb R}&(7,7)&(\C^7)_{\mathbb R},\ \text{standard}\\
\mathfrak{spin}(7,\C)_{\mathbb R}&(8,8)&(\C^8)_{\mathbb R},\ \text{spin}
\end{array}
\]

\setcounter{mainthm}{2}
\begin{mainthm}[Completely reducible conformal holonomy]\label{fullcr}
A completely reducible subalgebra $\h\subseteq\so(V)$ occurs as conformal holonomy if and only
if $\h_\C$ is semisimple and each of its simple ideals has rank at least two and Dynkin index
one in $\so(V_\C)$. The representation is then an orthogonal sum of factors from the preceding
table and a possibly zero trivial summand, with the direct sum of the indicated algebras acting
on the respective summands. Each has a local real-analytic realisation. In each signature the
list is finite up to orthogonal conjugacy.
\end{mainthm}
\begin{proof}
By Theorems~\ref{berger} and~\ref{uniform} it suffices to solve $\h=\Ber_N(\h)$.
Theorem~\ref{confcomplete} gives the stated criterion. Corollary~\ref{cr:list} gives the complex
representations and Appendix~\ref{app:realforms} their real forms. The dimensions and
multiplicities are bounded by $\dim V$.
\end{proof}

\subsection{Irreducible conformal holonomy}\label{sec:irreducible}
We now determine which factors in Theorem~\ref{fullcr} act irreducibly and have indefinite
signature. Alt \cite[Theorem~A]{Alt12} assumed transitivity on the isotropic quadric.
Theorem~\ref{confclassification} excludes cases (iii) and (v) discussed in
\cite[Section~4]{Alt12}.

\begin{thm}[Irreducible conformal holonomy]\label{confclassification}
For $\h\subset\so(V)$ irreducible over $\mathbb R$, the following are equivalent.
\begin{enumerate}
\item $\h=\Ber_N(\h)$.
\item $\h$ occurs locally as real-analytic conformal holonomy.
\item The representation is one of the eight in Table~\ref{tab:irreducible}, up to orthogonal
conjugacy.
\end{enumerate}
In Table~\ref{tab:irreducible} we assume $r,s\ge1$. The dimensions of $\h_\ell^1$ are
independent of $\ell$. In the four cases in which $\h_\ell^1=0$, namely the quaternionic case
and the three non-transitive cases, the obstruction tensor vanishes in even dimension.
\end{thm}

\begin{proof}
The equivalence of (1) and (2) follows from Theorems~\ref{berger} and~\ref{uniform}. By
irreducibility, conjugation acts transitively on the summands in Corollary~\ref{cr:list}. Thus
there is a single summand or a pair interchanged by conjugation. For the special linear and
symplectic representations, both the split forms and the complex representations regarded as
real preserve a proper totally isotropic subspace. Thus only the Hermitian and quaternionic
Hermitian representations remain in these two cases. The compact exceptional forms are excluded
since the tractor metric is indefinite. The conformal signatures are obtained by subtracting
$(1,1)$.

A non-zero element of $\h^1_{[X]}$ has real rank two. Thus $\h^1_{[X]}=0$ in the quaternionic
case and for the three underlying real representations of complex orthogonal modules, since all
their endomorphisms in $\h$ have real rank divisible by four. In the unitary case its image must
be the complex line through $X$, and $\h^1_{[X]}=\mathbb R(X\wedge JX)$ for the complex
structure $J$. Appendix~\ref{app:realforms} gives the two exceptional ranks by Clifford
multiplication and verifies the equivalences of the metric representations. If $\h_\ell^1=0$ the
obstruction tensor vanishes by Proposition~\ref{movingsaturation}(2). Conversely, each
representation in the table satisfies $\Ber_N(\h)=\h$ by Corollary~\ref{cr:list}.
\end{proof}

In the last three cases the complex null cone projects to a non-empty proper invariant subset of
the quadric.

The only proper irreducible conformal holonomy algebra in odd dimension is $\mathfrak g_{2(2)}$
in dimension five. In Lorentzian signature we recover the special unitary case in even dimension
(see \cite[Corollary~1]{DL11}, \cite[Theorem~5.1]{Leit08} and \cite[Theorem~2]{ADL14}). If both
indices $p,q$ are even, proper irreducible holonomy requires $p=q\ge4$ and is complex orthogonal
or, for $p=q=6$, possibly $\mathfrak g_2^\C$ in its underlying real representation.

\subsection{Holonomy under restriction to a null hypersurface}\label{sec:holonomyrestriction}
In the four cases of generic rank zero in Theorem~\ref{confclassification} we shall take the
quotient of a null hypersurface by the flow of a concurrent vector field. When does restriction
to this hypersurface preserve the holonomy algebra of the Levi-Civita connection? For this
question the metric need not be Ricci-flat.

\begin{prop}[Holonomy under restriction]\label{holonomyrestriction}
Let $(\widetilde M,\widetilde g)$ be a connected analytic pseudo-Riemannian manifold with a
concurrent vector field $E$, i.e.\ $\widetilde\nabla E=\mathrm{id}$, and holonomy algebra
$\hprescribed$. Let $\Sigma$ be a connected open subset of $\{\widetilde g(E,E)=0,\ E\ne0\}$. If
$\hprescribed_{[E]}^1=0$ on a non-empty open subset of $\Sigma$, then the restriction of
$\widetilde\nabla$ to $\Sigma$ has holonomy algebra $\hprescribed$.

If in addition $\widetilde g$ is Ricci-flat and the local quotient of $\Sigma$ by $E$ has
dimension $n\ge3$, its normal conformal holonomy is $\hprescribed$ under the same rank
hypothesis, or without that hypothesis if $n$ is odd.
\end{prop}
\begin{proof}
Write $\mathfrak a$ for the holonomy algebra on $\Sigma$ and $X=E|_\Sigma$. Since
$d\widetilde g(E,E)=2\widetilde g(E,\cdot)$, we have $T\Sigma=X^\perp$. By analyticity both
holonomy algebras may be computed on arbitrarily small open patches \cite[Ch.~II,
Theorem~10.8]{KN63}. Take analytic coordinates $(s,x^a)$ with $\Sigma=\{s=0\}$ in the rank-zero
region. Parallel transport an orthonormal frame along coordinate rays in $\Sigma$, then along
the $s$-curves. The connection form $A$ takes values in $\hprescribed$, with $A_s=0$ and
$A_a|_\Sigma\in\mathfrak a$.

If $A$ is not $\mathfrak a$-valued, take its first non-zero transverse coefficient modulo
$\mathfrak a$. Since $\mathfrak a$ is a subalgebra, the curvature $F$ satisfies
\[
 A\equiv s^r b+O(s^{r+1}),\qquad F\equiv r s^{r-1}ds\wedge b+O(s^r)
            \pmod{\mathfrak a}\qquad(r\ge1)
\]
with $b$ tangential. For $\xi\in\mathfrak a^\perp$ consider the ordinary two-form
$\pair{F}{\xi}$. By pair symmetry its metric dual bivector is the curvature operator applied to
$\xi$, hence belongs to $\hprescribed$ and annihilates $E$ since
$\widetilde\nabla E=\mathrm{id}$. All lower coefficients vanish, so its coefficient of order
$r-1$ annihilates $X$. Since the corresponding two-form vanishes on $\Lambda^2 T\Sigma$, this
coefficient lies in
\[
 \hprescribed\cap(X\wedge V)\cap\{B:BX=0\}=\hprescribed_{[X]}^1=0 .
\]
Thus $ds\wedge\pair{b}{\xi}=0$ for all such $\xi$, contradicting the choice of $b$. This proves
$\mathfrak a=\hprescribed$.

In the Ricci-flat case the restriction descends to the normal tractor connection on the local
quotient (see \cite{FG12} for the ambient metric and \cite[(2-3)]{CGGH16} for the induced
connection). The Euler direction adds no local holonomy. In odd dimension equality in the
real-analytic case follows without the rank hypothesis from \cite[Corollary~1.2]{CGGH16}.
\end{proof}
The hypothesis may be checked on the model quadric. By $\widetilde\nabla E=\mathrm{id}$ the
derivative of the map to $Q$ in a transport frame at a cone point induces the soldering
isomorphism on the quotient. Hence if $r(\hprescribed)=0$, then $\hprescribed_{[E]}^1=0$ on a
non-empty open part of the cone.

\subsection{Geometric realisations in the irreducible case}\label{sec:irrrealisations}
Table~\ref{tab:irrrealisations} shows how the eight representations in
Theorem~\ref{confclassification} arise geometrically. In the special unitary and split spin
cases we use the obstruction tensor to determine the holonomy. In the last five cases we apply
Proposition~\ref{holonomyrestriction}.

\begin{table}[!ht]
\centering\small
\setlength{\tabcolsep}{3pt}
\setlength{\abovecaptionskip}{0pt}
\setlength{\belowcaptionskip}{0pt}
\setlength{\belowbottomsep}{5pt}
\renewcommand{\arraystretch}{1.055}
\begin{tabular*}{\linewidth}{@{\extracolsep{\fill}}l>{\raggedright\arraybackslash}p{.35\linewidth}>{\raggedright\arraybackslash}p{.221\linewidth}>{\raggedright\arraybackslash}p{.211\linewidth}@{}}
\toprule
 & & \multicolumn{2}{c@{}}{Holonomy}\\
\cmidrule(l){3-4}
\raisebox{.9em}[0pt][0pt]{Group} & \raisebox{.9em}[0pt][0pt]{Geometry} & Earlier work & Argument\\
\midrule
$\mathrm{SO}_0(p+1,q+1)$ & A surface of variable curvature times a flat space & \cite{Car26} & Tractor curvature\newline (Appendix~\ref{app:realisations})\\
\midrule
$\mathrm{SU}(r,s)$ & Fefferman spaces \cite{Fef76} with non-zero CR obstruction & \cite{CG08,CG10,LL17} & \smash{\raisebox{-1.67\baselineskip}{$\left.\rule[-1.75\baselineskip]{0pt}{3.5\baselineskip}\right\}$}}\,\raisebox{-.69\baselineskip}[0pt][0pt]{\begin{tabular}[t]{@{}l@{}}Obstruction of\\maximal rank\\(Prop.~\ref{movingsaturation}(2))\end{tabular}}\\
\addlinespace[4pt]
$\mathrm{Spin}(4,3)$ & $(3,6)$-distributions \cite{Bry06} with obstruction of rank three & \cite{Bry06,HS11,LL17,ALN20} & \\
\midrule
$G_{2(2)}$ & $(2,3,5)$-distributions\newline \cite{Car10,Nur05} & \cite{Car10,Nur05,HS09,LN12a,GW12} & \\
\addlinespace[4pt]
$\mathrm{Sp}(r,s)$ & Pseudo-hyperk\"ahler quotients \newline (cf.\ \cite{HKLR87}) & \cite{Alt10,GNW24} & \\
\cmidrule(r){1-3}
$\mathrm{SO}(k,\C)$ & Complexified cones over Einstein products $S^2\times S^{k-3}$ & & \smash{\raisebox{-1.07\baselineskip}{$\left.\rule[-5.65\baselineskip]{0pt}{11.3\baselineskip}\right\}$}}\,\raisebox{-.15\baselineskip}[0pt][0pt]{\begin{tabular}[t]{@{}l@{}}Restriction to a\\null hypersurface\\(Proposition~\ref{holonomyrestriction})\end{tabular}}\\
\addlinespace[4pt]
$G_2(\C)$ & Complexified cone over the\newline nearly K\"ahler flag manifold\newline $\mathrm{SU}(3)/T^2$ \cite{Bry87,Bar93} & \smash{\raisebox{-.96\baselineskip}{$\left.\rule[-3.25\baselineskip]{0pt}{6.5\baselineskip}\right\}$}}\,\raisebox{-.45\baselineskip}[0pt][0pt]{\begin{tabular}[t]{@{}l@{}}Cone holonomy\\\cite{ACL23}\end{tabular}} & \\
\addlinespace[4pt]
$\mathrm{Spin}(7,\C)$ & Complexified cone over the Berger space $\mathrm{SO}(5)/\mathrm{SO}(3)$ \cite{Bry87,Bar93} & & \\
\bottomrule
\end{tabular*}
\caption{Explicit geometric realisations of irreducible conformal
  holonomy.}\label{tab:irrrealisations}
\end{table}

For a simple algebra $\hprescribed$ of positive generic rank, $\jj(\hprescribed)=\hprescribed$.
Thus by Proposition~\ref{movingsaturation}(2) it suffices to find a continuous bundle map into
$\mathcal H^1$ of rank $r(\hprescribed)$ at one point. For full holonomy we use tractor
curvature along a hypersurface in the product of a surface with a flat space
(Appendix~\ref{app:realisations}).

For $\su(r,s)$ let $N\subset\C^{r+s-1}$ be a real-analytic hypersurface with non-degenerate Levi
form of signature $(r-1,s-1)$. For the associated Fefferman space we have $\h\subset\su(r,s)$ by
\cite[Theorems~2.3 and~3.1]{CG08} and \cite[Proposition~2.1]{CG10}. Denote the projection by
$\pi$ and choose a contact form $\theta$. In the corresponding scale the obstruction tensor is
$c\,\pi^*(L\theta^2)$, where $c\ne0$ is constant and $L$ denotes the CR obstruction
\cite[Section~3]{GH08}. By Lemma~\ref{irr:CR} we can choose the hypersurface so that $L$ is
non-zero at the origin. Over this point the rank is one, whence $\h=\su(r,s)$ by
Proposition~\ref{movingsaturation}(2).

For Bryant's conformal structure \cite{Bry06} associated to a generic three-plane distribution
in dimension six, tractor holonomy is contained in $\spin(4,3)$ \cite[Theorem~3.10]{HS11}. On
the distribution of \cite[Remark~5.1]{ALN20} recalled in Appendix~\ref{app:realisations} we have
$\rk\mathcal O=3$ by \cite[p.~433]{LL17}. Thus $\h=\spin(4,3)$ by the same argument
(cf.\ \cite[Proposition~5.12]{LL17}).

For the conformal structures associated by Nurowski \cite{Nur05} to the generic two-plane
distributions of \cite[Theorem~1.1(2)]{LN12a} with defining function
$q^2+\sum_{i=0}^6 a_i p^i+bz$ and at least one of $a_3,\ldots,a_6$ non-zero, the analytic
ambient metric has holonomy $G_{2(2)}$. Since the conformal dimension is five,
Proposition~\ref{holonomyrestriction} gives equality of the conformal and ambient holonomy
algebras. Reversing the metric sign gives the other signature. Graham and Willse
\cite[Theorem~1.2]{GW12} give a different sufficient condition for ambient holonomy $G_{2(2)}$.

In the quaternionic case we apply Proposition~\ref{irr:sp} to obtain a pseudo-hyperk\"ahler
quotient with a concurrent vector field which is null along a regular hypersurface. Since
$\h_\ell^1=0$ for every $\ell$, passage to the conformal structure preserves holonomy by
Proposition~\ref{holonomyrestriction}. In signature $(4r+3,3)$ compare the construction from
quaternionic contact geometry in \cite[Theorem~A]{Alt10}.

To realise the underlying real representations of the complex holonomy algebras we start with a
Riemannian cone $(\mathbb R_+\times N,dr^2+r^2h)$ of dimension $k$, real-analytic and
Ricci-flat, and denote its holonomy algebra by $\mathfrak a$. On a local complexification put
\[
 \widetilde g=\operatorname{Re}(dz^2+z^2h^\C),\qquad
 E=u\partial_u+v\partial_v,\qquad z=u+iv,\quad u>0.
\]
This metric is Ricci-flat with holonomy $(\mathfrak a\otimes\C)_{\mathbb R}$
(Appendix~\ref{app:definite}). Since $\widetilde\nabla E=\mathrm{id}$ and
$\widetilde g(E,E)=u^2-v^2$, the section $z=e^{i\pi/4}$ of the space of rays in $u=v>0$ has
metric $-\operatorname{Im}h^\C$. A complex-skew endomorphism has even complex rank, hence real
rank divisible by four. Thus $\hprescribed_\ell^1=0$ for the ambient algebra and
Proposition~\ref{holonomyrestriction} gives the required conformal holonomy.

\subsection{Symmetric-space isotropy representations}\label{sec:symmetric}
Which entries of Theorem~\ref{confclassification} occur as isotropy representations of symmetric
spaces?
\begin{thm}[Symmetric-space isotropy representations]\label{symmetricisotropy}
Let $\h\subset\so(V)$ be the isotropy algebra of a non-flat pseudo-Riemannian symmetric space.
Suppose that $\h$ is proper and acts irreducibly over $\mathbb R$. Its representation occurs as
conformal holonomy in the smooth category if and only if it is orthogonally~equivalent~to
\[
 \so(k,\C)\subset\so(k,k),\qquad k\ge5.
\]
Thus the corresponding conformal signatures are precisely $(k-1,k-1)$, $k\ge5$.
\end{thm}
\begin{proof}
By \cite[theorem on p.~2]{BK99} each proper algebra in Theorem~\ref{confclassification}, with
the exception of $\so(k,\C)_{\mathbb R}$, annihilates a non-zero complex spinor. For the complex
exceptional algebras one can also see this by complexifying the real representation and taking
the tensor product of the two invariant spinors. Suppose such an algebra occurred as symmetric
isotropy. On the symmetric space we would have locally a parallel spinor $\psi\ne0$ and hence
$\Ric^\sharp(v)\cdot\psi=0$ for all $v$. The transvection algebra of an irreducible non-flat
symmetric space is semisimple. On the tangent space its Killing form is non-degenerate and
proportional to the Ricci tensor. Choosing $\Ric^\sharp(v)$ non-null gives a contradiction by
the Clifford relation. Conversely, the standard complex orthogonal representation realised above
is the isotropy representation of $\mathrm{SO}(k+1,\C)/\mathrm{SO}(k,\C)$ endowed with the real
part of the invariant complex bilinear form.
\end{proof}

\begin{rema}\label{rem:symmetricisotropy}
Alt, Di Scala and Leistner \cite{ADL14} asked whether such proper isotropy representations can
occur as conformal holonomy at all. They excluded them in odd dimension in the real-analytic
case \cite[Theorem~5 and Corollary~3]{ADL14} and suggested that a proof of nonexistence in
general might also lead to a Berger criterion for conformal holonomy. The first example occurs
in conformal signature $(4,4)$, for the isotropy representation of
$\mathrm{SO}(6,\C)/\mathrm{SO}(5,\C)$.
\end{rema}

When does containment in an isotropy algebra force local conformal flatness? The conformal
holonomy representation itself may now be reducible.

\begin{thm}[Flatness under symmetric-space reductions]\label{symmetricflat}
Let $\hprescribed\subset\so(V)$ be the isotropy algebra of a pseudo-Riemannian symmetric space
with semisimple transvection algebra. Suppose each irreducible factor of a compact real form of
the complexified symmetric pair has rank at least two. Then $\K(\hprescribed)=0$. In particular,
every smooth conformal structure with $\h\subset\hprescribed$ is locally conformally flat.
\end{thm}
\begin{proof}
Pass to the compact real form. This leaves the complex isotropy module and hence the indices
unchanged. Each simple isotropy ideal acts on just one factor. For such a factor write
$\mathfrak k\oplus W$ for the decomposition of its transvection algebra into the eigenspaces of
the involution, with isotropy algebra $\mathfrak k$ and tangent space $W$. Use the negative
Killing form as inner product.

Suppose a simple ideal of $\mathfrak k$ has index one. By the proof of
Theorem~\ref{confcomplete}, the compact subgroup corresponding to its highest root acts by unit
quaternions on a quaternionic line $U$ and fixes $F=U^\perp$ pointwise. Conjugation by its
central involution splits $\mathfrak k=\mathfrak d\oplus\mathfrak m$ into block diagonal and
off-diagonal parts. Since $[\mathfrak d,\mathfrak m]\subset\mathfrak m$ and
$\mathfrak m F\subset U$, the subspace $U+\mathfrak m U$ is invariant. Thus $\mathfrak m U=F$ by
irreducibility. For unit $u\in U$, the subspace $\mathfrak m u$ is independent of $u$ since the
subgroup normalises $\mathfrak m$, fixes $F$ and acts transitively on the unit sphere of $U$.
Thus $\mathfrak m u=F$. Since $\mathfrak d u=U\cap u^\perp$, we obtain $\mathfrak k u=u^\perp$.
The orbit of $u$ is open and, by compactness, closed in the unit sphere of $W$. Hence the
isotropy group is transitive.

But rank at least two gives orthonormal $x,y\in W$ with $[x,y]=0$. Then $([A,x],y)=(A,[x,y])=0$
for all $A\in\mathfrak k$, contradicting $\mathfrak k x=x^\perp$. Thus no simple ideal has index
one. Theorem~\ref{confcomplete} gives $\K(\hprescribed)=0$, whence
$\h=\Ber_0(\h)\subset\Ber_0(\hprescribed)=0$ by Theorem~\ref{berger}.
\end{proof}

The rank condition applies to the individual factors. For
$\mathrm{SO}(k+1,\C)/\mathrm{SO}(k,\C)$ in Theorem~\ref{symmetricisotropy} the compact form is
locally $S^k\times S^k$.

All three isotropy reductions in \cite[Theorems~2--4]{ADL14} therefore force local conformal
flatness. Alt, Di Scala and Leistner proved this in the first case and obtained Einstein metrics
on dense open subsets in the other two. Indeed the three complexified representations $S^4\C^2$,
$\slie(3,\C)$ and $\Lambda^2_0\C^6$ have indices $10,3,2$, respectively, so
Theorem~\ref{confcomplete} excludes all three.

\subsection{Positive-definite conformal holonomy}\label{def:sec}
We recover Armstrong's classification \cite{Arm07a} (see also \cite{AL12}) by solving
$\h=\Ber_N(\h)$ in Lorentzian tractor signature. Put
\[
 \mathcal S=\{\so(d)\ (d\ge4),\ \su(m)\ (m\ge2),\
 \sprm(l)\ (l\ge1),\ \mathfrak g_2,\ \spin(7)\}
\]
for the non-trivial irreducible Ricci-flat Riemannian Berger representations, with
$\su(2)=\sprm(1)$ counted only once.
For $\Ber_0$, Theorem~\ref{confcomplete} retains the index-one ideals of type $A_1$. Compact
conjugation preserves each simple ideal by orthogonality and positivity of $\pair{a}{\bar a}$
for $a\ne0$. Thus each such ideal has a real four-dimensional support, necessarily the whole
space. Each non-zero projection to either ideal of $\so(4,\C)$ contributes one to the index.
This gives $\sprm(1)$ or both ideals of $\so(4)$. In higher dimensions use the real factors
listed before Theorem~\ref{fullcr}.

Given a null pair $p,q$, $(p,q)=1$, put $E=\langle p,q\rangle^\perp$. We regard
$\mathfrak k\subset\so(E)$ as acting trivially on $\langle p,q\rangle$ and write
$\mathfrak k\ltimes E$ for $\mathfrak k+(p\wedge E)$.

\begin{thm}[Positive-definite conformal holonomy]\label{definiteclassification}
Suppose that $V$ has signature $(n+1,1)$, $n\ge3$, and $\h\subset\so(V)$. Then $\h=\Ber_N(\h)$
if and only if either $\h=\so(V)$ or we can write
\[
 V=V_0\perp V_1\perp\cdots\perp V_r,\qquad
 \h=\h_1\oplus\cdots\oplus\h_r,
\]
where $V_0$ is a trivial summand, possibly zero, and $\h_i$ annihilates $V_i^\perp$. For the
non-trivial summands $(V_i,\h_i)$ we have the following possibilities.
\begin{enumerate}
\item A positive-definite representation in $\mathcal S$ of dimension at least five.
\item The standard representation of $\so(d-1,1)$, $5\le d\le n+1$.
\item A Lorentzian space $\mathbb Rp\oplus E\oplus\mathbb Rq$ with algebra
$\mathfrak k\ltimes E$, where $E$ is a non-empty orthogonal sum of independent representations
in $\mathcal S$ and $\mathfrak k$ is the corresponding direct sum of their algebras.
\end{enumerate}
At most one of the non-trivial summands can be Lorentzian. In (3) we allow $V_i=V$. Up to order
and isometry the non-trivial representations $(V_i,\h_i)$ are uniquely determined. All
possibilities are realised locally by the conformal holonomy of real-analytic Riemannian metrics.
\end{thm}

\begin{proof}
Take the orthogonally indecomposable summands, combining the trivial ones into $V_0$.
Lemma~\ref{splitberger} and Corollary~\ref{radialberger} give independence and the dimension
bound for proper factors. For irreducible factors Theorem~\ref{confcomplete} and the list in
Theorem~\ref{fullcr} give exactly (1), (2) and the full algebra on $V$.

A non-trivial reducible factor is Lorentzian and preserves an isotropic line, the radical of a
proper invariant subspace. This line is fixed pointwise by Lemma~\ref{invlinezero} (its proof
applies also to generic non-null vectors). It is the entire fixed space by indecomposability.
Lemma~\ref{lem:fixedtranslations} in Appendix~\ref{sec:lorline} applies in Witt index one. It
gives the full translation space $E$ and $\mathfrak k=\Ber_0(\mathfrak k)$ with
$E^{\mathfrak k}=0$. Thus $E$ is a sum of independent members of $\mathcal S$ by
Lemma~\ref{splitberger}. Here four-dimensional factors are possible since we only require
$\mathfrak k=\Ber_0(\mathfrak k)$.

Conversely, for each of the factors in (1) and (2) we have $\h_i=\Ber_{\rm rad}(\h_i)$ by
Theorem~\ref{confcomplete}. In (3) the same holds by Lemma~\ref{lem:fixedtranslations}. Thus for
a proper orthogonal sum the Berger criterion follows from Corollary~\ref{radialberger}. For the
full orthogonal algebra and for $V_i=V$ in (3) it follows directly from
Theorem~\ref{confcomplete} and Lemma~\ref{lem:fixedtranslations}, respectively. Uniqueness
follows from Lemma~\ref{lem:uniqueorth} and local real-analytic realisation from
Theorem~\ref{uniform}.
\end{proof}

In dimension three Theorem~\ref{definiteclassification} gives $0$ and $\so(4,1)$. In dimension
four one obtains
\[
 0,\quad\so(5,1),\quad\so(5),\quad\so(4,1),\quad
 \so(4)\ltimes\mathbb R^4,\quad\sprm(1)\ltimes\mathbb R^4 .
\]

\begin{cor}\label{def:rankzero}
In definite signature proper conformal holonomy has generic rank zero. For any continuous
bivector field $\omega$ defined on an open set the Weyl and Cotton tensors then satisfy
\[
  W(\omega)=0\quad\Rightarrow\quad C(\omega)=0 .
\]
\end{cor}
\begin{proof}
By Lemma~\ref{genericnullity}, $\h_\ell^1$ is totally isotropic at every regular line $\ell$ and
hence zero since $\ell^\perp/\ell$ is definite. If $W(\omega)=0$, then $\Omega(\omega)$ is a
continuous section of $\mathcal H^1$, hence zero by Proposition~\ref{movingsaturation}(2). Its
Cotton component gives $C(\omega)=0$.
\end{proof}

For the relation with Einstein metrics and their cones see \cite{Arm07a,AL12}, and for the
affine case \cite[Section~4]{Lei06} and \cite{Arm07a}.

\section{Lorentzian conformal holonomy}\label{sec:lorcomplete}
\subsection{The classification theorem}\label{sec:lorlist}

For Lorentzian conformal structures the Berger criterion is sufficient in every dimension, even
for reducible representations.

\begin{mainthm}[Lorentzian conformal holonomy]\label{lorcomplete}
Let $V=\mathbb R^{n,2}$, $n\ge3$, and let $\h\subset\so(V)$ be a Lie subalgebra. The following
conditions are equivalent.
\begin{enumerate}
\item $\h=\Ber_N(\h)$.
\item $\h$ occurs as the conformal holonomy algebra of a smooth Lorentzian conformal structure
of dimension $n$.
\item $\h$ occurs as the infinitesimal conformal holonomy algebra at a point of a smooth
Lorentzian conformal manifold of dimension $n$.
\item $\h$ occurs locally as the conformal holonomy algebra of a real-analytic Lorentzian
conformal structure of dimension $n$.
\end{enumerate}
For each fixed $n$ only finitely many isomorphism classes of real Lie algebras occur.

For $n=3,4,5$ there are respectively $3,11,26$ orthogonal conjugacy classes, distinguished in
each dimension by the abstract Lie algebra. For every $n\ge6$ there is a three-parameter family
of pairwise non-conjugate, orthogonally indecomposable representations of
$\mathfrak{heis}_{2n-5}$, realised by geodesically complete real-analytic Ricci-flat plane waves
on $\mathbb R^n$ with the same Levi-Civita holonomy and pointwise isometric curvature tensors.
\end{mainthm}
\begin{proof}[Proof of the equivalence]
The implications (2)$\Rightarrow$(1) and (3)$\Rightarrow$(1) follow from Theorem~\ref{berger}
and Proposition~\ref{infberger}, respectively. Since the tractor metric has Witt index two, (1)
implies (4) by Theorem~\ref{uniform}. The realisation in (4) also satisfies (2) and (3), since
for an analytic connection the infinitesimal holonomy algebra coincides with the holonomy algebra.
\end{proof}

If $\h$ fixes a null vector, we can restrict the analytic realisation to the Ricci-flat scale of
the corresponding parallel tractor without changing holonomy. A pointwise fixed totally
isotropic plane gives a Ricci-flat Brinkmann metric in this way (Remark~\ref{rem:brinkmann}).

We now describe the list up to orthogonal conjugacy. The irreducible possibilities are
$\so(n,2)$ and, for $n=2m$, $\su(m,1)$ on the underlying real space of $\C^{m,1}$. By
Lemma~\ref{splitberger} and Corollary~\ref{radialberger} the decomposable representations are
orthogonal sums of independent factors, with a possibly zero trivial summand. Each non-trivial
factor has dimension at least five. A definite factor belongs to $\mathcal S$, and a factor of
index one is the full orthogonal algebra or one of the extensions in
Theorem~\ref{definiteclassification}(3). In index two the same orthogonally indecomposable
factors occur on their own and in proper sums, as we show in Proposition~\ref{lor:radialequality}.

It remains to describe the reducible orthogonally indecomposable representations of index two.
Their fixed space $V^\h$ is totally isotropic. Its dimension distinguishes the three cases below.

Write $\g_z$ for the annihilator of $z$ in $\so(V)$. For a null vector $p$ put
$W_p=p^\perp/\mathbb Rp$. For a totally isotropic plane $U$ put $E=U^\perp/U$. In a Witt
splitting the stabiliser of $U$ and its ideal $\jj_U$ are
\[
 \pp_U=(\gl(U)\oplus\so(E))\ltimes\pp_{U,+},\qquad
 \jj_U=\slie(U)\ltimes\pp_{U,+}.
\]
The nilradical $\pp_{U,+}=(U\wedge E)\oplus\Lambda^2U$ is isomorphic to
$\mathfrak{heis}_{2n-3}$, with $\Lambda^2U$ corresponding to the centre.

The action on $\Lambda^2U$ and the induced action on $E$ give the quotient map
\begin{equation}\label{lor:pi}
 \pi:\pp_U\longrightarrow\mathbb R\oplus\so(E),\qquad
 A\longmapsto(\tr(A|_U),A_E),\qquad \ker\pi=\jj_U .
\end{equation}
Here $A_E[v]=[Av]$ for $v\in U^\perp$. If $\h$ fixes $U$ pointwise, its image in $\so(E)$ and
the projection of $\h\cap\pp_{U,+}$ to $U\otimes E$ will be denoted by $\mathfrak k$ and
$\nn_1$, respectively. Under the identification $p\otimes e\mapsto p\wedge e$ the bracket is
given by
\[
 [p\wedge e,q\wedge f]=-(e,f)p\wedge q\qquad(p,q\in U,\ e,f\in E).
\]
We use the list $\mathcal S$ of Section~\ref{def:sec} and put
$\mathcal S_{\rm w}=\mathcal S\cup\{\so(3)\}$. Write $\mathcal R_{\rm Riem}$ for the non-trivial
irreducible Riemannian holonomy representations, including those of symmetric spaces.

\begin{thm}[Classification by the fixed space]\label{lor:types}
The reducible orthogonally indecomposable representations in Theorem~\ref{lorcomplete} are
precisely the following, up to orthogonal conjugacy.
\[
\renewcommand{\arraystretch}{1.2}
\begin{array}{c|ccl}
 & V^\h & r(\h) & \h\\ \hline
 (1)&0 & 1 & \pi^{-1}(\mathfrak q)\\
 (2)&\mathbb Rp & 0 & \mathfrak l\ltimes W_p\\
 (3)&U & 0 & \mathfrak k\ltimes\big(\nn_1\oplus[\nn_1,\nn_1]\big)
\end{array}
\]

\noindent (1) The quotient $\mathfrak q\subseteq\mathbb R\oplus\so(E)$ is one of
\[
  0\oplus\mathfrak k,\qquad \mathbb R\oplus\mathfrak k .
\]
In the first case $\mathfrak k$ is a direct sum of factors in $\mathcal S_{\rm w}$ acting on
mutually orthogonal summands. In the second the factors belong to $\mathcal R_{\rm Riem}$ and at
least one is the isotropy representation of a non-flat irreducible Riemannian symmetric space.
In either case $E$ may also have a trivial summand. Conjugacy is determined by the orthogonal
representation of the quotient on $E$ together with its scalar projection.

\smallskip
\noindent (2) The algebra $\mathfrak l\subseteq\so(W_p)$ acts by independent factors in
$\mathcal S$ and one Lorentzian factor of dimension $d\ge4$, with no trivial summand. The
Lorentzian factor is
\[
  \so(d-1,1)\qquad\text{or}\qquad
  (\mathbb R\oplus\mathfrak k)\ltimes F ,
\]
where $F$ is Euclidean of dimension $d-2$ and $\mathbb R\oplus\mathfrak k$ is as in (1) with $F$
in place of $E$. Conjugacy is determined by the orthogonal representation of $\mathfrak l$.

\smallskip
\noindent (3) Write $E=E_0\oplus\bigoplus_{i\ne0} E_i$ with $E_0=E^{\mathfrak k}$. The induced
algebra $\mathfrak k\subseteq\so(E)$ acts by independent irreducible factors $\mathfrak k_i$ on
the $E_i$, $i\ne0$. We have $\nn_1=\bigoplus_i\nn_{1,i}$ with $\nn_{1,i}\subseteq U\otimes E_i$.
For a common basis $p_0,p_1$ of $U$, the possibilities on each $E_i$, $i\ne0$, are
\[
\begin{array}{ll}
 \nn_{1,i}=U\otimes E_i,& \mathfrak k_i\in\mathcal S_{\rm w},\\[2pt]
 \nn_{1,i}=\{p_0\otimes e+p_1\otimes\varphi_i e:e\in E_i\},&
 \mathfrak k_i\in\mathcal S,\quad \varphi_i\in\operatorname{End}_{\mathfrak k_i}(E_i).
\end{array}
\]
On $E_0$ let $B:U\otimes E_0\to(U\otimes E_0)/\nn_{1,0}$ be the quotient map and put
$B_j e=B(p_j\otimes e)$. The pencil $aB_0+bB_1$ must be surjective for every
$(a,b)\in\C^2\setminus\{0\}$ after complexification. If its kernel has dimension one, we require
$\nn_{1,i}=U\otimes E_i$ for at least one $i\ne0$.

If $[\nn_1,\nn_1]=0$, only summands $\ell_i\otimes E_i$ occur, with at least three distinct
lines $\ell_i\subset U$. For non-zero bracket there is no further condition. The pairs
$(\mathfrak k,\nn_1)$ are taken up to the action of $\mathrm{GL}(U)\times\mathrm O(E)$,
including permutations of equivalent factors.
\end{thm}

In (3) the second possibility for $\nn_{1,i}$ is the graph of $\varphi_i$ in $E_i\oplus E_i$.
The condition on the pencil says that its Kronecker decomposition consists entirely of right
singular blocks (Lemma~\ref{lem:planepencil}). A block of index $d$ has $d+1$ columns and maps
$(z_0,\ldots,z_d)$ to $(az_0+bz_1,\ldots,az_{d-1}+bz_d)$, with zero target for $d=0$. Each block
contributes one dimension to the kernel. Its index records the degree of the kernel vector
$(1,t,\ldots,t^d)$ for $(a,b)=(-t,1)$. Orthogonal conjugacy retains the metric on $E_0$, so the
indices alone need not distinguish the representations.

\begin{proof}[Proof of Theorem~\ref{lor:types}]
In the absence of a fixed vector the radical of a non-zero proper invariant subspace is an
invariant totally isotropic plane $U$, since every invariant line is fixed pointwise by
Lemma~\ref{invlinezero}. The action on $U$ is irreducible and spanned by singular maps, since
each generator annihilates a generic null vector $X$ and hence maps $U$ into $U\cap X^\perp$.
Thus the action contains $\slie(U)$. Indecomposability then forces all of $U\otimes E$ in the
nilradical, and brackets give $\Lambda^2U$ (Lemma~\ref{lem:planeimage}). This accounts for
$\ker\pi$. In the quotient, the mixed curvature terms determine the rotations and their
contractions determine the dilations. For definite $E$ a non-zero contraction already gives the
scalar factor independently of the rotations. This gives (1) by Lemma~\ref{low:projection} and
Theorem~\ref{lorcoupledlist}.

If $V^\h=\mathbb Rp$, the curvature on $\langle p,X\rangle^\perp\cong W_p$ for generic null $X$
gives $\mathfrak l=\Ber_0(\mathfrak l)$. As in Theorem~\ref{definiteclassification},
indecomposability forces the full translation space (Lemma~\ref{lem:fixedtranslations}). The
Lorentzian factor of $\mathfrak l$ can itself preserve an isotropic line. Since
$W_p^{\mathfrak l}=0$, its action on that line must then be non-trivial, which accounts for the
scalar factor in (2) (Appendix~\ref{sec:lorline}).

If $V^\h=U$ is a plane, put $\ell=U\cap X^\perp$. The translations in the stabiliser, modulo the
centre, lie in $\ell\otimes E$. On $E_0$ their directions are precisely the kernel of
$aB_0+bB_1$ for $\ell=\mathbb R(ap_0+bp_1)$. They must span $E_0$ as $\ell$ varies. On each
$E_i$ with $i\ne0$ the translation space in $\h$ contains one or two copies of $E_i$. With a
single copy the stabiliser has no translations on $E_i$ for generic $\ell$, so the rotations
must be generated by Ricci-flat curvature on $E_i$ alone. With two copies the mixed curvature
terms also contribute. Appendix~\ref{sec:lorplane} proves these assertions, the converse and the
conjugacy statement in (3).
\end{proof}

\looseness=-1 In Theorem~\ref{lor:types}(3) the rotation algebra $\mathfrak k$ is necessarily semisimple. For
metric holonomy of signature $(n,2)$, $n\ge4$, Galaev \cite[Theorem~1]{Gal13} realised
$\mathfrak k\ltimes\pp_{U,+}$ for every Lie subalgebra $\mathfrak k\subseteq\so(E)$.

\subsection{Structure of the classification}\label{sec:lorstructure}
To pass from an indecomposable representation to a proper orthogonal summand we must replace the
generic null vector by a generic non-null vector. In Witt index at most two this leaves the
curvature span unchanged.

\begin{prop}[Null and non-null vectors]\label{lor:radialequality}
If $V$ is indefinite of dimension at least five and Witt index at most two, then for every Lie
subalgebra $\h\subset\so(V)$
\[
                     \Ber_N(\h)=\Ber_{\rm rad}(\h).
\]
\end{prop}
\begin{proof}
Both operations are monotone and idempotent by the argument of
Proposition~\ref{generationoperations}. Each therefore gives the largest subalgebra it fixes, so
it suffices to compare their fixed points.

Suppose $\h$ is fixed by either operation. The spans agree for proper orthogonal sums and for
algebras with a non-zero fixed vector by Corollary~\ref{radialberger}, and for irreducible
representations by Theorem~\ref{confcomplete}. In the remaining case $\h$ is reducible,
orthogonally indecomposable and has no non-zero fixed vector. Lemma~\ref{lem:planeimage} gives
$\h=\pi^{-1}(\mathfrak q)$ for a totally isotropic plane $U$. For such an inverse image the two
spans agree by Lemma~\ref{low:projection}.
\end{proof}

\begin{introremark}
Thus the same indefinite factors occur alone and in orthogonal sums.
\end{introremark}

\begin{cor}\label{lorentzianzeroreduction}
For a reducible orthogonally indecomposable $\h=\Ber_N(\h)\subset\so(n,2)$ we have $\jj(\h)=0$
if and only if $V^\h\ne0$.
\end{cor}
\begin{proof}
If $V^\h\ne0$, then $\jj(\h)=0$ by Lemma~\ref{invlinezero}. Otherwise, by
Lemma~\ref{lem:planeimage} we have $\jj_U\subseteq\h\subseteq\pp_U$ for a totally isotropic
plane $U$. Thus $\jj(\h)=\jj_U\ne0$ by Lemma~\ref{nullplanespan}.
\end{proof}

\begin{proof}[Proof of finiteness in Theorem~\ref{lorcomplete}]
In bounded dimension there are finitely many compact semisimple Lie algebras and, by highest
weight theory, finitely many real and complex modules of bounded dimension for each. In an
irreducible orthogonal image a non-zero centre acts by $i\mathbb R$ for an orthogonal complex
structure. Equivalent orthogonal or unitary modules are isometrically equivalent by polar
decomposition. Thus only finitely many Riemannian factors occur up to orthogonal conjugacy. In
Theorem~\ref{lor:types}(1) the dilation factor, when present, is independent of the rotations.
This proves finiteness also in (2), since the Lorentzian factor is either the full orthogonal
algebra or $(\mathbb R\oplus\mathfrak k)\ltimes F$ with $\mathbb R\oplus\mathfrak k$ as in (1).

If $V^\h$ is a plane $U$, the embeddings in Theorem~\ref{lor:types}(3) vary continuously. They
involve a pencil of matrices on the fixed space of the rotations and a choice of graphs on some
irreducible factors. To count abstract Lie algebras we only need the rotation module and its
bracket.

Here $\mathfrak k$ is compact semisimple. If the bracket on $\mathfrak n_1$ vanishes, only the
real $\mathfrak k$-module $\mathfrak n_1$ remains to be specified. Otherwise choose a generator
$z$ of the central line $[\mathfrak n_1,\mathfrak n_1]$ and write $[x,y]=(Ax,y)z$ for an
invariant inner product on $\mathfrak n_1$. The skew-adjoint operator $A$ commutes with
$\mathfrak k$. On $(\ker A)^\perp$ the equivariant change of variables $(-A^2)^{-1/4}$ replaces
$A$ by the orthogonal complex structure $J=A(-A^2)^{-1/2}$. The real module $\ker A$ and the
complex module $((\ker A)^\perp,J)$ therefore determine the Lie algebra and range over finite
lists.
\end{proof}

\begin{rema}[Geometric origin of the continuous families]\label{rem:brinkmann}
In each dimension only finitely many orthogonal conjugacy classes occur without a pointwise
fixed totally isotropic plane. Indeed, continuous parameters arise only in
Theorem~\ref{lor:types}(3), possibly on a proper factor. In even dimensions a non-zero fixed
tractor forces $\mathcal O\equiv0$ by Lemma~\ref{invlinezero} and
Proposition~\ref{movingsaturation}(2). Thus for $\mathcal O\not\equiv0$ the list is finite in
each dimension.

On the universal cover let $I,J$ be parallel tractors spanning such a plane. On the dense open
set where the scale of $I$ is non-zero, let $g$ be the corresponding Ricci-flat metric. In this
splitting $I=Y$ and, by orthogonality, $J=fY+Z(K)$. Since $J$ is parallel and null,
\[
 K=\operatorname{grad}_g f,\qquad DK=0,\qquad g(K,K)=0.
\]
Independence of $I,J$ makes $K$ nowhere zero. Thus $g$ is a Ricci-flat Brinkmann metric. In the
real-analytic case restriction to such a scale preserves the holonomy algebra.
\end{rema}

\subsection{Dimensions three to five}\label{low:sec}
Take $0\ne p\in U$ and $(e_\pm,e_\pm)=\pm1$, with $U\subset e_+^\perp$.

\begin{proof}[Proof of the counts in Theorem~\ref{lorcomplete}]
In dimension three the list is $\so(3,2),\jj_U,0$. In dimension four we use
Table~\ref{low:table}, writing the algebras as stabilisers to check conjugacy.

\looseness=-1 In dimension three every proper orthogonal summand is trivial by
Corollary~\ref{radialberger}. Since $\dim E=1$, the only quotient in Theorem~\ref{lor:types}(1)
is zero. In the indecomposable case $\dim V^\h=1$ requires $n\ge4$ and $\dim V^\h=2$ requires
$\dim E\ge2$.

\looseness=-1 In dimension four the irreducible entries are $\so(4,2)$ and $\su(2,1)$. For the
reducible indecomposable entries with no fixed vector, $\dim E=2$ leaves only the trivial action
in the first case of Theorem~\ref{lor:types}(1), while $\so(2)$ is the isotropy algebra of the
round two-sphere. This gives the quotients $\mathbb R\oplus\so(2)$ and zero, hence $\pp_U$ and
$\jj_U$.

A proper non-trivial decomposition consists of a line and a five-dimensional factor of signature
$(4,1)$ or $(3,2)$. Proposition~\ref{lorradial} gives the two full orthogonal factors and, in
signature $(3,2)$, the algebra $\jj_U$ on the five-dimensional summand extended by zero. The
latter is $\jj_U\cap\g_{e_+}$ in $\so(4,2)$.

If the fixed space is $\mathbb Rp$, the induced algebra on $W_p$ is $\so(3,1)$ or the stabiliser
$\mathfrak{sim}(2)$ of an isotropic line. Their full affine extensions are $\g_p$ and
$\g_p\cap\pp_U$. If the fixed space is a totally isotropic plane, a non-trivial rotation factor
would require $\dim E\ge3$. The pencil has two-dimensional generic kernel by
Theorem~\ref{lor:types}(3), so $\h=\pp_{U,+}$.

The fixed spaces in Table~\ref{low:table} follow from the Witt splittings. Together with the
dimensions and irreducibility they distinguish all entries. Witt's theorem gives conjugacy for
each choice of plane, flag or pair $(e_+,U)$, and a unitary basis gives conjugacy for
$\su(2,1)$. The standard inclusion $\so(3,2)\subset\so(4,2)$ identifies the list for $n=3$ with
the entries fixing a spacelike vector. In each list $\dim\h$ and the isomorphism type of the
Levi factor distinguish the entries.

In dimension five there are eleven orthogonally indecomposable representations and fourteen
non-trivial decomposable ones. Including the trivial representation gives twenty-six classes.
Appendix~\ref{app:dimfive} verifies this count and shows that the abstract Lie algebra again
distinguishes them.
\end{proof}

\begin{rema}\label{rem:leitnerwaves}
Leitner \cite[Table~3]{Leit04}, \cite[Table~2]{Leit07} described several of the conformal
holonomy reductions in dimension four. Of the two reducible indecomposable algebras in
Table~\ref{low:table} with no non-zero fixed vector, only $\pp_U$ acts non-trivially on
$\Lambda^2 U$. This gives the case left open as ``undecomposable with dilation'' in
\cite[Table~3]{Leit04}. The metric $w_0$ in Table~\ref{low:metrics} gives an example.
\end{rema}

\subsection{The Weyl and Bach tensors}\label{sec:weylbach}

Fix an orientation of the Lorentzian four-space $T$. On $\so(T)=\Lambda^2T$ the Hodge operator
satisfies $*^2=-\mathrm{id}$ and $\pair{*A}B=\pair A{*B}$. It is equivariant for the adjoint
representation and thus defines a complex structure on the Lie algebra. With this complex
structure $\so(T)\cong\slie(2,\C)$ and the invariant complex bilinear form is
\[
                 \kappa(a,b)=\pair ab-i\pair{*a}b .
\]
Recall that the Weyl operators are precisely the $\kappa$-symmetric complex-linear endomorphisms
of complex trace zero. Indeed, a Weyl operator commutes with $*$ by the double dual identity.
Its real trace and the real trace of $*R$ vanish by Ricci contraction and Bianchi, respectively.
Conversely these complex symmetric trace-free endomorphisms have real dimension ten.

For an isotropic line $L\subset T$ put $\bb_L=\operatorname{stab}_{\so(T)}L$ and
$\nn_L=L\wedge L^\perp$. Write $\pi_L$ for the projection of $\bb_L$ to its actions on $L$ and
$L^\perp/L$, with kernel $\nn_L$.

\begin{lem}\label{low:weyl}
For an isotropic line $L\subset T$, $\nn_L$ and $\bb_L$ are a complex line and a Borel
subalgebra of $\so(T)$, respectively. If $0\ne R\in\K(\bb_L)$, then either
\[
 \im R=\nn_L,\quad R^2=0,\qquad\text{or}\qquad
 \im R=\bb_L,\quad R^2\ne0,\quad R^3=0.
\]
A Lie subalgebra of $\so(T)$ spanned by the images of its Ricci-flat algebraic curvature
operators is one of $0,\nn_L,\bb_L,\so(T)$ for a suitable $L$.
\end{lem}
\begin{proof}
For any two-plane $\Pi$ with $L\subset\Pi\subset L^\perp$ we also have
$L\subset\Pi^\perp\subset L^\perp$. Thus the real two-plane $\nn_L$ is $*$-invariant. Writing
$\nn_L=\C e$ we have $\kappa(e,e)=0$, since $\nn_L$ is totally isotropic for the real pairing.
As $\kappa$ is a multiple of the Killing form, $\operatorname{ad}e$ is nilpotent. Now $\bb_L$
normalises $\nn_L$. In $\slie(2,\C)$ the normaliser of a nilpotent line is a Borel subalgebra
and thus has the same real dimension four as $\bb_L$. Take $h\in\bb_L\setminus\C e$. Since
$\kappa(e,h)=0\ne\kappa(h,h)$, the trace condition on $R\in S^2_\C\bb_L$ excludes a term in
$h\otimes h$. Lowering an index with $\kappa$ we thus obtain
\[
 R=a(e\otimes h^\flat+h\otimes e^\flat)+b\,e\otimes e^\flat,\qquad
 R^2=a^2\kappa(h,h)e\otimes e^\flat .
\]
For $a=0$ the image is $\C e$ and for $a\ne0$ it is all of $\bb_L$, with $R^3=0$. Now a real
span of images of complex-linear operators is a complex subspace. In complex dimension two a
subalgebra of $\slie(2,\C)$ is conjugate to $\bb_L$. In dimension one a symmetric operator with
image $\C z$ is a multiple of $z\otimes z^\flat$, so trace-freeness requires $\kappa(z,z)=0$ and
$\C z$ is conjugate to $\nn_L$.
\end{proof}

On a connected Lorentzian conformal four-manifold the vanishing of powers of the Weyl operator
$W$ on $\Lambda^2TM$ is independent of scale. The Weyl operator is nilpotent precisely in Petrov
types O, N and III, with nilpotency indices $1$, $2$ and $3$, respectively
\cite[Table~4.1]{SKMHH03}. For the restriction on the Petrov type when $\h$ preserves a totally
isotropic plane see \cite[Theorems~1 and~2 and Remark~1]{LN12b}.

\begin{cor}[Petrov types]\label{low:petrov}
Suppose that a totally isotropic plane $U$ is invariant under $\h$. Then the Weyl operator
satisfies $W^3=0$ and
\[
                  W^2\equiv0\quad\Leftrightarrow\quad
                  \h\subset\jj_U.
\]
The possible Petrov types are O, N and III. There is a non-empty open set of type III precisely
when $\h\not\subset\jj_U$. In the unitary case $\h\subset\su(2,1)$ we have $W^2=0$. If
$W^3\not\equiv0$ (type I, II or D somewhere), the only possibilities are $\so(4,2)$ and $\g_z$
with $z\ne0$.
\end{cor}
\begin{proof}
Work on the universal cover, which leaves the holonomy algebra unchanged. Extend $U$ to a
parallel tractor plane $\mathcal U$. By Proposition~\ref{prop:comparison} the locus
$(X,\mathcal U)\ne0$ corresponds locally to the complement of $Q\cap\mathbb P(U^\perp)$ and is
dense. On this locus the curvature annihilates $X$ and preserves $\mathcal U$, so $W$ takes
values in $\bb_L$, where $L$ is the image of $\mathcal U\cap X^\perp$ in $X^\perp/\mathbb RX$.
Since $\Omega$ annihilates $X$, its image on $\mathcal U$ lies in $\mathcal U\cap X^\perp$. Its
trace on $\mathcal U$ is therefore the action on $L$, and $L^\perp/L$ identifies with
$\mathcal U^\perp/\mathcal U$. Thus $\pi\Omega=\pi_L W$. By Lemma~\ref{low:weyl} we have $W^3=0$
there, and $W^2=0$ if and only if $\pi\Omega=0$. By continuity $W^3=0$ everywhere and
$W^2\equiv0$ if and only if $\pi\Omega\equiv0$. The two components of $\pi\Omega$ are the
curvatures of the induced connections on $\Lambda^2\mathcal U$ and
$\mathcal U^\perp/\mathcal U$. By the Ambrose--Singer theorem they vanish identically if and
only if $\pi(\h)=0$, i.e.\ $\h\subseteq\jj_U$ by \eqref{lor:pi}.

For a parallel orthogonal complex structure $J$ the curvature kills $X$ and $JX$. Its complex
trace on $\langle X,JX\rangle^\perp/\langle X,JX\rangle$ is zero, so it acts trivially on this
complex line. Thus $W$ takes values in $\nn_L$, where $L$ is the line represented by $JX$. The
last assertion now follows from Table~\ref{low:table}.
\end{proof}

Merkulov \cite{Mer84} showed that the Bach tensor vanishes identically if and only if the local
twistor connection satisfies the Yang--Mills equations.

\begin{cor}[Holonomy and the image of the Bach tensor]\label{low:bach}
Suppose $\h$ is proper and the Bach tensor $B$ is not identically zero. Then
$\mathcal L_B=\im B^\sharp$ is a null line distribution on $\{B\ne0\}$ and the following table
determines $\h$ up to conjugacy.
\[
\begin{array}{l|l|l}
 \mathcal L_B^\perp\ \text{on }\{B\ne0\} &\text{Weyl tensor on }M&\h\\ \hline
 \text{nowhere integrable}& W^2\equiv0&\su(2,1)\\
 \text{integrable}& W^2\equiv0&\jj_U\\
 \text{integrable}& W^2\not\equiv0&\pp_U
\end{array}
\]
In particular, on any connected Lorentzian four-manifold $B\not\equiv0$ and $W^3\not\equiv0$
imply full conformal holonomy.
\end{cor}
\begin{proof}
By Proposition~\ref{movingsaturation}(2) and Lemma~\ref{invlinezero} there is no non-zero fixed
vector. This leaves precisely the three proper algebras in the table. Each has generic rank one.
By Proposition~\ref{singularincidence} a point with $B\ne0$ is regular, so the insertion theorem
of \cite[Theorem~1.1]{LL17} gives $\mathcal L_B=\D_{\mathcal H}$ there.

In the two cases with invariant plane $\mathcal U$ we have $(X,\mathcal U)\ne0$ on $\{B\ne0\}$.
Indeed, otherwise $X\in\mathcal U$ by definiteness of $\mathcal U^\perp/\mathcal U$,
contradicting regularity. Write $\mathcal U\cap X^\perp=\langle Z(k)+aX\rangle$ locally.
Lemma~\ref{nullplanespan} identifies $\mathcal L_B$ with $\mathbb R k$. For $u\in k^\perp$ the
tractor derivative of $Z(k)+aX$ in direction $u$ still belongs to $\mathcal U\cap X^\perp$.
Projection onto $Z(TM)$ gives $D_u k+a u\in\mathbb R k$ and thus $d k^\flat|_{k^\perp}=0$.

In the unitary case write $JX=Z(k)+aX$ for a local parallel $J$. Since $X\wedge JX$ spans the
nilradical intersection, $\mathcal L_B=\mathbb R k$ (cf.\ \cite[Section~4.2]{KL03}).
Differentiating gives
\[
           d k^\flat(u,v)=2\big(JZ(u),Z(v)\big),\qquad u,v\perp k .
\]
This induces a non-degenerate form on $k^\perp/\mathbb R k$, since $J$ induces an orthogonal
complex structure on $\langle X,JX\rangle^\perp/\langle X,JX\rangle$. Now apply
Corollary~\ref{low:petrov}.
\end{proof}

\begin{rema}\label{rem:petrov}
Suppose the Weyl tensor is of Petrov type I, II or D at some point. If the conformal holonomy is
proper, Corollary~\ref{low:petrov} gives $\h=\g_z$ for some $z\ne0$. Since
$V^{\g_z}=\mathbb R z$, there is then, up to a constant multiple, a unique non-zero almost
Einstein scale on the universal cover. To exclude this case it suffices that the Bach tensor be
non-zero at some, possibly different, point (Corollary~\ref{low:bach}).
\end{rema}

\subsection{Explicit realisations in low dimensions}\label{sec:lowrealisations}
Table~\ref{low:metrics} gives explicit metrics for every case in dimensions three and four. We
write
\begin{align*}
 g_{m,Q,\Lambda}&=-f\,dt^2+f^{-1}dr^2+r^2g_{S^2},&
 f&=1-\frac{2m}{r}+\frac{Q^2}{r^2}-\frac{\Lambda r^2}{3},\\
 g_H&=2\,du\,dv+dx^2+dy^2+H\,du^2,&
 w_H&=g_H+2x^2du\,dy+2yv\,du^2,
\end{align*}
where $g_{S^2}$ is the unit round metric, $m\ne0$, $r>0$, $f>0$ and $H=H(x,y)$.

\begin{table}[!ht]
\centering\small
\setlength{\abovecaptionskip}{0pt}
\setlength{\belowcaptionskip}{0pt}
\setlength{\belowbottomsep}{5pt}
\setlength{\tabcolsep}{3pt}
\renewcommand{\arraystretch}{1.03}
\edef\metricrowheight{\the\dimexpr\arraystretch\baselineskip\relax}
\newcommand{\metriccentre}[2]{%
  \raisebox{\dimexpr-\metricrowheight*(#1-1)/2\relax}[0pt][0pt]{#2}}
\newcommand{\metricbrace}[1]{%
  \makebox[0pt][r]{\metriccentre{#1}{$\left\{\vcenter{\hbox{%
    \rule{0pt}{\dimexpr\metricrowheight*#1-2pt\relax}}}\right.$}\,}}
\begin{tabular*}{\linewidth}{@{\extracolsep{\fill}}cl@{\hspace{15pt}}llc@{}}
\toprule
Dimension & Geometry & \multicolumn{2}{@{}l}{Realisation} & Holonomy\\
\midrule
$3$ & Product & \multicolumn{2}{@{}l}{$-dt^2+dx^2+e^{2x^2}dy^2$} & $\so(3,2)$\\
    & pp-wave & \multicolumn{2}{@{}l}{$2\,du\,dv+dx^2+x^3du^2$} & $\jj_U$\\
    & Minkowski space & \multicolumn{2}{@{}l}{$2\,du\,dv+dx^2$} & $0$\\
\midrule
$4$ & \metriccentre{4}{Spherically symmetric}
    & \metricbrace{4}$g_{m,Q,0}$, $Q\ne0$ & Reissner--Nordstr\"om & $\so(4,2)$\\
    & & $g_{m,0,\Lambda}$, $\Lambda>0$ & Schwarzschild--de Sitter & $\g_{e_-}$\\
    & & $g_{m,0,\Lambda}$, $\Lambda<0$ & Schwarzschild--anti-de Sitter & $\g_{e_+}$\\
    & & $g_{m,0,0}$ & Schwarzschild & $\g_p$\\
\addlinespace[3pt]
    & \metriccentre{2}{Walker metrics} & \metricbrace{2}$w_0$ & & $\pp_U$\\
    & & $w_{2x^4/3}$ & & $\g_p\cap\pp_U$\\
\addlinespace[3pt]
    & \metriccentre{3}{pp-waves} & \metricbrace{3}$g_{x^4}$ & & $\jj_U$\\
    & & $g_{x^3}$ & & $\jj_U\cap\g_{e_+}$\\
    & & $g_{x^2-y^2}$ & & $\pp_{U,+}$\\
\addlinespace[3pt]
    & Minkowski space & $g_0$ & & $0$\\
    & Fefferman space & \multicolumn{2}{@{}l}{$g_{\rm F}(N_t)$, $0<|t|\ll1$} & $\su(2,1)$\\
\bottomrule
\end{tabular*}
\caption{Explicit geometric realisations of Lorentzian conformal holonomy in dimensions three
  and four.}\label{low:metrics}
\end{table}

We give the curvature calculations in Appendix~\ref{app:metrics}. In dimension three the Cotton
tensor takes values in the holonomy distribution after raising its first index, since the Weyl
tensor vanishes. For the product we obtain a timelike vector wherever $x\ne0$, forcing full
holonomy by Lemma~\ref{genericnullity}. For the pp-wave the Cotton tensor is non-zero and
$\langle Y,Z(\partial_v)\rangle$ is parallel, leaving only $\jj_U$.

All the spherically symmetric metrics have $W^3\not\equiv0$. For $Q=0$ they are Einstein, with
parallel tractor $Y-\tfrac{\Lambda}{6}X$ of squared length $-\Lambda/3$.
Corollary~\ref{low:petrov} gives its full stabiliser. For $Q\ne0$ the Bach tensor is non-zero,
so Corollary~\ref{low:bach} gives full conformal holonomy.

For $g_H$ and $w_H$ the tractor plane $\mathcal U=\langle Y,Z(\partial_v)\rangle$ is parallel.
The action on $\Lambda^2\mathcal U$ is trivial for $g_H$ and non-trivial for $w_H$, and for
$g_H$ the action on $\mathcal U^\perp/\mathcal U$ is also trivial. Thus $W^2\equiv0$ for $g_H$
and $W^2\not\equiv0$ for $w_H$ by Corollary~\ref{low:petrov}. Both $g_{x^4}$ and $w_0$ have
non-zero Bach tensor, giving $\jj_U$ and $\pp_U$, respectively, by Corollary~\ref{low:bach}.

The remaining three non-flat examples with parallel plane are distinguished by their fixed
tractors. For $w_{2x^4/3}$ the tractor $Y$ is parallel and the action on $\Lambda^2\mathcal U$
leaves only $\g_p\cap\pp_U$. For $g_{x^3}$ the tractor $xY+Z(\partial_x)$ is parallel and
spacelike. For $g_{x^2-y^2}$ two parallel tractors $Y,Z(\partial_v)+uY$ span $\mathcal U$.
Table~\ref{low:table} gives the two pp-wave algebras.

Finally, by Lemma~\ref{irr:CR} the CR obstruction of the hypersurface $N_t\subset\C^2$ is
non-zero at the origin for all sufficiently small $t\ne0$. The argument in
Section~\ref{sec:irrrealisations} therefore gives $\h=\su(2,1)$ for the Fefferman metric
$g_{\rm F}(N_t)$.

\subsection{Plane waves and orthogonal conjugacy}\label{sec:waves}

We determine the translations in tractor holonomy for the Ricci-flat plane waves
\[
  g=2\,dt\,dv+|dx|^2+x^{\mathsf T}A(t)x\,dt^2,\qquad A(t)^{\mathsf T}=A(t),\quad\tr A(t)=0 .
\]
Put $K=\partial_v$. Since $DK=0$ and $K^\flat=dt$, we obtain $\nabla^\T Y=0$ and
$\nabla^\T Z(K)=-dt\,Y$. Thus $\mathcal U=\langle Y,Z(K)+tY\rangle$ is totally isotropic with
the indicated parallel frame. Modulo $\mathcal U$ the $Z(\partial_{x^i})$ are also parallel. For
a fibre $U$ of $\mathcal U$ they give an orthonormal basis of $E=U^\perp/U$. It follows that
$\h\subset(U\wedge E)\oplus\Lambda^2U$. Up to sign the curvature values
$R^g(\partial_t,\partial_{x^i})$ are $K\wedge A(t)e_i$. In our parallel frame $Z(K)$ has
coordinates $(-t,1)$. Hence the projection of the tractor curvature to $U\otimes E$ has image
$(-t,1)\otimes\im A(t)$. For the projection $\mathfrak n_1(A)$ of $\h$ and its orthogonal
complement in $E\oplus E$ we obtain by Ambrose--Singer
\[
  \mathfrak n_1(A)=\spn_t\big((-t,1)\otimes\im A(t)\big),\qquad
 \mathfrak n_1(A)^\perp=\{(a,b)\in E\oplus E:b-ta\in\ker A(t)\text{ for all }t\}.
\]

If $A(t)e\ne0$, then $(A(t)e,A(s)e)\ne0$ for $s$ close to $t$. For $s\ne t$ the bracket gives
the central line. Thus $\h=\mathfrak n_1(A)\oplus\Lambda^2U$ for every non-flat Ricci-flat plane
wave.

\begin{rema}\label{rem:wavequalification}
Leistner \cite[Proposition~8.1]{Lei06} showed that plane waves are locally conformally
Ricci-flat. The assertion there that $\h=\pp_{U,+}$ for an indecomposable plane wave requires a
qualification. In the Ricci-flat case equality holds precisely when no non-zero affine function
$t\mapsto b-ta$ lies in $\ker A(t)$ for all $t$. Metric indecomposability amounts to excluding
non-zero \emph{constant} functions of this kind. Indeed, the transverse frame is parallel modulo
$K$, so the metric holonomy algebra is $K\wedge\spn_t\im A(t)$. The two five-dimensional
examples below illustrate this distinction.
\end{rema}

In dimension four every non-zero trace-free symmetric $A(t)$ is invertible, so $\h=\pp_{U,+}$
for a non-flat wave. In dimension five take $E=\mathbb R^3$ and
\[
 A(t)=e_1e_1^{\mathsf T}-
 \frac{(e_2+te_3)(e_2+te_3)^{\mathsf T}}{1+t^2}.
\]
For $t>0$ the waves with profiles $A(t)$ and $A(t^2)$ both have metric holonomy algebra
$K\wedge E$, since the images span $E$ in either case. Their curvature tensors are pointwise
isometric since both profiles have eigenvalues $1,-1,0$.

Now $\ker A(t)=\mathbb R(e_3-te_2)$, so $\mathfrak n_1(A)=\{(a,b)\in E\oplus E:a_2+b_3=0\}$. The
alternating form $(a,b')-(a',b)$ giving the bracket has rank four on this hyperplane. Hence
$\h\cong\mathfrak{heis}_5\oplus\mathbb R$. On the other hand $b-ta\in\mathbb R(e_3-t^2e_2)$ for
all $t$ implies $a=b=0$. Thus the second wave has conformal holonomy algebra
$\pp_{U,+}\cong\mathfrak{heis}_7$. These are the two nilpotent entries of Table~\ref{tab:five}
acting orthogonally indecomposably on $\mathbb R^{5,2}$.

\begin{prop}[Nilpotent conformal holonomy and plane waves]\label{lor:nilwaves}
The nilpotent Lorentzian conformal holonomy algebras are precisely those realised by Ricci-flat
plane waves. In each dimension $n$ every non-zero such representation is realised, up to
orthogonal conjugacy, by a geodesically complete real-analytic plane wave on $\mathbb R^n$ for
which $A(t)$ has eigenvalues $1,-1$ and $n-4$ zeros at every point. In particular, all these
non-flat realisations in a fixed dimension have pointwise isometric curvature tensors. For the
orthogonally indecomposable representations, the Levi-Civita holonomy can also be chosen to be
the same.
\end{prop}
\begin{proof}
The curvature calculation gives nilpotence. Conversely, an indecomposable entry with no fixed
vector contains a non-zero semisimple algebra. If $\dim V^\h=1$, the linear part contains such
an algebra or a dilation acting non-trivially on translations. If $\dim V^\h=2$, nilpotence is
equivalent to $\mathfrak k=0$. By Proposition~\ref{lorradial} every non-zero nilpotent entry is
therefore of this last form, possibly extended by zero on a positive-definite summand. The flat
wave gives the zero algebra.

For this last case take $W=E_0$, $M=\mathfrak n_{1,0}$ in Theorem~\ref{lor:types}(3). The pencil
of the quotient by $M$ has at least two right singular blocks and no other blocks. We can
therefore choose two independent vectors in $F(t)=\{w\in W:(-t,1)\otimes w\in M\}$ depending
polynomially on $t$ so that their planes $L(t)$ satisfy
\[
           M=\spn_t(-t,1)\otimes L(t),\qquad W=\spn_t L(t).
\]
The construction in Appendix~\ref{app:profiles} uses disjoint powers of $t$ for the different
blocks. Take $A(t)$ with eigenvalues $1,-1$ on $L(t)$ as there and extend by zero on $L(t)^\perp$.

This gives the prescribed tractor holonomy and metric holonomy $K\wedge W$, with $W=E$ in the
indecomposable case. In a null frame the profile determines the curvature, so the common
spectrum gives pointwise isometric curvature tensors. Along geodesics $t$ is affine,
$x''=(t')^2A(t)x$ is linear with smooth coefficients for all times and $v$ is obtained by
quadrature. This proves completeness.
\end{proof}

\begin{proof}[Conclusion of the proof of Theorem~\ref{lorcomplete}]
For $n\ge6$ take a quadratic form $q$ on $E=\mathbb R^{n-2}$ with non-zero eigenvalues
$1,a,-b,-c$, where $1<a<b<c$. The determinant on the space of real $2\times2$ matrices has
signature $(2,2)$. Thus $q(x)=\det R(x)$ for a linear surjection $R$ onto this space. Write the
rows of $R(x)$ as $(P_1x)^{\mathsf T},(P_2x)^{\mathsf T}$ and put
\[
              M=\{(u,v)\in E\oplus E:P_1u+P_2v=0\}.
\]
Every non-zero complex linear combination of $P_1,P_2$ is onto. Its kernel has dimension
$n-4\ge2$, so Lemma~\ref{lem:planepencil} gives precisely $n-4$ right singular blocks.

A change of basis of $U$ or of the two-dimensional quotient multiplies $q$ by a non-zero scalar.
Thus its spectrum up to scale is an invariant of orthogonal conjugacy by
Theorem~\ref{lor:types}(3). Normalising the eigenvalue of smallest non-zero absolute value to
$+1$ recovers $a,b,c$.

The bracket is given by the alternating form $\omega((u,v),(x,y))=(u,y)-(v,x)$. The symplectic
orthogonal of $M$ is spanned by $b_i=(P_2^*e_i,-P_1^*e_i)$ for the standard basis of
$\mathbb R^2$. For any orthonormal basis $(f_j)$ of $E$,
\begin{equation}\label{lor:trq}
             \omega(b_1,b_2)=\sum_j\det R(f_j)=\tr_E q.
\end{equation}
Here $1+a-b-c\ne0$, so $\omega|_M$ is non-degenerate. Since $\dim M=2n-6$,
Theorem~\ref{lor:types}(3) gives the required indecomposable representations of
$\mathfrak{heis}_{2n-5}$ and Proposition~\ref{lor:nilwaves} gives the complete plane waves.
\end{proof}

For pencils with two rows and only right singular blocks, the spectrum up to scale is in fact a
complete invariant. In dimension six one obtains two families of nilpotent holonomy
representations and six individual classes, including zero (Appendix~\ref{app:pencilproof}).

\section{Positive generic rank and the obstruction tensor}\label{sec:positiveconformal}
\subsection{The obstruction ideal}\label{sec:obstruction}
We return to arbitrary signature. In even dimension the insertion $\mathcal A_{\mathcal O}$ of
the obstruction tensor takes values in $\mathcal H^1$ by Section~\ref{sec:insertions}. Fix a
scale. At a regular point, raising both indices of $\mathcal O$ and applying
$u\mapsto X\wedge Z(u)$ in both factors gives
\[
 N_{\mathcal O}\in S^2_0\h^1_{[X]} .
\]
Indeed the inclusion follows from the insertion theorem and symmetry, and the trace vanishes
since $\mathcal O$ is trace-free. Thus if $H$ completes the tractor curvature at this point,
$H+N_{\mathcal O}$ is another completion of the same data by Theorem~\ref{alg}.

Write $\tau_\gamma$ for adjoint tractor parallel transport. Let $\mathcal I_{\mathcal O}$ be the
smallest parallel Lie ideal subbundle of $\mathcal H$ containing the image of the insertion,
with model fibre $\mathfrak i_{\mathcal O}$.

\setcounter{mainthm}{5}
\begin{mainthm}[The ideal determined by the obstruction tensor]\label{obstructionideal}
Let $(M,c)$ be a connected smooth conformal manifold of even dimension $n\ge4$, with
$\mathcal O\not\equiv0$. Then $\mathcal I_{\mathcal O}=\mathcal J_{\mathcal H}$ and at every
$x\in M$,
\[
 (\mathcal J_{\mathcal H})_x=\spn\{\tau_\gamma\mathcal A_{\mathcal O,z}(v):\gamma:z\to x,\ v\in (TM\otimes\mathcal E[n-2])_z\},
\]
where all paths in $M$ are allowed. If $\h$ acts completely reducibly, this is the entire
holonomy algebra $\mathcal H_x$.

At any point with non-zero obstruction a single non-zero obstruction insertion generates
$(\mathcal J_{\mathcal H})_x$ as an ideal of $(\mathcal J_{\mathcal H})_x$ and hence of
$\mathcal H_x$.

For analytic conformal structures, in any analytic scale one also has
\[
 (\mathcal J_{\mathcal H})_x=\spn_{j\ge0}\{(\nabla^j\mathcal A_{\mathcal O})_x(v_1,\ldots,v_j;v)\}.
\]
Here the derivatives use the adjoint tractor connection and the Levi-Civita connection on the
tensor arguments, with the induced density connection.
\end{mainthm}

\begin{proof}
A non-zero insertion occurs at a regular point by Proposition~\ref{singularincidence}. There it
generates the whole ideal by Theorem~\ref{movingperfect}. Proposition~\ref{movingsaturation}(1)
applied to $\mathcal A_{\mathcal O}$ therefore gives the assertion about parallel translates. In
particular $r(\h)>0$. For completely reducible $\h$, Theorems~\ref{berger}
and~\ref{confcomplete} give $\jj(\h)=\Ber_0(\h)=\h$.

Since $\mathcal J_{\mathcal H}$ is parallel, all covariant derivatives of
$\mathcal A_{\mathcal O}$ take values in this ideal. Conversely, along an analytic curve
starting at $x$ we evaluate each covariant derivative on parallel arguments and transport the
result back to $x$. Its Taylor coefficients at the initial point belong to the span on the right
hand side. By analytic continuation the transported values belong to this span along the whole
curve. Repeating the argument on successive analytic arcs and using continuity of parallel
transport we obtain the assertion for piecewise smooth paths. The span is therefore independent
of the choice of analytic scale.
\end{proof}

In particular, if $\h$ is proper and the obstruction tensor has rank $d>0$ at some point, then
\[
 \dim\mathfrak i_{\mathcal O}\ge (d+1)n-\binom d2.
\]
Indeed $d\le r(\h)\le n/2$ by Proposition~\ref{movingsaturation}(2) and total isotropy, and the
lower bound in Proposition~\ref{prop:isotropy} increases with $r$ in this range. For the Bryant
example of Section~\ref{sec:irrrealisations} we have $n=6$, $d=3$ and $\dim\spin(4,3)=21$, so
equality holds.

\subsection{Classification of the ideals \texorpdfstring{$\jj(\h)$}{j(h)}}\label{sec:genideals}
By Proposition~\ref{generationoperations} the ideal $\mathfrak c=\mathfrak j(\h)$ in
Theorem~\ref{obstructionideal} satisfies $\mathfrak j(\mathfrak c)=\mathfrak c$. We determine
all Lie algebras with this property. As in Section~\ref{sec:structural}, $W=U^\perp/U$ denotes
the orthogonal quotient of a totally isotropic $k$-plane $U$. In the symplectic cases we fix a
non-degenerate alternating form $\omega$ on $U$. The action of $\slie(U)$ on $U\oplus U^*$ is
the direct sum of the standard and dual actions.

\begin{thm}[Algebras generated by their nilradical intersections]\label{flatclassification}
Let $V$ be indefinite of dimension $n+2$, $n\ge3$. Up to orthogonal conjugacy, the algebras
$\h\subset\so(V)$ satisfying $\h=\jj(\h)$ are precisely the following, with the indicated
generic ranks.
\[
\renewcommand{\arraystretch}{1.16}
\begin{array}{l|l|c}
 \h &\text{tractor signature or representation}&r(\h)\\ \hline
 0&\text{all signatures}&0\\
 \so(V)&\text{all signatures}&n\\
 \mathfrak{su}(r,s)&(2r,2s),\ r,s\ge1,\ r+s\ge3&1\\
 \mathfrak g_{2(2)}&(3,4)\text{ or }(4,3),\ \text{standard module}&2\\
 \mathfrak{spin}(4,3)&(4,4),\ \text{real spin module}&3\\ \hline
 \slie(U)&V=U\oplus U^*,\ k\ge3&1\\
 \mathfrak j_U&2\le k\le\text{Witt index of }V&k-1\\
 \mathfrak{sp}(U,\omega)\ltimes\mathfrak p_{U,+}&k\ge4\text{ even},\ W\ne0&1\\
 \mathfrak{sp}(U,\omega)\ltimes\Lambda^2_0U&k\ge4\text{ even},\ W=0&1
\end{array}
\]
\end{thm}

\begin{proof}
By Proposition~\ref{generationoperations} the equality $\h=\jj(\h)$ implies the conformal Berger
criterion. For $\h$ irreducible we can therefore use Theorem~\ref{confclassification}. The
representations of positive generic rank in that theorem have simple algebra, so the non-zero
ideal $\jj(\h)$ is all of $\h$.

Now suppose that $0\ne\h=\jj(\h)$ acts reducibly. If $V=V_1\perp V_2$ were a proper invariant
orthogonal decomposition, the mixed component of $X\wedge w\in\h_{[X]}^1$ would give
$X_1\otimes w_2=w_1\otimes X_2$. For generic isotropic $X$ both projections are non-zero, so
$w\in\mathbb RX$. This contradicts $\jj(\h)\ne0$.

Take $U$ minimal among the non-zero invariant subspaces. Its radical is invariant and non-zero,
hence equals $U$. Write $k=\dim U$ and $W=U^\perp/U$. It follows from Lemma~\ref{nullplanespan}
that $k\ge2$ and $\h\subset\jj_U$. At a generic isotropic line $\mathbb RX$ the generators have
the form
\[
             X\wedge u,\qquad  u\in U,\qquad y(u)=0,\qquad
             y=(X,\cdot)|_U\ne0 .
\]
The image $\mathfrak l\subset\slie(U)$ acts irreducibly by minimality and contains the rank-one
map $-u\otimes y$. Thus $U_\C$ is irreducible. Otherwise it is the direct sum of a proper
irreducible submodule and its conjugate, on which a real map in $\mathfrak l$ has equal ranks.
Hence $\mathfrak l_\C$ is reductive and in fact semisimple by Schur's lemma and trace-freeness.

\looseness=-1 On $U\oplus U^*$ with the dual pairing each generator $-u\otimes y$ is represented
by $d=y\wedge u$. Since its plane is totally isotropic, $d^{\otimes2}\in\K(\mathfrak l)$. Thus
$\mathfrak l=\Ber_0(\mathfrak l)$ on $U\oplus U^*$. By Theorem~\ref{confcomplete} every simple
ideal of $\mathfrak l_\C$ has index one, also for $k=2$ by adjoining a trivial line as in its
proof. Its highest root triple therefore acts on $U_\C$ with just one copy of the standard
representation, the other copy occurring on the dual. Any further simple factor in the
irreducible tensor product would multiply this multiplicity by the dimension of its module. Thus
$\mathfrak l_\C$ is simple. For $k=2$ irreducibility and semisimplicity give
$\mathfrak l=\slie(U)$. For $k\ge3$ the calculation for a one-dimensional top space in
Appendix~\ref{app:dynkin} gives the standard or dual special linear representation or the
standard symplectic representation. In the latter case the invariant alternating line has a real
generator $\omega$. By dimension $\mathfrak l=\slie(U)$ or $\mathfrak l=\sprm(U,\omega)$.

Since $\h\subset\jj_U$, the kernel $\mathfrak n$ of $\h\to\mathfrak l$ is contained in
$\pp_{U,+}$. Thus $\mathfrak n$ is nilpotent and, since $\mathfrak l$ is semisimple, equals the
radical of $\h$.

Fix a Levi factor and split the sequence $0\to U\to U^\perp\to W\to0$ equivariantly. In
$W^\perp$ take an equivariant lift $s$ of $U^*$. For $L:U^*\to U$ defined by $z(Lq)=(sq,sz)$,
the lift $s-\tfrac12 L$ is totally isotropic. In this Witt splitting the Levi factor acts
trivially on $W$ and dually on $U^*$. In particular
\[
           \h=\mathfrak l\ltimes\mathfrak n,\qquad
           \mathfrak n\subset(U\wedge W)\oplus\Lambda^2U.
\]

Suppose $W\ne0$. The projection of $\mathfrak n$ to $U\otimes W$ is $U\otimes W_1$ for some
$W_1\subset W$, since $U$ is absolutely irreducible. Every vector of $W_1^\perp$ in $W$ is
annihilated by $\h$. Lemma~\ref{invlinezero} therefore gives $W_1=W$. Taking brackets of lifts
of $p\wedge w,p'\wedge w$ with $(w,w)\ne0$ gives $(w,w)p'\wedge p$, since the terms in
$\Lambda^2U$ are central in the nilradical. Thus $\mathfrak n=\pp_{U,+}$.

If $W=0$, then $k\ge3$ and $\mathfrak n\subset\Lambda^2U$ is an abelian $\mathfrak l$-module.
For $\slie(U)$ irreducibility of $\Lambda^2U$ leaves zero or the whole module. For
$\sprm(U,\omega)$, $k\ge4$, the module is the sum of the invariant line and the irreducible
primitive part $\Lambda^2_0U$. By Theorem~\ref{movingperfect} we have
$\mathfrak n=\mathfrak l\cdot\mathfrak n$, excluding the invariant line. In the symplectic case,
if $\mathfrak n=0$, then for $X=z+y\in U\oplus U^*$ with both components non-zero and $y(z)=0$
the intersection is contained in the line $\mathbb R(z\wedge y)$ by the calculation after
Lemma~\ref{nullplanespan}. The endomorphism $z\otimes y$ is symplectic precisely if $y$ is a
multiple of $\omega(z,\cdot)$. This fails generically, excluding $\mathfrak n=0$.

For $\slie(U)$ and $\jj_U$ both generation and the generic ranks follow from
Lemma~\ref{nullplanespan} and the subsequent calculation. Now consider the two symplectic
algebras. For $X=z+w+y$ with $y\ne0$ define $l_y\in U$ by $\omega(l_y,\cdot)=y$. The rank-one
condition on $U$ reads
\[
 -u\otimes y\in\sprm(U,\omega)\quad\Leftrightarrow\quad u\in\mathbb R l_y .
\]
Moreover $X\wedge l_y$ belongs to the algebra. Indeed, if $W=0$ then $y(z)=0$, so
$\omega(l_y,z)=0$ and $z\wedge l_y$ is primitive. Thus $\h^1_{[X]}=\mathbb R(X\wedge l_y)$. We
may take $X=y$ for every $y\ne0$ since these lines already have the generic intersection
dimension. By polarisation the restrictions $-l_y\otimes y$ span $\sprm(U,\omega)$. Consequently
$\jj(\h)$ maps onto $\mathfrak l$ and $\h/\jj(\h)$ is a quotient of $\mathfrak n$. It is
nilpotent and also perfect, hence zero. Indeed $\h$ is perfect since brackets with $\mathfrak l$
and brackets of mixed terms generate the radical.

By Witt's theorem it remains only to compare the choices of $\omega$ for fixed $U$. Any change
of basis of $U$ extends to an isometry of $V$ by the contragredient action on $U^*$ and the
identity on $W$. Taking symplectic bases gives the required conjugacy.
\end{proof}

\begin{rema}\label{rem:extremal}
An algebra generated by extremal elements (cf.\ \cite{CSUW01}) need not be generated by its
intersections with $\mathfrak p_{\ell,+}$ at generic lines. For example $\sprm(U,\omega)$ on
$U\oplus U^*$ is spanned by the wedges $u\wedge\omega(u,\cdot)$, whereas its generic nilradical
intersection vanishes for $k\ge4$.
\end{rema}

\subsection{Conformal holonomy of positive generic rank}\label{sec:poshol}
Write $\mathfrak{csp}(U,\omega)=\sprm(U,\omega)\oplus\mathbb R\,\mathrm{id}_U$ for the Lie
algebra preserving $\mathbb R\omega$.

\begin{thm}\label{positiveconformal}
Let $\h$ be the tractor holonomy algebra of a connected smooth conformal manifold of dimension
$n\ge3$. If $r(\h)>0$, then for $\mathfrak c=\jj(\h)$ exactly one of the following holds.

\smallskip
\noindent (i) We have $\h=\mathfrak c$, and this is one of the simple Lie algebras $\so(V)$,
$\su(r,s)$, $\mathfrak g_{2(2)}$, $\spin(4,3)$ and $\slie(U)$, with representation, range and
rank as in Theorem~\ref{flatclassification}.

\noindent (ii) The algebra $\h$ is non-reductive and preserves a totally isotropic $k$-plane
$U$. In a Witt splitting we have $\mathfrak c\subseteq\h\subseteq N_\g(\mathfrak c)$ with
\[
\renewcommand{\arraystretch}{1.2}
\begin{array}{l|l|c}
 \mathfrak c& N_\g(\mathfrak c)&r(\h)\\ \hline
 \mathfrak j_U &\mathfrak p_U & k-1\\
 \mathfrak{sp}(U,\omega)\ltimes\mathfrak p_{U,+}
  &(\mathfrak{csp}(U,\omega)\oplus\so(W))\ltimes\mathfrak p_{U,+} &1\\
 \mathfrak{sp}(U,\omega)\ltimes\Lambda^2_0U
  &\mathfrak{csp}(U,\omega)\ltimes\Lambda^2U &1
\end{array}
\]
The conditions on $k$ and $W$ are as in Theorem~\ref{flatclassification}. In particular $W=0$
requires $n$ even. Conversely, in each row every Lie algebra $\h$ between $\mathfrak c$ and
$N_\g(\mathfrak c)$ satisfies $\jj(\h)=\mathfrak c$ and has the indicated generic rank.

For even $n\ge4$ the hypothesis $r(\h)>0$ is automatic if $\mathcal O\not\equiv0$. Moreover
$\rk\mathcal O\le r(\h)$ at every point by Proposition~\ref{movingsaturation}(2).
\end{thm}
\begin{proof}
By Proposition~\ref{generationoperations} we have $[\h,\mathfrak c]\subset\mathfrak c$,
$\jj(\mathfrak c)=\mathfrak c$ and $\mathfrak c^1_{[X]}=\h^1_{[X]}$ for generic $[X]$. Thus
$\mathfrak c$ occurs in Theorem~\ref{flatclassification}. If it is simple, the derivations of
$\mathfrak c$ are inner, so $N_\g(\mathfrak c)=\mathfrak c+Z_\g(\mathfrak c)$. The only non-zero
centralisers in $\g$ are spanned by the complex structure in the unitary case and by the
para-complex structure on $U\oplus U^*$ in the special linear case. In either case
Corollary~\ref{smoothdet}, applied over $\C$ in the first case, excludes this additional
generator. Thus $\h=\mathfrak c$ in (i). For the conformal structures with split $G_2$ holonomy
see \cite[Theorem~3.9]{HS11}.

Otherwise $\operatorname{rad}(\mathfrak c)$ is $\mathfrak p_{U,+}$ or $\Lambda^2_0U$, with
common kernel $U$. For $W\ne0$ this follows by applying $U\wedge W$ and for $W=0$ by
irreducibility of $U^*$ under the Levi factor. Thus both the normaliser and the full holonomy
group preserve $U$. For $\mathfrak c=\jj_U$ the normaliser is all of $\mathfrak p_U$. In the two
symplectic cases its projection to $\gl(U)$ normalises $\sprm(U,\omega)$, hence preserves the
line $\mathbb R\omega$. Conversely $\mathfrak{csp}(U,\omega)$ and $\so(W)$ preserve the radical.
Also $[\mathfrak p_{U,+},\mathfrak c]\subset\mathfrak c$, since for $W=0$ the action of
$\sprm(U,\omega)$ on $\Lambda^2U/\Lambda^2_0U$ is trivial. This proves the assertions on the
normalisers.

It remains to compare $\mathfrak c^1_{[X]}$ and $N_\g(\mathfrak c)^1_{[X]}$ for generic $[X]$.
For $\mathfrak c=\jj_U$ they agree by Lemma~\ref{nullplanespan}. In the symplectic cases write
$X=z+w+y$ with $y\ne0$. By Lemma~\ref{nullplanespan} an element of $N_\g(\mathfrak c)^1_{[X]}$
has the form $X\wedge u$ with $u\in U\cap X^\perp$. Its restriction $-u\otimes y$ to $U$ is
trace-free and belongs to $\mathfrak{csp}(U,\omega)$, hence to $\sprm(U,\omega)$. By the
calculation in the proof of Theorem~\ref{flatclassification} we obtain
\[
 N_\g(\mathfrak c)^1_{[X]}=\mathfrak c^1_{[X]}=\mathbb R(X\wedge l_y),\qquad \omega(l_y,\cdot)=y .
\]
For the assertion on $\mathcal O$ apply Proposition~\ref{movingsaturation}(2).
\end{proof}

The quotient $\h/\mathfrak c$ in Theorem~\ref{positiveconformal}(ii) is the holonomy algebra of
an induced connection. In the first two rows take
$\Lambda^k\mathcal U\oplus(\mathcal U^\perp/\mathcal U)$, where $\mathcal U$ is the parallel
subbundle with fibre $U$. The action $A\mapsto(\tr(A|_U),\bar A)$, with $\bar A$ induced on $W$,
has kernel $\mathfrak c$. For $k=2$ this is \eqref{lor:pi}, and Theorem~\ref{lorpositiveocc}
determines which inverse images occur for arbitrary signature of $W$.

In the last row take the parallel subquotient of the adjoint tractor bundle with fibre
$N_\g(\mathfrak c)/\mathfrak c$. This Lie algebra has zero centre since the class of
$\mathrm{id}_U$ acts on the remaining line $\Lambda^2U/\Lambda^2_0U$ by $2$. Thus the action of
$\h$ again has kernel $\mathfrak c$ and the assertion follows by Ambrose--Singer.

More generally, consider a parallel reduction to a group $H$ with Lie algebra $\hprescribed$ of
positive generic rank and put $\mathfrak a=\jj(\hprescribed)$. On a regular domain the
projection to $\hprescribed/\mathfrak a$ gives a local connection with the projected curvature
and holonomy algebra. It is flat precisely when there is a further local Cartan reduction to the
connected subgroup with Lie algebra $\mathfrak a$.

Indeed, fix a regular line $\ell$. By transitivity the frames in the reduction taking $\ell$ to
the canonical line form an $H_\ell$-bundle with the induced Cartan connection
\cite[Theorem~2.6]{CGH14}. In a local section both the structure equation and parallel transport
project to the quotient. Since $\hprescribed=\mathfrak a+(\hprescribed\cap\pp_\ell)$ by
Proposition~\ref{singlefibregen}, the local homomorphism from $H_\ell$ to the group with algebra
$\hprescribed/\mathfrak a$ is a submersion. In the flat case we can thus lift a gauge in which
the projected form vanishes. The resulting section and its translates by the stabiliser of
$\ell$ in the connected subgroup with algebra $\mathfrak a$ give the Cartan reduction by
transitivity and dimension. The converse follows by projection.

\begin{rema}\label{rem:intermediate}
For the intermediate algebras in Theorem~\ref{positiveconformal}(ii), $\jj(\h)$ alone does not
determine whether $\h$ satisfies the Berger criterion. For instance, in maximal split signature
put $\widehat{\mathfrak S}_U=\sprm(U,\omega)\ltimes\Lambda^2U$, $k\ge4$ even. Its generic
intersections agree with those of $\mathfrak S_U$. For $y=X^\flat|_U\ne0$ choose $p,p'\in\ker y$
with $\omega(p,p')\ne0$. Then
\[
 A=p\wedge p',\qquad A^{\otimes2}\in\mathcal K_{0,[X]}(\widehat{\mathfrak S}_U),
 \qquad A\notin\Lambda^2_0U .
\]
Thus $\Ber_N(\widehat{\mathfrak S}_U)=\widehat{\mathfrak S}_U$, whereas
$\jj(\widehat{\mathfrak S}_U)=\mathfrak S_U$. The intermediate algebras with one-dimensional
quotient in the Lorentzian four-dimensional case fail the Berger criterion by
Lemmas~\ref{low:projection} and~\ref{low:weyl}.
\end{rema}

\subsection{Geometric consequences for the obstruction tensor}\label{sec:obstructionsharp}
\begin{cor}[Obstruction rank and invariant totally isotropic planes]\label{obstructionrank}
Let $n\ge4$ be even and suppose that the smooth conformal holonomy is proper. If
$\rk\mathcal O\ge2$ somewhere, then either the conformal signature is $(3,3)$ and
$\h=\spin(4,3)$, or there is a parallel totally isotropic tractor subbundle $\mathcal U$ of rank
$k$ with fibre $U$ satisfying
\[
 \mathfrak j_U\subset\h\subset\mathfrak p_U,\qquad
 k\ge 1+\max_M\rk\mathcal O .
\]
In the second case the projection of $\mathcal U\cap X^\perp$ to $X^\perp/\mathbb RX$ gives the
holonomy distribution wherever $(X,\mathcal U)\ne0$. This is the only possible case if
$\rk\mathcal O\ge4$ somewhere.
\end{cor}
\begin{proof}
In even dimension the proper entries of Theorem~\ref{positiveconformal} with $r(\h)\ge2$ are the
spin representation with $r(\h)=3$ and the interval with ideal $\jj_U$. In the latter case
Lemma~\ref{nullplanespan} gives both $r(\h)=k-1$ and the stated distribution.
\end{proof}

If $\mathcal O\not\equiv0$, Theorems~\ref{obstructionideal} and~\ref{positiveconformal}(ii)
recover $U$ from the obstruction tensor in all three cases by
\[
 U=\bigcap_{A\in\operatorname{rad}(\mathfrak i_{\mathcal O})}\ker A.
\]
The radical is parallel, so its common kernel defines a parallel tractor subbundle $\mathcal U$.

\begin{cor}[Geometric alternatives for proper holonomy with non-zero obstruction]\label{cor:obstructiongeometries}
Let $(M,c)$ be a connected smooth conformal manifold of even dimension $n\ge4$ with proper
holonomy and $\mathcal O\not\equiv0$. Locally on a dense open subset of $M$ we have the
following alternatives.
\begin{enumerate}
 \item For $\h=\su(r,s)$, $r,s\ge1$, $r+s\ge3$, one obtains CR Fefferman spaces of signature $(2r-1,2s-1)$ and $\rk\mathcal O\le1$.
 \item For $\h=\slie(k,\mathbb R)$, $k\ge3$, one obtains the Fefferman spaces of torsion-free Lagrangean contact structures, of signature $(k-1,k-1)$ and with $\rk\mathcal O\le1$.
 \item For $\h=\spin(4,3)$ the conformal structure is Bryant's structure of signature $(3,3)$ induced by a generic three-plane distribution and $\rk\mathcal O\le3$.
 \item In the non-reductive cases there is a Walker metric in the conformal class. It admits a parallel totally isotropic distribution $L$ of rank $k-1$ containing both $\im\Ric^\sharp$ and $\im\mathcal O^\sharp$, where $k=\dim U$ in Theorem~\ref{positiveconformal}(ii). For $\mathfrak c=\jj_U$ the Walker distribution $L$ coincides with the holonomy distribution and $\rk\mathcal O\le k-1$. For $\mathfrak c=\mathfrak S_U$ the holonomy distribution is a line in $L$ and $\rk\mathcal O\le1$.
\end{enumerate}
\end{cor}
\begin{proof}
Full holonomy is excluded by hypothesis and the split real form of $\mathfrak g_2$ occurs only
in conformal dimension five. In the remaining simple cases of Theorem~\ref{positiveconformal} we
use \cite[Theorem~2.5]{CG10} for CR Fefferman spaces and \cite[Propositions~3.9--3.10]{HSSTZ17}
for (2), restricting in the latter case to the open curved orbit on which the projections of $X$
to both summands are non-zero. Case (3) follows from the characterisation by twistor spinors in
\cite[Theorem~3.10 and Corollary~3.11]{HS11}. For Lorentzian Fefferman spaces compare also the
description by twistor spinors in \cite{Bau99}.

In (4) apply \cite[Theorem~1]{Lis15} to $\mathcal U$. By the local comparison in
Section~\ref{sec:berger}, $(X,\mathcal U)\ne0$ on a dense open set. There the image of the Ricci
tensor of the resulting Walker metric lies in the Walker distribution
$L=((\mathcal U\cap X^\perp)+\mathbb RX)/\mathbb RX$. Lemma~\ref{nullplanespan} and the
calculation in the proof of Theorem~\ref{positiveconformal} identify the holonomy distribution
there with the indicated subdistribution. Thus
$\im\mathcal O^\sharp\subset\D_{\mathcal H}\subset L$ by \cite[Theorem~1.1]{LL17}. For the
inclusion in $L$ see also \cite[Corollary~5.2]{LL17} and \cite[Theorem~1.2]{ALLN24}.
Theorem~\ref{positiveconformal} and Proposition~\ref{movingsaturation}(2) give the rank estimates.
\end{proof}
Leistner and Lischewski \cite[Theorem~1.4]{LL17} described the non-integrable holonomy
distributions locally on a dense open set. Corollary~\ref{cor:obstructiongeometries} shows that
the listed geometries exhaust the possibilities for proper conformal holonomy with
$\mathcal O\not\equiv0$.

\begin{prop}[Sharpness for irreducible holonomy]\label{obstructionsharp}
Let $\h$ be an irreducible algebra in Theorem~\ref{confclassification} with $r(\h)>0$ and
$n\ge4$ even. Then the bound $\rk\mathcal O\le r(\h)$ is attained locally by a real-analytic
conformal structure with holonomy algebra $\h$.
\end{prop}
\begin{proof}
For the special unitary and split spin representations use the Fefferman and Bryant examples in
Section~\ref{sec:irrrealisations}, where the ranks are one and three, respectively. For full
holonomy, linearise the obstruction tensor at a flat metric. On a trace-free amplitude $S$
satisfying $S(\xi^\sharp,\cdot)=0$ its principal symbol is a non-zero multiple of
$(g^{-1}(\xi,\xi))^{n/2}S$ for non-null $\xi$, by the leading term of the obstruction tensor
\cite[Theorem~3.8(1)]{FG12}. In an orthonormal basis take diagonal trace-free endomorphisms
supported on pairs of indices and for each pair take $\xi$ in a third coordinate direction.
These endomorphisms span the trace-free diagonal subspace, which contains invertible elements.
Adding the corresponding homogeneous terms of degree $n$ to the metric gives any such value at
the origin, since the lower jets there are unchanged. Full rank forces full holonomy by
\cite[Corollary~5.6]{LL17} (see also Lemma~\ref{genericnullity} and
Proposition~\ref{movingsaturation}(2)). Restrict to a neighbourhood on which the rank is constant.
\end{proof}

\FloatBarrier
\appendix
\section{Completely reducible conformal holonomy}\label{app:formsandrealisations}
We determine the real orthogonal factors in Theorem~\ref{fullcr}. Those of indefinite signature
which act irreducibly give the eight entries in Table~\ref{tab:irreducible}. In
Sections~\ref{app:realisations} and~\ref{app:definite} we complete the verification of their
geometric realisations in Table~\ref{tab:irrrealisations}.

\subsection{Uniqueness of the orthogonal factors}\label{app:uniqueness}
\begin{proof}[Proof of Lemma~\ref{lem:uniqueorth}]
Let $P_i,Q_j$ be the orthogonal projections for two such decompositions
$V=\bigoplus_i V_i=\bigoplus_j W_j$. Fix $i\ge1$ and put $S_j=P_iQ_j|_{V_i}$. Since $\h_i$
annihilates $V_i^\perp$, equivariance gives
\[
 (1-P_i)Q_j(\h_i V_i)=0,\qquad P_iQ_j(V_i^\perp)\subset V_i^{\h_i}\subset (V_i^{\h_i})^\perp=\h_i V_i,
\]
where the second inclusion follows from indecomposability. Thus
\[
 S_j-S_j^2=P_iQ_j(1-P_i)Q_j|_{V_i},\qquad (S_j-S_j^2)^2=0.
\]
Since $S_j$ is self-adjoint and equivariant, its generalised eigenspaces for $0,1$ are
orthogonal and invariant. Hence one vanishes. Taking traces in $\sum_j S_j=1$ gives exactly one
$j$ with $(S_j-1)^2=0$. Now $(Q_j u,Q_j v)=(S_j u,v)$ for $u,v\in V_i$, so $Q_j(V_i)$ is
non-degenerate and non-trivial as an $\h$-module. Hence $j\ne0$ and $Q_j(V_i)=W_j$ by
indecomposability. The map $Q_j\circ(1-\tfrac12(S_j-1))\colon V_i\to W_j$ is an equivariant
isometry. Distinct $V_i$ have distinct annihilators in $\h$. Interchanging the decompositions
gives the assertion and determines the signature of $V_0$.
\end{proof}

\subsection{Orthogonal representations of Dynkin index one}\label{app:dynkin}
We give the calculation used in Corollary~\ref{cr:list} and Theorem~\ref{flatclassification}.
Let $\mathfrak s$ be a complex simple ideal of rank at least two and index one. Let $\theta$ be
the highest root and $(e,H,f)$ a corresponding triple with $H=\theta^\vee$. The weight-one space
$V_1$ of $H$ has dimension two by the proof of Theorem~\ref{confcomplete}.

We compute the contribution of each constituent to this dimension. On a non-trivial irreducible
constituent the highest weight satisfies $\lambda(H)=1$. Writing $H=\sum_i m_i\alpha_i^\vee$, we
have $\sum_i m_i\lambda(\alpha_i^\vee)=\nobreak 1$, so $\lambda=\omega_i$ for a node with
$m_i=1$. The lowering operators preserving the top $H$-weight are precisely those generated by
the simple roots perpendicular to $\theta$. Thus the top space is the irreducible module of the
remaining diagram with highest weight the restriction of $\omega_i$. It contributes one
dimension if node $i$ has been deleted, two if it is isolated and more than two otherwise.

For example, in type $G_2$ with $\alpha_1$ short we have $\theta=3\alpha_1+2\alpha_2$ and
$\theta^\vee=\alpha_1^\vee+2\alpha_2^\vee$. Only $\omega_1$ is possible. Since $\alpha_1(H)=0$
and $\alpha_2(H)=1$, deleting node~$2$ leaves an $A_1$ on which the top space is the standard
two-dimensional representation. The seven-dimensional module therefore accounts for all of $V_1$.

Here are the nodes $I$ of coefficient one and the nodes $J$ not perpendicular to $\theta$, in
Bourbaki numbering.
\[
\begin{array}{c|c|c|c}
 & I & J & \text{nodes of }I\text{ isolated after deleting }J\\\hline
 A_r & 1,\ldots,r & 1,r & 2\ (r=3)\\
 B_r\ (r\ge3)&1,r&2& 1\ \text{and also }3\ (r=3)\\
 C_r\ (r\ge2)&1,\ldots,r&1&2\ (r=2)\\
 D_r\ (r\ge4)&1,r-1,r&2&1\ \text{and also }3,4\ (r=4)\\
 E_6,E_7,E_8 & \{1,6\},\{7\},\varnothing & 2,1,8\ \text{resp.}&-\\
 F_4 &4&1&-\\
 G_2 &1&2&1
\end{array}
\]
Each entry in the last column accounts for both dimensions of $V_1$. Besides the vector modules
it gives the standard $G_2$ and spin $B_3$ modules, and the full orthogonal images in dimensions
six, five and eight by $A_3=D_3$, $C_2=B_2$ and triality.
The nodes in $I\cap J$ give the standard modules of types $A,C$ and their duals. The metric
pairs the standard representation with its dual in type $A$ and requires two copies of the
standard representation in type $C$.

\subsection{Real forms, tractor signatures and generic ranks}\label{app:realforms}
We determine the real representations corresponding to the complex summands of
Corollary~\ref{cr:list} and compute the ranks in Theorem~\ref{confclassification}.

Conjugation permutes the simple ideals and with them the summands on which they act. A pair
interchanged by conjugation gives the underlying real representation of either member. Suppose a
summand is preserved. For $\slie(k,\C)$ the two totally isotropic summands are either
individually preserved or interchanged, giving respectively the real standard representation
together with its dual and the standard Hermitian representation. On $W\otimes\C^2$ Schur's
lemma gives the conjugation in the form $J\otimes K$ with $J,K$ antilinear. Since $J^2$ and
$K^2$ are reciprocal real scalars we can normalise both to $1$ or both to $-1$. We obtain the
doubled real symplectic representation in the first case and the quaternionic Hermitian
representation in the second. For $\so(d,\C)$ the real form acts by the whole orthogonal algebra
by dimension.

A real form of an irreducible complex orthogonal module, if it exists for a given real form of
the algebra, is unique up to equivalence by Schur's lemma. Its invariant real metric is unique
up to a non-zero real factor.

For type $G_2$ we have only the compact and the split real form. For type $B_3$ we have to
consider the spin representation of $\so(7-j,j)$, $0\le j\le3$. The Clifford algebra table
\cite[Ch.~I, Theorem~3.7 and Table~II]{LM89} gives a real spin module precisely for $j=0,3$. For
$j=1,2$ the complex spin module is quaternionic. The compact cases are definite. For a split
Cartan subalgebra each pair of opposite non-zero weights contributes a null pair, since all
weights in the two representations have multiplicity one. For the standard representation of
split $G_2$ there are three such pairs and a zero weight, giving $(3,4)$ or $(4,3)$. For the
spin representation of $\so(4,3)$ there are four pairs, giving $(4,4)$.

For the split spin representation let $W$ have signature $(3,4)$ and let $S$ be its real spin
module with skew Clifford multiplication $c(w)$, $c(w)^2=-(w,w)\,\mathrm{id}$. For $(w,w)=-1$
the skew involution $c(w)$ is an anti-isometry. It normalises $\spin(W)$ since it conjugates
$c(W)$ to itself. Thus an intertwiner changing the sign of the spin metric can be composed with
$c(w)$ and rescaled to an isometry. For the underlying real modules of the complex orthogonal
representations multiplication by $i$ has the same effect. The Hermitian cases are determined by
the signatures of the corresponding Hermitian or quaternionic Hermitian forms.

This proves the list of real factors preceding Theorem~\ref{fullcr}.

To compute $\h_\ell^1$, observe that a non-zero decomposable bivector has rank two. For a
quaternionic-linear map $A$ we have $\rk_{\mathbb R} A=4\rk_{\mathbb H} A$, and for an
endomorphism skew with respect to a complex metric $\rk_{\mathbb R} A=2\rk_{\C} A\in4\mathbb Z$.
Hence $\h^1_\ell=0$ for $\sprm(r,s)$, $\so(k,\C)_{\mathbb R}$, $(\mathfrak g_2^\C)_{\mathbb R}$
and $\spin(7,\C)_{\mathbb R}$ in Theorem~\ref{confclassification}. For $\su(r,s)$ denote the
complex structure by $J$. The image of any $0\ne X\wedge w\in\h^1_{[X]}$ is a complex line
containing $X$, hence equals $\langle X,JX\rangle$. Now $X\wedge JX$ is complex linear and its
square vanishes, so its complex trace is zero. Thus $\h^1_{[X]}=\mathbb R(X\wedge JX)$.

For the two exceptional ranks use the spin module $S$ above. The trace orthogonal complement of
$\spin(W)$ in $\so(S)$ is $c(W)$, since these are inequivalent irreducible modules of dimensions
$21$ and $7$. For a non-zero null spinor $X$ put $L_X=c(W)X$. The Clifford relation gives
\[
                 (c(u)X,c(v)X)=(u,v)(X,X)=0 .
\]
The kernel of $w\mapsto c(w)X$ is totally isotropic in $W$, so it has dimension at most three.
Hence $\dim L_X=4$ and $L_X=L_X^\perp$. By skew symmetry $X\in L_X$. Pairing $X\wedge v$ with
$c(W)$ gives
\[
                       \spin(W)^1_{[X]}=X\wedge L_X .
\]
This has dimension three at every isotropic line.

Fix a unit spinor $s$. Its stabiliser algebra acts on $s^\perp$ as the standard representation
of $\mathfrak g_{2(2)}$ \cite[Proposition~2.8]{HS11}. For $X\in s^\perp$ as above we therefore
have
\[
             (\mathfrak g_{2(2)})^1_{[X]}=X\wedge(L_X\cap s^\perp).
\]
Since $s\notin L_X=L_X^\perp$, the intersection has dimension three, giving rank two. Metric
reversal gives the other signature. In both cases transitivity on isotropic lines follows from
Theorem~\ref{regularorbits}.

\subsection{Realisations of irreducible conformal holonomy}\label{app:realisations}
We give the calculations for the first three entries and the quaternionic example in
Table~\ref{tab:irrrealisations}.

For full holonomy take $g=h+g_0$, where $h=dx^2+(1+x+x^3)^2dy^2$ and $g_0$ is flat of dimension
$n-2$, reversing the overall sign if necessary. The Schouten tensor is
$P=\frac K{n-1}(h-\frac1{n-2}g_0)$ for the Gauss curvature $K$ of $h$. Along $\Sigma=\{x=0\}$ we
have $K=0$ and $dK=-6\,dx$. Thus the Weyl tensor vanishes there and the Cotton tensor gives all
of $X\wedge T\Sigma$ as tractor curvature values.

Differentiate along $\Sigma$ in the parallel holonomy bundle. For a non-null parallel vector $w$
on the flat factor and $e=\partial_y$, $\nu=\partial_x$ we have
\[
 \nabla_w(X\wedge w)=-g(w,w)X\wedge Y,\qquad
 \nabla_e(X\wedge e)=-X\wedge(Y+\nu).
\]
Thus $X\wedge Y$ and $X\wedge\nu$ belong to $\mathcal H$. Differentiating $X\wedge Y$ gives
$Y\wedge T\Sigma$, and $\nabla_e(Y\wedge e)=-Y\wedge\nu$. Now \eqref{incidencebrackets} gives
$\mathcal H=\so(\T)$.

In coordinates $x^i,y^i$ the three-plane distribution of \cite[Remark~5.1]{ALN20} used in
Section~\ref{sec:irrrealisations} is the common kernel of
\[
 dy^1+x^2dx^3,\quad dy^2+f dx^1,\quad dy^3+x^1dx^2,\qquad
 f=x^3+x^1x^2+(x^2)^2+(x^3)^2.
\]
The obstruction tensor has rank three by \cite[p.~433]{LL17}.

\begin{lem}[Perturbations of a hyperquadric]\label{irr:CR}
Fix $m\ge2$ and signs $\epsilon_i=\pm1$, $1\le i<m$. Consider the family of real-analytic
hypersurfaces in $\C^m$ given by
\[
 N_t=\left\{(z,w):\ \operatorname{Im}w-\sum_{i=1}^{m-1}\epsilon_i|z^i|^2=t\,|z^1|^{2(m+2)}\right\}.
\]
In a neighbourhood of $0$ the Levi form of $N_t$ is non-degenerate of the prescribed signature.
For all sufficiently small $t\ne0$ the CR obstruction of $N_t$ does not vanish at $0$.
\end{lem}
\begin{proof}
Write $r_0=\operatorname{Im}w-\sum_i\epsilon_i|z^i|^2$ and use homogeneous coordinates
$z^i=\zeta^i/\zeta^0$, $w=\zeta^m/\zeta^0$. Then $R_0=|\zeta^0|^2r_0$ is a non-degenerate
Hermitian quadratic form. For a defining function $r$ put $R=|\zeta^0|^2r$ and
\[
J(r)=\frac{\det(\partial_A\partial_{\bar B}R)}
              {\det(\partial_A\partial_{\bar B}R_0)} .
\]
Once the sign of $r$ has been fixed, $J(r)=1+O(r^{m+1})$ determines $r$ modulo $O(r^{m+2})$. Up
to a non-zero constant the CR obstruction is the boundary value of $(J(r)-1)/r^{m+1}$ (see
\cite{Fef76}, \cite[Introduction and (4.11)]{Gra87} and \cite[Section~3]{GH08}).

Choose the normalised $r_t$ smoothly in $t$, with $r_0$ as above, and write
$J(r_t)=1+R_t^{m+1}\Psi_t$. Let $\Delta_0$ be the complex Laplacian of the Hermitian form $R_0$.
Since $\Psi_0=0$, differentiation of the determinant gives
\[
 \Delta_0\dot R=R_0^{m+1}\dot\Psi,\qquad
 \dot R=-|\zeta^0|^{-2m-2}|\zeta^1|^{2m+4}+R_0H ,
\]
where the second identity follows by differentiating the boundary equation and $H$ has bidegree
$(0,0)$.

For $F$ of bidegree $(b,b)$ the product rule and homogeneity give
\[
 \Delta_0^k(R_0F)=R_0\Delta_0^k F+k(m+2+2b-k)\Delta_0^{k-1}F .
\]
Thus $\Delta_0^{m+2}(R_0H)$ vanishes on $R_0=0$. Applying the same identity successively to
$R_0^j\dot\Psi$, with $k=j$ and $b=j-m-2$, gives at $\zeta=(1,0,\ldots,0)$
\[
 (-1)^{m+1}((m+1)!)^2\dot\Psi
 =\Delta_0^{m+2}\dot R=-(-\epsilon_1)^{m+2}((m+2)!)^2 .
\]
Indeed only the $\zeta^1$-derivatives contribute there. The obstruction therefore has non-zero
derivative at $t=0$, while the Levi form at the origin is independent of $t$.
\end{proof}

\begin{prop}\label{irr:sp}
For $r,s\ge1$ there is a real-analytic Ricci-flat metric with holonomy algebra $\sprm(r,s)$ and
a concurrent vector field $E$ which is non-zero and null at some point. The same construction in
definite signature gives a Riemannian cone with holonomy algebra $\sprm(l)$ for every $l\ge2$.
\end{prop}
\begin{proof}
Write $l=r+s$. On the right quaternionic vector space $\mathbb H^{l+1}$ take the real part of
the Hermitian form with diagonal entries $\sigma_j=\pm1$. Let $I_\alpha$ be right multiplication
by $i,j,k$, respectively, and $A$ left multiplication in the individual coordinates by $w_j i$,
with
\[
                          (w_1,\ldots,w_{l+1})=(1,2,1,\ldots,1).
\]
Left and right multiplication commute and $A$ is skew. For the hyperk\"ahler quotient by the
flow of $A$ (cf.\ \cite{HKLR87}) take
\[
 \mu_\alpha(x)=\tfrac12(I_\alpha Ax,x),\qquad Z=\{x:\mu_1(x)=\mu_2(x)=\mu_3(x)=0,\ (Ax,Ax)\ne0\}.
\]
The equations $\mu_\alpha(x)=0$ amount to $\sum_j\sigma_jw_j\bar x_j i x_j=0$. Thus at least two
coordinates are non-zero on $Z$. Since the weights are pairwise coprime the circle acts freely.
The gradients $I_\alpha Ax$ of $\mu_\alpha$ are mutually orthogonal of square norm $(Ax,Ax)$.
Thus $Z$ is regular and the horizontal space at $x$ is $(Ax\,\mathbb H)^\perp$. For invariant
horizontal fields $U,V$ the horizontal part of the ordinary derivative $D_U V$ induces the
covariant derivative on $Z/S^1$ by metric compatibility and torsion-freeness. Since the
horizontal projection commutes with each $I_\alpha$, the quotient is pseudo-hyperk\"ahler and
hence Ricci-flat. The position field is horizontal and invariant and induces a field $E$ with
$\widetilde\nabla E=\mathrm{id}$ and $(E,E)=(x,x)$.

Take $\sigma_1=\sigma_2=1$ and $r+1$ positive signs altogether, allowing $s=0$. At
$x_*=(\sqrt2\,j,1,0,\ldots,0)\in Z$ we have $(Ax_*,Ax_*)=6$. The quotient has signature
$(4r,4s)$ near $[x_*]$ and its tangent space there is
\[
             E\mathbb H\oplus\bigoplus_{a=3}^{l+1}e_a\mathbb H .
\]
Here $e_a$ are the coordinate vectors. On $\langle e_a,I_1e_a\rangle$ the Hessians
$(I_\alpha A\,\cdot,\cdot)$ of the moment functions restrict to minus the metric for $\alpha=1$
and to zero otherwise. The Gauss equation gives sectional curvature $1/6$ on $Z$. Since
$(D_{e_a}(I_1e_a),Ax_*)=-(I_1e_a,Ae_a)=-\sigma_a$ for horizontal extensions, the submersion
formula adds $3/6$ on the quotient.

The independent changes of sign of the coordinates $a\ge3$ induce isometries fixing $[x_*]$.
Thus $R_a=R(e_a,I_1e_a)$ preserves $e_a\mathbb H$ and is invertible there, being quaternionic
linear and non-zero on this line. By Ambrose--Singer the holonomy algebra contains
\[
 T_u=(\widetilde\nabla_u R)(e_a,I_1e_a)\qquad (u\in e_a\mathbb H).
\]
Differentiating $R(\cdot,\cdot)E=0$ gives $T_u E=-R_a u$. Conjugation by the $a$-th sign change
sends $T_u$ to $-T_u$ and all the others fix it. Hence only the off-diagonal block between
$E\mathbb H$ and $e_a\mathbb H$ can occur. Such a skew quaternionic-linear map is determined by
its value on $E$, so we obtain the whole block.

Varying $a$ gives the whole $(-1)$-eigenspace $\mathfrak m$ of conjugation by reflection in
$E\mathbb H$. By the Jacobi identity $\mathfrak m+[\mathfrak m,\mathfrak m]$ is a non-zero ideal
of $\sprm(r,s)$ and hence the whole algebra.

For $s=0$ we obtain a Riemannian cone with compact link $(Z\cap S^{4l+3})/S^1$
(cf.\ \cite[Section~5 and Theorem~E]{BGM94}). Otherwise take $\sigma_3=-1$. The arc
\[
 x(t)=(\sqrt2\cos t\,j,1,\sqrt2\sin t,0,\ldots,0),\qquad 0\le t\le\pi/3,
\]
satisfies the moment equations and $(Ax,Ax)=4+2\cos(2t)>0$. Along this curve $(E,E)=1+2\cos(2t)$
has a simple zero at the endpoint. Thus $E$ is non-zero and null there. Analyticity preserves
the holonomy algebra on restriction to a neighbourhood of this point \cite[Ch.~II,
Theorem~10.8]{KN63}.
\end{proof}

\subsection{Ricci-flat cones}\label{app:definite}
Consider the complexification of the real-analytic Ricci-flat cone of
Section~\ref{sec:irrrealisations} with holonomy algebra $\mathfrak a$. The holomorphic
Levi-Civita connection is torsion-free and preserves the real part $\widetilde g$ of the complex
metric. Analytic continuation and $\tr_{\mathbb R}=2\operatorname{Re}\tr_\C$ give
$\Ric_{\widetilde g}=0$. At a real point the curvature derivatives extend complex-multilinearly.
Evaluating with one argument multiplied by $i$ gives the imaginary multiples of their real
values, so the span over $\mathbb R$ is $(\mathfrak a\otimes\C)_{\mathbb R}$. Analyticity gives
this holonomy algebra throughout the connected complexification (cf.\ \cite[Proposition~2.4,
Theorem~2.5 and Corollary~2.6]{ACL23}). The real Euler field $E$ is concurrent by the same
continuation.

For $\so(k)$ take the Einstein product of round spheres of dimensions $2$ and $k-3$ with
Einstein constant $k-2$ (Lemma~\ref{def:cones}). For $G_2$ and $\mathrm{Spin}(7)$ take the cones
over the homogeneous nearly K\"ahler flag manifold $\mathrm{SU}(3)/T^2$ and the Berger space
$\mathrm{SO}(5)/\mathrm{SO}(3)$ with the irreducible embedding, respectively (see
\cite[Section~5]{Bry87} and \cite[Sections~7 and~8]{Bar93}).

\begin{lem}\label{def:cones}
For every $d\ge5$ both $\so(d)$ and $\so(d-1,1)$ occur as holonomy algebras of Ricci-flat cones
over Riemannian Einstein products.
\end{lem}
\begin{proof}
Fix $\epsilon\in\{1,-1\}$ and write $d-1=a+b$, $a,b\ge2$. Choose Riemannian space forms of
dimensions $a,b$ so that their product $h$ has Einstein constant $\epsilon(d-2)$. Then
$\epsilon\,dr^2+r^2h$ is Ricci-flat with concurrent vector field $E=r\partial_r$. For vectors
tangent to the base at $r=1$ we have $R(u,v)=R^h(u,v)-\epsilon u\wedge v$. For $u,v$ tangent to
different factors we thus obtain $-\epsilon u\wedge v$. Their brackets give the rotations within
each factor. Now $\nabla E=\mathrm{id}$ and $R(v,w)E=0$ imply
\[
                        (\nabla_uR)(v,w)E=-R(v,w)u .
\]
The right hand sides span $E^\perp$. Together with $\so(E^\perp)$ this gives the full holonomy
algebra.
\end{proof}

\linespread{.979}\selectfont
\section{Lorentzian conformal holonomy}\label{app:loralg}
We prove the three parts of Theorem~\ref{lor:types} in Sections~\ref{sec:lorpositivegeneric},
\ref{sec:lorline} and~\ref{sec:lorplane}, respectively. For Theorem~\ref{uniform} we need only
the stabiliser calculations in Lemmas~\ref{lem:curvblocks}--\ref{lem:weakcentre},
\ref{lem:fixedtranslations} and~\ref{lem:planestabiliser}. These use neither the classification
of the quotients in Theorem~\ref{lorcoupledlist} nor the lists in Theorem~\ref{lor:types}.

After passing to orthogonal sums we determine the list in dimension five and the nilpotent
representations in dimension six. Sections~\ref{app:profiles}--\ref{app:metrics} give explicit
metrics and the curvature calculations for Table~\ref{low:metrics}. The Walker metrics of
Theorem~\ref{lorpositiveocc} realise the algebras in Theorem~\ref{lor:types}(1). The
construction also applies when the orthogonal quotient is indefinite.

\subsection{The curvature of a vector stabiliser}\label{sec:coupledweak}
We shall use the same calculation for an isotropic line in a Lorentzian space and for a totally
isotropic plane in tractor space. In the latter case the translation space has one additional
direction, which may be null.

Let $l,n$ be a null pair, $(l,n)=1$, and $W\ne0$ a non-degenerate subspace orthogonal to the
pair. For a Lie subalgebra $\mathfrak q\subset\mathbb R\oplus\so(W)$ put
$\mathfrak k=\operatorname{pr}_{\so(W)}\mathfrak q$ and $\mathfrak k_*=\mathfrak q\cap\so(W)$.
Represent $(a,A)$ by $a\,l\wedge n+A$. For $B:W\to\mathfrak k$ put
\[
 T_B=\sum_j\epsilon_j B(e_j)e_j,\qquad \tau_B(w)=(T_B,w)
\]
in a pseudo-orthonormal basis with signs $\epsilon_j$. Write $\mathcal P(\mathfrak k)$ for the
weak curvature tensors, i.e.\ the maps satisfying
\[
 (B(u)v,w)+(B(v)w,u)+(B(w)u,v)=0 .
\]
Let $\mathcal P_0(\mathfrak k)=\ker\tau$ in this space and put
\[
 \mathcal P_{\mathfrak q}=\{B\in\mathcal P(\mathfrak k):(\tau_B(w),B(w))\in\mathfrak q\text{ for all }w\in W\}.
\]

\begin{lem}[Curvature of the stabiliser blocks]\label{lem:curvblocks}
Let $F=W\oplus F'$ with $F'$ orthogonal to $W,l,n$, possibly zero or degenerate. We also allow
$W=0$ with $\mathfrak q=0$. In the ambient non-degenerate space we have
\begin{equation}\label{lor:block}
 \K\big(\mathfrak q\ltimes(l\wedge F)\big)
 \cong\K(\mathfrak k_*)\oplus\mathcal P_{\mathfrak q}\oplus S^2_0 F .
\end{equation}
Here $S^2_0 F$ is the kernel of contraction by the restricted metric, even when $F$ is
degenerate. The projections of the curvature values to $\mathfrak q$ span
\[
 \mathcal W(\mathfrak q)=\spn\{(\tau_B(w),B(w)): B\in\mathcal P_{\mathfrak q},\ w\in W\}.
\]
For $\dim F\ge2$ we have
\[
 \Ber_0\big(\mathfrak q\ltimes(l\wedge F)\big)
       =\mathcal W(\mathfrak q)\ltimes(l\wedge F).
\]
\end{lem}
\begin{proof}
Work in the symmetric square of the algebra (cf.\ \cite{Gal10a,Gal10b,Gal15} for $F=W$). Put
$E_l=l\wedge n$, $t(w)=l\wedge w$ and $a\odot b=a\otimes b+b\otimes a$. Exterior multiplication
excludes $E_l\odot\so(W)$ and $t(F')\odot\so(W)$ by the separate components in
$l\wedge n\wedge\Lambda^2 W$ and $l\wedge F'\wedge\Lambda^2W$. Ricci contraction excludes
$E_l^{\otimes2}$ and $E_l\odot t(F')$ by their $l\odot n$ and $l\odot F'$ components.

The rotation part therefore belongs to $\K(\mathfrak k_*)$. The remaining mixed terms have the
form
\[
            \sum_j\epsilon_j\,t(e_j)\odot\big(a(e_j)E_l+B(e_j)\big).
\]
The first Bianchi identity reduces to the cyclic identity for $B$. The anticommutators of $t(w)$
with $E_l$ and with $A\in\so(W)$ are $l\odot w$ and $-l\odot Aw$, respectively, after lowering
an index. Thus the Ricci contraction vanishes precisely for $a=\tau_B$. On $S^2(l\wedge F)$
exterior multiplication vanishes and Ricci contraction is the trace on $F$ times $l^{\otimes2}$.
These conditions suffice, proving \eqref{lor:block}. Inserting a vector in a rotation curvature
tensor gives a weak tensor with zero contraction, so the mixed terms already give the whole
projected span. For $\dim F\ge2$ the images of the off-diagonal products in an orthogonal basis
of $F$ span $l\wedge F$, since we evaluate in the ambient space.
\end{proof}

\begin{lem}[The case without fixed vectors]\label{lem:planeimage}
Let $V$ be indefinite of dimension at least five and Witt index at most two. Let $\h$ act
reducibly and orthogonally indecomposably with $V^\h=0$. If $\h=\Ber_N(\h)$ or
$\h=\Ber_{\rm rad}(\h)$, then $\h$ preserves a totally isotropic plane $U$ and equals
$\pi^{-1}(\pi(\h))$ in \eqref{lor:pi}.
\end{lem}
\begin{proof}
Every invariant line is fixed pointwise by the argument of Lemma~\ref{invlinezero} applied to
generic null vectors in the first case and to generic non-null vectors in the second. Thus the
radical of a proper non-zero invariant subspace is a totally isotropic plane $U$ on which $\h$
acts irreducibly. Each generator maps $U$ into $U\cap Z^\perp$ for the corresponding generic
vector $Z$. Thus the plane action is spanned by singular maps. A solvable irreducible algebra on
a real plane consists of complex scalars in a suitable basis, by Lie's theorem. Hence the action
is non-solvable and contains $\slie(U)$, since every proper subalgebra of $\slie(U)$ is solvable.

Lift $\slie(U)$ to a simple ideal of a Levi factor and take an equivariant Witt splitting,
choosing a dual complement and making it isotropic by complete reducibility. This ideal acts
trivially on the definite space $E=U^\perp/U$. The standard isotypic component of $\pp_U$ is
$U\otimes E$, so that of $\h$ is $U\otimes E'$ for some $E'\subset E$. The induced rotations
preserve $E'$ by the bracket. Thus $(E')^\perp$ in $E$ splits off unless $E'=E$. Brackets now
give $\Lambda^2 U$, so $\h$ contains $\ker\pi=\jj_U$.
\end{proof}

\begin{lem}\label{low:projection}
Let $U$ be a totally isotropic plane with non-zero orthogonal quotient $W$ of arbitrary
signature and $\h=\pi^{-1}(\mathfrak q)$ as in \eqref{lor:pi}. For $(Z,U)\ne0$ we have
\[
    \Ber_0(\h_Z)=\big(\pi^{-1}(\mathcal W(\mathfrak q))\big)_Z,\qquad
    \Ber_N(\h)=\Ber_{\rm rad}(\h)=\pi^{-1}(\mathcal W(\mathfrak q)).
\]
In particular, if $\mathfrak a\subset\pp_U$ satisfies $\mathfrak a=\Ber_N(\mathfrak a)$ or
$\mathfrak a=\Ber_{\rm rad}(\mathfrak a)$, then $\mathfrak q=\pi(\mathfrak a)$ satisfies
\begin{equation}\label{coupledweakcriterion}
                      \mathfrak q=\mathcal W(\mathfrak q).
\end{equation}
\end{lem}
\begin{proof}
For $(Z,U)\ne0$ choose a basis $p,l$ of $U$ with $(Z,p)=1$, $(Z,l)=0$. Complete it to a Witt
splitting with dual basis $q,n$ and $Z=q+cp$, where $2c=(Z,Z)$. This is possible since $q=Z-cp$
is null. Put $e=q-cp$. Then
\[
       \h_Z=\mathfrak q\ltimes\big(l\wedge(W\oplus\mathbb Re)\big).
\]
Indeed $A\in\h_Z$ sends $U$ into $\mathbb Rl$. Its trace on $U$ is its action on $l$, and
$l\wedge e$ sends $p$ to $l$. After subtracting these plane components and the rotation on $W$,
precisely $l\wedge W$ remains.

Since $\dim W+1\ge2$, Lemma~\ref{lem:curvblocks} gives the assertion about $\h_Z$. In particular
both generic spans contain $l\wedge e$. On $U$ these maps span $\slie(U)$ as the line
$\mathbb Rl$ varies over an open set. Both spans are ideals of $\h$, so they contain $\jj_U$.
Indeed, modulo $\Lambda^2U$, brackets of the lifts with $U\otimes W$ give all of $U\otimes W$,
and further brackets give $\Lambda^2U$. The last assertion follows by monotonicity and
$\mathcal W(\mathfrak q)\subset\mathfrak q$.
\end{proof}

For an inverse image, \eqref{coupledweakcriterion} is therefore equivalent to
$\h_Z=\Ber_0(\h_Z)$ for a single $Z$ with $(Z,U)\ne0$. For null $Z$, restriction to
$Z^\perp/\mathbb RZ$ drops the direction $e=Z$. This preserves the projected image of each
curvature tensor since $l\wedge e$ occurs only in the symmetric translation block. The trace on
$U$ becomes the dilation of $U\cap Z^\perp$.

For example, consider the pure scalar quotient, $\h=\pi^{-1}(\mathbb R\oplus0)$. Both generic
spans are $\jj_U$, whereas $\Ber_0(\h)=\h$. Indeed, let $A$ act as $1,0,-1$ on $U,W,U^*$ and
take $0\ne z\in\Lambda^2U$. Since $A\wedge z=0$ and $Az+zA=0$, we have
$A\otimes z+z\otimes A\in\K(\h)$ with $A$ in its image.

\subsection{Positive generic rank}\label{sec:lorpositivegeneric}
We first determine the quotients in Theorem~\ref{lor:types}(1). We use the notation
$\mathcal R_{\rm Riem}$ and $\mathcal S_{\rm w}$ of Section~\ref{sec:lorlist}.

\begin{lem}[Weak curvature on a definite space]\label{lem:weakcentre}
Suppose $W$ is positive definite and $\mathfrak q=\mathcal W(\mathfrak q)$. The projection
$\mathfrak k$ acts by independent factors on its irreducible summands. For $J$ in the centre of
$\mathfrak k$ and $B\in\mathcal P_{\mathfrak q}$ we have
\[
                  \tr(JB(w))=2(JT_B,w).
\]
In particular $\mathfrak k$ is semisimple if the scalar projection of $\mathfrak q$ vanishes.
\end{lem}
\begin{proof}
Taking $u$ in one summand and $v,w$ in another gives $(B(u)v,w)=0$ by the cyclic identity. Thus
each $B(u)$ acts only on the summand containing $u$, and generation gives independence. Sum the
cyclic identity on $e_j,Je_j,w$ over an orthonormal basis. The first two terms each give
$(JT_B,w)$ by centrality and the third gives $-\tr(JB(w))$. If the scalar projection vanishes,
then $T_B=0$ for every such $B$. Hence $J$ is trace-orthogonal to $\mathfrak k$ and therefore
zero by definiteness.
\end{proof}

\begin{thm}[The quotients for definite $W$]\label{lorcoupledlist}
Suppose that $W$ is definite. Then \eqref{coupledweakcriterion} holds precisely in the following
cases.
\begin{enumerate}
\item $\mathfrak q=0\oplus\mathfrak k$, where $\mathfrak k$ is an orthogonal sum of independent
factors in $\mathcal S_{\rm w}$.
\item $\mathfrak q=\mathbb R\oplus\mathfrak k$, where $\mathfrak k$ is an orthogonal sum of
independent factors in $\mathcal R_{\rm Riem}$ and the contraction $B\mapsto T_B$ is non-zero on
the space of weak curvature tensors of at least one factor. Equivalently, at least one of these
factors is an isotropy representation of a non-flat irreducible Riemannian symmetric space.
\end{enumerate}
In both cases $W$ may have a trivial summand. In particular neither the graph of a non-zero
character of $\mathfrak k$ nor the scalar algebra alone occurs.
\end{thm}
\begin{proof}
Take $W$ positive definite and suppose $\mathfrak q=\mathcal W(\mathfrak q)$. The projection
$\mathfrak k$ is a weak Berger algebra, hence a Riemannian holonomy algebra by Leistner's
theorem \cite{Lei07} (see also \cite[Theorem~15]{Gal15}). The summands act independently by
Lemma~\ref{lem:weakcentre}.

For $J$ in the centre of $\mathfrak k$, Lemma~\ref{lem:weakcentre} gives
\[
 \tr(JB(T_B))=2(JT_B,T_B)=0.
\]
Thus $B(T_B)\in[\mathfrak k,\mathfrak k]$ by non-degeneracy of the trace form. Since
$0\oplus[\mathfrak k,\mathfrak k]\subset\mathfrak q$, we obtain
\[
 (|T_B|^2,0)=(|T_B|^2,B(T_B))-(0,B(T_B))\in\mathfrak q
 \qquad(B\in\mathcal P_{\mathfrak q}).
\]
Hence $\mathfrak q=\mathbb R\oplus\mathfrak k$ if some $T_B\ne0$ and
$\mathfrak q=0\oplus\mathfrak k$ otherwise.

Suppose first that $\mathfrak q=0\oplus\mathfrak k$. Then
$\mathcal P_{\mathfrak q}=\mathcal P_0(\mathfrak k)$. On an irreducible factor $W_i$ of
dimension at least four, $\mathcal P_0(\mathfrak k_i)$ is spanned by $R(u,\cdot)$ with
$R\in\K(\mathfrak k_i)$ by \cite[Theorem~1]{Gal10b}. Thus we obtain the list $\mathcal S$ of
Section~\ref{def:sec}. In dimension three write $B(u)v=(Mu)\times v$ in an oriented orthonormal
basis. The cyclic identity gives $\tr M=0$ and $T_B=0$ amounts to symmetry of $M$. For
$M=\operatorname{diag}(1,1,-2)$ we have $B(W_i)=\so(3)$. In dimension two we have $B=bJ$ for a
quarter-turn $J$, so $T_B=Jb^\sharp$ excludes this factor.

For $\mathfrak q=\mathbb R\oplus\mathfrak k$ we have
$\mathcal P_{\mathfrak q}=\mathcal P(\mathfrak k)$. If $\mathfrak k$ is a Riemannian holonomy
algebra, $\mathcal W(\mathfrak q)$ is an ideal by equivariance and projects onto $\mathfrak k$
by insertion in ordinary curvature. Thus a non-zero contraction gives the full sum by the same
trace argument applied to this ideal. By \cite[Table~1]{Gal10b} the irreducible factors with
identically zero contraction are precisely $\su(m),\sprm(m),\mathfrak g_2,\spin(7)$ in
$\mathcal S$, proving (2).
\end{proof}

\begin{proof}[Proof of Theorem~\ref{lor:types}(1)]
Positive generic rank excludes a non-zero fixed vector by Lemma~\ref{invlinezero}. Necessity
follows from Lemmas~\ref{lem:planeimage} and~\ref{low:projection} and
Theorem~\ref{lorcoupledlist}. Conversely, each listed inverse image satisfies \eqref{nullberger}
by Lemma~\ref{low:projection}. It has $\jj(\h)=\jj_U$ and generic rank one by
Lemma~\ref{nullplanespan}. The common kernel of $\pp_{U,+}$ is $U$. By Engel's theorem every
non-zero invariant summand meets $U$ and hence contains $U$ by irreducibility. Thus $\h$ acts
orthogonally indecomposably. The plane is intrinsic as the image of the centre of the radical of
$\jj_U$. Conjugation preserving $U$ acts on the quotient by orthogonal conjugation on $E$, and
every such conjugation lifts.
\end{proof}

Every Riemannian holonomy algebra occurs as the rotation projection. A parallel volume form on
$U$ restricts the factors to $\mathcal S_{\rm w}$. For example $\slie(U)\oplus\so(E)$ extended
by the whole nilradical occurs in dimension three and in every dimension at least five, but not
in dimension four.

\linespread{.986}\selectfont
\subsection{A fixed null vector}\label{sec:lorline}
For a fixed null vector $p$ write $V=\mathbb Rp\oplus W_p\oplus\mathbb Rq$, $(p,q)=1$, and
denote the image of $\h$ in $\so(W_p)$ by $\mathfrak l$. For $X=q+w+cp$ we have
\[
           (A+p\wedge b)X=0\quad\Leftrightarrow\quad b=Aw .
\]
For orthogonally indecomposable $\h$ with $\h=\Ber_N(\h)$ or $\h=\Ber_{\rm rad}(\h)$ this gives
\begin{equation}\label{lorzeroRicBerger}
            \mathfrak l=\Ber_0(\mathfrak l),\qquad
            V^\h=\mathbb Rp\oplus W_p^{\mathfrak l}.
\end{equation}
Since $\h_X$ annihilates $p$ and $X$, pair symmetry reduces the curvature calculation to
$\langle p,X\rangle^\perp\cong W_p$, giving the first equality. Every $\mathfrak l$-fixed vector
is perpendicular to every $Aw$, hence killed by the stabilisers. Conversely
$V^\h\subseteq p^\perp$ by indecomposability.

In the splitting of Section~\ref{sec:normalcomparison} a Ricci-flat scale gives $P=0$ and $p=Y$.
The tractor connection then takes the affine form of \cite[Section~4]{Lei06} and
\cite[Proposition~4.2]{ACL23}. The algebraic argument also applies across zeros of the scale.

\begin{lem}[Translations when the fixed space is an isotropic line]\label{lem:fixedtranslations}
Let $\dim V\ge5$ and let $V$ have Witt index one or two. Among the orthogonally indecomposable
algebras with $V^\h=\mathbb Rp$, those satisfying $\h=\Ber_N(\h)$ or $\h=\Ber_{\rm rad}(\h)$ are
precisely
\[
 \h=\mathfrak l\ltimes W_p,\qquad
 \mathfrak l=\Ber_0(\mathfrak l),\qquad W_p^{\mathfrak l}=0.
\]
In either case $\h=\Ber_N(\h)=\Ber_{\rm rad}(\h)$. Any reducible orthogonally indecomposable
factor of $\mathfrak l$ acts on a Lorentzian space $\mathbb R l\oplus W\oplus\mathbb R n$ as
$\mathfrak q\ltimes(l\wedge W)$ with non-zero scalar projection and $\dim W\ge2$.
\end{lem}
\begin{proof}
By \eqref{lorzeroRicBerger} and Lemma~\ref{splitberger} the factors on $S=W_p$ act
independently. Each factor has dimension at least four since Ricci-flat algebraic curvature
vanishes in lower dimensions, and Theorem~\ref{confcomplete} gives semisimplicity for the
irreducible factors.

Write $t(w)=l\wedge w$ and $E_l=l\wedge n$ for a null pair $l,n$ with $(l,n)=1$. If a reducible
orthogonally indecomposable summand $S_1$ occurs, its algebra $\mathfrak l_1$ preserves an
isotropic line $\mathbb R l$ on which the action is non-trivial. Write
$S_1=\mathbb R l\oplus W\oplus\mathbb R n$. Choose $aE_l+A+t(b)\in\mathfrak l_1$ with $a\ne0$
and $A\in\so(W)$. Since $aI+A$ is invertible, conjugation by $\exp t((aI+A)^{-1}b)$ removes the
translation. The adjoint action of $aE_l+A$ on $t(W)$ and on $\mathbb R E_l\oplus\so(W)$ has
eigenvalues with real parts $a$ and $0$, respectively. Thus $\mathfrak l_1$ is the sum of its
intersections with these spaces. The orthogonal complement in $W$ of the translation subspace
would be an invariant summand. Hence $\mathfrak l_1=\mathfrak q\ltimes t(W)$, with $\dim W\ge2$
by $\mathfrak l=\Ber_0(\mathfrak l)$.

Put $T=\{b\in S:p\wedge b\in\h\}$. If $T\ne S$, take an irreducible $\mathfrak l$-submodule
$L\subset T^\perp$ and let $\widehat L$ be its inverse image in $p^\perp$. Since $p\wedge T$
annihilates $\widehat L$, the action on
\[
              0\longrightarrow\mathbb Rp\longrightarrow\widehat L
                       \longrightarrow L\longrightarrow0
\]
factors through $\mathfrak l$. If $L$ is non-degenerate, its independent factor $\mathfrak l_L$
is semisimple. Since $S^{\mathfrak l}=0$, complete reducibility gives a complement
$\mathfrak l_L\widehat L$ of $\mathbb Rp$ in $\widehat L$. It is invariant under $\mathfrak l$
since $\mathfrak l_L$ is an ideal. Thus $L$ lifts to a proper non-degenerate invariant summand
of $V$.

Otherwise $L$ is totally isotropic by irreducibility, hence a line since $S$ has Witt index at
most one. Its projections to the irreducible factors vanish, so we may take $\mathbb R l=L$ in
$S_1$ above. Replacing the lift of $l$ by $l+cp$ we may assume that $aE_l+A$ acts diagonally on
$\widehat L$. The component mapping $l$ to $p$ has weight $-a$, which does not occur in the
adjoint action on $\mathfrak l$. Hence the lifted line is invariant with non-trivial action,
again a contradiction. Thus $T=S$.

Conversely for the full extension we have $\h_X=\operatorname{Ad}_{\exp(-p\wedge w)}\mathfrak l$
by the stabiliser equation. Under the above isometry, extension by zero on $\langle p,X\rangle$
gives $\Ber_0(\h_X)=\h_X$. As $w$ varies over an open set, differences give
$p\wedge\mathfrak l W_p=p\wedge W_p$ since $(\mathfrak l W_p)^\perp=W_p^{\mathfrak l}=0$. This
argument applies both to null and to non-null $X$. The translations fix precisely $\mathbb Rp$.
An invariant summand meeting $V\setminus p^\perp$ contains $p$ by applying two translations,
then all of $W_p$ and hence all of $V$.
\end{proof}

\begin{proof}[Proof of Theorem~\ref{lor:types}(2)]
By Lemma~\ref{lem:fixedtranslations} it remains to determine the orthogonally indecomposable
factors of $\mathfrak l=\Ber_0(\mathfrak l)$ on $W_p$. The definite ones follow from
Section~\ref{def:sec}. The Lorentzian factor $W_1$ has dimension $d\ge4$. For $d=4$ and
irreducible action use Lemma~\ref{low:weyl}.

Suppose the action is irreducible and $d\ge5$. By Theorem~\ref{confcomplete} each complex simple
ideal has index one. An ideal $\mathfrak s$ of type $A_1$ would have a non-degenerate
four-dimensional support $T=\mathfrak s(W_1)_\C$. The invariant subspace $T\cap\bar T$ is
defined over $\mathbb R$, hence zero by irreducibility. Thus
$\mathfrak s\bar T\subseteq T\cap\bar T=0$, so $T$ and $\bar T$ are orthogonal. Their sum has
real form of signature $(4,4)$, impossible in Lorentzian signature. Thus $\Ber_N$ retains all
the ideals. The list in Theorem~\ref{fullcr} gives the full Lorentzian algebra.

In the reducible case Lemma~\ref{lem:fixedtranslations} gives the full translation space and a
quotient with non-zero scalar projection. By Lemma~\ref{lem:curvblocks} this quotient satisfies
\eqref{coupledweakcriterion}. Theorem~\ref{lorcoupledlist}(2) gives the asserted possibilities.

Conversely, each $\mathfrak l$ in the list satisfies $\mathfrak l=\Ber_0(\mathfrak l)$ by
Section~\ref{def:sec}, Theorem~\ref{confcomplete} (in dimension four any non-zero Weyl tensor
generates the simple Lorentzian algebra under conjugation) and \eqref{lor:block}, where the
images of the tensors in $S^2_0 F$ span the translation space. Apply the converse of
Lemma~\ref{lem:fixedtranslations}. The fixed space $\mathbb Rp$ determines $W_p$ intrinsically
and every isometry of $W_p$ lifts.
\end{proof}

\subsection{A fixed totally isotropic plane}\label{sec:lorplane}
Let $V^\h=U$ be a totally isotropic plane in $V=\mathbb R^{n,2}$. In a Witt splitting
$V=U\oplus E\oplus U^*$ write $\mathfrak k$ for the image of $\h$ in $\so(E)$ and
$\mathfrak n_1$ for the projection of the kernel to $U\otimes E$. Recall that
\[
 [p\wedge e,q\wedge f]=-(e,f)p\wedge q\qquad(p,q\in U,\ e,f\in E).
\]
Put $E_0=E^{\mathfrak k}$ and for a line $\ell\subset U$ let
\[
 L_\ell=\{e\in E:\ell\otimes e\subset\mathfrak n_1\},\qquad
 F_\ell=L_\ell\cap E_0 .
\]

\begin{lem}[Stabiliser of a generic vector]\label{lem:planestabiliser}
Suppose $\h$ acts orthogonally indecomposably and $\h=\Ber_N(\h)$ or $\h=\Ber_{\rm rad}(\h)$. In
a suitable Witt splitting
\begin{equation}\label{lorzeroalgform}
 \h=\mathfrak k\ltimes\big(\mathfrak n_1\oplus[\mathfrak n_1,\mathfrak n_1]\big).
\end{equation}
The algebra $\mathfrak k$ is semisimple and acts by independent factors $\mathfrak k_i$ on the
non-trivial irreducible summands $E_i$ of $E$. Write
$\mathfrak n_{1,i}=\mathfrak n_1\cap(U\otimes E_i)$, including $i=0$. Each $E_i$ with $i\ne0$
occurs once or twice in $\mathfrak n_1$. Put $\mathcal I=\{i\ne0:\mathfrak n_{1,i}=U\otimes E_i\}$.
Then
\begin{equation}\label{lorzeropencil}
 E_0=\spn_{\ell\ {\rm generic}}F_\ell,\qquad
 L_\ell=F_\ell\oplus\bigoplus_{i\in\mathcal I} E_i,\quad
 \dim L_\ell\ne1\qquad(\ell\ {\rm generic}).
\end{equation}
For generic $X$, null or non-null, contraction with $y=(X,\cdot)|_U$ maps $\mathfrak n_1$ onto
$E$. Up to conjugation by $\exp\mathfrak n_1$ we have, for $\ell=\ker y$,
\begin{equation}\label{lorzerostab}
 \h_X=\mathfrak k\ltimes(\ell\otimes L_\ell),\qquad
 \K(\h_X)\cong\bigoplus_{i\ne0}\K(\mathfrak k_i)
 \oplus\bigoplus_{i\in\mathcal I}\mathcal P_0(\mathfrak k_i)
 \oplus S^2_0 L_\ell .
\end{equation}
\end{lem}
\begin{proof}
Lemmas~\ref{low:projection} and~\ref{lem:weakcentre} give the assertions about $\mathfrak k$
since $\pi(\h)=0\oplus\mathfrak k$. Choose a Witt splitting invariant under a Levi factor. If
the kernel of $\h\to\mathfrak k$ misses $\Lambda^2U$, it is the graph of an invariant map
$\mathfrak n_1\to\Lambda^2U$. The map is supported on $\mathfrak n_{1,0}$ and can be removed by
conjugation in $\exp(U\otimes E_0)$ since the bracket pairing there is non-degenerate. Thus the
kernel is $\mathfrak n_1\oplus Z$ with $Z\subset\Lambda^2U$.

By independence the non-trivial $E_i$ are pairwise inequivalent, so
$\mathfrak n_1=\bigoplus_{i\ge0}\mathfrak n_{1,i}$. Each $E_i$ with $i\ne0$ occurs since
otherwise it splits off orthogonally. On a single copy contraction with generic $y$ is an
isomorphism by Schur's lemma. This gives the formula for $L_\ell$.

The covector $y$ varies freely also for null $X$, since the null equation determines just one
coordinate in $U$. For $A\in\h_X$ the $E_0$-component of $AX=0$ forces the mixed part on $E_0$
into $\ell\otimes F_\ell$. By either generation hypothesis these spaces span
$\mathfrak n_{1,0}$. Hence the $F_\ell$ span $E_0$ since their common orthogonal complement in
$E_0$ is fixed. Omitting one generic line does not change the span by continuity. As contraction
with $y$ maps $\ell'\otimes F_{\ell'}$ onto $F_{\ell'}$ for $\ell'\ne\ell$, it is onto also on
the trivial summand.

Thus $\exp\mathfrak n_1$ can remove the $E$-component of $X$. Now the central component of a
stabiliser element is zero and its mixed component lies in $\ell\otimes L_\ell$. This gives the
first formula in \eqref{lorzerostab}. Conjugating back introduces central terms only in
$[\mathfrak n_1,\mathfrak n_1]$, so generation gives \eqref{lorzeroalgform}. For the second
formula take $Y\in U$ with $(X,Y)=1$ and work on $\langle X,Y\rangle^\perp$. Split off the $E_i$
with $i\ne0$ outside $\mathcal I$ and $E_0\ominus F_\ell$, and apply Lemma~\ref{lem:curvblocks}
with zero dilation to the remaining block. If $\dim L_\ell=1$, then $L_\ell=F_\ell$ and
$\mathcal I=\varnothing$. Since $S^2_0L_\ell=0$, only the curvature tensors with values in
$\mathfrak k$ remain in \eqref{lorzerostab}. As $\mathfrak k$ acts trivially on $E_0$,
conjugating back cannot introduce any component in $U\otimes E_0$. This contradicts generation
since $0\ne\ell\otimes F_\ell\subseteq\mathfrak n_{1,0}$.
\end{proof}

On $E_0$ use the pencil of Theorem~\ref{lor:types}(3). For $\ell=\mathbb R(ap_0+bp_1)$ we have
$F_\ell=\ker(aB_0+bB_1)$.

\begin{lem}\label{lem:planepencil}
The first condition in \eqref{lorzeropencil} is equivalent to surjectivity of $aB_0+bB_1$ for
every $(a,b)\in\C^2\setminus\{0\}$ after complexification. It implies
\[
       \mathfrak n_{1,0}=\spn_{\ell\ {\rm generic}}\ell\otimes F_\ell .
\]
The dimension of $F_\ell$ is then constant, equal to the number of right singular blocks.
\end{lem}
\begin{proof}
In the Kronecker decomposition \cite[Chapter XII]{Gan59} a regular or left singular block
contributes no generic kernel in its columns and fails surjectivity somewhere over $\C$. A left
block without columns is excluded by joint surjectivity. On a right block of index $d\ge0$ the
pencil is everywhere onto and the kernel for $\ell_t=\mathbb R(-tp_0+p_1)$ is generated by
\[
                  w(t)=e_0+te_1+\cdots+t^de_d
\]
in a column basis. The coefficients of $w(t)$ span the columns, and the $d+2$ coefficients of
$(-tp_0+p_1)\otimes w(t)$ are independent in the $2(d+1)-d$ dimensional kernel of $B$ on this
block. Evaluation on any open interval gives the same spans.
\end{proof}

\begin{proof}[Proof of Theorem~\ref{lor:types}(3)]
By Lemma~\ref{lem:planepencil} the pencil conditions in (3) are equivalent to
\eqref{lorzeropencil}. Indeed $\dim L_\ell=\dim F_\ell+\sum_{i\in\mathcal I}\dim E_i$ and each
$E_i$ in this sum has dimension at least three.

Suppose $\h=\Ber_N(\h)$. By Lemma~\ref{lem:planestabiliser}, whenever $E_i$ occurs only once in
$\nn_1$, contraction with a generic covector on $U$ identifies $\nn_{1,i}$ with $E_i$. Choosing
such a covector simultaneously for all these summands as the first coordinate on $U$, we obtain
the asserted graph representations. Theorem~\ref{lorcoupledlist}(1) gives
$\mathfrak k_i\in\mathcal S_{\rm w}$. If $\nn_{1,i}$ is the graph of $\varphi_i$, only
$\K(\mathfrak k_i)$ contributes to the rotation projection in \eqref{lorzerostab}, independently
of $\ell$. Thus $\mathfrak k_i=\Ber_0(\mathfrak k_i)$, giving $\mathcal S$ by
Section~\ref{def:sec}.

Conversely, for the proposed data contraction with generic $y$ is onto by \eqref{lorzeropencil}
and the graph description. Thus the stabiliser calculation \eqref{lorzerostab} applies. The
curvature values project onto all rotations by the choice of factors and
Theorem~\ref{lorcoupledlist}(1). Since $\dim L_\ell\ne1$, the images of $S^2_0 L_\ell$ span
$\ell\otimes L_\ell$. Hence $\Ber_0(\h_X)=\h_X$ for generic $X$. The span of these stabilisers
is an ideal. Modulo the centre it contains every non-trivial mixed module by bracketing with
$\mathfrak k$. On $E_0$ the spaces $\ell\otimes F_\ell$ span $\mathfrak n_{1,0}$ by
Lemma~\ref{lem:planepencil}. Brackets give $[\mathfrak n_1,\mathfrak n_1]$, proving
$\h=\Ber_N(\h)$.

If the bracket vanishes, $\mathcal I=\varnothing$ and $E_0=0$. Indeed, if
$\nn_{1,i}=U\otimes E_i$ for some $i\ne0$, then
$[p_0\wedge e,p_1\wedge e]=-(e,e)p_0\wedge p_1\ne0$ for $0\ne e\in E_i$. If $E_0\ne0$, a
non-zero local section of the kernel of the pencil has non-orthogonal values at nearby distinct
lines, again giving a non-zero bracket. The graph brackets are given up to sign by
$\varphi_i-\varphi_i^*$. Hence each $\varphi_i$ is self-adjoint and therefore scalar, giving
$\ell_i\otimes E_i$. For at most two distinct lines, dual null pairs along them give an
orthogonal splitting.

In all remaining cases the nilpotent ideal has common kernel $U$. The mixed maps have no common
kernel on $E$, and on $U^*$ either a non-zero central bivector is injective or the $\ell_i$ span
$U$. By Engel's theorem every non-zero invariant summand meets $U$. A proper orthogonal
decomposition would therefore split $U$ into two lines. A skew endomorphism of rank two
preserving the decomposition has image in one summand since both restrictions have even rank.
This excludes a non-zero element of $\Lambda^2U$, whose image is $U$. If
$[\mathfrak n_1,\mathfrak n_1]=0$, apply the same observation to $l_i\wedge e$ for
$0\ne l_i\in\ell_i$ and $0\ne e\in E_i$. Each $\ell_i$ would have to be one of the two lines,
whereas there are at least three.

Finally every conjugacy preserves $U=V^\h$, hence acts on the data through $\mathrm{GL}(U)\times\mathrm O(E)$. The unipotent radical leaves the mixed module modulo the centre unchanged. Conversely these transformations lift by the dual action on $U^*$. An element $\left(\begin{smallmatrix}a&b\\c&d\end{smallmatrix}\right)\in\mathrm{GL}(U)$ sends the graph of $\varphi_i$ to the graph of $(c+d\varphi_i)(a+b\varphi_i)^{-1}$ whenever defined.
\end{proof}

\begin{rema}\label{app:pencilmetric}
Kronecker equivalence allows arbitrary changes of basis in the column space $E_0$. Orthogonal
conjugacy requires an isometry there, while still allowing a change of basis in $U$. Thus the
minimal indices determine the pencil up to Kronecker equivalence but need not determine the
represented algebra up to orthogonal conjugacy, as both families in Proposition~\ref{lor:six}
illustrate.

Fix the minimal indices of the pencil $aB_0+bB_1$ and let $E_K,C_K,B_K$ denote the column space,
row space and canonical homogeneous pencil. Put
$\mathfrak n_{1,K}=\ker(B_K:U\otimes E_K\to C_K)$. The additional metric datum is a positive
definite form $G_K$ on $E_K$. Two such forms give equivalent represented pencils precisely if
there are $g\in\mathrm{GL}(U)$ and $T\in\mathrm{GL}(E_K)$ with
\[
 (g\otimes T)\mathfrak n_{1,K}=\mathfrak n_{1,K},\qquad T^*G'_K=G_K.
\]
Equivalently the first equation is $B_K(gp\otimes Te)=S B_K(p\otimes e)$ for an invertible row
map $S$. This criterion is necessary by passage to the quotient of the represented mixed module,
and sufficient by the isometry of column spaces. The same $g$ must also carry the graphs of the
$\varphi_i$ to the corresponding graphs. A change of homogeneous coordinates on $U$ preserves
the degrees of the polynomial kernel vectors and hence the minimal indices. The Kronecker blocks
need not be mutually orthogonal for the column metric.

When the quotient has dimension two and $\nn_{1,i}=U\otimes E_i$ for every $i\ne0$,
Proposition~\ref{lor:determinant} gives the complete metric invariant, the spectrum of the
determinant form up to scale.
\end{rema}

The graph and pencil conditions refine the fixed-plane alternative for affine extensions in
\cite[Theorem~1.3]{ACL23}.

\subsection{Orthogonal decompositions}\label{sec:radialproof}

\begin{prop}[Orthogonally indecomposable factors of Witt index at most two]\label{lorradial}
The non-zero orthogonally indecomposable representations of Witt index at most two with
$\mathfrak a=\Ber_{\rm rad}(\mathfrak a)$ have dimension $d\ge5$. They are precisely
\begin{enumerate}
\item in definite signature, the members of $\mathcal S$ of dimension at least five,
\item in index one, the full orthogonal algebra and the extensions in
Theorem~\ref{definiteclassification}(3),
\item in index two, $\so(d-2,2)$, $\su(m,1)$ for $d=2m+2$, $m\ge2$, and the three reducible
types in the table of Section~\ref{sec:lorlist} with $n=d-2$.
\end{enumerate}
\end{prop}
\begin{proof}
For a generic non-null vector $X$ the curvature tensors in $\K(\mathfrak a_X)$ restrict to
Ricci-flat algebraic curvature tensors on $X^\perp$. Since these vanish in dimension at most
three, we have $d\ge5$.

In definite signature the assertion follows from Theorem~\ref{confcomplete} and the real factors
listed before Theorem~\ref{fullcr}. In indefinite signature we have
$\Ber_{\rm rad}(\mathfrak a)=\Ber_N(\mathfrak a)$ by Proposition~\ref{lor:radialequality}. Thus
(2) follows from Theorem~\ref{definiteclassification} and (3) from
Theorem~\ref{confclassification} and Appendices~\ref{sec:coupledweak}--\ref{sec:lorplane}.
\end{proof}

\begin{cor}[Realisation by Ricci-flat cones]\label{cor:radialcones}
The representations of Proposition~\ref{lorradial} are precisely the non-trivial orthogonally
indecomposable holonomy representations of real-analytic Ricci-flat metric cones of Witt index
at most two. Both radial signs are possible in indefinite signature. In definite signature the
radial sign agrees with the sign of the metric.
\end{cor}
\begin{proof}
In indefinite signature Theorem~\ref{uniform} gives a Ricci-flat metric with the prescribed
holonomy and a concurrent vector field $E$ in a neighbourhood of a point at which $E$ is
non-zero and null. Since $d(\widetilde g(E,E))=2\widetilde g(E,\cdot)$, both signs occur. On
either side, with $r^2=|\widetilde g(E,E)|$, $\widetilde\nabla E=\mathrm{id}$ gives
$\widetilde g=\pm dr^2+r^2h$ and $E=r\partial_r$. Analyticity preserves the holonomy algebra on
restriction.

For a positive-definite factor adjoin a trivial negative line. Theorem~\ref{confcomplete} gives
the conformal Berger criterion for the sum. In the metric of Theorem~\ref{uniform} the line is
parallel and splits off locally as a flat factor. The projection of $E$ onto the Riemannian
factor is concurrent and non-zero at the chosen point since $E$ is non-zero and null. This gives
the required cone. Reversing the metric treats the negative-definite case.

Conversely, on a Ricci-flat cone we have $\iota_E R=0$ for the Euler field $E$. Its components
in a frame parallel along geodesics from any point have derivative the identity there. Thus they
meet the maximum-rank locus on a dense open set. Parallel transport and the Ambrose--Singer
theorem thus give $\mathfrak a=\Ber_{\rm rad}(\mathfrak a)$ for the holonomy algebra
$\mathfrak a$.
\end{proof}

Corollary~\ref{radialberger} now gives the proper sums in Section~\ref{sec:lorlist}, with
uniqueness by Lemma~\ref{lem:uniqueorth}.

\subsection{Dimension five}\label{app:dimfive}
Table~\ref{tab:five} completes the enumeration in Theorem~\ref{lorcomplete}. The first eleven
entries act orthogonally indecomposably on $\mathbb R^{5,2}$. Besides $\so(5,2)$ there are four
with no fixed vector, three with a one-dimensional fixed space and three with a two-dimensional
fixed space, by Theorem~\ref{lor:types}(1)--(3), respectively.

For a pointwise fixed plane, non-zero rotations force $\mathfrak k=\so(3)$ and
$\mathfrak n_1=U\otimes E$. Without rotations there must be at least two right singular blocks
on three columns. A block of index $d$ has $d+1$ columns, so the indices are $(0,0,0)$ or
$(0,1)$. The latter gives a hyperplane defined by a rank-two map $U\to E^*$. An isometry of $E$
takes its image to the first coordinate plane in $E^*$, and we can then choose a basis of $U$
mapping to the first two coordinate covectors. Hence there is just one conjugacy class. The
alternating bracket on this hyperplane has a one-dimensional kernel, giving
$\mathfrak{heis}_5\oplus\mathbb R$. The profiles $A(t)$ and $A(t^2)$ in Section~\ref{sec:waves}
realise this class and $\mathfrak{heis}_7$, respectively (see also
Proposition~\ref{lor:nilwaves}).

By Proposition~\ref{lorradial} there is at most one non-trivial proper factor. The five possible
signatures in the table give $1+1+2+3+7=14$ such entries. Including zero gives $11+14+1=26$.

\begin{table}[!htbp]
\centering
\small
\renewcommand{\arraystretch}{1.04}
\begin{tabular*}{.98\linewidth}{@{\extracolsep{\fill}}clccl@{}}
\toprule
Signature & Lie algebra $\h$ & $V^\h$ & $\dim\h$ & Levi factor\\
\midrule
$(5,2)$ & $\so(5,2)$ & $0$ & 21 & $\so(5,2)$\\
 & $\slie(2,\mathbb R)\ltimes\mathfrak{heis}_7$ & $0$ & 10 & $\slie(2,\mathbb R)$\\
 & $(\slie(2,\mathbb R)\oplus\so(3))\ltimes\mathfrak{heis}_7$ & $0$ & 13 & $\slie(2,\mathbb R)\oplus\so(3)$\\
 & $(\gl(2,\mathbb R)\oplus\so(2))\ltimes\mathfrak{heis}_7$ & $0$ & 12 & $\slie(2,\mathbb R)$\\
 & $(\gl(2,\mathbb R)\oplus\so(3))\ltimes\mathfrak{heis}_7$ & $0$ & 14 & $\slie(2,\mathbb R)\oplus\so(3)$\\
\addlinespace[2pt]
 & $\so(4,1)\ltimes\mathbb R^{4,1}$ & $L$ & 15 & $\so(4,1)$\\
 & $((\mathbb R\oplus\so(2))\ltimes\mathbb R^3)\ltimes\mathbb R^{4,1}$ & $L$ & 10 & $0$\\
 & $\mathfrak{sim}(3)\ltimes\mathbb R^{4,1}$ & $L$ & 12 & $\so(3)$\\
\addlinespace[2pt]
 & $\so(3)\ltimes\mathfrak{heis}_7$ & $U$ & 10 & $\so(3)$\\
 & $\mathfrak{heis}_7$ & $U$ & 7 & $0$\\
 & $\mathfrak{heis}_5\oplus\mathbb R$ & $U$ & 6 & $0$\\
\midrule
$(5,0)$ & $\so(5)$ & $\mathbb R^{0,2}$ & 10 & $\so(5)$\\
$(4,1)$ & $\so(4,1)$ & $\mathbb R^{1,1}$ & 10 & $\so(4,1)$\\
$(3,2)$ & $\so(3,2)$ & $\mathbb R^{2,0}$ & 10 & $\so(3,2)$\\
 & $\slie(2,\mathbb R)\ltimes\mathfrak{heis}_3$ & $\mathbb R^{2,0}$ & 6 & $\slie(2,\mathbb R)$\\
\midrule
$(5,1)$ & $\so(5,1)$ & $\mathbb R^{0,1}$ & 15 & $\so(5,1)$\\
 & $\so(4)\ltimes\mathbb R^4$ & $\mathbb R^{0,1}\perp L$ & 10 & $\so(4)$\\
 & $\su(2)\ltimes\mathbb R^4$ & $\mathbb R^{0,1}\perp L$ & 7 & $\su(2)$\\
\midrule
$(4,2)$ & $\so(4,2)$ & $\mathbb R^{1,0}$ & 15 & $\so(4,2)$\\
 & $\su(2,1)$ & $\mathbb R^{1,0}$ & 8 & $\su(2,1)$\\
 & $(\gl(2,\mathbb R)\oplus\so(2))\ltimes\mathfrak{heis}_5$ & $\mathbb R^{1,0}$ & 10 & $\slie(2,\mathbb R)$\\
 & $\slie(2,\mathbb R)\ltimes\mathfrak{heis}_5$ & $\mathbb R^{1,0}$ & 8 & $\slie(2,\mathbb R)$\\
 & $\so(3,1)\ltimes\mathbb R^{3,1}$ & $\mathbb R^{1,0}\perp L$ & 10 & $\so(3,1)$\\
 & $\mathfrak{sim}(2)\ltimes\mathbb R^{3,1}$ & $\mathbb R^{1,0}\perp L$ & 8 & $0$\\
 & $\mathfrak{heis}_5$ & $\mathbb R^{1,0}\perp U$ & 5 & $0$\\
\midrule
--- & $0$ & $V$ & 0 & $0$\\
\bottomrule
\end{tabular*}
\caption{Conformal holonomy in signature $(4,1)$. The first column gives the signature of the
  non-trivial orthogonally indecomposable factor. In the fixed space of the full representation,
  $L$ denotes an isotropic line and $U$ a totally isotropic plane.}\label{tab:five}
\end{table}

In the seventh row of Table~\ref{tab:five} the algebra $\so(2)$ fixes a line in $\mathbb R^3$
pointwise. Dimension and Levi factor distinguish all entries except the two ten-dimensional
algebras with Levi factor $\slie(2,\mathbb R)$. In signature $(5,2)$ the radical is
$\mathfrak{heis}_7$. On the factor of signature $(4,2)$ the radical contains a dilation acting
non-trivially on the centre of $\mathfrak{heis}_5$ and hence is not nilpotent.
\FloatBarrier

\subsection{Pencils with two rows and nilpotent holonomy in dimension six}\label{app:pencilproof}
We complete the argument of Section~\ref{sec:waves} by recovering the pencil from the
determinant form and the metric on its column space.

\begin{prop}[Pencils with two rows]\label{lor:determinant}
Let $\dim U=2$ and let $W$ be Euclidean. Suppose $M\subset U\otimes W$ has codimension two and
the pencil of the quotient has only right singular blocks. Choose bases of $U$ and of the
quotient and write
\[
 M=\{(u,v):P_1u+P_2v=0\},\qquad
 R(x)=\begin{pmatrix}(P_1x)^{\mathsf T}\\(P_2x)^{\mathsf T}\end{pmatrix},\qquad
 q(x)=\det R(x).
\]
The unordered spectrum of $q$ with multiplicities, up to a common non-zero factor, is a complete
invariant of $M$ under $\mathrm{GL}(U)\times\mathrm O(W)$. Up to sign the possible signatures on
$W/\operatorname{rad}q$ are $(2,2)$ and $(1,2)$, with arbitrary non-zero eigenvalues of the
indicated signs. The alternating form on $M$ induced by the bracket has kernel of dimension two
if $\tr_W q=0$ and is non-degenerate otherwise.
\end{prop}
\begin{proof}
As in Section~\ref{sec:waves}, changing either basis multiplies $q$ by a non-zero scalar, and an
isometry of $W$ preserves its spectrum. The calculation of \eqref{lor:trq} applies to any
codimension-two $M$ with quotient maps $P_1,P_2$. In particular $\omega$ on $M^{\perp_\omega}$
has matrix entry $\tr_W q$ in the basis used there. The kernel of $\omega|_M$ is
$M\cap M^{\perp_\omega}$, which has dimension two if this trace vanishes and is zero otherwise.

For $\ell=[\alpha:\beta]$ put $F_\ell=\ker(\alpha P_1+\beta P_2)$. Thus
$\bigcup_\ell F_\ell=\{q=0\}$.

To prove completeness, put $P=\ker R=\bigcap_\ell F_\ell$. A right block of index $d$ has $d$
rows, so the positive indices sum to two. Removing $P$, which accounts for the zero indices,
leaves just two possibilities. In Kronecker bases the rows of $R$ are $(x_0,y_0),(x_1,y_1)$ for
indices $(1,1)$ and $(x_0,x_1),(x_1,x_2)$ for index~$2$. Thus $R$ identifies $P^\perp$ with all
real $2\times2$ matrices or with the symmetric ones, respectively. The determinant is
non-degenerate on both spaces, so $P=\operatorname{rad}q$.

On $P^\perp$ the projective zero set is therefore a ruled quadric or a conic. The subspaces
$F_\ell\cap P^\perp$ give one ruling of the quadric or all the points of the conic, parametrised
in each case by the left kernel of a rank-one matrix. Equal spectra up to scale give an isometry
identifying the forms up to scale. It may interchange the two rulings. In that case compose with
reflection perpendicular to a unit eigenvector of the target form on $P^\perp$. This preserves
the form and interchanges the rulings. Indeed, every totally isotropic two-plane for the form
meets the reflecting hyperplane in a line and is moved, since it can neither contain the
eigenvector nor lie in its non-degenerate orthogonal complement. In both cases the
parametrisation and its inverse are algebraic. The induced automorphism of $\mathbb P^1$ is
therefore projective. Now Lemma~\ref{lem:planepencil} recovers $M=\spn_\ell\ell\otimes F_\ell$.

Conversely the determinant has signature $(2,2)$ on all real $2\times2$ matrices and $(1,2)$ on
symmetric matrices. By Sylvester's law of inertia any prescribed $q$ of the corresponding
signature on $P^\perp$ is its pullback by a linear isomorphism $R$. Extend $R$ by zero on $P$
and read off $P_1,P_2$ from its rows. Every non-zero complex row combination is onto even on
symmetric matrices. Indeed a change of basis by congruence reduces it to taking the first row.
Thus Lemma~\ref{lem:planepencil} applies.
\end{proof}

\begin{prop}[Nilpotent holonomy in dimension six]\label{lor:six}\label{app:pencilsix}
Up to orthogonal conjugacy the nilpotent Lorentzian conformal holonomy representations in
dimension six consist of six individual classes, including zero, and the following two families.
In each row the complete invariant is the unordered spectrum of $q$ on $\mathbb R^4$ up to a
common non-zero factor.
\[
\renewcommand{\arraystretch}{1.13}
\begin{array}{@{}c@{\qquad}l@{\qquad}l@{\qquad}c@{}}
\toprule
\text{\upshape Minimal indices}&\text{\upshape Spectrum}&\text{\upshape Range}&\text{\upshape Parameters}\\
\midrule
(1,1)&\{\lambda_1,\lambda_2,-\mu_1,-\mu_2\}&\lambda_i,\mu_i>0&3\\
(0,2)&\{0,1,-a,-b\}&0<a\le b&2\\
\bottomrule
\end{array}
\]
In either family the algebra is $\mathfrak{heis}_7$ if the sum of the eigenvalues is non-zero
and $\mathfrak{heis}_5\oplus\mathbb R^2$ otherwise.
\end{prop}
\begin{proof}
By Theorem~\ref{lor:types}(3) a non-zero entry has at least two right singular blocks on
$d=\dim W\le4$ columns, with $4-d$ trivial directions. With $d$ blocks the mixed space is full
($d=2,3,4$). With $d-1$ blocks it is a hyperplane defined by a rank-two map $U\to W^*$, unique
up to equivalence ($d=3,4$). These give five distinct dimensions $2d+1$ and $2d$. For two blocks
on four columns $M$ has codimension two. Proposition~\ref{lor:determinant} gives the spectra in
the table and \eqref{lor:trq} gives the two Lie algebras. Proposition~\ref{lor:nilwaves}
realises every entry.
\end{proof}

\subsection{Plane wave profiles}\label{app:profiles}
We construct a profile of rank two for a prescribed space of translations $M\subset U\otimes W$,
where $W$ is Euclidean. Put
\[
 \ell_t=\mathbb R(-t,1),\qquad F(t)=\{x\in W:\ell_t\otimes x\subset M\}.
\]
Suppose the pencil of the quotient map $U\otimes W\to(U\otimes W)/M$ consists of $r\ge2$ right
singular blocks. By Lemma~\ref{lem:planepencil},
\[
 M=\spn_t\ell_t\otimes F(t),\qquad
 F(t)=\spn\{w_1(t),\ldots,w_r(t)\},\qquad
 w_i(t)=\sum_{j=0}^{d_i}t^j e_{ij},
\]
where the $e_{ij}$ form a possibly non-orthogonal basis of $W$. Choose an integer
$m>\max_i(d_i+1)$ and put
\[
 u(t)=w_1(t),\qquad v(t)=\sum_{i=2}^r t^{(i-2)m}w_i(t),\qquad
 L(t)=\langle u(t),v(t)\rangle .
\]
The components along $e_{10}$ and $e_{20}$ give independence for every $t$. With orthogonal
projections in the given metric take
\[
 A(t)=2\Pi_{\mathbb R u(t)}-\Pi_{L(t)} .
\]
This is real-analytic on $\mathbb R$ by the Gram matrix formula, with non-zero eigenvalues
$1,-1$ and image $L(t)\subset F(t)$. On every non-empty open interval $I$ we have
\[
       M=\spn_{t\in I}\ell_t\otimes\im A(t),\qquad
       W=\spn_{t\in I}\im A(t).
\]
Indeed the values of a vector polynomial on $I$ span its coefficients. In $(-t,1)\otimes v(t)$
the blocks occupy disjoint ranges of powers of $t$, and likewise in $v(t)$.
Taking $A(t)=0$ on the additional trivial summand gives the profile used in
Proposition~\ref{lor:nilwaves}.

\subsection{A Walker metric for the prescribed quotient}\label{sec:lorpositive}
We use the weak curvature tensors of Appendix~\ref{sec:coupledweak} to prescribe curvature along
a null geodesic. For the construction of Lorentzian metrics with prescribed Levi-Civita holonomy
see Galaev \cite[Sections~7 and~8]{Gal15}. Here $W$ has arbitrary signature. Write $d=\dim W$
and $*$ for the metric transpose. Set
\begin{equation}\label{lorwalkermetric}
 g=2du\,\eta+(dz,dz),\quad
 \eta=dv+A+\tfrac12 L\,du,\quad L=vf+H,
 \qquad \tfrac12 d_z A(w,w')=(\mathsf B w,w').
\end{equation}
Here $A$ is a transverse one-form and $A,f,H$ depend on $u,z$. In the frame $(l,E,m)$ dual to
$(\eta,dz,du)$ the connection is
\[
 \omega^g=\begin{pmatrix}a&-b^*&0\\0&K&b\\0&0&-a\end{pmatrix},
 \qquad a=\tfrac12 fdu,\qquad K=\mathsf B\,du,\qquad b=\mathsf B\,dz+Vdu,
\]
\[
 V=\partial_u A^\sharp-\tfrac12\nabla_z L+\tfrac12 f A^\sharp.
\]
Indeed $K^*=-K$ and the torsion equations are
$d^K dz+b\wedge du=0$, $d\eta=-a\wedge\eta+b^*\wedge dz$. The curvature entries are
$da,d_z\mathsf B\wedge du$ and $R_b=db+(K+a\,\mathrm{id})\wedge b$. In particular, for
$E_w=\partial_w-A(w)l$,
\[
 R_b(l,m)=-\tfrac12\nabla_z f,\qquad
 R_b(E_w,m)=\partial_w V+\tfrac12 A(w)\nabla_z f
       -(\partial_u\mathsf B+\mathsf B^2+\tfrac12 f\mathsf B)w.
\]
Only the mixed and $m,m$ Ricci components can be non-zero. Taking the trace gives
\begin{align*}
 \Ric(m,E_w)&=\tfrac12\partial_w f-\tau_{d_z\mathsf B}(w),\\
 \Ric(m,m)&=-\tfrac12\Delta_z L+\partial_u\Div_z A+\tfrac12 f\Div_z A
               +(A^\sharp,\nabla_z f)-\tr(\mathsf B^2).
\end{align*}

For an analytic family $B(u)\in\mathcal P_{\mathfrak q}$ choose
\[
 \mathsf B=B(u)(z),\qquad A(w)=\tfrac23(\mathsf B z,w),\qquad
 f=2\tau_{B(u)}(z).
\]
By the weak Bianchi identity the transverse two-form $(\mathsf B\,\cdot,\cdot)$ is closed in
$z$. Its coefficients are linear, so $A$ is the radial primitive of twice this form. The mixed
Ricci term vanishes. For any analytic covector $\alpha(u)$ and trace-free self-adjoint $S(u)$ we
can arrange
\[
 \Ric=r\,du^2,\qquad r=\alpha(u)(z),\qquad H=(S(u)z,z)+H_3+H_4 .
\]
Indeed $\Delta_z f=0$ and the remaining terms besides $-\tfrac12\Delta_z H$ in $\Ric(m,m)$ are
linear or quadratic in $z$. Solve for the homogeneous terms $H_3,H_4$ by fixed right inverses of
$\Delta_z$, which is onto in each degree by duality with multiplication by the non-zero metric
polynomial.

Along $v=z=0$ the metric frame is parallel. The curvature on $(E_w,m)$ there has projection
$(\tau_{B(u)}(w),B(u)(w))$ and translation component $-S(u)w$. Suppose
$\mathfrak q=\mathcal W(\mathfrak q)$. By polynomial interpolation choose $B(u)$ to take the
values of a basis of $\mathcal P_{\mathfrak q}$ at distinct parameters. The induced connection
on the null line and the orthogonal quotient,
\[
                 d+(\tau_{B(u)}(z),B(u)(z))\,du ,
\]
then has holonomy $\mathfrak q$ by Ambrose--Singer. For $d\ge2$ prescribe at a further parameter
$u_2$ the values $B=\alpha=0$ and $S$ invertible, for instance diagonal with entries
$1,\ldots,1,1-d$ in a pseudo-orthonormal basis. Thus the translation components $-S(u_2)w$ range
over $W$. In particular $\alpha\equiv0$ gives a Ricci-flat metric with Levi-Civita holonomy
$\mathfrak q\ltimes(l\wedge W)$ for $d\ge2$.

\begin{thm}[Geometric realisation for totally isotropic two-plane reductions]\label{lorpositiveocc}
Let $V=U\oplus W\oplus U^*$ with $\dim U=2$, $W$ non-degenerate and $n=2+\dim W\ge3$. For
$\mathfrak q\subseteq\mathbb R\oplus\so(W)$ the inverse image $\pi^{-1}(\mathfrak q)$ under
\eqref{lor:pi} occurs as normal conformal tractor holonomy if and only if
\eqref{coupledweakcriterion} holds. It is realised by a real-analytic Walker metric with a
straight Ricci-flat extension of the same holonomy. We have
$\jj(\pi^{-1}(\mathfrak q))=\jj_U=\slie(U)\ltimes((U\otimes W)\oplus\Lambda^2U)$. For definite
$W$ the possible quotients are precisely those in Theorem~\ref{lorcoupledlist}.
\end{thm}
\begin{proof}
Necessity follows from Theorem~\ref{berger} and Lemma~\ref{low:projection}, and the ideal
assertion from Lemma~\ref{nullplanespan}. Conversely, use the preceding metric. In the
interpolation prescribe $B=S=0$ and $\alpha=\alpha_*\ne0$ at two additional distinct parameters
$u_0,u_1$.

Write $P_l=Z(l)$, $N=Z(m)$. The plane $\mathcal U=\langle Y,P_l\rangle$ is parallel, with
connection matrix
\[
                 \begin{pmatrix}0&-1\\ r/d&f/2\end{pmatrix}du ,
\]
since $P=(r/d)du^2$ and $Dl=a\otimes l$ for the Levi-Civita connection $D$. On
$\mathcal U^\perp/\mathcal U$ the classes of $Z(E_w)$ have connection $d+K$. The quotient
holonomy is therefore exactly $\mathfrak q$ by the preceding calculation.

Along $v=z=0$ we have $P=0$, so $Y,N$ and $Z(E_w)$ are parallel, while $\nabla_u P_l=-Y$ and
$\nabla_u X=N$. At $u_0,u_1$ the metric curvature vanishes. Since $P=(r/d)du^2$, the Cotton
component on $(E_w,m)$ is, up to sign, $\alpha_*(w)P_l\wedge X/d$. Transporting to $u=0$ along
the geodesic, we obtain by Ambrose--Singer
\[
                     (P_l-u_iY)\wedge(X+u_iN)\in\h,\qquad i=0,1 .
\]
On $U$ these are non-zero nilpotents with distinct kernels. In a basis adapted to the two
kernels they are opposite elementary matrices up to scale and hence generate $\slie(U)$. For
$d\ge2$ the Cotton term vanishes at $u_2$ and the Weyl term gives $(P_l-u_2Y)\wedge Z(W)$ after
transport. Bracketing with $\slie(U)$ gives $U\otimes W$, and further brackets give $\Lambda^2U$.

For $d=1$ we have $\mathfrak q=0$. Take $B=S=0$ and $\alpha=\alpha_*$ constant. The Weyl tensor
vanishes identically and the Cotton component gives a curvature map of rank one with image in
$\mathcal H^1$. Since $\jj_U$ has generic rank one, Proposition~\ref{movingsaturation}(2)
applied to the parallel algebra $\jj_U$ gives $\jj_U\subset\h$.

This proves equality for the normal tractor connection.

For the ambient equations of null Ricci Walker metrics see \cite[Section~4]{ALLN24}. Here we
obtain a straight Ricci-flat extension by taking $g_\rho=g+2\rho rdu^2/(n-2)$ in ambient normal
form. Since $\Delta_z r=0$, we have $\Ric(g_\rho)=\Ric(g)$. Writing
$g'_\rho=\partial_\rho g_\rho$ we obtain
\[
 \tr_{g_\rho}g'_\rho=0,\qquad (g_\rho^{-1}g'_\rho)^2=0,\qquad g''_\rho=0,\qquad \Div_{g_\rho}g'_\rho=0,
\]
since $\nabla du=\tfrac12 f\,du\otimes du$, $du$ is null and $l(r)=0$. Thus the tangential,
mixed and radial Ricci equations in \cite{FG12} all vanish. In coordinates $R=s\rho$ the metric
and Euler field are
\[
 G=2ds\,dR+s^2g+\frac{2sRr}{n-2}du^2,\qquad
 \mathcal E=s\partial_s+R\partial_R.
\]
Homogeneity and $\mathcal E^\flat=d(sR)$ give $\nabla^G\mathcal E=1$. The parallel totally
isotropic plane has frame $p_0=\partial_R$, $p_1=s^{-1}\partial_v$; direct differentiation gives
\[
 \nabla^G p_0=\tfrac r{n-2}du\otimes p_1,\qquad
 \nabla^G p_1=-du\otimes p_0+\tfrac f2du\otimes p_1.
\]
The classes of $s^{-1}(\partial_a-A_a\partial_v)$ give a pseudo-orthonormal frame of the
orthogonal quotient with connection $d+\mathsf Bdu$ (radial scaling cancels the $ds/s$ term).
Hence the ambient upper bound is the same inverse image. The lower bound already holds on the
cone $R=0$, proving equality of the two holonomies.
\end{proof}

\subsection{Curvature of the low-dimensional examples}\label{app:metrics}
We use the notation of Table~\ref{low:metrics}. In the three-dimensional product the surface has
Gauss curvature $-2-4x^2$, whence
\[
 P=-(1+2x^2)(dt^2+dx^2+e^{2x^2}dy^2),\qquad C(\cdot,\partial_x,\partial_t)=-4x\,dt.
\]
For the three-dimensional pp-wave we have $P=-3x\,du^2$, so the Cotton tensor is non-zero. Since
$\partial_v$ is parallel and $P^\sharp$ takes values in $\mathbb R\partial_v$, the tractor plane
$\langle Y,Z(\partial_v)\rangle$ is parallel.

For the spherically symmetric metrics put $s=1/r$ and $F=s^2f$. Then
\[
 r^{-2}g_{m,Q,\Lambda}=h+g_{S^2},\qquad h=-F\,dt^2+F^{-1}ds^2,\qquad
 K_h=-\tfrac12 F''=-1+6ms-6Q^2s^2.
\]
The area form of the sphere is an eigenvector of the Weyl operator with eigenvalue $(1+K_h)/3$.
This is non-zero on a dense open set since $m\ne0$. For $Q=0$ we have $\Ric=\Lambda g$ in the
original scale.

For $Q\ne0$ we use the formula for the Bach tensor of a product of surfaces \cite[(31)]{DS00}.
Its restriction to the first factor has trace-free part proportional to $(D_h^2K_h)_0$ with
non-zero coefficient. Since $D_h^2s=\tfrac12 F'h$, we have
\[
 (D_h^2K_h)_0=-12Q^2(ds^2)_0\ne0.
\]

For $g_H$ and $w_H$ put $a=0$ and $a=1$, respectively, and write $K=\partial_v$,
$\Delta=\partial_x^2+\partial_y^2$. The formulae in Appendix~\ref{sec:lorpositive} give
\[
 DK=ay\,du\otimes K,\qquad \Ric=\rho\,du^2,\qquad
 \rho=4a^2x^2-\tfrac12\Delta H .
\]
Indeed, in \eqref{lorwalkermetric} put $z=(x,y)$, $A=ax^2dy$ and $f=2ay$. Then $\mathsf B$ is
$ax$ times rotation through $\pi/2$. In the mixed Ricci term $\tau_{d_z\mathsf B}=a\,dy$ cancels
$\tfrac12d_zf$, whereas $(A^\sharp,\nabla_zf)=2a^2x^2=-\tr(\mathsf B^2)$.

The tractor plane $\mathcal U=\langle Y,Z(K)\rangle$ is parallel. In the indicated frame we obtain
\[
 \nabla^{\mathcal U}=d+\begin{pmatrix}0&-1\\ \rho/2&ay\end{pmatrix}du,\qquad
 R^{\Lambda^2\mathcal U}=a\,dy\wedge du .
\]
For $a=0$ the classes of $Z(\partial_x),Z(\partial_y)$ in $\mathcal U^\perp/\mathcal U$ are
parallel. For $a=1$, $H=2x^4/3$ gives $\rho=0$, so $Y$ is parallel.

In both cases $C=\tfrac12du\otimes(d\rho\wedge du)$. Since $R^g(K,\cdot)K=0$ and
$P=\tfrac12\rho\,du^2$, we have $W(K,\cdot,K,\cdot)=0$. Hence only the divergence of $C$
contributes to the Bach tensor. As $d\rho$ is transverse and $Ddu=ay\,du\otimes du$, contraction
gives
\[
  B=\tfrac12\Delta\rho\,du^2,\qquad
  B(w_0)=4\,du^2,\qquad B(g_{x^4})=-6\,du^2 .
\]

For $a=0$ and $H=x^3$ or $H=x^2-y^2$ the trace-free transverse Hessian is not identically zero,
so neither pp-wave is conformally flat. In the first case $D\partial_x=\tfrac32x^2du\otimes K$
and $P=-\tfrac32x\,du^2$. The splitting formula of Section~\ref{sec:normalcomparison} gives
$\nabla(xY+Z(\partial_x))=0$. In the second case $P=0$, so $\nabla Y=0$ and
$\nabla Z(K)=-du\otimes Y$.

\section{Involutivity of the Bianchi tableau}\label{app:uniform}
We first determine the prolongations of the full second Bianchi tableau on $\K(\h)$ for
completely reducible $\h$ and prove the corresponding quadratic identity
(Proposition~\ref{un:resolution} and Lemma~\ref{un:pure}). We shall need both results in the two
cases of Proposition~\ref{un:test}.

In \S\ref{un:cr} we then impose $\iota_xR=0$ and complete the proof in the completely reducible
case. In Witt index at most two we use the invariant flag of \S\ref{un:construction} to restrict
the tableau and obtain the required jets from explicit closed two-forms (\S\ref{un:lor}). In
both cases we conclude by showing that arguments tangent to the null cone suffice to generate
$\h$ (Lemmas~\ref{un:tangent} and~\ref{un:lorend}).

\subsection{Completely reducible representations}\label{un:cr}
We first omit the condition $\iota_xR=0$ and put
\[
  L=\K(\h),\quad \mathsf T=\{P\in V^*\otimes L:\operatorname{Alt}_{123}P=0\},\quad
  G_0=L,\quad G_j=\mathsf T^{(j-1)}\quad(j\ge1).
\]
Only Lemma~\ref{un:tangent} requires $\Ber_N(\h)=\h$. For the calculation without the insertion
condition we include $\dim V=4$ by adjoining a trivial line.

Work over $\C$ and identify $V$ with $V^*$ by the metric $q$. By Theorem~\ref{confcomplete} only
the simple ideals $\mathfrak s$ of index one contribute to $L$. For a highest root triple
$(e,H,f)$ of such an ideal, $V$ is the sum of two standard representations of the triple and
trivial representations. Thus $e^2=0$ and $\rk e=2$. Let $X\subset\mathbb P(\mathfrak s)$ be the
closed orbit of $[e]$ and $\widehat X$ its affine cone. For $0\ne z\in\widehat X$ put
\[
 U_z=\im z,\quad N_z=\ker z=U_z^\perp,\quad
 \omega_z(x,y)=q(x,zy),\quad R_z=\omega_z\otimes z .
\]
Then $\omega_z$ spans $\Lambda^2U_z$ and
\begin{equation}\label{un:waves}
 L=\bigoplus_{\mathfrak s}L_\mathfrak s,\qquad
 L_\mathfrak s=\spn\{R_z:z\in\widehat X\}\simeq V_{2\theta},
\end{equation}
where $\theta$ is the highest root of $\mathfrak s$. Since the second Bianchi identity holds
separately in each ideal we have $\mathsf T=\bigoplus_{\mathfrak s}\mathsf T_\mathfrak s$ with
$\mathsf T_\mathfrak s=\mathsf T\cap(V^*\otimes L_\mathfrak s)$.

\begin{lem}\label{un:first}
For each simple ideal in \eqref{un:waves} we have
\[
             \mathsf T_\mathfrak s=\spn\{u\otimes R_z: u\in U_z,\ [z]\in X\}.
\]
\end{lem}
\begin{proof}
For $u\in U_z$ we have $u\wedge\omega_z=0$. Conversely, let $P\in \mathsf T_\mathfrak s$ and
lower the indices, taking the derivative index first. On the first three indices the split
Casimir of $\so(V)$ on $V\otimes\Lambda^2V$ for the trace form $\tr_V$ is
\[
             \tfrac12\big(\tau_{12}+\tau_{13}-C_{12}-C_{13}\big),
\]
where $\tau_{ij}$ interchanges the $i$-th and $j$-th factors and $C_{ij}$ denotes contraction in
these factors followed by insertion of the metric. This follows by summing over the elementary
skew matrices. Ricci-flatness and the second Bianchi identity give
\[
 C_{12}P=C_{13}P=0,\qquad \tau_{12}P+\tau_{13}P=P .
\]
Thus the eigenvalue is $1/2$ for either curvature pair by pair symmetry.

Projecting either curvature pair orthogonally onto $\mathfrak s$ gives the split Casimir of
$\mathfrak s$, since $[\mathfrak s^\perp,\mathfrak s]\subset\mathfrak s^\perp$. Adding the two
identities we see that the split Casimir on $V\otimes V_{2\theta}$ acts on $P$ by one.

Normalise long roots to have square length two. Then $\tr_V$ on $\mathfrak s$ is twice the
normalised form since $\tr_V H^2=4$. On any irreducible constituent $V_\lambda$ of $V$ the
largest eigenvalue on $V_\lambda\otimes V_{2\theta}$ is
\[
             (\lambda,2\theta)/2=\lambda(H)\le1 .
\]
Indeed the eigenvalue is given by the difference of the Casimir eigenvalues, and the maximum is
attained only on the Cartan product by strict monotonicity in the dominance order. For
$\lambda(H)=1$ every highest weight vector of $V_\lambda$ belongs to $U_e$. Thus the highest
weight vectors of all these Cartan products are of the form $u\otimes R_e$ with $u\in U_e$.
\end{proof}

Fix $\mathfrak s$. To determine the prolongations we use the homogeneous bundles
$\mathcal U,\mathcal N$ on $X$ with fibres $U_z,N_z$, respectively. Put $S=\operatorname{Sym} V$
and
\[
 \mathsf M=\bigoplus_{j\ge0} H^0(X,\mathcal O_X(2)\otimes S^j\mathcal U^*).
\]
The action of $S$ comes from $V\otimes\mathcal O_X\to\mathcal U^*$ with kernel $\mathcal N$.
Here $\mathcal O_X(1)=\det\mathcal U^*$ is induced by the adjoint embedding. We use
Borel--Weil--Bott and the geometric technique for free resolutions as in
\cite[Chapters~4--5]{Wey03}.

\begin{lem}\label{un:van}
For every $p$ and $\mathcal F=\mathcal O_X$ or $\mathcal U^*$ we have
\[
 \begin{aligned}
 H^i(X,\mathcal O_X(2)\otimes\Lambda^p\mathcal N)&=0 &&(i>0),\\
 H^i(X,\mathcal O_X(1)\otimes\Lambda^p\mathcal N\otimes\mathcal F)&=0 &&(i>1).
 \end{aligned}
\]
\end{lem}
\begin{proof}
For any weight $\nu$ of $\Lambda^p V^*$ we have $|(\nu,\theta)|\le2$, since $H=\theta^\vee$ has
eigenvalues $1,-1$ each with multiplicity two and all others zero. By Weyl invariance the same
bound holds for every long root. For a positive root $\beta$ outside the Levi of the stabiliser
of $[e]$ put $r=2/(\beta,\beta)$. Then $(\theta,\beta)=\beta(H)\ge1$. Since $s_\beta\theta$ is
again long,
\[
   (\theta,\beta)|\nu(\beta^\vee)|=|(\nu,\theta-s_\beta\theta)|\le4 .
\]
Thus $|\nu(\beta^\vee)|\le\min(2r,4)$ and $\theta(\beta^\vee)\ge r$.

Filter the fibres by submodules of the stabiliser with irreducible quotients. The highest
weights of their duals are dominant for the Levi factor and of the form $2\theta+\nu$ and
$\theta+\nu+\mu$, respectively, where $\mu$ is zero or a weight of $U_e$. We have
$\mu(\beta^\vee)\ge0$ since the raising operator for $\beta$ annihilates $U_e$. Thus
$2\theta+\nu$ is dominant and
\[
       (\theta+\nu+\mu)(\beta^\vee)\ge r-\min(2r,4)\ge-2 .
\]
After adding $\rho$ a negative pairing is possible only for a simple root of square length one
outside the Levi. There is at most one such root. For two of them $\alpha,\gamma$ we would have
$(\theta,\alpha+\gamma)\ge2$ and $\|\alpha+\gamma\|^2\le2$, forcing $\theta=\alpha+\gamma$ with
$\alpha,\gamma$ orthogonal, impossible for simple roots. Borel--Weil--Bott now gives both
assertions.
\end{proof}

\begin{prop}\label{un:resolution}
The tableau $\mathsf T_\mathfrak s$ is involutive and for $j\ge1$ we have
\[
  \mathsf T_\mathfrak s^{(j-1)}=\mathsf M_j^*
    =\spn\{\xi^{\otimes j}\otimes R_z:
                   \xi\in U_z,\ [z]\in X\}.
\]
\end{prop}
\begin{proof}
Tensor the Koszul resolution of $\operatorname{Sym}\mathcal U^*$ associated to
$\mathcal N\subset V\otimes\mathcal O_X$ with $\mathcal O_X(2)$. By Lemma~\ref{un:van}, taking
global sections gives a linear free resolution of $\mathsf M$ with terms
\[
               S(-p)\otimes H^0(X,\mathcal O_X(2)\otimes\Lambda^p\mathcal N).
\]
By Borel--Weil $\mathsf M_0^*=L_\mathfrak s$. The duals of the evaluation maps span
$\mathsf M_j^*$ and give the tensors in the assertion. Thus
$\mathsf M_1^*=\mathsf T_\mathfrak s$ by Lemma~\ref{un:first}. Since the relations are generated
in degree one, $\mathsf M_j^*=\mathsf T_\mathfrak s^{(j-1)}$ for $j\ge1$.

For a generic basis $v_1,\ldots,v_n$ of $V$, $n=\dim V$, put
$\mathsf M^i=\mathsf M/(v_1,\ldots,v_i)\mathsf M$. We claim that multiplication by $v_{i+1}$ on
$\mathsf M^i$ is injective in positive degrees.

Let $H_b^a$ denote the Koszul homology of $v_1,\ldots,v_a$ with coefficients in $\mathsf M$,
with the exterior generators of degree one. For $b>0$ these modules have finite length. Indeed
each $v_{i+1}$ avoids the associated primes of $\mathsf M^i$ other than the irrelevant ideal.
Hence the sequence is regular off the origin wherever the quotient is non-zero.

By the linear resolution $H_b^n$ is concentrated in degree $b$. Suppose $b>0$ and $d$ is the
highest degree with $(H_b^a)_d\ne0$. Then $v_{a+1}(H_b^a)_d=0$ and the exact sequence
\[ (H_{b+1}^{a+1})_{d+1}\longrightarrow(H_b^a)_d\xrightarrow{v_{a+1}}(H_b^a)_{d+1} \]
gives $(H_{b+1}^{a+1})_{d+1}\ne0$. Thus $d\le b$ by descending induction on $a$. For $d>0$ we
have $(H_1^{a+1})_{d+1}=0$, so the sequence with $b=0$ shows that $v_{a+1}$ acts injectively on
$(H_0^a)_d=\mathsf M^a_d$.

Since $\mathsf M^n_2=0$ we obtain equality in Cartan's estimate
\[
 \dim \mathsf M_2=\sum_{i=0}^{n-1}(\dim \mathsf M^i_2-\dim \mathsf M^{i+1}_2)=\sum_{i=0}^{n-1}\dim \mathsf M^i_1
          =\sum_{i=0}^{n-1}\dim (\mathsf T_\mathfrak s)_i .\qedhere
\]
\end{proof}
A generic flag is regular for all the summands. In particular $\mathsf T$ is involutive.
Contraction of the generators of $G_j$ in the derivative arguments spans $L$ for every $j$.

\begin{lem}\label{un:pure}
For $R\in L$ we have $Q_R\in\operatorname{Alt}(V^*\otimes \mathsf T)$.
\end{lem}
\begin{proof}
Distinct simple ideals act trivially on each other's curvature summands. Polarising on the
generators in \eqref{un:waves} gives a bihomogeneous condition on $X\times X$. It suffices to
treat $([e],[f])$, whose orbit is open since the stabilisers are opposite parabolics.

For $[z]\in X$ we have $\omega_{[H,z]}=H\cdot\omega_z\in V^*\wedge U_z$ since
$\omega_z\in\Lambda^2 U_z$. Hence by Lemma~\ref{un:first}
\[
        \omega_{[H,z]}\otimes R_z\in
        \operatorname{Alt}(V^*\otimes\mathsf T_{\mathfrak s}).
\]
Put $z(t)=\exp(t\,\ad f)e=e-tH-t^2f$. Then $[H,z(t)]/2=e+t^2f$. The coefficients of $t$ and
$t^3$ in $R_{z(t)}$ are $f\cdot R_e$ and $e\cdot R_f$, respectively. Taking the coefficient of
$t^3$ in $\omega_{e+t^2f}\otimes R_{z(t)}$ gives the required mixed term
\[
  \omega_e\otimes(e\cdot R_f)+\omega_f\otimes(f\cdot R_e)
       \in\operatorname{Alt}(V^*\otimes\mathsf T_{\mathfrak s}).\qedhere
\]
\end{proof}

We now impose $\iota_xR=0$. Since $M=0$, \eqref{un:formula} gives
\[
 L_x=\{R\in L:\iota_xR=0\},\quad \mathsf T_x=\mathsf T\cap(V^*\otimes L_x),\qquad
 G_j(x)=G_j\cap(S^jV^*\otimes L_x).
\]
For $R_z$ the condition reads $zx=0$, i.e.\ $q(x,U_z)=0$. The zero scheme $Y_x\subset X$ of the
section $q(x,\cdot)$ of $\mathcal U^*$ need not be reduced for null $x$.

\begin{lem}\label{un:regular}
There is a Zariski open subset of $V_\C$ meeting the null cone in a dense subset on which each
$Y_x$ is empty or locally defined by a regular sequence of length two. On this open set
\begin{equation}\label{un:symbol}
 G_j(x)^*=\bigoplus_\mathfrak s H^0(Y_x,(\mathcal O_X(2)\otimes S^j\mathcal U^*)|_{Y_x})
                    \qquad(j\ge0).
\end{equation}
The dimensions are constant. For generic $x\in V_\C$ each non-empty $Y_x$ is smooth.
\end{lem}

\begin{proof}
For fixed $[z]$ we have $zx=0$ if and only if $x\in N_z$. Now $\operatorname{codim}N_z=2$ and
$\rk(q|_{N_z})=\dim V-4>0$. Thus $N_z$ meets the null cone in codimension one in $N_z$. Apply
the fibre dimension theorem over $V_\C$ and over the null cone, in each case to every component
dominating the base. This gives $\dim Y_x\le\dim X-2$ for general $x$ in either base, also when
the null incidence is reducible in dimension six. As $Y_x$ is cut out locally by two equations
on the smooth variety $X$, every component has codimension at most two. Thus, for such $x$,
either $Y_x$ is empty or the two equations form a regular sequence. The incidence over $V_\C$ is
the total space of $\mathcal N$, so the last assertion follows by generic smoothness.

Write $F_j=\mathcal O_X(2)\otimes S^j\mathcal U^*$. The Koszul resolution of
$F_j|_{Y_x}$ has terms, from left to right,
\begin{equation}\label{un:kos}
 \mathcal O_X(1)\otimes S^j\mathcal U^*,\qquad
 \mathcal O_X(1)\otimes\mathcal U^*\otimes S^j\mathcal U^*,\qquad F_j .
\end{equation}
At $[e]$ the positive part of the grading annihilates the weight-one space $U_e$ of $H$. Thus
each highest weight vector for the Levi factor in the dual fibres in \eqref{un:kos} is a highest
weight vector for $\mathfrak s$ in the corresponding tensor product. By Borel--Weil--Bott all
three terms have vanishing higher cohomology.

The sections of the middle term are spanned by the products from
$\mathfrak s^*\otimes V\otimes S^j V$. Indeed the dual of evaluation at $[e]$ identifies the
dual fibre with $\C e\otimes U_e\otimes S^j U_e$ and linearly independent highest weight vectors
for the Levi factor generate independent copies of the corresponding $\mathfrak s$-modules.

Under the identification of Proposition~\ref{un:resolution}, the image of the middle term on
global sections is the space of linear equations $\iota_xT=0$ on $T\in G_j$. Indeed the
differential pairs the $\mathcal U^*$ factor with $q(x,\cdot)$ by exterior multiplication. Up to
sign the pairing of the image of $\lambda\otimes w\otimes\mathbf v$ with $\xi^j\otimes R_z$ is
$\lambda(z)\,\omega_z(x,w)\,\xi^j(\mathbf v)$. This proves \eqref{un:symbol}. Exactness on
global sections gives constancy of the dimensions also for non-reduced fibres.
\end{proof}

\begin{prop}\label{un:invol}
The tableau $\mathsf T_x$ is involutive with locally constant characters on
the open set of Lemma~\ref{un:regular}.
\end{prop}
\begin{proof}
We first show that
\begin{equation}\label{un:vanY}
 H^i(Y_x,(\mathcal O_X(2)\otimes\Lambda^a\mathcal N)|_{Y_x})=0\qquad(i>0).
\end{equation}
Indeed the Koszul resolution on $X$ has terms $\mathcal O_X(1)$,
$\mathcal O_X(1)\otimes\mathcal U^*$ and $\mathcal O_X(2)$, each tensored with
$\Lambda^a\mathcal N$. By Lemma~\ref{un:van} the first two have no cohomology in degrees greater
than one and the last has no higher cohomology. This gives \eqref{un:vanY}.

Resolve $\operatorname{Sym}\mathcal U^*$ on $Y_x$ by the Koszul complex of the subbundle
$\mathcal N\subset V\otimes\mathcal O_{Y_x}$, and twist by $\mathcal O_X(2)$. This is
locally split in each symmetric degree, including over a non-reduced
base. By \eqref{un:vanY} and \eqref{un:symbol} the global sections give a
linear free resolution of $\bigoplus_{j\ge0}G_j(x)^*$ over $\operatorname{Sym} V$.
The module structure is dual to contraction. Thus $\mathsf T_x$ is involutive by the argument in
the proof of Proposition~\ref{un:resolution}. The characters are constant since they are
determined by the dimensions of the prolongations.
\end{proof}

For $P\in \mathsf T$ equation \eqref{un:jet} amounts to
\begin{equation}\label{un:insert}
  \iota_xP_u=-\iota_u R\qquad (u\in V).
\end{equation}
For $S\in V^*\otimes \mathsf T$ we seek
\begin{align}
 \iota_x S_{uv}&=-\iota_uP_v-\iota_vP_u,\label{un:second}\\
 S_{uv}-S_{vu}&=Q_R(u,v).\label{un:secondq}
\end{align}
We first solve \eqref{un:second} with $S$ symmetric. We may then add any element of
$V^*\otimes \mathsf T_x$.

\begin{lem}\label{un:solve}
For each $R\in L_x$ there is a $P\in \mathsf T$ satisfying \eqref{un:insert}. For each such $P$
the equations \eqref{un:second} and \eqref{un:secondq} admit a common solution. Both choices can
be made analytically in a neighbourhood of each point.
\end{lem}
\begin{proof}
For generic $x\in V_\C$ all $Y_x$ are smooth by Lemma~\ref{un:regular}, so the duals of
evaluation maps span $G_j(x)$ in \eqref{un:symbol}. At $[z]\in Y_x$ take a local complex surface
in $X$ transverse to $Y_x$, with coordinates $a_1,a_2$ centred at $[z]$. Choose a holomorphic
lift $z(a)$ and a frame with $\omega_{z(a)}=\xi_1(a)\wedge\xi_2(a)$. By transversality the
equations
\[
                  \xi_i(a(y))(y)=0,\qquad i=1,2,
\]
determine $a(y)$ near $x$ with $a(x)=0$. Differentiating gives
$\langle\mathrm{d}a_1,\mathrm{d}a_2\rangle=U_{z(a(y))}$, since the matrix of derivatives with
respect to $a$ is invertible. Hence for any holomorphic function $b$ on the surface
\[
               F_b=b(a)\,\mathrm{d}a_1\wedge\mathrm{d}a_2\otimes z(a)
\]
is a multiple of $R_{z(a)}$ annihilating $y$. It is closed as the pullback of a holomorphic
two-form on a complex surface.

Constant $b$ give all multiples of $R_z$ at $x$. For $b(0)=0$ the first derivatives give all
$\xi\otimes R_z$ with $\xi\in U_z$. These span $\mathsf T_x$, the freedom in \eqref{un:insert}.
Thus sums of the $F_b$ realise every pair in $\mathcal J_x$ and their second derivatives give
symmetric solutions of \eqref{un:second}.

To obtain \eqref{un:secondq} we need $Q_R\in\operatorname{Alt}(V^*\otimes \mathsf T_x)$. By
Proposition~\ref{un:resolution} we may restrict to the sum of the ideals in \eqref{un:waves}.
Choose a compact real form of this sum preserving a Euclidean real form of $V$. Such a choice is
possible by decomposing the orthogonal module into irreducibles and pairing dual summands. For
$x$ in the Euclidean real form its annihilator in the compact algebra is compact. Its
complexification thus acts completely reducibly, with curvature space $L_x$ and tableau
$\mathsf T_x$. The assertion follows from Lemma~\ref{un:pure}.

The kernels of the three maps in \eqref{un:insert}, \eqref{un:second} on $G_2$ and
\eqref{un:secondq} on $V^*\otimes \mathsf T_x$ are $G_1(x)$, $G_2(x)$ and $G_2(x)$,
respectively. Their dimensions are constant by Lemma~\ref{un:regular}. At each step solvability
is the vanishing of the class of the right hand side in the cokernel bundle. Since both the set
of points with smooth fibre and the Euclidean real form are Zariski dense, the three equations
are solvable on the open set of Lemma~\ref{un:regular}, in particular at its null vectors. Local
splittings give analytic solutions.
\end{proof}

Let $C$ be the punctured complex null cone.

\begin{lem}\label{un:tangent}
For each $j\ge0$, the values of $G_j(y)$ with all derivative and both
curvature arguments in $y^\perp$, as $y$ varies over any Zariski open
dense subset of $C$, span $\h_\C$.
\end{lem}
\begin{proof}
Fix a simple ideal of $\h_\C$. By \eqref{un:symbol} and \eqref{un:berger} its $Y_y$ is non-empty
for generic $y\in C$. Since the $G_j(y)$ form a vector bundle, shrinking the dense open set
leaves the span unchanged. By equivariance it is an ideal. It suffices to find one non-zero
value in the chosen simple ideal.

If $y\notin U_z$ for some $y$ in the given open set and $[z]\in Y_y$, then
$\xi^{\otimes j}\otimes R_z$ has non-zero restriction to $y^\perp$ for any $0\ne\xi\in U_z$.
Otherwise $y\in U_z$ throughout. On a component of the reduced incidence $zy=0$ dominating $C$,
generic smoothness gives a local holomorphic section $[z(y)]$ near a general $y$. Choose a lift
with $\omega_{z(y)}=y\wedge\xi(y)$.

Take $u\in U_z^\perp\setminus U_z$, possible since $\dim V\ge5$. Then $u\in y^\perp$ and
$\dot z y=-zu=0$ for the derivative in direction $u$. Thus the derivative of
$\xi^{\otimes j}\otimes R_z$ lies in $G_j$ and still satisfies the insertion condition at the
fixed vector $y$, so belongs to $G_j(y)$. Its restriction to $y^\perp$ is
\[
             \left.\xi^{\otimes j}\otimes(u\wedge\xi)\otimes z
                        \right|_{y^\perp}\ne0,
\]
since $u,\xi$ are independent modulo $\C y$.
\end{proof}

The linear equations and equality in Cartan's estimate descend to the real form by
complexification and choice of a generic real flag. Every non-empty relatively open subset of
the real null cone is Zariski dense in the complex null cone. This proves
Proposition~\ref{un:test} for completely reducible $\h$.

\subsection{Representations of Witt index at most two}\label{un:lor}
By Lemma~\ref{splitberger} and Corollary~\ref{radialberger} we may consider one non-trivial
orthogonally indecomposable summand $V$ at a time. Indeed the algebras act independently, so
$\mathfrak u$ and $\nn_x$ split accordingly. In \eqref{un:flag} we use the projections of the
generic null vectors to the summand under consideration. On a proper summand these range over an
open set and are generically non-null. For a completely reducible summand apply
Appendix~\ref{un:cr}, extending the action trivially to the orthogonal complement.

Suppose now that the action is not completely reducible. The fixed space $V^\h$ is totally
isotropic and every invariant line $\mathbb Rp$ is fixed pointwise. Indeed for $A\in\h_x$ and
$Ap=ap$ we have $a(x,p)=-(Ax,p)=0$, and the $\h_x$ for generic $x$ span $\h$.

We determine the flag in \eqref{un:flag} from the stabilisers in Appendix~\ref{app:loralg}. To
distinguish the invariant plane from $U$ in the flag we denote it by $P_0$. If the fixed space
is $\mathbb Rp$ we write $S$ and $\mathfrak r$ for $W_p$ and $\mathfrak l$ of
Lemma~\ref{lem:fixedtranslations}. The vector $x$ is the generic vector denoted by $Z$ in
Lemma~\ref{low:projection}. Here we use the bound on the Witt index. For an isotropic line
$\ell$ the quotient $\ell^\perp/\ell$ has Witt index at most one, and for a totally isotropic
plane $P_0$ the quotient $P_0^\perp/P_0$ is definite. Write $t_l(w)=l\wedge w$ and
$E_l=l\wedge n$ for a null pair $l,n$ with $(l,n)=1$. Changing the sign of the metric if
necessary, we take $P_0^\perp/P_0$ positive definite.

\begin{lem}[The invariant flag]\label{un:flaglemma}
If $\nn_x=0$ generically then $M=0$. Otherwise there is an invariant totally isotropic plane
$P_0$ with
\[
  U=P_0,\qquad P_0\subseteq M\subseteq P_0^\perp,\qquad
  \nn_x^2 V=P_0\cap x^\perp .
\]
For $\mathbb Rl=P_0\cap x^\perp$ we have $\nn_x=l\wedge F_0$ with $F_0\subseteq P_0^\perp$
projecting injectively to $P_0^\perp/P_0$.
\end{lem}
\begin{proof}
If $V^\h=0$, Lemma~\ref{lem:planeimage} gives $\h=\pi^{-1}(\mathfrak q)$ for an invariant
totally isotropic plane $P_0$. The actions on $P_0$ and $E=P_0^\perp/P_0$ are completely
reducible, so $\mathfrak u=(P_0\otimes E)\oplus\Lambda^2P_0$. Choose a basis $p,l$ of $P_0$ with
$(x,p)=1$, $(x,l)=0$ and dual null vectors $q,n$ with $x=q+\rho p$. For $e=q-\rho p$ the
calculation in Lemma~\ref{low:projection} gives
\[
 \h_x=\mathfrak q\ltimes t_l(E\oplus\mathbb R e),\qquad
 \nn_x=t_l(E),\qquad \mathfrak q=\{(\tr(A|_{P_0}),A_E):A\in\h\}.
\]
Thus $l\wedge e$ belongs to the stabiliser but lies outside $\mathfrak u$. Here we take $W=E$
and $F=E\oplus\mathbb R e$. In particular $\dim F\ge2$ even when $e=x$ is null.

Suppose $V^\h=\mathbb Rp$. Write $V=\mathbb Rp\oplus S\oplus\mathbb Rq$, $(p,q)=1$, and rescale
$x$ so that $x=q+z+rp$. By Lemma~\ref{lem:fixedtranslations},
\[
   \h=\mathfrak r\ltimes S,\qquad
   \h_x=\operatorname{Ad}_{\exp(-p\wedge z)}\mathfrak r,\qquad
   \mathfrak r=\Ber_0(\mathfrak r),\quad S^\mathfrak r=0 .
\]
The factors of $\mathfrak r$ act independently by Lemma~\ref{splitberger}. If they are all
irreducible then $\mathfrak u=p\wedge S$ and $\nn_x=0$. Otherwise the reducible orthogonally
indecomposable factor acts on $S_1=\mathbb R l_0\oplus W\oplus\mathbb R n_0$ as
$\mathfrak q\ltimes t_{l_0}(W)$ with $\dim W\ge2$.

In the latter case put $P_0=\langle p,l_0\rangle$. The inverse image of $t_{l_0}(W)$ in $\h$
acts strictly triangularly on the flag given by $\mathbb Rp\subseteq P_0$ and its orthogonal
complements. The action on the associated graded is completely reducible, so this inverse image
is $\mathfrak u$. Conjugation by $\exp(-p\wedge z)$ gives
\[
       l=l_0-(z,l_0)p,\qquad
       F=\{w-(z,w)p:w\in W\},\qquad \nn_x=t_l(F).
\]
In particular $F$ projects onto the same subspace $W$ of $P_0^\perp/P_0$.

Finally suppose $V^\h=P_0$ is a totally isotropic plane. Put $E=P_0^\perp/P_0$. By
Lemma~\ref{lem:planestabiliser} with $P_0$ in place of $U$ we have
$\mathfrak u=\nn_1\oplus[\nn_1,\nn_1]$. For $y=(x,\cdot)|_{P_0}$ and $\mathbb Rl=\ker y$ put
$F_y=L_{\mathbb Rl}$. Write $W$ for the sum of the $E_i$ with $i\in\mathcal I$ and $G$ for the
sum of the remaining non-trivial factors. After removing the $E$-component of $x$ we have by
\eqref{lorzerostab}
\[
 F_y=W\oplus(F_y\cap E_0),\qquad
 \h_x=(\mathfrak k_W\ltimes t_l(F_y))\oplus\mathfrak k_G,\qquad
 \nn_x=t_l(F_y).
\]
Here $\mathfrak k_W,\mathfrak k_G$ act on $W,G$, respectively, and $\dim F_y\ne1$ by
\eqref{lorzeropencil}. Conjugating back changes each lift of $w\in F_y$ only by an element of
$P_0$. Take $F$ to be the resulting lift of $F_y$. If $F_y=0$ only the completely reducible
summand on $G$ remains.

These descriptions hold in a neighbourhood in $V$ of a generic null vector. Indeed the
parameters determining the ranks vary freely also on the null cone. For $\nn_x=0$ generically we
have $M=0$. Otherwise in all three cases $\mathbb Rl=P_0\cap x^\perp$ and $\nn_x$ consists of
elements $l\wedge w$ with $w\in P_0^\perp$. Since $(l\wedge w)^2=-(w,w)l\otimes l^\flat$ and the
quotient is definite, $\nn_x^2V=\mathbb Rl$. These lines span $P_0$ as $x$ varies. Every product
$\nn_x\nn_z$ maps $V$ into $P_0$ since $\nn_zV\subseteq P_0^\perp$ and
$\nn_xP_0^\perp\subseteq P_0$. This gives
\[
 U=P_0,\qquad U\subseteq M\subseteq U^\perp,\qquad
 M/U=\begin{cases}
    W,&\dim V^\h=0\ \text{or}\ 1,\\
    W\oplus E_0,&\dim V^\h=2.
 \end{cases}
\]
In the last case the spaces $F_y\cap E_0$ span $E_0$ by \eqref{lorzeropencil}. Thus $\Pi$
records just the action on $W$, since $E_0$ is fixed pointwise. The variation of $F_y$ does not
change this action. In the notation of the lemma one takes $F_0=E$ in the first case and $F_0=F$
in the other two, using the indicated lifts.
\end{proof}

For $M\ne0$ we now have a single calculation on the summand $\mathfrak q\ltimes t_l(F)$ of
$\h_x$. In the fixed-plane case take $\mathfrak q=0\oplus\mathfrak k_W$. We identify $W$ with
its lift in $F$ in an adapted Witt splitting. In each case $\dim F\ge2$ and the metric on $F$ is
not identically zero, though it may be degenerate. Put
\[
 H=l^\perp=U^\perp+\mathbb R x,\qquad
 \mathcal M(B)=\sum_i t_l(e_i)\odot\big(B(e_i)+\tau_B(e_i)E_l\big),\qquad
 \mathcal B_F=S^2_0(t_l(F)),
\]
where $B\in\mathcal P_{\mathfrak q}$, the $e_i$ form an orthonormal basis of $W$ and the trace
is taken on $F$. By Lemma~\ref{lem:curvblocks},
\begin{equation}\label{un:block}
       \K(\mathfrak q\ltimes t_l(F))=\K(\mathfrak k_*)\oplus\{\mathcal M(B)\}\oplus\mathcal B_F .
\end{equation}

\begin{lem}[Restriction to the flag]\label{un:restrictionlemma}
On the summand $\mathfrak q\ltimes t_l(F)$ the curvature space $L_x$ and the tableau
$\mathsf T_x$ of \eqref{un:formula} are respectively
\begin{equation}\label{un:retained}
   L=\{\mathcal M(B): B\in\mathcal P_{\mathfrak q}\}\oplus\mathcal B_F,\qquad
   \im L=\im\K(\mathfrak q\ltimes t_l(F)),
\end{equation}
\begin{equation}\label{un:one}
 \mathsf T_L=\{P\in V^*\otimes L:\operatorname{Alt}_{123}P=0,\ P(H)\subseteq\mathcal B_F\}.
\end{equation}
The other summands retain their full curvature spaces and Bianchi tableaux.
\end{lem}
\begin{proof}
Since $\iota_xR=0$, the condition in \eqref{un:formula} that $\Pi\circ R$ vanish on
$\Lambda^2 U^\perp$ is equivalent to its vanishing on $\Lambda^2 H$. On $H\times H$ the mixed
term has only translation values and $\mathcal B_F$ vanishes. The first summand is supported on
$W\subseteq H$ and $\Pi$ is injective on $\mathfrak k_*$. This gives the first equality in
\eqref{un:retained}. For the second, given $R\in\K(\mathfrak k_*)$ and $u\in W$ take
$B=R(u,\cdot)\in\mathcal P_{\mathfrak q}$. Then $\tau_B=0$, so $\mathcal M(B)(n,w)=R(u,w)$ for
$w\in W$.

For $P\in\mathsf T_x$ we have $P_x=0$ and $\iota_xP_y=0$. If $y\in U^\perp$, the two-form
$\Pi\circ P_y$ vanishes on $H\times V$ by \eqref{un:extra}, hence identically since $H$ is a
hyperplane. This holds for all $y\in H$ since $P_x=0$. Now $\Pi(\mathcal M(B)(n,w))=B(w)$ on
$W$, so only the $\mathcal B_F$-component remains for $P_y$ on this summand. Conversely this
restriction implies \eqref{un:extra}. This proves \eqref{un:one}.

The independent summands of $\h_x$ act trivially on $M/U$, so \eqref{un:extra} imposes no
condition on them.
\end{proof}

For the independent completely reducible summands we use the calculation without the insertion
condition in Appendix~\ref{un:cr}. This applies to the whole stabiliser when $M=0$ on the factor
under consideration.

\begin{lem}[Prolongation by insertion]\label{un:lineD}
The tableau $\mathsf T_L$ of \eqref{un:one} is involutive and satisfies \eqref{un:quadratic}
with $\mathsf T_L$ in place of $\mathsf T_x$. Put $G_0=L$ and $G_j=\mathsf T_L^{(j-1)}$ for
$j\ge1$. Inserting $n$ in a derivative argument gives exact sequences
\[
 0\longrightarrow S^{j+2}_0 F\longrightarrow G_j
       \xrightarrow{\ \iota_n\ }G_{j-1}\longrightarrow0\qquad(j\ge1).
\]
\end{lem}
\begin{proof}
Identify $F$ with a subspace of $H^*$ by the metric. Given $P_n\in L$, only its component
$\mathcal M(B)$ contributes to $P_n(u,v)$ for $u,v\in H$. The second Bianchi identity reads
$P_v(u,n)-P_u(v,n)=P_n(u,v)$. Identifying $\mathcal B_F$ with $S^2_0F$, we must therefore invert
on $W$ the map
\begin{equation}\label{un:curl}
 C_{a,bc}\longmapsto C_{a,bc}-C_{b,ac},\qquad C\in W^*\otimes S^2_0 W,
\end{equation}
on tensors $b_{ab,c}$ skew in $a,b$ with zero cyclic sum. A solution without the trace condition
is $C_{a,bc}=(b_{ab,c}+b_{ac,b})/3$. Subtract a symmetric cubic with the same trace and extend
by zero on $W^\perp\cap H$. The freedom on $H$ is precisely $S^3_0F$ by symmetry. This proves
exactness for $j=1$.

For $j\ge2$ lift $A\in G_{j-1}$ to $T\in S^jV^*\otimes L$ by $\iota_n T=A$, $T|_{H^j}=0$.
Indeed, fixing $j-1$ arguments in $H$ gives an element of
$\mathbb R l^\flat\otimes\mathcal B_F\subset\mathsf T_L$, and fixing one argument at $n$ gives
$A$. Thus $T\in G_j$. In $\ker\iota_n$ the values lie in $\mathcal B_F\cong S^2_0F$ and the
second Bianchi identity gives symmetry in each derivative index and the last two indices. Hence
$\ker\iota_n=S^{j+2}_0F$.

For a flag beginning with $n$ the successive kernels after the first evaluation are $S^3_0F_i$,
where $F_i\subset F$ annihilates the next $i$ flag vectors. Choose these so that $\dim F_i$
drops by one until zero and the metric on each non-zero $F_i$ is not identically zero. Then
\[
  \sum_{i\ge0}\dim S^3_0F_i=\sum_{r=1}^{\dim F}\left(\binom{r+2}{3}-r\right)
  =\dim S^4_0F=\dim G_2-\dim G_1 .
\]
Thus equality holds in Cartan's estimate. Since a generic flag minimises each kernel dimension,
this flag is regular and $\mathsf T_L$ is involutive.

For \eqref{un:quadratic} choose $T_{n\cdot}\in \mathsf T_L$ and prescribe
$T_{un}=T_{nu}+Q_R(u,n)$ for $u\in H$. By surjectivity of evaluation at $n$ this defines
$T\in V^*\otimes \mathsf T_L$ up to $H^*\otimes S^3_0F$. Put
\[ b(u,v)=T_{uv}-T_{vu}-Q_R(u,v). \]
Since $R(H,H)\subset t_l(F)$ and $t_l(F)\cdot L\subset\mathcal B_F$, we have
$b\in\Lambda^2H^*\otimes S^2_0F$. We claim that
\[ \sum_{\rm cyc} b(u,v)(w,\cdot)=0. \]
Alternate $b(u,v)(w,n)$ in all four arguments before identifying $\mathcal B_F$ with $S^2_0F$.
The terms involving $T$ vanish by the second Bianchi identity. The brackets of curvature values
cancel under interchange of the pairs and the remaining terms vanish by the first Bianchi
identity. Since $b(n,\cdot)=0$, evaluation of the resulting endomorphism on $n$ gives the
asserted cyclic identity.

We have to write $b$ as the alternation of an element of $H^*\otimes S^3_0 F$. Put
$K=F^\circ\subset H$. By the cyclic identity $b(K,K)=0$ and
$b(k,\cdot\,;\cdot,\cdot)\in S^3_0 F$ for $k\in K$. Extend this map on $K$ linearly to $H$ and
subtract its alternation.

On $H/K$ the cyclic identity says that the remaining tensor is a closed two-form with
homogeneous quadratic coefficients. Contracting with the Euler field and dividing by four we
obtain a primitive with cubic coefficients. Since $b$ is trace-free, the trace of the primitive
is symmetric in the two remaining indices. Subtracting a symmetric quartic with the same trace
therefore makes the primitive trace-free without changing its alternation. Here and in
\eqref{un:curl} surjectivity of the trace follows by duality from injectivity of multiplication
by a non-zero quadratic form.
\end{proof}

We now realise the curvature values and the symbol by solutions $\Psi$ of \eqref{un:linear}. To
see why one variable suffices for the projected mixed term, suppose $U\ne0$. For fixed
$u\in U^\perp$, $v\in V$ the function $x\mapsto\Pi(\Psi_x(u,v))$ factors locally through
$V/U^\perp$ by \eqref{un:extra} and has degree $-2$ under dilations by $P_x=-2R$. Fixing the
scale leaves one projective coordinate on this two-dimensional quotient.

Suppose first $V^\h=0$ or $V^\h=P_0$. Choose a basis $p_0,p_1$ of the invariant plane $P_0$ with
dual null vectors $q_0,q_1$. On $s=(x,p_0)=1$ write
\[
  x=q_0+tq_1+z+r p_0+v p_1,\qquad
  \rho=r+tv+|z|^2/2 .
\]
Put $\lambda=p_1-tp_0$. Extending the coordinate differentials to vanish on $x$ and identifying
$V^*$ with $V$ gives
\[
\mathrm{d}t=\lambda,\quad \mathrm{d}v=q_1-vp_0,\quad
\mathrm{d}z_i=e_i-z_ip_0,\quad \mathrm{d}\rho=x-2\rho p_0.
\]
Take $l=\mathrm{d}t$, $n=\mathrm{d}v$ as Witt pair, so $H=\ker\mathrm{d}t$. The remaining
vectors are orthogonal to this pair and have Gram matrix $\operatorname{diag}(I,-2\rho)$.

For $V^\h=0$ take $W=E$ and $F=\langle\mathrm{d}z_i,\mathrm{d}\rho\rangle$.

For $V^\h=P_0$ put $F_t^0=F_y\cap E_0$ and take for $F$ the image of $F_y=W\oplus F_t^0$ under
$w\mapsto w-(z,w)p_0$. If $F_y=0$ only the summand on $G$ remains.

This describes the translation summand and its rotations for arbitrary $z$. Indeed
$\lambda\wedge w$ changes by an element of $\Lambda^2P_0$ and the corrections to the action on
$W$ lie in $P_0\otimes W$. If $V^\h=P_0$ and $F_y\ne0$, take a non-vanishing local section
$w(t)$ of $F_y$. The bracket of $\lambda(t)\wedge w(t)$ and $\lambda(t')\wedge w(t')$ is a
non-zero multiple of $p_0\wedge p_1$ for $t'\ne t$ sufficiently close to $t$, so
$\Lambda^2P_0\subset\h$.

For $F\ne0$ we have $U=P_0$. For a curvature tensor $R$ on the summand \eqref{un:retained} its
action on $M/U$ is
\begin{equation}\label{un:project}
       \Pi\circ R=\sum_i \lambda\wedge(e_i-z_i p_0)\otimes B(e_i),
\end{equation}
where the $e_i$ form a fixed orthonormal basis of $W$. The translations and the scalar part
$\tau_B(e_i)E_l$ act trivially on $M/U$. Ricci contraction already determines $\tau_B$ from $B$
by Lemma~\ref{lem:curvblocks}. In the fixed-plane case we extend $B(e_i)$ by zero on $E_0$.

Evaluation at $(q_1,e_i)$ recovers $B(e_i)$. Since $e_i\in U^\perp$, condition~\eqref{un:extra}
makes $B$ a function of $t$ alone on $s=1$. Conversely, for $B=B(t)$ differentiation along
$U^\perp$ leaves only multiples of $\lambda\wedge p_0$ in the first factor of
\eqref{un:project}. These vanish on $U^\perp\times V$, as required by \eqref{un:extra}. We shall
realise all first jets on this summand by an arbitrary analytic curve $B(t)$ and a scalar
potential satisfying one trace equation for each $t$.

To extend an algebraic curvature tensor from the hyperplane to $V$ write $y=s(q_0+w)$,
$w\in p_0^\perp$. Extend each covector $\alpha$ by zero on $q_0$ and put
\[ \widehat\alpha=\alpha-\alpha(w)\,\mathrm{d}s,\qquad
\widehat\omega=\omega-\mathrm{d}s\wedge\iota_w\omega\quad(\omega\in\Lambda^2(p_0^\perp)^*). \]
Apply this extension to both pairs of curvature indices and multiply by $s^{-2}$. The first pair
with the factor $s^{-2}$ is the pullback by $y\mapsto y/s$. In the second pair the term arising
from the derivative of $w$ vanishes by the first Bianchi identity. Thus closedness on the
hyperplane, with values in the fixed space $\Lambda^2(p_0^\perp)^*$, implies closedness on
$s\ne0$. Conversely, by Cartan's formula a closed two-form vanishing on insertion of the Euler
field is invariant under dilations.

For $V^\h=0$ put $Z=(z,\rho)$. For $V^\h=P_0$ let $Z$ be the coordinates of the orthogonal
projection of $z$ onto $W\oplus F_t^0$ in an analytic orthonormal frame constant on $W$. Such a
frame exists locally since $\dim F_t^0$ is constant.

For the summand with $F\ne0$ put $\theta=\mathrm{d}t$, $\gamma_a=\theta\wedge\mathrm{d} Z_a$ and
$\beta_i(u,v)=(u,B(e_i)v)$ for $u,v\in W$. On the hyperplane consider
\begin{equation}\label{un:chartfield}
 \sum_i \gamma_i\odot\big(\beta_i+\tau_B(e_i)\theta\wedge\mathrm{d} v\big)
           +\sum_{a,b} S_{ab}\gamma_a\otimes\gamma_b ,
\end{equation}
where $S=S(t,Z)$ is symmetric and trace-free for the above Gram matrix on $F$.

For any real-analytic $B(t)$ the exterior derivative of the first sum in \eqref{un:chartfield}
is $\sum_i\theta\wedge\dot\beta_i\otimes\gamma_i$, since $\theta\wedge\gamma_i=0$. Write
$\mathrm{d}_H$ for differentiation on the affine slices $t=\mathrm{const}$. By \eqref{un:curl}
we may choose $S^0$ symmetric and trace-free, supported on $W$ and linear in $z_W$, such that
\[
         \mathrm{d}_H\Big(\sum_a S^0_{ai}\,\mathrm{d}_H z_a\Big)=\dot\beta_i
         \qquad(e_i\in W).
\]
Its contribution to the exterior derivative cancels the preceding sum. For $W=0$ take $S^0=0$.

On each slice take the flat Hessian of $f(t,Z)$ in the affine coordinates $(z,r,v)$ and apply
$\alpha\mapsto\theta\wedge\alpha$ to both factors. This gives a closed two-form by symmetry of
the third derivatives, since derivatives in $t$ drop out. Write the result as
$\sum_{a,b}S^f_{ab}\gamma_a\otimes\gamma_b$ and put $S=S^0+S^f$. For $V^\h=P_0$ the coordinates
$Z$ are linear on the slice, so $S^f=\operatorname{Hess}_Z f$ and the trace condition is
$\Delta_Z f=0$. For $V^\h=0$ the only additional term in the chain rule comes from
$\operatorname{Hess}_H\rho=\sum_i(\mathrm{d}_H z_i)^2$. Thus
\[
          S^f_{ab}=f_{ab}+g_{ab}f_\rho,\qquad
          g=\operatorname{diag}(I_d,0),\quad d=\dim W,
\]
and the trace condition is
\begin{equation}\label{un:pde}
              \Delta_z f+d f_\rho-2\rho f_{\rho\rho}=0 .
\end{equation}

\begin{lem}\label{un:firstblock}
The first jets of the tensors \eqref{un:chartfield} form a real-analytic vector bundle.
Evaluation at the base point maps each fibre onto $L$ in \eqref{un:retained} with kernel
$\mathsf T_L$ in \eqref{un:one}.
\end{lem}
\begin{proof}
Write the Laplace equation and \eqref{un:pde} as $\partial_1^2 f=\mathcal A f$,
$\partial_1=\partial/\partial Z_1$. In either case $\mathcal A$ involves only the remaining
variables and lowers polynomial degree. In particular the term $2\rho\partial_\rho^2$ lowers the
degree by one. Thus for polynomial Cauchy data on $Z_1=\mathrm{const}$ the recursion
$\partial_1^{k+2}f=\mathcal A\partial_1^k f$ terminates. Choosing these data to prescribe the
derivatives with at most one index $1$ realises every compatible finite jet, also at $\rho=0$
for $d=1$.

Given $B,S$, choose $B(t)$ with the prescribed value and take $\mathrm{d} f=0$,
$\operatorname{Hess}_Z f=S-S^0$ at the point. This proves surjectivity.

If the curvature vanishes at the point, its derivative satisfies \eqref{un:jet} with $R=0$ and
\eqref{un:extra} by \eqref{un:project}. Thus the kernel is contained in $\mathsf T_L$.

Conversely, let $P\in\mathsf T_L$ and denote by $t_0$ the value of $t$ at the point. We choose
$B(t)$ with $B(t_0)=0$ and $\dot B(t_0)$ prescribed by the mixed component of $P_n$. Taking
$\mathrm{d}f=0$ and $\operatorname{Hess}_Z f=-S^0$ at the point, we obtain $\Psi_x=0$. By
\eqref{un:curl} the difference $(P-(\partial\Psi)_x)|_H$ is now a cubic in $S^3_0F$. Since the
differentiated trace equation is precisely the trace condition on this cubic, we may add to $f$
a solution vanishing through order two with the prescribed cubic as third derivative in $Z$.
Finally, adding $(t-t_0)\tilde f$ for a further solution $\tilde f$ allows us to prescribe the
$\mathcal B_F$-component of $P_n$ without changing the derivative on $H$.

Thus the kernel is $\mathsf T_L$ for all $s\ne0$ by homogeneity, also at $\rho=0$. Since $L$ and
$\mathsf T_L$ have locally constant dimensions, the equations for the first jets have constant
rank.
\end{proof}

Suppose $V^\h=P_0$. On each $E_i\subset G$ contraction with generic $y$ identifies $\nn_{1,i}$
with $E_i$ by Lemma~\ref{lem:planestabiliser}. Taking a common such $y$ as first coordinate on
$P_0$ gives $\nn_{1,i}$ as the graph of an equivariant endomorphism $\varphi$ of $E_i$. Write
$z$ for the $E_i$-component of the coordinate above and $\mathfrak k$ for the corresponding
factor of $\mathfrak k_G$. Put
\[
      C_t=1+t\varphi,\quad \zeta=C_t^{-1}z,\quad
      N(b)=p_0\wedge b+p_1\wedge\varphi b,\quad g=\exp(-N(\zeta)).
\]
On the open set where $C_t$ is invertible we have $C_t^*C_t=c^2I$ by irreducibility, since $C_t$
commutes with $\mathfrak k$. The $E_i$-component of $g^{-1}x$ vanishes, so the corresponding
summand of $\h_x$ is $\operatorname{Ad}_g\mathfrak k$. For $A\in\mathfrak k$ the two-form
corresponding to $\operatorname{Ad}_gA$ restricts to the affine hyperplane as
\[
       (\mathrm{d} z-\varphi\zeta\,\mathrm{d} t,A(\mathrm{d} z-\varphi\zeta\,\mathrm{d} t))
            = c^2(\mathrm{d}\zeta,A\mathrm{d}\zeta)
\]
since the $E_i$-component of $g^{-1}a$ for a tangent vector $a$ is
$\mathrm{d}z(a)-\varphi\zeta\,\mathrm{d}t(a)=C_t\mathrm{d}\zeta(a)$.

For a closed two-form $K$ on $E_i$ with $K(\zeta)\in\K(\mathfrak k)$ put
\begin{equation}\label{un:graph}
           \Psi(a,b)=\operatorname{Ad}_g\big(K(\zeta)(\mathrm{d}\zeta(a),\mathrm{d}\zeta(b))\big).
\end{equation}
Since $C_t/c$ is orthogonal and commutes with $\mathfrak k$, this is the restriction of the
algebraic curvature tensor $c^{-2}g\cdot K(\zeta)$ by pair symmetry. Modulo $\Lambda^2P_0$ we
have $g^{-1}\mathrm{d}g=-N(\mathrm{d}\zeta)$, and $\Lambda^2P_0$ commutes with $\mathfrak k$. As
$\varphi$ commutes with $\mathfrak k$, the only additional term in the exterior derivative of
\eqref{un:graph} is, up to sign and conjugation,
\[
           N\Big(\sum_{\rm cyc} K(\zeta)(\mathrm{d}\zeta(a),\mathrm{d}\zeta(b))\mathrm{d}\zeta(c)\Big)=0
\]
by the first Bianchi identity. We extend to $V$ as above.

By homogeneity we may assume $s=1$. Taking $K$ constant in \eqref{un:graph} we obtain all
curvature values on this summand. To prescribe the derivative at a point where the curvature
vanishes, let $P^0$ belong to the Bianchi tableau of $\mathfrak k$ and put
$K(\zeta)=P^0_{\zeta-\zeta_0}$. At $\zeta_0$ the derivative of \eqref{un:graph} is the pullback
of $P^0$ in all three arguments by $\mathrm{d}\zeta$, followed by $\operatorname{Ad}_g$ on the
value. This map is injective since $\zeta$ is a submersion. At a zero of the curvature the
derivative on this summand vanishes on $(gE_i)^\perp$ in both curvature arguments and hence, by
the second Bianchi identity, also in the derivative argument. Thus the target is the Bianchi
tableau of $\operatorname{Ad}_g\mathfrak k$ on $gE_i$. Conjugation by $g$ identifies it with the
original tableau, so the two spaces have the same dimension and the map is bijective.

The action on $\zeta$ is by translations for $\nn_{1,i}$, linear for $\mathfrak k$ and trivial
for $\Lambda^2P_0$. The summand on $G$ acts trivially on $M/U$, so $\Pi\circ\Psi=0$. Since $\Pi$
is fixed, \eqref{un:extra} follows on differentiation. The summands of $\h_x$ commute, so we may
add the two-forms.

Finally suppose $V^\h=\mathbb Rp$ and write $x=q+z+rp$ as above. On $S=p^\perp/\mathbb Rp$ take
$K(z)=K_0+P^0_z$. On $S_1$, when present, take $K_0\in L$ and $P^0\in\mathsf T_L$ from
\eqref{un:retained} and \eqref{un:one} with $l=l_0$ and $F=W$. On the other summands use the
full curvature spaces and Bianchi tableaux. On the hyperplane $(x,p)=1$ put
\[ \Psi(a,b)=\operatorname{Ad}_{\exp(-p\wedge z)}\big(K(z)(\mathrm{d}z(a),\mathrm{d}z(b))\big). \]
Again the additional terms in $\mathrm{d}\Psi$ vanish by the first Bianchi identity. If $S_1$
occurs put $p_0=p$, $p_1=l_0$ and $t=(z,l_0)$. Since $P^0(l_0^\perp)$ takes values in
$\mathcal B_W$ on $S_1$, the mixed component $\mathcal M(B)$ depends only on $t$. The extensions
of $l_0,e_i$ are $l_0-tp,e_i-(z,e_i)p$, respectively. Thus \eqref{un:project} holds and gives
\eqref{un:extra}. At any $z_0$ we may prescribe $K(z_0)$ and $P^0$ independently. When
$K(z_0)=0$ the derivative is the pullback of $P^0$ followed by conjugation, giving the whole
symbol as in \eqref{un:graph}.

\begin{proof}[Conclusion of the proof of Proposition~\ref{un:test}(1)--(3)]
We have constructed a solution of \eqref{un:linear} with each prescribed value $R\in L_x$.
Subtracting its first jet from any $(R,P)\in\mathcal J_x$ leaves an element of $\mathsf T_x$,
and every such element occurs at value zero. Adding the corresponding solution therefore
realises the given pair. This proves exactness in Proposition~\ref{un:test}(1). The dimensions
of $L_x$ and $\mathsf T_x$ are locally constant by the block descriptions and
Lemma~\ref{un:lineD}, hence so is their sum $\dim\mathcal J_x$. The second derivatives of the
same solutions give the extensions in (2).

For an orthogonal decomposition the second Bianchi identity implies that the derivative of the
curvature on one summand vanishes in directions in the others. A generic flag projects to
regular flags for all summands, so equality in Cartan's estimate follows by addition. Since
$M\ne0$ requires index two, at most one summand contributes to $M$, and \eqref{un:extra} imposes
no condition on the others.

For (3) write $R=\sum_i R_i$ according to the independent summands of the stabiliser. Each
summand annihilates the support of the others and commutes with them. Thus $R_i(u,v)\cdot R_k=0$
for $i\ne k$ and $Q_R=\sum_i Q_{R_i}$. On the summand \eqref{un:retained} use
Lemma~\ref{un:lineD}, on the remaining completely reducible parts of the stabiliser use
Lemma~\ref{un:pure}, and on any completely reducible orthogonal factor of the original
representation use Lemma~\ref{un:solve}. Adding the resulting tensors gives \eqref{un:quadratic}.
\end{proof}

\begin{lem}[Generation on the null cone]\label{un:lorend}
For every $j\ge0$ the values of $G_j(x)$ on arguments in $x^\perp$ span $\h$ as $x$ ranges over
any non-empty relatively open subset of $O\cap C$ in Proposition~\ref{un:test}.
\end{lem}
\begin{proof}
We may take all generic null $x$ by Lemma~\ref{rationalspan}, since $G_j(x)$ and $x^\perp$ are
kernels of linear maps depending rationally on $x$. By equivariance the span is an ideal of $\h$.

For a proper summand $V_i$ the projection $x^\perp\to V_i$ is generically onto since $x$ has
non-zero component in $V_i^\perp$. Thus we may use arbitrary arguments in $V_i$. For irreducible
$V_i$ apply Appendix~\ref{un:cr} with trivial action on $V_i^\perp$.

On a reducible orthogonally indecomposable summand contraction of $G_j(x)$ in the $j$ derivative
arguments gives a spanning set of $L_x$ for every $j\ge1$. For \eqref{un:retained} insert $n$ in
all $j$ arguments by Lemma~\ref{un:lineD}. On the completely reducible parts of $\h_x$ contract
the generators $\xi^{\otimes j}\otimes R_z$, $\xi\ne0$, of Proposition~\ref{un:resolution} over
$\C$ and take real forms. Thus on a proper summand the assertion follows from \eqref{un:berger}
and $\im L_x=\im\K(\h_x)$.

Suppose now that $V$ is orthogonally indecomposable and $0\ne p\in V^\h$. For generic null $x$
we have $(x,p)\ne0$. Every $R\in L_x$ is supported on $\langle x,p\rangle^\perp$ by pair
symmetry. For $P\in\mathsf T_x$ and $a\in\langle x,p\rangle$ we therefore have
\[
                P_a(u,v)=-P_u(v,a)-P_v(a,u)=0.
\]
By symmetry this holds in every derivative argument of $G_j(x)$. We may thus project all
arguments to $\langle x,p\rangle^\perp\subset x^\perp$, and the same contraction argument applies.

Finally suppose $V^\h=0$ and $V$ is reducible. Since $x$ is null we have $e=x$ in the Witt
splitting for $P_0$, so $n$ and $E$ lie in $x^\perp$. Inserting $n$ in all derivative arguments
maps $G_j(x)$ onto $L_x$ by Lemma~\ref{un:lineD}. For $w\in E$ we obtain
\[
 \begin{aligned}
 \mathcal M(B)(n,w)&=B(w)+\tau_B(w)E_l,\\
 \big(t_l(w)\odot t_l(x)\big)(n,w)&=(w,w)\,l\wedge x .
 \end{aligned}
\]
The first line spans $\mathfrak q$ after projection by Lemma~\ref{low:projection}. In the
second, $(w,x)=0$ gives trace-freeness. Although $l\wedge x$ vanishes as a two-form on
$x^\perp$, it occurs as a curvature value there. Since $\mathbb R l=P_0\cap x^\perp$, these
values span $\ker\pi=\jj_{P_0}$ by Lemma~\ref{nullplanespan}. This proves
Proposition~\ref{un:test}(4).
\end{proof}

\begingroup
\raggedbottom

\endgroup

\end{document}